\documentclass[11pt,reqno]{amsart}

\usepackage[T1]{fontenc}
\usepackage[utf8]{inputenc}
\usepackage{amsmath,amssymb,amsthm,mathtools}
\usepackage{lmodern,microtype}
\usepackage[a4paper,margin=28mm]{geometry}
\usepackage{tikz}
\usetikzlibrary{arrows.meta}
\usepackage[colorlinks=true,linkcolor=blue,citecolor=blue,urlcolor=blue,bookmarksnumbered=true,bookmarksdepth=2]{hyperref}

\allowdisplaybreaks[2]
\theoremstyle{plain}
\newtheorem{theorem}{Theorem}[section]
\newtheorem{proposition}[theorem]{Proposition}
\newtheorem{lemma}[theorem]{Lemma}
\theoremstyle{definition}
\newtheorem{definition}[theorem]{Definition}

\numberwithin{equation}{section}

\DeclareMathOperator{\Rea}{Re}
\DeclareMathOperator{\Ima}{Im}
\DeclareMathOperator{\Aut}{Aut}
\DeclareMathOperator{\Ad}{Ad}
\DeclareMathOperator{\Ric}{Ric}
\DeclareMathOperator{\sgn}{sgn}
\DeclareMathOperator{\divop}{div}
\DeclareMathOperator{\id}{id}
\DeclareMathOperator{\dvol}{dvol}
\DeclareMathOperator{\TN}{TN}
\DeclareMathOperator{\spn}{span}
\DeclareMathOperator{\im}{im}
\DeclareMathOperator{\supp}{supp}

\newcommand{\R}{\mathbb{R}}
\newcommand{\C}{\mathbb{C}}
\newcommand{\Z}{\mathbb{Z}}
\newcommand{\Hbb}{\mathbb{H}}
\newcommand{\Pbb}{\mathbb{P}}
\newcommand{\CP}{\mathbb{CP}}
\newcommand{\SU}{\mathrm{SU}}
\newcommand{\SO}{\mathrm{SO}}
\newcommand{\GL}{\mathrm{GL}}
\newcommand{\Ugrp}{\mathrm{U}}
\newcommand{\calO}{\mathcal{O}}
\newcommand{\calA}{\mathcal{A}}
\newcommand{\calB}{\mathcal{B}}
\newcommand{\calF}{\mathcal{F}}
\newcommand{\calG}{\mathcal{G}}
\newcommand{\calH}{\mathcal{H}}

\newcommand{\calL}{\mathcal{L}}
\newcommand{\calS}{\mathcal{S}}
\newcommand{\calT}{\mathcal{T}}
\newcommand{\sfQ}{\mathsf{Q}}
\newcommand{\frh}{\mathfrak{h}}
\newcommand{\bfe}{\mathbf{e}}
\newcommand{\one}{\mathbf{1}}

\hypersetup{
  pdftitle={A gluing construction for nearly K\"ahler and nearly
    parallel G2-structures},
  pdfauthor={Yuanbo Zhou}
}
\begin{document}

\title[A gluing construction for nearly K\"ahler and nearly
parallel $\mathrm G_2$-structures]{A gluing construction for nearly K\"ahler and nearly
parallel $\mathrm G_2$-structures}

\author{Yuanbo Zhou}
\date{December 2026}

\begin{abstract}
We construct infinitely many nearly K\"ahler structures on
$S^2\times S^4$ with pairwise non-isometric metrics of cohomogeneity
two. We generalize our gluing construction to obtain further examples
of compact simply connected nearly K\"ahler six-manifolds.
We also construct compact simply connected proper nearly parallel
$\mathrm G_2$-manifolds by the same method. 
\end{abstract}

\maketitle
\begingroup\small\tableofcontents\endgroup

\section{Introduction}\label{sec:intro}

In this paper we study nearly K\"ahler structures on compact simply
connected six-manifolds. With the normalization~\eqref{eq:nk} below, only
six examples were previously known up to isometry~\cite{Foscolo}.
Four are homogeneous. Wolf and Gray~\cite{WolfGray} described them
as $3$-symmetric spaces. Butruille~\cite{Butruille} proved that
these four exhaust the homogeneous examples. They include
\begin{itemize}
  \item the complex projective space
  $\CP^3=\mathrm{Sp}(2)/(\mathrm{Sp}(1)\times\Ugrp(1))$,
  \item the manifold of complete flags in $\C^3$, $\SU(3)/T^2$, and
  \item the product $S^3\times S^3=\SU(2)^3/\Delta\SU(2)$,
  where $\Delta\SU(2)$ is the diagonal subgroup.
\end{itemize}
Foscolo and Haskins~\cite[Theorems~7.12 and~8.1]{FoscoloHaskins}
constructed the two inhomogeneous examples, one of them also on
$S^3\times S^3$. Both structures are invariant
under $\SU(2)\times\SU(2)$. In each case the principal orbits are
$(\SU(2)\times\SU(2))/\Delta\Ugrp(1)\cong S^2\times S^3$~\cite[Table~1]{FoscoloHaskins}. The action therefore has cohomogeneity
one.

All six examples occur on just four manifolds.
We construct infinitely many new nearly K\"ahler structures on
$S^2\times S^4$. 

For an $\SU(3)$-structure $(\omega,\Omega)$ on a six-manifold,
write $\Omega=\rho+i\widehat\rho$, $\sigma=\omega^2/2$ and
$\tau=(\omega,\rho,\widehat\rho,\sigma)$ (Section~\ref{subsec:positive-su3}).
We normalize the nearly K\"ahler equations by
\begin{equation}\label{eq:nk}
  d\omega=3\rho,\qquad d\widehat\rho=-4\sigma .
\end{equation}
Equations~\eqref{eq:nk} hold precisely when the induced $\mathrm G_2$-structure
on the metric cone is torsion-free. The metric $g$ on the link then
satisfies $\Ric(g)=5g$ (Section~\ref{subsec:nk-equations}).

Let $H=S^3\times S^3$ carry the homogeneous nearly K\"ahler structure
$\tau_H$ with metric $g_H$. Let $(Q,g_Q)$ be its Riemannian quotient by
the diagonal right circle $S^1_Z$ (Section~\ref{subsec:homog}), so
$Q\cong S^2\times S^3$. Write $\calO(a)$ for the line bundle
of degree $a$ on $\CP^1=S^2$ and $S(E)$ for the unit sphere bundle
of $E$. Set
\begin{equation}\label{eq:Mk-def}
 M_k=S\bigl(\R\oplus\calO(k)\oplus\calO(-k-2)\bigr).
\end{equation}
Oriented real rank-five bundles over $S^2$ are classified by their
second Stiefel--Whitney class. Here
\[
  w_2\bigl(\R\oplus\calO(k)\oplus\calO(-k-2)\bigr)
  \equiv k+(-k-2)\equiv0\pmod2,
\]
so $M_k$ is diffeomorphic to $S^2\times S^4$ for every $k$.
Set $G_k=\Ugrp(2)$ for odd $k$ and $G_k=\SO(3)\times S^1$ for even $k$.

\begin{theorem}\label{thm:main}
For every sufficiently large integer $k$, the manifold
$M_k$ admits a smooth $G_k$-invariant
nearly K\"ahler structure with metric $g_k$.
The metrics $g_k$ are pairwise non-isometric and have the
following properties.
\begin{enumerate}
  \item The connected isometry group of $(M_k,g_k)$ is $G_k$
  and acts with cohomogeneity two.

  \item As $k\to\infty$, $(M_k,g_k)$ collapses to $(Q,g_Q)$
  in the Gromov--Hausdorff topology.
  Let $S_k=S(\R\oplus0\oplus0)$. For each $d>0$, the
  curvature is uniformly bounded on
  $\{x\in M_k:d_{g_k}(x,S_k)\ge d\}$.

  \item For any sequence $x_k\in S_k$, we have
  \[
    (M_k,k^2g_k,x_k)
    \longrightarrow
    \bigl(\C\times\TN,\,g_{\C}+g_{\TN},\,(0,\mathrm{nut})\bigr)
  \]
  in the pointed Gromov--Hausdorff topology as $k\to\infty$.
  Here $g_{\C}$ is the Euclidean metric and $(\TN,g_{\TN})$
  is the one-centre Taub--NUT space of Section~\ref{subsec:TN-geom}.
\end{enumerate}
\end{theorem}

\noindent\emph{Further nearly K\"ahler examples.}
The construction on $S^2\times S^4$ inspire us to the five families of
nearly K\"ahler six-manifolds in Table~\ref{tab:further}.
The existence proofs follow much the similar strategy as the proof of
Theorem~\ref{thm:main}. We omit the details. In Section~\ref{sec:further}
we explain how to generalize the surgery, illustrate each case and
describe the detailed process of the resulting manifolds. We would be happy to
give the details if there is interest.

The manifolds in Table~\ref{tab:further} are compact and simply connected.
None is isometric to the round sphere, so every Killing field preserves
the nearly K\"ahler structure~\cite[\S3.4]{Foscolo}. As in
Section~\ref{sec:metric-limits}, the isometry group of $g$ and the
automorphism group of $\tau$ have the same identity component,
\[
  \operatorname{Isom}_0(M,g)=\Aut_0(M,\tau).
\]
We list this component in A--D and both full groups in E.
Here $c$ denotes cohomogeneity, $D_s$ the dihedral group of order $2s$,
and $k$ a sufficiently large positive integer.

\begin{table}[!hb]
\caption{Further examples.}
\label{tab:further}
\centering
\small
\setlength{\tabcolsep}{2pt}
\renewcommand{\arraystretch}{1.16}
\begin{tabular*}{\linewidth}{@{\extracolsep{\fill}}llclcccl@{}}
\hline
 & Surgery & Parameters & Six-manifold & $b_2$ & $b_3$ & $c$ & Symmetries\\
\hline
\hyperref[fig:more-A]{A} & Four sections & $k$ even & $(S^2)^3$ & $3$ & $0$ & $2$ & $\SO(3)\times S^1$\\
 & & $k$ odd & $E\times_{S^2}E$ & $3$ & $0$ & $2$ & $\Ugrp(2)$\\
\hyperref[fig:more-B]{B} & $r$ tori & $r\ge1$ & $W_r$ & $r$ & $2r+2$ & $3$ & $T^3$\\
\hyperref[fig:more-C]{C} & A square & $k$ odd or even & $Y_{4,k}$ & $7$ & $0$ & $4$ & $T^2$\\
\hyperref[fig:more-D]{D} & An octahedron & $k$ odd or even & $Y_{6,k}$ & $11$ & $0$ & $5$ & $S^1$\\
\hline
\hyperref[fig:more-E]{E} & Two polygons & $k$ even & $Z_{m,n',k}$ & $m+n'-1$ & $0$ & $6$ & $\operatorname{Isom}=D_m\times D_{n'}$\\
 & \multicolumn{6}{l}{$m,n'\ge2$, $6\nmid m$, $3\nmid n'$ and $m\equiv n'\pmod 2$}
 & $\Aut=\{(R,S):\det R=\det S\}$\\
\hline
\end{tabular*}
\end{table}

\pagebreak[3]
In A we take the fibre product of two $S^2$-bundles over $S^2$.
Both are trivial for even $k$. For odd $k$ both are isomorphic to the
nontrivial oriented $S^2$-bundle $E\to S^2$ (Section~\ref{subsec:more-spheres}).

In B we obtain, for every integer $r\ge1$, the connected sum
\[
 W_r=\bigl(\#^{\,r}(S^2\times S^4)\bigr)
      \mathbin{\#}\bigl(\#^{\,r+1}(S^3\times S^3)\bigr).
\]
We first describe the surgery construction of \(W_1\) and \(W_2\), and then iterate the procedure to obtain \(W_r\) for general \(r\)(Section~\ref{subsec:more-tori}). 

In C and D, $Y_{N,k}$ is a bundle over $S^2$ with fibre
$\#^{\,N-1}(S^2\times S^2)$, where $N=4$ in C and $N=6$ in D.
We obtain infinitely many diffeomorphism types for each $N$
(Section~\ref{subsec:more-spheres}).

In E, $m$ and $n'$ count the vertices of the two polygons, with
a diameter counted as a two-gon. 
The lower bound on $k$ may depend on $m$ and $n'$.
The automorphism group has index two in the isometry group. A pair $(R,S)\in D_m\times D_{n'}$ preserves the nearly K\"ahler
structure precisely when both are rotations or both are reflections
(Section~\ref{subsec:more-reversal}). 

Theorem~\ref{thm:main} answers Madnick's question~\cite[Introduction]{Madnick}
on the existence of compact simply connected nearly K\"ahler
six-manifolds of cohomogeneity two. Example A gives two further
diffeomorphism types.
Moroianu and Nagy~\cite[Section~1]{MN} conjectured that the only
compact nearly K\"ahler six-manifold admitting an effective $T^3$-action
preserving the structure is the homogeneous $S^3\times S^3$.
Already for $r=1$, B would give a counterexample.

Each of A--E gives infinitely many pairwise non-isometric metrics.
With the normalization~\eqref{eq:nk}, all these families collapse
in the Gromov--Hausdorff topology.

\vspace{5pt}
\noindent\emph{Nearly parallel $\mathrm G_2$-manifolds.}
A natural question is whether our surgery for nearly K\"ahler
six-manifolds extends to nearly parallel $\mathrm G_2$-manifolds.

A positive three-form $\varphi$ on a seven-manifold determines a
metric $g_\varphi$ and an orientation. We say that $\varphi$ is
\emph{nearly parallel} if
\[
 d\varphi=4 *_\varphi\varphi,
\]
where $*_\varphi$ is the
Hodge star of $g_\varphi$. With this normalization
the metric cone has holonomy contained in $\mathrm{Spin}(7)$.
We call the structure \emph{proper} if the holonomy is
$\mathrm{Spin}(7)$~\cite{FKMSseven}.

The seven-manifolds in Table~\ref{tab:seven} are compact and simply
connected. In F--H we start with the squashed seven-sphere (defined
in Section~\ref{subsec:seven-squashed}). In I we first construct compact nearly parallel
$\mathrm G_2$-manifolds with automorphism group $T^4$
and then apply circle surgery to them. As for the nearly
K\"ahler examples in Table~\ref{tab:further}, we explain in Section~\ref{sec:seven}
how to obtain each manifold by surgery.
We omit the analytic details and would be happy to provide the
proofs to interested readers.%
\def\sevenDraftURL{}%
\ifx\sevenDraftURL\empty\else
  \space Preliminary drafts are also available in the
  \href{\sevenDraftURL}{author's GitHub repository}.%
\fi

An automorphism of $(M,\varphi)$ is a diffeomorphism preserving
$\varphi$ and hence $g_\varphi$. In general an isometry need not
preserve $\varphi$~\cite[Introduction]{RSseven}. For the proper
structures in Table~\ref{tab:seven} the two full groups coincide
(Section~\ref{sec:seven}),
\[
  \operatorname{Isom}(M,g_\varphi)=\Aut(M,\varphi).
\]
We list a subgroup of the identity component $\Aut_0$ in F,
$\Aut_0$ itself in G and H, and the full group in I. In G and H we use
the hypothesis on Killing fields in Section~\ref{subsec:seven-squashed}.
As in Table~\ref{tab:further}, $c$ denotes cohomogeneity and $k$
is a sufficiently large positive integer.

\begin{table}[!hb]
\caption{Seven-manifolds obtained by circle surgery.}
\label{tab:seven}
\centering
\small
\setlength{\tabcolsep}{2pt}
\renewcommand{\arraystretch}{1.16}
\begin{tabular*}{\linewidth}{@{\extracolsep{\fill}}llclcccl@{}}
\hline
 & Surgery & Parameters & Seven-manifold
 & $b_2$ & $b_3$ & $c$ & Symmetries\\
\hline
\hyperref[flow:seven-F]{F}
 & A regular polygon
 & $n\ge2$
 & $\mathcal P_{n,0}/T^n_k$
 & $n$ & $n-1$ & $\le5$ & $\Aut_0\supseteq T^2$\\
\hyperref[flow:seven-G]{G}
 & Products and spheres
 & $n\ge6$ even, $m=2$
 & $\mathcal P_{n,2}/T^{n+2}_k$
 & $n+2$ & $n-1$ & $5$ & $\Aut_0=T^2$\\
 & & & & & & $6$ & $\Aut_0=S^1$\\
 & & $n\ge6$ even, $m\ge3$
 & $\mathcal P_{n,m}/T^{n+m}_k$
 & $n+m$ & $n-1$ & $6$ & $\Aut_0=S^1$\\
\hline
\hyperref[flow:seven-H]{H}
 & Two polygons
 & $m\ge3$, $4\mid k$
 & $U_{m,k}\cup_{\partial}(\mathbb{RP}^3\times N_0)$
 & $m$ & $0$ & $7$ & $\Aut_0=\{1\}$\\
\hline
\hyperref[flow:seven-I]{I}
 & Two $T^3$-orbits
 & $p\gg1$
 & $X_{p+2}$
 & $p+2$ & $3p+11$ & $3$ & $\Aut=T^4$\\
\hline
\end{tabular*}
\end{table}

Here $\mathcal P_{n,m}$ and $T^{n+m}_k$ are the fibre product
and the torus (defined in~\eqref{eq:seven-pullback}
and~\eqref{eq:seven-torus}). In H we glue $U_{m,k}$ (defined in
Section~\ref{subsec:seven-reverse}) to the product of $\mathbb{RP}^3$
with the truncation of $N_0$ (defined in Section~\ref{subsec:more-reversal}).

After Problem~8.11 in~\cite{BGseven}, Boyer and Galicki suggested
looking for a proper nearly parallel $\mathrm G_2$-manifold with
$b_3\ne0$. See also Semmelmann, Wang and Wang~\cite[p.~3]{SWWseven}. The manifolds in F, G and I would give such examples. More generally, we
can prescribe any positive third Betti number.

In G, for $m=2$ we would obtain metrics of cohomogeneities five
and six on the same manifold.

In H we would obtain a proper nearly parallel $\mathrm G_2$-metric
with finite isometry group.

In I put
\[
 X_p=\bigl(\#^{\,p}(S^2\times S^5)\bigr)
     \mathbin{\#}\bigl(\#^{\,3p+5}(S^3\times S^4)\bigr).
\]
For every sufficiently large integer $p$, we construct
infinitely many proper nearly parallel $\mathrm G_2$-structures
on $X_p$ with pairwise non-isometric metrics and 
automorphism group $T^4$.

Russo and Swann~\cite[Corollary~4.7]{RSseven} constructed
incomplete nearly parallel $\mathrm G_2$-manifolds admitting
an effective $T^4$-action preserving the three-form.
They noted in~\cite[Introduction]{RSseven} that no complete
examples with this symmetry were known. Since $X_p$ is
compact, our construction answers their existence question.

Starting from any one of these structures on $X_p$, we
obtain by circle surgery infinitely many proper nearly
parallel $\mathrm G_2$-structures on $X_{p+2}$ with pairwise
non-isometric metrics and full automorphism group $T^4$
(Section~\ref{subsec:seven-tori}).

As $k\to\infty$ with the other parameters fixed, the metrics
in F--I collapse in the Gromov--Hausdorff topology.
In I the limit is the Riemannian quotient of $X_p$ by
a free circle in $T^4$.

\subsection{Outline of the construction}

\subsubsection{The circle surgery}
Write $\SU(2)=S^3$ as the unit quaternions in $\Hbb$, with imaginary
units $i,j,\ell$ satisfying $ij=\ell$. We identify $\C$ with
$\R\oplus i\R\subset\Hbb$ and orient $S^2\subset\Ima\Hbb$
by its outward normal. On $H=S^3\times S^3$,
let $\SU(2)$ act diagonally on the left by $g\cdot(p,q)=(gp,gq)$.
The diagonal right circle $S^1_Z$, with generator $Z$ of period $2\pi$,
acts by $(p,q)\mapsto(pe^{it},qe^{it})$. The quotient map is
\[
  \pi_Q(p,q)=(n,b)=(pip^{-1},qp^{-1})\in S^2\times S^3.
\]
Left multiplication by $g\in\SU(2)$ then descends to
$g\cdot(n,b)=(gng^{-1},gbg^{-1})$ on $Q$.

\begin{figure}[!htbp]
\centering
\begingroup
\definecolor{opInk}{HTML}{1D3445}
\definecolor{opBlue}{HTML}{16599D}
\definecolor{opRed}{HTML}{AF284E}
\definecolor{opTeal}{HTML}{007969}
\definecolor{opSlate}{HTML}{53646F}
\definecolor{opBase}{HTML}{A95B00}
\definecolor{opCircle}{HTML}{76389D}
\begin{tikzpicture}[x=1cm,y=1cm,>=Stealth,
  font=\fontsize{8}{9.3}\selectfont,text=opInk,line join=round,line cap=round,
  every node/.style={inner sep=1.3pt},
  title/.style={font=\fontsize{9}{10.2}\selectfont\bfseries},
  fine/.style={line width=.48pt},outline/.style={line width=.82pt,draw=opInk},
  action/.style={-{Stealth[length=2.2mm]},line width=.98pt,draw=opInk},
  smallarrow/.style={-{Stealth[length=1.4mm]},line width=.62pt},
  section/.style={line width=.55pt,dash pattern=on 2pt off 1.6pt}]
\path[use as bounding box] (0,0) rectangle (15.25,13.67);

\newcommand{\surgerybase}[2]{%
  \begin{scope}[shift={(#1,3.25)}]
    \draw[outline,fill=opBase!21,draw=opBase] (0,0) ellipse (.68 and .49);
    \draw[fine,opSlate!68] (-.66,.07) arc[start angle=175,end angle=365,
      x radius=.66,y radius=.16];
    \draw[fine,opSlate!64] (-.14,.47) .. controls (-.47,.25) and (-.45,-.18) .. (-.12,-.47);
    \draw[fine,densely dotted,opSlate] (0,.17) -- (0,#2);
    \fill[opInk] (0,.17) circle (1.55pt);
    \node[right] at (.08,.22) {$n$};
    \node[right] at (.77,-.05) {$S^2$};
  \end{scope}}
\newcommand{\surgerycap}[3]{%
  \begin{scope}[shift={(#1,#2)},yscale=#3]
    \draw[outline,fill=\capcol!38] (-.69,0) .. controls (-.67,.42) and (-.32,.73) ..
      (0,.73) .. controls (.32,.73) and (.67,.42) .. (.69,0)
      arc[start angle=0,end angle=-180,x radius=.69,y radius=.13] -- cycle;
    \draw[fine,draw=\capcol!72] (-.57,.35) arc[start angle=180,end angle=360,x radius=.57,y radius=.11];
    \draw[fine,draw=\capcol!72] (-.365,.57) arc[start angle=180,end angle=360,x radius=.365,y radius=.073];
    \draw[fine,draw=\capcol!66,dashed] (-.69,0) arc[start angle=180,end angle=0,x radius=.69,y radius=.13];
    \fill[\capcol] (0,.73) circle (1.85pt);
  \end{scope}}

\newcommand{\freecircle}[2]{%
  \begin{scope}[shift={(#1,#2)}]
    \node at (-.57,0) {$\times$};
    \draw[opCircle,fill=opCircle!12,line width=.82pt] (0,0) ellipse (.21 and .56);
    \node[text=opCircle] at (0,.79) {$S^1$};
  \end{scope}}
\newcommand{\slicecylinder}[4]{%
  \begin{scope}[shift={(#1,#2)}]
    \draw[outline,fill=#3] (-.78,-.68) -- (-.78,.68)
      arc[start angle=180,end angle=0,x radius=.78,y radius=.17] -- (.78,-.68)
      arc[start angle=0,end angle=-180,x radius=.78,y radius=.17] -- cycle;
    \draw[fine,opSlate] (-.78,.68) arc[start angle=180,end angle=360,x radius=.78,y radius=.17];
    \draw[fine,densely dashed,opSlate!70] (-.78,-.68) arc[start angle=180,end angle=0,x radius=.78,y radius=.17];
    #4
  \end{scope}}
\node[title] at (3.66,13.46) {(a) Before surgery};
\node at (3.66,13.07) {Quotient $Q=S^2\times S^3$};
\node[title] at (11.06,13.46) {(b) After excision};
\node at (11.06,13.07) {Punctured $S^3$-fibre, $I=(-1,1)$};

\begin{scope}[shift={(3.01,11.86)}]
  \draw[outline,fill=opSlate!6] (0,0) ellipse (.72 and .76);
  \draw[fine,opSlate!65] (-.72,0) arc[start angle=180,end angle=360,x radius=.72,y radius=.14];
  \draw[fine,opSlate!55,dashed] (-.72,0) arc[start angle=180,end angle=0,x radius=.72,y radius=.14];
  \draw[section,opBlue] (-1.18,.59) .. controls (-.78,.87) and (-.32,.82) .. (0,.76)
      .. controls (.48,.64) and (.75,.65) .. (1.12,.83);
  \draw[section,opRed] (-1.18,-.93) .. controls (-.73,-.68) and (-.36,-.64) .. (0,-.76)
      .. controls (.49,-.90) and (.71,-.89) .. (1.12,-.70);
  \fill[opBlue] (0,.76) circle (1.9pt);
  \fill[opRed] (0,-.76) circle (1.9pt);
  \node[anchor=east,text=opBlue] at (-.82,.83) {$\Sigma_+(n)$};
  \node[anchor=east,text=opRed] at (-.82,-.71) {$\Sigma_-(n)$};
  \node at (0,.05) {$S^3$};
\end{scope}
\freecircle{4.85}{11.86}
\slicecylinder{10.48}{11.86}{opSlate!8}{\node at (0,0) {$I\times S^2$};}
\freecircle{12.36}{11.86}
\begin{scope}[shift={(0,7.01)}]
  \surgerybase{3.01}{.82}
  \surgerybase{10.48}{.80}
\end{scope}
\node[anchor=west] at (4.26,10.30) {Degree $k$ over the base};
\node[align=center] at (12.36,10.77) {Degree $0$ on a\\linking $S^2$};
\draw[action] (5.76,11.86) -- (8.96,11.86);
\node[align=center] at (7.36,12.30) {Remove $\Sigma_+(n)$\\and $\Sigma_-(n)$};

\draw[action,rounded corners=3pt] (12.77,11.86) -- (14.62,11.86) -- (14.62,9.22)
   -- (1.90,9.22) -- (1.90,8.72);
\node[fill=white,inner xsep=5pt] at (6.25,9.22) {Twist by $\mathcal S$ on each linking $S^2$};

\node[title] at (1.90,8.40) {(c) After the twist};
\node at (1.90,7.98) {Hopf bundle over each $S^2$};
\node[title] at (7.32,8.40) {(d) Two Taub--NUT four-balls per fibre};
\node at (7.32,7.98) {Hopf fibration $S^3\to S^2$ on both boundaries};
\node[title] at (12.58,8.40) {(e) After surgery};
\node at (12.58,7.98) {The compactified fibre over $n$};

\slicecylinder{1.90}{5.95}{opTeal!28}{%
  \foreach \xx in {-.46,-.08,.30}{
    \draw[opTeal!88,line width=.73pt] (\xx,-.29)
      .. controls ++(.19,.20) and ++(.17,.22) .. (\xx+.10,.29)
      .. controls ++(-.16,-.11) and ++(-.15,-.12) .. (\xx,-.29);}
}
\node at (1.90,7.19) {$I\times S^3$};
\surgerybase{1.90}{1.81}
\node at (1.90,2.40) {Degree $-1$ on a linking $S^2$};
\draw[action] (3.33,5.93) -- (5.90,5.93);
\node[align=center] at (4.62,6.39) {Truncate\\both ends};
\draw[action] (9.04,5.93) -- (10.81,5.93);
\node[align=center] at (9.91,6.42) {Glue along\\boundary $S^3$};

\begin{scope}[shift={(7.30,5.95)}]
  \draw[outline,fill=opTeal!28] (-.69,-.53) -- (-.69,.53)
    arc[start angle=180,end angle=0,x radius=.69,y radius=.16] -- (.69,-.53)
    arc[start angle=0,end angle=-180,x radius=.69,y radius=.16] -- cycle;
  \foreach \xx in {-.50,-.12,.26}{
    \draw[opTeal!83,line width=.69pt] (\xx,-.29) .. controls ++(.20,.23) and ++(.20,.25) .. (\xx+.11,.30)
      .. controls ++(-.17,-.10) and ++(-.16,-.12) .. (\xx,-.29);}
  \draw[fine,opTeal!78] (-.69,.53) arc[start angle=180,end angle=360,x radius=.69,y radius=.16];
  \draw[fine,dashed,opTeal!65] (-.69,-.53) arc[start angle=180,end angle=0,x radius=.69,y radius=.16];
\end{scope}
\def\capcol{opBlue}\surgerycap{7.30}{6.96}{1}
\def\capcol{opRed}\surgerycap{7.30}{4.95}{-1}
\node[left,text=opBlue] at (6.68,7.53) {nut};
\draw[fine,opBlue] (6.73,7.54) -- (7.22,7.66);
\node[left,text=opRed] at (6.68,4.42) {nut};
\draw[fine,opRed] (6.73,4.40) -- (7.22,4.25);
\draw[smallarrow,opBlue] (7.30,6.78) -- (7.30,6.51);
\draw[smallarrow,opRed] (7.30,5.13) -- (7.30,5.42);
\node[right,text=opBlue,align=left] at (8.04,7.29) {$\varepsilon\mathrm{TN}$ at $\Sigma_+(n)$};
\node[right,text=opRed,align=left] at (8.04,4.60) {$\varepsilon\mathrm{TN}$ at $\Sigma_-(n)$};
\node[right] at (8.05,5.41) {boundary $S^3$};
\surgerybase{7.30}{.90}
\node at (7.30,2.40) {Same base factor $\mathcal O(k)$};

\begin{scope}[shift={(11.94,6.02)}]
  \draw[outline,fill=opTeal!28] (-.69,-.47) -- (-.69,.47) -- (.69,.47)
     -- (.69,-.47) arc[start angle=0,end angle=-180,x radius=.69,y radius=.13] -- cycle;
  \node at (0,-.02) {$S^4$};
\end{scope}
\def\capcol{opBlue}\surgerycap{11.94}{6.49}{1}
\def\capcol{opRed}\surgerycap{11.94}{5.55}{-1}
\draw[smallarrow] (12.74,5.83) .. controls (13.11,5.80) and (13.31,5.55) .. (13.40,5.31);
\node[right,align=left] at (12.94,6.24) {Quotient\\by $S^1_K$};
\begin{scope}[shift={(13.95,5.02)}]
  \draw[outline,fill=opSlate!7] (0,0) ellipse (.43 and .52);
  \draw[fine,opSlate!70] (-.43,0) arc[start angle=180,end angle=360,x radius=.43,y radius=.11];
  \fill[opBlue] (0,.52) circle (1.45pt);
  \fill[opRed] (0,-.52) circle (1.45pt);
  \node[right] at (.44,0) {$S^3$};
\end{scope}
\node[align=center] at (13.85,4.06) {Circles collapse\\at both nuts};
\surgerybase{11.94}{1.50}
\node at (12.58,2.40) {$w_2=0,\quad M_k\cong S^2\times S^4$};

\draw[opSlate!48,line width=.55pt] (.12,2.10) -- (7.84,2.10);
\node[anchor=west] at (.12,1.77) {\textbf{Above a sphere surrounding one puncture}};
\node[anchor=west] at (.12,1.30) {Degree $0$: $S^2\times S^1$\qquad Degree $-1$: Hopf $S^3$};
\draw[opBase,line width=.65pt] (.20,.17) .. controls (.95,.09) and (1.62,.09) .. (2.37,.17);
\foreach \xx/\yb in {.62/.14,1.27/.11,1.92/.14}{
  \draw[opSlate,densely dotted,fine] (\xx,\yb) -- (\xx,.43);
  \fill[opBase] (\xx,\yb) circle (1pt);
  \begin{scope}[shift={(\xx,.66)}]
    \filldraw[fill=opTeal!28,draw=opSlate,line width=.45pt]
      (-.16,-.08) rectangle (.16,.08);
    \filldraw[fill=opBlue!55,draw=opBlue,line width=.55pt]
      (-.16,.08) .. controls (-.16,.29) and (.16,.29) .. (.16,.08) -- cycle;
    \filldraw[fill=opRed!55,draw=opRed,line width=.55pt]
      (-.16,-.08) .. controls (-.16,-.29) and (.16,-.29) .. (.16,-.08) -- cycle;
  \end{scope}}
\node[anchor=west] at (2.58,.77) {\textbf{Two disk bundles over $S^2$}};
\node[anchor=west] at (2.58,.35) {$\mathcal D_k^+\to\Sigma_+,\qquad \mathcal D_k^-\to\Sigma_-$};

\draw[opBlue!75,fine,densely dotted] (11.94,7.22) circle (.14);
\draw[-{Stealth[length=1.45mm]},opBlue!64,densely dashed,line width=.55pt] (12.06,7.29) .. controls (12.38,7.77) and
 (14.68,7.83) .. (14.95,7.13) -- (14.95,2.12);
\draw[opBlue!45,fill=opBlue!8,rounded corners=2pt,line width=.68pt]
  (8.00,.04) rectangle (15.22,2.10);
\node[anchor=west,title] at (8.18,1.82) {(f) Blow-up at a point of $\Sigma_+$};
\begin{scope}[shift={(9.29,.51)},x=.74cm,y=.74cm]
  \fill[opSlate!10] (-1.30,-.10) -- (.60,-.39) -- (1.30,.10) -- (-.60,.39) -- cycle;
  \begin{scope}
  \clip (-1.30,-.10) -- (.60,-.39) -- (1.30,.10) -- (-.60,.39) -- cycle;
  \foreach \t in {-2,-1.6,...,2.0}{
     \draw[opSlate!53,line width=.37pt] (\t,-.80) -- ++(2.28,1.60);
     \draw[opSlate!53,line width=.37pt] (-1.52,\t) -- ++(3.04,-.46);}
  \end{scope}
  \draw[draw=opBlue,fill=opBlue!23,line width=.72pt] (0,0)
   .. controls (-.28,.02) and (-.36,.34) .. (-.37,1.24)
   arc[start angle=180,end angle=0,x radius=.37,y radius=.09]
   .. controls (.36,.34) and (.28,.02) .. (0,0);
  \foreach \yy/\rr in {.17/.23,.42/.32,.78/.357,1.24/.37}{
    \draw[fine,opBlue!80] (-\rr,\yy) arc[start angle=180,end angle=360,x radius=\rr,y radius=.071];}
  \fill[opBlue] (0,0) circle (1.6pt);
\end{scope}
\node[anchor=west] at (10.60,1.24) {$k=\varepsilon^{-1}$ brings $\varepsilon\mathrm{TN}$ to unit scale};
\node[anchor=west] at (10.60,.82) {$T_nS^2\simeq\mathbb C$};
\node[anchor=west] at (10.60,.36) {Pointed limit $\mathbb C\times\mathrm{TN}$};
\end{tikzpicture}
\endgroup
\caption{Circle surgery over a fixed $n\in S^2$. The purple circle in
(a) and (b) is the circle factor, of length $4\pi\varepsilon/3$, over $\{n\}\times S^3$. Removing the two points $\Sigma_\pm(n)$
changes the quotient fibre from $S^3$ to $I\times S^2$. In (c) the
twist has degree $-1$ on each linking sphere $\CP^1$, so
the circle bundle at each height is the Hopf fibration $S^3\to S^2$.
Truncating both ends gives two boundary three-spheres $S^3$. Gluing a rescaled Taub--NUT four-ball
to each boundary $S^3$ gives the $S^4$ in (e). As $n$ varies, the blue and red four-balls
form the disk bundles $\mathcal D_k^+\to\Sigma_+$ and $\mathcal D_k^-\to\Sigma_-$.
The circle $S^1_K$ in (e) acts by~\eqref{eq:K-action}.
In (d) and (f), $\varepsilon\TN$ denotes $(\TN,\varepsilon^2g_{\TN})$
(Section~\ref{subsec:TN-geom}).}
\label{fig:topology}
\end{figure}
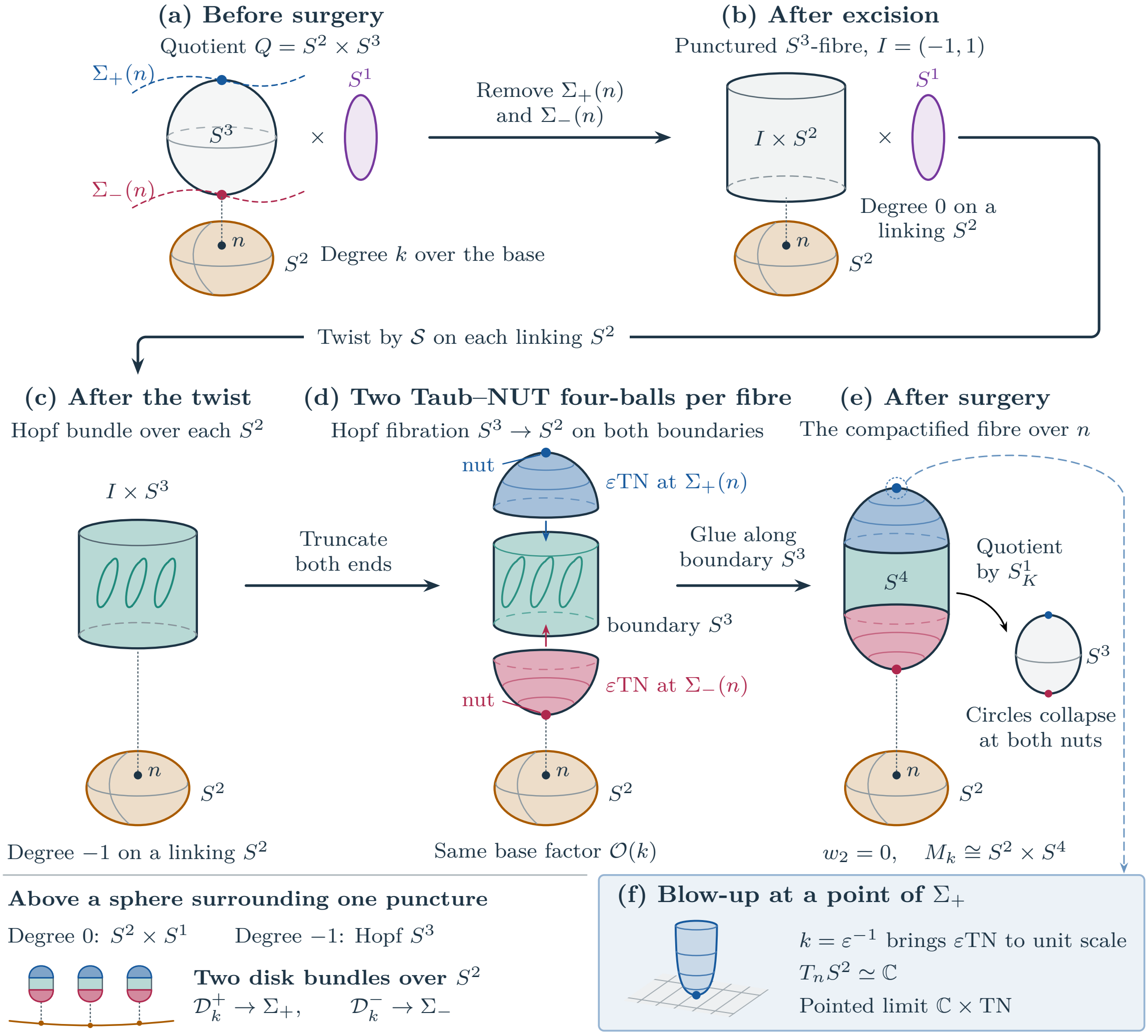

\emph{Step 1. The $\Z_k$-quotient and excision of $\Sigma_\pm$.}
In the coordinates $(p,b)=(p,qp^{-1})$ on $H$, the $S^1_Z$-action
is $(p,b)\mapsto(pe^{it},b)$. Put $\varepsilon=1/k$. Quotienting
by $\Z_k\subset S^1_Z$ reduces the circle length from $4\pi/3$ to
$4\pi\varepsilon/3$. The resulting circle bundle
\[
  H/\Z_k\cong(S^3/\Z_k)\times S^3\longrightarrow S^2\times S^3
\]
is the pullback of $S(\calO(k))=S^3/\Z_k\to S^2$ by the first
projection. Thus over a fixed $n\in S^2$
we have the product $S^3\times S^1$ in Figure~\ref{fig:topology}(a).

In $\{n\}\times S^3$ remove the two points
$\Sigma_\pm(n)=(n,\exp(\theta_\pm n))$, where $\theta_\pm=\pm\pi/6$.
As $n$ varies, these points trace out two sections $\Sigma_\pm$
of $Q\to S^2$ (Section~\ref{subsec:homog}). To describe the punctured
fibre, use the change of coordinates $(n,b')=\Upsilon^{-1}(n,b)$
given by a M\"obius transformation (Section~\ref{subsec:surgery}).
It sends $\Sigma_+(n)$ to $(n,-1)$ and $\Sigma_-(n)$ to $(n,1)$.
On the complement of these two points write
\[
  b'=t+\sqrt{1-t^2}\,m,\qquad t\in I=(-1,1),\quad m\in S^2\subset\Ima\Hbb.
\]
The punctured fibre is therefore $I\times S^2$, and the circle bundle
over it is still the product $I\times S^2\times S^1$ in
Figure~\ref{fig:topology}(b).

\emph{Step 2. An $\SU(2)$-equivariant description of the punctured base.}
To twist the circle bundle equivariantly, we first describe how
$\SU(2)$ acts on the punctured fibres. Write
$m=an+\xi$ with $a\in\R$, $\xi\in T_nS^2$ and $a^2+|\xi|^2=1$.
The map $(a,\xi)\mapsto an+\xi$ trivializes the real bundle
$\R\oplus TS^2$. Since $\Upsilon$ is $\SU(2)$-equivariant, $g\in\SU(2)$
acts on $n$ and $m$ by simultaneous conjugation, taking $T_nS^2$ to
$T_{gng^{-1}}S^2$. Thus we can describe the structure merely on a point on $S^2$.

At $n=i$, the stabilizer $\{e^{it}\}\subset\SU(2)$ fixes $\R\cdot i$
and rotates $T_iS^2=\spn\{j,\ell\}$ by $2t$. Thus, with its complex
orientation, $TS^2=\calO(2)$ as an $\SU(2)$-equivariant line bundle.
Writing $\calO=\calO(0)$, we obtain
(Section~\ref{subsec:surgery})
\[
 \calF=S(\R\oplus\calO(2))\cong\Pbb(\calO\oplus\calO(2)),\qquad
 Q^\circ=Q\setminus(\Sigma_+\cup\Sigma_-)\cong I\times\calF.
\]

\emph{Step 3. Twisting the circle bundle from $I\times S^2\times S^1$ to $I\times S^3$.}
For fixed $n\in S^2$ and $t\in I$, the projective line
$\calF_n=\Pbb(\calO_n\oplus\calO(2)_n)$ is a linking sphere
in the punctured $S^3$. The bundle $\calO(k)$
is pulled back from $S^2$ and hence has degree zero on $\calF_n$.
To twist the circle bundle, we need to obtain the Hopf fibration over $\calF_n$ and thus we need a line bundle
of degree $-1$ there.

A point of $\calF_n$ is a complex line $L\subset\calO_n\oplus\calO(2)_n$.
The tautological line bundle $\calS=\calO_{\calF}(-1)$ has fibre $L$
at this point. Since $\calS$ has degree $-1$ on every $\calF_n$, we
replace $\calO(k)$ over $I\times\calF$ by $\calO(k)\otimes\calS$
and take its unit circle bundle
\[
  M_k^\circ:=S\bigl(\calO(k)\otimes\calS\bigr)\longrightarrow I\times\calF\cong Q^\circ.
\]

Over each $n$ the Hopf fibration on the linking spheres replaces
the product $I\times S^2\times S^1$ by the cylinder $I\times S^3$
in Figure~\ref{fig:topology}(c).

\emph{Step 4. Capping both ends with rescaled Taub--NUT four-balls.}
Truncate the cylinder $I\times S^3$ near its two ends and glue a
rescaled Taub--NUT four-ball to each boundary three-sphere
(Figure~\ref{fig:topology}(d)). The fibre over $n$ is now $S^4$,
with circle quotient $S^3$ and one fixed point at each nut
(Figure~\ref{fig:topology}(e)).

To see how these four-balls fit $\SU(2)$-equivariantly over $S^2$, recall that
the fibre of $\calO(k)\otimes\calS$ at $L\in\calF_n$ is the line
\[
  \calO(k)_n\otimes L\ \subset\
  \calO(k)_n\otimes(\calO_n\oplus\calO(2)_n)
  =\calO(k)_n\oplus\calO(k+2)_n.
\]
Conversely, a unit vector in the direct sum determines $L$ by
tensoring the line it spans with $\calO(-k)_n$.
Thus at each height $t$ the Hopf three-spheres form the unit sphere
bundle of $\calO(k)\oplus\calO(k+2)$. Complex conjugation identifies
the second summand with $\calO(-k-2)$. The four-balls at the two ends
therefore form two copies $\mathcal D_k^\pm\to\Sigma_\pm$ of the
disk bundle of $\calO(k)\oplus\calO(-k-2)$ (Section~\ref{subsec:glue-map}).
By the calculation of $w_2$ above, each is diffeomorphic to $S^2\times B^4$,
although $\calO(k)\oplus\calO(-k-2)$ is nontrivial both as a complex
bundle and as a $G_k$-equivariant bundle.

Gluing in the two disk bundles gives the sphere bundle $M_k$
in~\eqref{eq:Mk-def} (Section~\ref{subsec:surgery}).
The zero section of $\mathcal D_k^\pm$ lies at $x_0=\mp1$, where $x_0$
is the coordinate in the real summand of~\eqref{eq:Mk-def}.

To describe the action on $M_k$, fix $n\in S^2$ and choose $p\in\SU(2)$
with $pip^{-1}=n$. Since the Hopf bundle is $S(\calO(1))$, the choice of $p$ gives a unit vector
in $\calO(1)_n$. Let $p^\vee\in\calO(-1)_n$ be its dual, so that
$p^\vee(p)=1$. Using the induced frames of $\calO(k)_n$ and
$\calO(-k-2)_n$, we can write each point of $M_k$ over $n$ uniquely as
\[
  \bigl(x_0,u\,p^{\otimes k},v\,(p^\vee)^{\otimes(k+2)}\bigr),
  \qquad x_0\in\R,\quad u,v\in\C,\quad x_0^2+|u|^2+|v|^2=1.
\]
Every other choice of $p$ over $n$ is of the form $pe^{it}$. We may therefore represent points of $M_k$ by
classes $[p,x_0,u,v]$ under the equivalence relation
\begin{equation}\label{eq:Mk-equiv}
 (pe^{it},x_0,u,v)\sim(p,x_0,e^{ikt}u,e^{-i(k+2)t}v).
\end{equation}
Conjugating the second coordinate gives $(u,\bar v)$ in
$\calO(k)_n\oplus\calO(k+2)_n$. The Hopf circle multiplies both
coordinates by $e^{is}$.
Thus the fibre circle $S^1_K$, with generator $K$, acts by
\begin{equation}\label{eq:K-action}
 e^{is}[p,x_0,u,v]=[p,x_0,e^{is}u,e^{-is}v].
\end{equation}
Moreover the left $\SU(2)$ action acts on $M_k$ by\[
g\cdot[p,x_0,u,v]=[gp,x_0,u,v],
\]
since every step in our surgery is $\SU(2)$-equivariant.

Left multiplication on $p$ commutes with the fibre circle.
Taking $e^{it}=-1$ in~\eqref{eq:Mk-equiv}, we see that $-1\in\SU(2)$
acts on both $u$ and $v$ by $(-1)^k$. Since only $\pm1\in\SU(2)$
act trivially on $S^2$, the kernel of the $\SU(2)\times S^1_K$-action
is $\{(1,1),(-1,(-1)^k)\}$. The effective group is therefore
\[
  G_k\cong
  \begin{cases}
    (\SU(2)\times S^1_K)/\{\pm(1,1)\}\cong\Ugrp(2),& k\text{ odd},\\
    (\SU(2)/\{\pm1\})\times S^1_K\cong\SO(3)\times S^1,& k\text{ even}.
  \end{cases}
\]
The principal orbits have dimension four (Section~\ref{subsec:orbits}).

\subsubsection{The approximate nearly K\"ahler structure}
The homogeneous nearly K\"ahler structure $\tau_H$ descends to $H/\Z_k$.
The twist changes the circle bundle but leaves the base $Q^\circ$ unchanged.

\emph{Step 1. The exterior structure on $M_k^\circ$.}
Let $\eta_0$ be the $g_H$-orthogonal connection on $H$ with
$\eta_0(Z)=1$ (Section~\ref{subsec:homog}). On $M_k^\circ$ let
$\eta_\varepsilon$ be the tensor product connection on
$\calO(k)\otimes\calS$ divided by $k$. Each component $\gamma$ of
$\tau_H$ is $S^1_Z$-invariant. In the decomposition
$\gamma=\gamma_{\mathrm{hor}}+\eta_0\wedge\iota_Z\gamma$, both
$\gamma_{\mathrm{hor}}$ and $\iota_Z\gamma$ descend to $Q$.
We pull these two forms back from $Q^\circ$ to $M_k^\circ$ and
replace $\eta_0$ by $\eta_\varepsilon$. This gives a positive
$\SU(3)$-structure $\tilde\tau_H$ on $M_k^\circ$ with circle length
$4\pi\varepsilon/3$ (Section~\ref{subsec:exterior}).

In normal coordinates $y$ about $\Sigma_\pm$, put $r=|y|$
(Section~\ref{subsec:normal-coframes}). The curvature of $\calS$
introduces an error in~\eqref{eq:nk} of order $\varepsilon$ away
from the sections and $O(\varepsilon/r^2)$ near them.

\emph{Step 2. The choice of $\Sigma_\pm$ and the structure on $\mathcal D_k^\pm$.}
Let $g_{\TN}$ and $\Theta_1,\Theta_2,\Theta_3$ be the Taub--NUT
metric and hyperk\"ahler forms, and let $\Omega_{\C\times\TN}$ be
the complex volume form of the product (Section~\ref{subsec:TN-geom}).
Give each four-ball the metric $\varepsilon^2g_{\TN}$. With $R$ the
radial coordinate on the Taub--NUT base $\R^3$, the constant $9/4$
in $V(R)=9/4+1/(2R)$ gives the required circle length
$4\pi\varepsilon/3$ at infinity (Section~\ref{subsec:TN-geom}).

To match the complex volume forms we want to identify the horizontal
lift of $T\Sigma_\pm$ with $T\C$ in $\C\times\TN$. Since
$\iota_K\Omega_{\C\times\TN}$ vanishes on $T\C$, we require
$\Sigma_\pm^*(\iota_Z\Omega_H)=0$. For $\Sigma_\theta(n)=(n,\exp(\theta n))$,
we have (Section~\ref{subsec:homog})
\[
 \Sigma_\theta^*(\iota_Z\Omega_H)=iC_H(\theta)\mu_{S^2},\qquad
 C_H(\theta)=\frac{2(1-2\cos 2\theta)}{27},
\]
where $\mu_{S^2}$ is the area form of the unit sphere. This explains
the choice $\theta_\pm=\pm\pi/6$ in the surgery. In both cases the
horizontal lift of $T\Sigma_\pm$ is a complex line. Let $\bfe$ be
a local unit coframe on this line (Section~\ref{subsec:normal-coframes}).

The restriction of $\eta_0$ over $\Sigma_\pm$ induces a connection
on $\calO(k)\oplus\calO(-k-2)$. On each fibre pull back the forms
$\Theta_a$ by $(u,v)\mapsto(u,v)/\sqrt\varepsilon$ and extend them
to vanish on horizontal vectors. Set
\[
 \omega_{\mathrm{in}}=\tfrac i2\bfe\wedge\bar{\bfe}+\varepsilon^2\Theta_1,
 \qquad
 \Omega_{\mathrm{in}}=\bfe\wedge\varepsilon^2(\Theta_2+i\Theta_3).
\]
The two forms define
an $\SU(3)$-structure $\tau_{\mathrm{in}}$ on $\mathcal D_k^\pm$
(Section~\ref{subsec:glue-map}).

\emph{Step 3. Matching the two structures.}
Under the identification in Section~\ref{subsec:surgery},
the Hopf quotient coordinates $\tilde y$ of $(u,v)$
(Section~\ref{subsec:glue-map}) do not agree with the normal
coordinates $y$ about $\Sigma_\pm$. To compare the two structures
in the same coordinates, we modify the gluing map near each
section so that $\tilde y=y$ (Proposition~\ref{prop:gluing-map}).

On the overlap, the exterior structure $\tilde\tau_H$ obtained
from $\tau_H$ in Step~1 and the interior structure $\tau_{\mathrm{in}}$
defined by $(\omega_{\mathrm{in}},\Omega_{\mathrm{in}})$ in Step~2
satisfy (Lemma~\ref{lem:mismatch})
\[
  |\tau_{\mathrm{in}}-\tilde\tau_H|
  \le C(r+\varepsilon/r).
\]
We interpolate $\omega$ and
$\rho$ on $\sqrt\varepsilon\le r\le2\sqrt\varepsilon$ by a radial cutoff.
The interpolated three-form determines an almost complex structure.
We take the $(1,1)$-part of the interpolated two-form and normalize
by~\eqref{eq:alg} to obtain approximate nearly K\"ahler structure $\tau_0$ on $M_k$ (Section~\ref{subsec:interpolation}).
Write $g_0$ for the metric of $\tau_0$.

\subsubsection{The perturbation to an exact solution}
We write the nearly K\"ahler equations as $D\tau=0$
(Section~\ref{subsec:nk-equations}). We include the differential
consequences $d\rho=0$ and $d\sigma=0$ so that the principal
symbol of the linearization has better structures. We seek a $G_k$-invariant solution
close to the approximate structure $\tau_0$.

\emph{Step 1. Measuring the error.}
On the transition annulus $\sqrt\varepsilon\le r\le2\sqrt\varepsilon$,
$\tau_{\mathrm{in}}$ and $\tilde\tau_H$ differ by $O(\sqrt\varepsilon)$,
but the derivative of the cutoff is $O(\varepsilon^{-1/2})$.
Thus the error $D\tau_0$ need not be pointwise small. We use a weight $w$ with
$w\asymp r+\varepsilon$ near the sections and $w\asymp1$ elsewhere
(Section~\ref{subsec:weight}). For the Levi--Civita connection $\nabla$
of $g_0$, Lemma~\ref{lem:approx} gives
\[
 w^a|\nabla^aD\tau_0|\le C_a\min\{1,\varepsilon/w^2\}\qquad(a\ge0).
\]
Since $D$ is first order, we measure the correction in $H^{11}_\delta$
and the error in $H^{10}_{\delta-1}$ (Section~\ref{subsec:weighted}).
To estimate the weighted norm we rescale each annulus $t/2<r<2t$,
$t=2^d\varepsilon$, to unit size (Section~\ref{subsec:neck-estimate}).
The contribution of each annulus to the norm is
bounded by $Ct^{1-\delta}\min\{1,\varepsilon/t^2\}$. 
Summing errors in each annulus gives
\[
 \|D\tau_0\|_{H^{10}_{\delta-1}}\le C\varepsilon^{(1-\delta)/2}.
\]

\emph{Step 2. The linearized equations and the choice of weight.}
To get a nearly K\"ahler structure by the
implicit function theorem, we need a right inverse for the
linearization whose norm is bounded independently of $k$. The difficulty is that the equation $D\tau=0$
 is overdetermined. The error
$D\tau$ takes values in $E^2_\tau$ (Section~\ref{subsec:variations})
and satisfies the compatibility identities $\sfQ D=0$
(Section~\ref{subsec:symbol}). 

To obtain a surjective symbol, we introduce an auxiliary tuple
$B$ of forms of degrees $(4,5,5,6)$ and consider the equation
\[
  D\tau+\Pi_\tau\sfQ^*B=0,
\]
where $\Pi_\tau$ is the $g_0$-orthogonal projection onto
$E^2_\tau$. 
Moreover, since $\sfQ D=0$, the two terms in the equation
are $L^2$-orthogonal. Thus every solution satisfies $D\tau=0$.

For a variation $U$ of $\tau_0$, put $PU=\Pi_{\tau_0}DU$.
Projecting the linearization at $(\tau_0,0)$ onto $E^2_{\tau_0}$
gives an operator with formal adjoint $\calA=(P^*,\sfQ)$
(Section~\ref{subsec:augmented}).
To obtain a uniformly bounded right inverse, we seek a uniform
lower bound for $\calA$. If the bound fails along a sequence
$k\to\infty$, there are $G_k$-invariant sections $F_k$ of $E^2_{\tau_0}$ with
\[
 \|F_k\|_{H^{-10}_s}=1,\qquad
 \|\calA F_k\|_{H^{-11}_{s-1}}\longrightarrow0,\qquad
 s=-2-\delta .
\]

To contradict the normalization $\|F_k\|_{H^{-10}_s}=1$,
we need to show that $F_k$ converges to zero both on the
exterior and near each section after rescaling, and to rule
out concentration in the necks $\varepsilon\ll r\ll1$.

On the exterior, replacing $\eta_\varepsilon$ by $\eta_0$
identifies $F_k$ with a tuple $(F_k)_H$ on $H$ away from
$\pi_Q^{-1}(\Sigma_+\cup\Sigma_-)$
(Section~\ref{subsec:neck-estimate}).
A subsequence converges strongly in
$H^{-10}_{\mathrm{loc}}\bigl(H\setminus\pi_Q^{-1}(\Sigma_+\cup\Sigma_-)\bigr)$
to a smooth section $F_{\mathrm{ext}}$ of $E^2_{\tau_H}$ satisfying
\[
  \calA_H F_{\mathrm{ext}}=0,\qquad
  |F_{\mathrm{ext}}|_{g_H}=O(r^s).
\]
For $s>-2$ the solution extends smoothly across both orbits in $H$.
Lemma~\ref{lem:homog-ker} then gives $F_{\mathrm{ext}}=0$.

At either section $\Sigma_\pm$, rescaling lengths by
$\varepsilon^{-1}$ gives the blow-up limit $\C\times\TN$.
In these coordinates let $F_{k,\pm}$ denote the tuple obtained
by multiplying the coefficients of $F_k$ in orthonormal frames by
$\varepsilon^{-s}$(Section~\ref{subsec:right-inverse}). Along a  subsequence, $F_{k,\pm}$
converges strongly in $H^{-10}_{\mathrm{loc}}(\C\times\TN)$
to $F_\pm$ (Section~\ref{subsec:right-inverse}).
The limits $F_\pm$ are smooth invariant solutions of
\[
  \calA_{\C\times\TN}F_\pm=0,\qquad
  |F_\pm|=O(R^s)\quad\text{as }R\to\infty
\]
(Section~\ref{subsec:product-kernel}).

We solve a Poisson equation at weight $1/3$,
with right-hand side of weight $1/3-2=-5/3$.
We require $s<-5/3$ so that $F_\pm$ belong to the
weighted Sobolev space of weight $-5/3$.
Together with the condition $s>-2$ on $H$, this gives
\[
  -2<s<-5/3\quad\Longleftrightarrow\quad -1/3<\delta<0.
\]
We take $\delta=-1/8$ and $s=-15/8$
(Section~\ref{sec:inverse}).

\emph{Step 3. Removing the two obstructions at each section.}
We now show that $F_\pm=0$. By Proposition~\ref{prop:TN-ker},
$F_\pm$ obtained in Step~2 have the form
\[
  F_\pm=(0,d_\pm A\wedge\kappa,b_\pm A\wedge\kappa,0),
  \qquad d_\pm,b_\pm\in\R,
\]
where $A$ is the area form of $\C$ and $\kappa$ is the
$L^2$-harmonic two-form on $\TN$
(Sections~\ref{subsec:TN-geom} and~\ref{subsec:TN-kappa}).
We impose an additional symmetry to force $d_\pm=0$
and vary the two sections $\Sigma_{\pm}$ independently to eliminate $b_\pm$.

The map $(p,q)\mapsto(qj,pj)$ induces an involution of $Q$ preserving
each section. We lift this involution to a symmetry $W$ of $M_k$
(Sections~\ref{subsec:W-sym} and~\ref{subsec:W-lift}) and impose
$W^*\omega=-\omega$ and $W^*\Omega=-\overline\Omega$. Under this symmetry, $d_\pm=0$.

It remains to show that $b_\pm=0$. Recall that we chose
$\theta_\pm$ so that $C_H(\theta_\pm)=0$. Since both zeros
are simple, $\Sigma_\theta^*(\iota_Z\widehat\rho_H)$ varies to
first order at each $\theta_\pm$.
The corresponding infinitesimal variations of $\tau_H$
give two variations $h_\pm$ on $M_k$ supported in disjoint
neighbourhoods of $\Sigma_\pm$
(Section~\ref{subsec:variations}).

We include $\varepsilon^\delta h_\pm$ in the linearization
(Section~\ref{subsec:right-inverse}).
If the resulting adjoint estimate~\eqref{eq:dual-est} failed,
we could choose the sequence $F_k$ in Step~2 so that
\[
  \varepsilon^\delta\langle P h_\pm,F_k\rangle_{d\mu_\varepsilon}
  \longrightarrow 0,\qquad
  d\mu_\varepsilon=\varepsilon^{-1}\dvol_{g_0}.
\]
On the other hand, Lemma~\ref{lem:variations} shows that
these pairings converge to nonzero multiples of
$C_H'(\theta_\pm)b_\pm$, respectively.
Since $C_H'(\theta_\pm)\ne0$, we obtain $b_\pm=0$
and hence $F_\pm=0$.

\emph{Step 4. The neck estimate and the implicit function theorem.}
It remains to rule out
concentration of $F_k$ on the necks $\varepsilon\ll r\ll1$.
Using Bartnik's isomorphism (Theorem~\ref{thm:bartnik-end})
on $\R^3\setminus\{0\}$, we obtain a uniform estimate
(Lemma~\ref{lem:neck-est}(2)) which bounds the norm of $F_k$
on each neck by the norm of $\calA F_k$ and the norms of
$F_k$ at its two ends, which all tend to zero. Thus
\[
  \|F_k\|_{H^{-10}_s}\longrightarrow0,
\]
contradicting the normalization. This proves~\eqref{eq:dual-est}
and hence gives a uniformly bounded right inverse by duality
(Proposition~\ref{prop:right-inverse}).

We now apply the implicit function theorem
(Section~\ref{subsec:nonlinear-equations}).
The error estimate in Step~1 determines the radius
$b_k=C\varepsilon^{(1-\delta)/2}$ of the ball on which
we apply the contraction mapping theorem.
By the quadratic estimate~\eqref{eq:quad-lip}, the Lipschitz
constant of the fixed point map is
\[
  O(\varepsilon^{2\delta}b_k)
  =O(\varepsilon^{(1+3\delta)/2}).
\]
Thus the range $-1/3<\delta<0$ obtained in Step~2 also
ensures that the map is a contraction for sufficiently small
$\varepsilon$. Taking $\delta=-1/8$, we obtain a nearly
K\"ahler structure $\tau'$ satisfying
\[
  \|\tau'-\tau_0\|_{C^0}=O(\varepsilon^{7/16}).
\]

It remains to establish the geometric conclusions of
Theorem~\ref{thm:main}. For $g_0$, the exterior has quotient
metric $g_Q$ and circle length $4\pi\varepsilon/3$, while
the regions $r<2\sqrt\varepsilon$ have volume $o(\varepsilon)$.
After equivariant smoothing, the metric comparison
\eqref{eq:limit-relative-metrics} allows us to deduce the
metric and volume limits for $g_k$ from those for $g_0$
(Section~\ref{sec:metric-limits}).

Finally, the connected isometry group $G_k$ determines
the parity of $k$ (Proposition~\ref{prop:aut-group} and
Section~\ref{sec:metric-limits}). The largest finite stabilizer
of the $[G_k,G_k]$-action has order $(k+2)/\gcd(k,2)$.
Together these two invariants determine $k$, so the metrics
$g_k$ are pairwise non-isometric.

\section*{Acknowledgements}
The author is grateful to his advisor, Professor Song Sun, for
introducing him to this problem and for his thoughtful guidance
throughout this work. He also thanks Chunhui Wei for helpful discussions on possible generalizations of the construction. He also thanks IASM for providing an excellent
environment for study and research.

\section*{Use of generative AI}

I used generative AI extensively throughout this project, which I
began study this problem in October 2026. I also regard this work as an experiment to
see how far AI can assist in finding new mathematical constructions
and developing their proofs.

The original motivation came from the work of Mingyang Li and
Song Sun on compact toric Einstein four-manifolds~\cite{LiSun}.
I was interested in finding toric solutions of the nearly
K\"ahler equations. Another motivation came from my earlier
work on a question of Bobby Acharya. \emph{For coprime positive
integers $a$ and $b$, does the weighted projective space
$\Pbb(a,a,b,b)$ admit a nearly K\"ahler structure as an orbifold?}
In a companion paper I obtained an affirmative answer when $a/b$
is sufficiently close to one. For $a\ne b$, the nearly K\"ahler
metrics I constructed have cohomogeneity two, as do the toric
Einstein metrics of Li and Sun. This led me to look for nearly
K\"ahler metrics of cohomogeneity two on smooth compact simply
connected six-manifolds.

The connected isometry groups of my orbifold examples are
$\Ugrp(2)$ or $\SO(3)\times S^1$. Both have Lie algebra
$\mathfrak{su}(2)\oplus\mathfrak{u}(1)$. Madnick
proved~\cite[Theorem~1.1]{Madnick} that any closed connected
group of automorphisms acting with cohomogeneity two on a
complete nearly K\"ahler six-manifold has precisely this Lie
algebra. I therefore looked for nearly K\"ahler structures
invariant under an $\SU(2)\times S^1$-action with finite kernel
and four-dimensional principal orbits.

My initial idea was to obtain new examples by modifying one of
the known nearly K\"ahler manifolds and applying a gluing
construction. I used AI to study gluing constructions in
differential geometry and to collect examples of spaces that
might serve as local models. In the course of these discussions
I explained to the AI the general strategy of a gluing argument,
the geometric conditions required to match the two pieces and
the analytic techniques used to perturb an approximate solution
to an exact one. I then asked it to use these ideas in looking
for possible constructions.

I also asked AI to investigate the topological restrictions
on six-manifolds admitting such a nearly K\"ahler structure.
In particular, the underlying manifold must be spin and admit
an action of the above group with cohomogeneity two.
Among the oriented linear $S^4$-bundles over $S^2$, for example,
the spin condition singles out the trivial bundle.
I decided to concentrate on $S^2\times S^4$, partly because
of its simple topology and partly because of its resemblance
to the homogeneous example $H=S^3\times S^3$.

I first asked AI for different ways of realizing $S^2\times S^4$
as a sphere bundle. Among the descriptions it suggested, the
following family was particularly useful for the construction.
\[
 M_k=S\bigl(\R\oplus\calO(k)\oplus\calO(-k-2)\bigr).
\]
In subsequent discussions with AI, I realized that $H$ and $M_k$
admit circle actions with the same orbit space
$Q\cong S^2\times S^3$. The circle acts freely on $H$, whereas
on $M_k$ it fixes two spheres. This observation led me to the
surgery described in Section~\ref{sec:geometry}. Starting with
$H/\Z_k$, we can obtain $M_k$ by twisting the circle bundle
over the complement of two spherical sections $\Sigma_\pm$
in $Q$ and filling the two ends.

The two sections suggested where to perform the gluing.
I then asked AI to look for a suitable local model using the
gluing constructions we had studied earlier. It suggested
the one-centre Taub--NUT space, whose circle fibration at
infinity agrees with the Hopf fibration obtained by the twist.

I subsequently worked with AI on the analysis of the nearly
K\"ahler equations. The main difficulty was the nontrivial
kernel of the limiting adjoint $\calA_{\C\times\TN}$ on the
blow-up model at each section. I suggested using additional
symmetries and perturbing the positions of $\Sigma_\pm$ to
remove the obstructions. After exploring several possibilities
with AI, I found that the symmetry $W$ and the infinitesimal
variations $h_\pm$ suffice to remove all of them.

After I discussed the construction on $S^2\times S^4$ with
Chunhui Wei, he suggested trying the same method on
$S^2\times S^2\times S^2$. My advisor, Song Sun, also encouraged
me to consider more general surgeries on nearly K\"ahler six-manifolds
and to extend this method to the construction of nearly parallel
$\mathrm G_2$-structures (Section~\ref{sec:seven}). With the help of AI,
I developed these ideas further and obtained the examples
described in Section~\ref{sec:further}.

I also used AI to carry out calculations, develop and check
proofs, prepare the figures and revise the manuscript.
I take responsibility for the mathematical arguments and
conclusions of this paper.

\section{Nearly K\"ahler structures in dimension six}\label{sec:nk-preliminaries}

\subsection{Positive \texorpdfstring{$\SU(3)$}{SU(3)}-structures}\label{subsec:positive-su3}
Let $M$ be an oriented six-manifold. A positive $\SU(3)$-structure on $M$
consists of a real two-form $\omega$ and a complex three-form $\Omega$
such that at each point there is an oriented coframe $e^1,\ldots,e^6$
in which
\begin{equation}\label{eq:standard-forms}
  \omega=e^{12}+e^{34}+e^{56},\qquad
  \Omega=(e^1+ie^2)\wedge(e^3+ie^4)\wedge(e^5+ie^6),
\end{equation}
where $e^{ab}=e^a\wedge e^b$. The common stabilizer of $\omega$ and
$\Omega$ is $\SU(3)$. Hence the metric $g$ for which the $e^a$ are
orthonormal and the almost complex structure $J$ for which the three
factors of $\Omega$ have type $(1,0)$ are independent of the choice of
coframe. They satisfy $g(X,Y)=\omega(X,JY)$.

Write
\[
  \rho=\Rea\Omega,\qquad \widehat\rho=\Ima\Omega,\qquad
  \sigma=\tfrac12\omega^2,\qquad
  \tau=(\omega,\rho,\widehat\rho,\sigma).
\]
The forms in~\eqref{eq:standard-forms} satisfy
\begin{equation}\label{eq:alg}
  \omega\wedge\Omega=0,\qquad
  \tfrac16\omega^3=\tfrac14\rho\wedge\widehat\rho=\dvol_g.
\end{equation}
The first identity says that $\omega$ is of type $(1,1)$.
The second fixes the norm of the complex volume form $\Omega$.

\subsection{Stable forms and Hitchin duality}\label{subsec:hitchin-duality}
The forms $\rho$ and $\sigma$ determine $\widehat\rho$ and $\omega$,
respectively. We recall how to recover these forms and how they vary.

\begin{definition}\label{def:stable-form}
A form $\varphi\in\Lambda^p E^*$ on a real vector space $E$ is
\emph{stable} if its $\GL(E)$-orbit is open in $\Lambda^p E^*$.
A differential form is stable if it is stable at every point.
\end{definition}

\begin{definition}[Hitchin dual]\label{def:hitchin-dual}
Let $E$ be an oriented real vector space of dimension $n$ and let
$\mathcal U\subset\Lambda^p E^*$ be an open $\GL^+(E)$-orbit,
$1\le p\le n$.
Suppose that the stabilizer of $\varphi_0\in\mathcal U$ preserves
a positive volume form $\nu_0$. Define
\[
  \mathcal V(A^*\varphi_0)=A^*\nu_0,\qquad A\in\GL^+(E).
\]
The \emph{Hitchin dual} of $\varphi\in\mathcal U$ is the unique
$(n-p)$-form $\widehat\varphi$ such that
\[
  D\mathcal V_\varphi(\dot\varphi)
     =\dot\varphi\wedge\widehat\varphi
     \qquad\text{for all }\dot\varphi\in\Lambda^p E^*.
\]
\end{definition}

By homogeneity~\cite[\S2]{HitchinStable},
\[
  \mathcal V(t\varphi)=t^{n/p}\mathcal V(\varphi)\quad(t>0),\qquad
  \varphi\wedge\widehat\varphi=\tfrac np\,\mathcal V(\varphi).
\]
For $\dim E=6$ we use the normalizations of~\cite[\S2.1]{Foscolo}.
For the forms in~\eqref{eq:standard-forms} the choices of $\nu_0$ are
\[
  \mathcal V(\omega)=\tfrac16\omega^3,\qquad
  \mathcal V(\rho)=\tfrac12\rho\wedge\widehat\rho,\qquad
  \mathcal V(\sigma)=\tfrac13\omega^3.
\]

A stable three-form $\rho$ of \emph{complex type} lies in the
$\GL^+(6,\R)$-orbit of the real part of $\Omega$ in~\eqref{eq:standard-forms}.
Its dual $\widehat\rho$ is characterized by the condition that
$\rho+i\widehat\rho$ be decomposable and induce the given
orientation~\cite[\S2]{Hitchin}. The space of $(1,0)$-forms is
$\{\alpha\in E^*\otimes\C:\alpha\wedge(\rho+i\widehat\rho)=0\}$.
This space determines $J$.

For a nondegenerate two-form $\omega$ with $\omega^3>0$ and a
four-form $\sigma$ in the orbit of $\tfrac12\omega^2$, we have
\begin{equation}\label{eq:stable-four}
  \widehat\omega=\tfrac12\omega^2,\qquad
  \sigma=\tfrac12\widehat\sigma^{\,2},\qquad
  \widehat\sigma^{\,3}>0.
\end{equation}
The dual maps are real analytic on their open orbits.
A pair $(\rho,\sigma)$ in the orbits above defines a positive
$\SU(3)$-structure precisely when $\omega=\widehat\sigma$ and
$\Omega=\rho+i\widehat\rho$ satisfy~\eqref{eq:alg} with
$\omega(X,JX)>0$ for $X\ne0$.

For a real three-form $\psi$ and a real four-form $\upsilon$, put
$\rho_t=\rho+t\psi$ and $\sigma_t=\sigma+t\upsilon$. Denote the
differentials of the two dual maps by
\begin{equation}\label{eq:hitchin-linearization}
  \calH_3(\psi)=\left.\frac{d}{dt}\right|_{t=0}\widehat{\rho_t},
  \qquad
  \calH_4(\upsilon)=\left.\frac{d}{dt}\right|_{t=0}\widehat{\sigma_t}.
\end{equation}
Differentiating the three factors of the decomposable form
$\rho_t+i\widehat{\rho_t}$ and the identity
$\sigma_t=\tfrac12\widehat{\sigma_t}^{\,2}$ gives
\[
  \psi+i\calH_3(\psi)\in\Lambda^{3,0}\oplus\Lambda^{2,1},
  \qquad \omega\wedge\calH_4(\upsilon)=\upsilon.
\]
The first relation determines $\calH_3(\psi)$ uniquely, since taking
real parts identifies $\Lambda^{3,0}\oplus\Lambda^{2,1}$ with the
space of real three-forms. By Definition~\ref{def:hitchin-dual},
\begin{equation}\label{eq:hitchin-volume-variation}
  \left.\frac{d}{dt}\right|_{t=0}
  \tfrac12\bigl(\rho_t\wedge\widehat{\rho_t}\bigr)
  =\psi\wedge\widehat\rho.
\end{equation}

\subsection{The nearly K\"ahler equations}\label{subsec:nk-equations}
An almost Hermitian manifold $(M,g,J)$ is nearly K\"ahler if
$(\nabla_XJ)X=0$ for every tangent vector $X$, where $\nabla$ is the
Levi-Civita connection of $g$.
In dimension six we use the normalization~\eqref{eq:nk}
of the nearly K\"ahler equations~\cite[\S2.3]{Foscolo},
\[
  d\omega=3\rho,\qquad d\widehat\rho=-2\omega^2.
\]

The forms $\rho$ and $\sigma$ are closed,
\[
  d\rho=\tfrac13d^2\omega=0,\qquad
  d\sigma=\omega\wedge d\omega=3\omega\wedge\rho=0.
\]
For any four-tuple $(\phi,\psi,\xi,\upsilon)$ of real forms
of degrees $(2,3,3,4)$, define
\begin{equation}\label{eq:D-def}
  D(\phi,\psi,\xi,\upsilon)
  =(d\phi-3\psi,\ d\psi,\ d\xi+4\upsilon,\ d\upsilon).
\end{equation}
Thus a positive $\SU(3)$-structure
$\tau=(\omega,\rho,\widehat\rho,\sigma)$ satisfies~\eqref{eq:nk}
precisely when $D\tau=0$.

On the cone $(0,\infty)\times M$ with metric $dt^2+t^2g$, the induced
$\mathrm G_2$ three-form and its Hodge dual are
\[
  \varphi=t^2dt\wedge\omega+t^3\rho,\qquad
  {*}\varphi=t^4\sigma-t^3dt\wedge\widehat\rho .
\]
Their exterior derivatives are
\[
  d\varphi=t^2dt\wedge(3\rho-d\omega)+t^3d\rho,\qquad
  d{*}\varphi=t^3dt\wedge(4\sigma+d\widehat\rho)+t^4d\sigma .
\]
Hence $\varphi$ is torsion-free precisely when the $\SU(3)$-structure
on the link $\{t=1\}$ satisfies~\eqref{eq:nk}. Since a torsion-free
$\mathrm G_2$-cone is Ricci-flat, the curvature formula for cones gives
$\Ric(g)=5g$ and scalar curvature $30$ on the link~\cite[\S2.3]{Foscolo}.

\section{The one-centre Taub--NUT space}\label{sec:TN}

\subsection{Gibbons--Hawking geometry and the product \texorpdfstring{$\C \times \TN$}{C x TN}}\label{subsec:TN-geom}

Let $Y=(Y_1,Y_2,Y_3)$ be Euclidean coordinates on $\R^3$, with
$R=|Y|$, Hodge star $*_3$ and nonnegative Laplacian
$\Delta_3=-\sum_{a=1}^3\partial_{Y_a}^2$. Write $\mu_{S^2}$ for the
area form of the unit sphere, normalized by $\int_{S^2}\mu_{S^2}=4\pi$.
On $\R^3\setminus\{0\}$ put
\begin{equation}\label{eq:TN-V}
  V(R) = v_0 + \frac{1}{2R}, \qquad v_0 = \frac{9}{4}.
\end{equation}
Since $dV=-\tfrac1{2R^2}\,dR$, the two-form
\begin{equation}\label{eq:monopole}
  -*_3 dV = \frac{1}{2}(Y/R)^*\mu_{S^2}
\end{equation}
has integral $2\pi$ over every outwardly oriented sphere $S^2_R=\{|Y|=R\}$.
For a circle connection $\eta$ with $\eta(K)=1$, where $K$ generates
the action of period $2\pi$, we use the convention
\[
  c_1=-[d\eta/(2\pi)].
\]
We call the integral of $d\eta$ over $S^2_R$ the \emph{outward flux}
of $\eta$. A form on a circle bundle is \emph{basic} if it is pulled
back from the base, or equivalently if it is circle-invariant and
annihilated by $\iota_K$.

On the pullback of the Hopf bundle by $Y\mapsto Y/R$, take the
Hopf connection $\eta$ with
\begin{equation}\label{eq:GH-eq}
  d\eta = -*_3 dV.
\end{equation}
Thus the circle bundle has degree $-1$ on every $S^2_R$.

The \emph{one-centre Taub--NUT space} $\TN$ is obtained by adjoining
a single fixed point of $S^1_K$ at $R=0$, called the \emph{nut}.
The Gibbons--Hawking metric and two-forms are
\begin{equation}\label{eq:TN-model}
  g_{\TN} = V |dY|^2 + V^{-1} \eta^2, \qquad
  \Theta_a = \eta \wedge dY_a + V *_3 dY_a \quad (a = 1,2,3).
\end{equation}

\begin{enumerate}
  \item \emph{Smoothness across the nut $R=0$.}
  Write $\varsigma=\sqrt{2R}$. The Hopf fibration identifies the
  circle bundle with $\R^4\setminus\{0\}$. The Euclidean radius is
  $\varsigma$ and $\eta(\partial_\varsigma)=0$.
  The Euclidean metric is
  \[
    g_{\mathrm{Euc}}
      =d\varsigma^2+\varsigma^2\bigl(\tfrac14g_{S^2(1)}+\eta^2\bigr),
  \]
  where $g_{S^2(1)}$ is the unit round metric. By~\eqref{eq:TN-model},
  with $V=v_0+\varsigma^{-2}$,
  \[
    g_{\TN}=(1+v_0\varsigma^2)g_{\mathrm{Euc}}
      -\frac{v_0(2+v_0\varsigma^2)}{1+v_0\varsigma^2}(\varsigma^2\eta)^2.
  \]
  Since $\varsigma^2\eta=g_{\mathrm{Euc}}(K,\cdot)$ extends smoothly across $0 \in \R^4$ and vanishes there, $g_{\TN}$ extends smoothly across the nut and equals $g_{\mathrm{Euc}}$ at $0$.

  \item \emph{Length of the circle fibres.}
  In the metric $\varepsilon^2g_{\TN}$, the circle over $Y$ has length
  \[
    2\pi\varepsilon V(R)^{-1/2}
    \longrightarrow 2\pi\varepsilon v_0^{-1/2}
    =4\pi\varepsilon/3\qquad(R\to\infty).
  \]
  For $\varepsilon=1/k$ this limit equals the length of the circle
  fibres of $H/\Z_k\to Q$ in Section~\ref{subsec:surgery}.

  \item \emph{The product $\C\times\TN$.}
  In the orientation with volume form
  $V\eta\wedge dY_1\wedge dY_2\wedge dY_3$, the forms
  $\Theta_a$ are self-dual and satisfy
  \[
    \langle\Theta_a,\Theta_b\rangle=2\delta_{ab},\qquad
    d\Theta_a=-*_3dV\wedge dY_a+dV\wedge *_3dY_a=0.
  \]
  Thus the three forms give a hyperk\"ahler triple away from the nut.
  To check smoothness at the nut, write
  \[
    \Theta_a=\left(\eta\wedge dY_a+\tfrac1{2R}*_3dY_a\right)
              +v_0*_3dY_a.
  \]
  The forms in parentheses are the hyperk\"ahler triple for $v_0=0$,
  so they are parallel for $g_{\mathrm{Euc}}$ and hence constant.
  By the formula for the Hopf map, each $Y_a$ is quadratic in the
  Euclidean coordinates, so $*_3dY_a$ also extends smoothly.
  The metric $g_{\TN}$ is complete since
  $g_{\TN}\ge v_0\,dR^2$ away from the nut.

  On $\C$ take a constant coframe $\bfe=\bfe_1+i\bfe_2$ of type $(1,0)$
  and put
  \[
    g_{\C}=\bfe_1^2+\bfe_2^2,\qquad
    A=\tfrac i2\bfe\wedge\bar{\bfe}=\bfe_1\wedge\bfe_2.
  \]
  The product metric $g_{\C\times\TN}=g_{\C}+g_{\TN}$ admits the
  parallel positive $\SU(3)$-structure
  \begin{equation}\label{eq:C-TN-SU3}
    \omega_{\C \times \TN} = A + \Theta_1, \qquad
    \Omega_{\C \times \TN} = \bfe \wedge (\Theta_2 + i\Theta_3).
  \end{equation}
  Thus $\C\times\TN$ is Ricci-flat K\"ahler.

  \item \emph{Reflections.} We have
  $\Theta_1=\eta\wedge dY_1+V\,dY_2\wedge dY_3$ and
  \begin{equation}\label{eq:Theta23-factor}
    \Theta_2+i\Theta_3=(\eta+iV\,dY_1)\wedge(dY_2+i\,dY_3).
  \end{equation}
  Consider a reflection fixing $Y_1$ and sending $Y_2+iY_3$ to
  $e^{i\vartheta}(Y_2-iY_3)$, where $\vartheta\in\R$.
  A lift to $\TN$ sending $\eta$ to $-\eta$ acts by
  \begin{equation}\label{eq:TN-refl}
    \Theta_1 \longmapsto -\Theta_1, \qquad
    \Theta_2 + i\Theta_3 \longmapsto -e^{i\vartheta}\overline{(\Theta_2 + i\Theta_3)}.
  \end{equation}
  If the coframe $\bfe$ on $\C$ transforms by
  $\bfe\mapsto e^{-i\vartheta}\bar{\bfe}$, then~\eqref{eq:C-TN-SU3} gives
  \[
    \omega_{\C\times\TN}\longmapsto-\omega_{\C\times\TN},\qquad
    \Omega_{\C\times\TN}\longmapsto-\overline{\Omega}_{\C\times\TN}.
  \]
\end{enumerate}

\subsection{The \texorpdfstring{$L^2$}{L2}-harmonic two-form \texorpdfstring{$\kappa$}{kappa}}\label{subsec:TN-kappa}

Let $K^\flat = V^{-1}\eta$ be the metric dual of the circle generator $K$, and define the exact two-form
\begin{equation}\label{eq:kappa-def}
  \kappa = d(V^{-1}\eta) = V^{-2}\bigl(\eta \wedge dV - V *_3 dV\bigr).
\end{equation}
We use the hyperk\"ahler orientation, so that
\[
  \dvol_{\TN}=\tfrac12\Theta_1^2
     =V\eta\wedge dY_1\wedge dY_2\wedge dY_3.
\]
In the oriented orthonormal coframe
$(V^{-1/2}\eta,V^{1/2}dY_1,V^{1/2}dY_2,V^{1/2}dY_3)$,
\eqref{eq:kappa-def} gives $*_{\TN}\kappa=-\kappa$
and hence $d\kappa=d^*\kappa=0$.

Since $K^\flat$ is smooth at $R=0$, so is $\kappa$.
By~\eqref{eq:kappa-def},
\[
  |\kappa|_{g_{\TN}}^2=2V^{-4}|dV|_{\R^3}^2
      =\frac{1}{2V^4 R^4},\qquad
  \int_{\{R\ge1\}}|\kappa|_{g_{\TN}}^2\,\dvol_{\TN}
  \le C\int_1^\infty R^{-4}R^2\,dR<\infty.
\]

Anti-self-duality also implies that $\kappa$ is primitive of type
$(1,1)$ for the complex structure with K\"ahler form $\Theta_1$.
Every lift in~\eqref{eq:TN-refl} sends $\kappa$ to $-\kappa$.

\section{Circle surgery on \texorpdfstring{$S^3\times S^3$}{S3 x S3}}\label{sec:geometry}

\subsection{The homogeneous manifold \texorpdfstring{$S^3\times S^3$}{S3 x S3} and the two sections}\label{subsec:homog}

On $H = S^3 \times S^3 = \SU(2) \times \SU(2)$ with coordinates $(p,q)$, let $\SU(2)$ act diagonally on the left by $g \cdot (p,q) = (gp, gq)$, and let $Z$ generate the free right circle action $(p,q) \mapsto (p e^{it}, q e^{it})$ of period $2\pi$. Let
\[
  \alpha = p^{-1}dp = \alpha_i i + \alpha_j j + \alpha_\ell \ell, \qquad
  \beta = q^{-1}dq = \beta_i i + \beta_j j + \beta_\ell \ell
\]
be the left-invariant Maurer--Cartan forms, satisfying $d\alpha_i = -2\alpha_j \wedge \alpha_\ell$, $d\beta_i = -2\beta_j \wedge \beta_\ell$, and cyclic permutations. Put $\zeta = \exp(2\pi i/3)$ and define the complex coframe $z_a = \frac{2}{3}(\alpha_a + \zeta \beta_a)$ ($a \in \{i,j,\ell\}$), with
\[
  \omega_H = \frac{i}{2}\sum_{a \in \{i,j,\ell\}} z_a \wedge \bar{z}_a, \qquad
  \Omega_H = i z_i \wedge z_j \wedge z_\ell = \rho_H + i\widehat{\rho}_H, \qquad
  \sigma_H = \frac{1}{2}\omega_H^2.
\]
The coframe gives~\eqref{eq:alg}. In the following sums
$(a,b,c)$ runs over the cyclic permutations of $(i,j,\ell)$.
The Maurer--Cartan equations give
\[
  \begin{aligned}
    d\omega_H&=\frac{4\sqrt3}{9}\sum_{\mathrm{cyc}}
       (\alpha_a\wedge\beta_b\wedge\beta_c
        -\alpha_b\wedge\alpha_c\wedge\beta_a)=3\rho_H,\\
    d\widehat\rho_H&=\frac{16}{27}\sum_{\mathrm{cyc}}
       \alpha_b\wedge\alpha_c\wedge\beta_b\wedge\beta_c=-4\sigma_H.
  \end{aligned}
\]
Write $\tau_H=(\omega_H,\rho_H,\widehat\rho_H,\sigma_H)$ and denote
its almost complex structure by $J_H$. We have
\[
  g_H=\tfrac49\sum_a(\alpha_a^2-\alpha_a\beta_a+\beta_a^2),
  \qquad |Z|_{g_H}=2/3.
\]
Thus every $S^1_Z$-fibre has length $4\pi/3$.

The quotient map $\pi_Q\colon H\to Q=S^2\times S^3$ and the
orthogonal connection $\eta_0=g_H(Z,\cdot)/|Z|_{g_H}^2$ are
\begin{equation}\label{eq:Q-eta0}
  \pi_Q(p,q) = (n,b) = (p i p^{-1},\, q p^{-1}), \qquad
  \eta_0 = \frac{1}{2}(\alpha_i + \beta_i) = \alpha_i + \frac{1}{2}\langle n, b^{-1}db\rangle.
\end{equation}
In the coordinates $(p,b)$ the circle action is $(p,b)\mapsto(pe^{it},b)$.
Thus $\pi_Q$ is the pullback of the Hopf bundle $p\mapsto pip^{-1}$
by the projection $Q\to S^2$. For this Hopf map,
\[
  dn=p[\alpha,i]p^{-1},\qquad
  n^*\mu_{S^2}=4\alpha_j\wedge\alpha_\ell=-2\,d\alpha_i .
\]
Since $\eta_0-\alpha_i$ is pulled back from $Q$, the first Chern class
of $\pi_Q$ is
\[
  \frh=-\left[\frac{d\eta_0}{2\pi}\right]
      =\left[\frac{\mu_{S^2}}{4\pi}\right]
      =c_1(\calO(1)),
\]
where we suppress the pullback from $S^2$ to $Q$.

\subsubsection*{The two sections \texorpdfstring{$\Sigma_\pm$}{Sigma+ and Sigma-}}
An $\SU(2)$-invariant section of $Q\to S^2$ is determined by its value
$(i,b)$ at $i$. Invariance under the stabilizer $\{e^{it}\}$ gives
$e^{it}be^{-it}=b$ for all $t$, so $b=e^{i\theta}$ for some
$\theta\in\R/2\pi\Z$. The section is therefore
$n\mapsto(n,\exp(\theta n))$.

For $a\in\{j,\ell\}$, let $X_a$ be the vector field on $H$
generated by the diagonal left action of $e^{ta/2}$, namely
\[
  X_a(p,q)
  = \left.\frac{d}{dt}\right|_{t=0}
    (e^{ta/2}p,e^{ta/2}q)
  = \frac12(ap,aq).
\]
Under the projection $(p,q)\mapsto n=pip^{-1}\in S^2$, we have
\[
  dn(X_a)
  = \left.\frac{d}{dt}\right|_{t=0}
    e^{ta/2}ne^{-ta/2}
  = \frac12[a,n].
\]
At $n=i$, this gives
\[
  dn(X_j)=-\ell,\qquad dn(X_\ell)=j.
\]
Thus the projections of $X_j,X_\ell$ form a positively oriented
orthonormal basis of $T_iS^2$, and
$\mu_{S^2}(dn(X_j),dn(X_\ell))=1$.

Lift $(i,e^{i\theta})\in Q$ to $(1,e^{i\theta})\in H$. At this point,
\[
  \alpha(X_a)=a/2,\qquad
  \beta(X_a)=e^{-i\theta}(a/2)e^{i\theta},
  \qquad a\in\{j,\ell\}.
\]
In particular, $X_j,X_\ell$ are horizontal for $\eta_0$.
The formulas for $g_H,\omega_H,\Omega_H$ give $g_H(X_j,X_\ell)=0$ and
\begin{align}
  g_H(X_j, X_j) &= g_H(X_\ell, X_\ell) = \frac{2 - \cos 2\theta}{9}, &
  \omega_H(X_j, X_\ell) &= \frac{\sqrt{3}\sin(2\theta)}{9}, \label{eq:gH-omegaH} \\
  \Omega_H(Z, X_j, X_\ell) &= i C_H(\theta), &
  C_H(\theta) &= \frac{2(1 - 2\cos 2\theta)}{27}. \label{eq:OmegaH-CH}
\end{align}

On $\C\times\TN$, equations~\eqref{eq:TN-model} and~\eqref{eq:C-TN-SU3} give
\[
  \iota_K\Omega_{\C\times\TN}
    =-\bfe\wedge(dY_2+i\,dY_3),\qquad
  (\iota_K\Omega_{\C\times\TN})|_{T\C}=0.
\]
To identify the horizontal lift of the tangent plane of the section
with $T\C$, we therefore require
\[
  \Omega_H(Z,X_j,X_\ell)=0
  \quad\Longleftrightarrow\quad
  \cos 2\theta=\tfrac12
  \quad\Longleftrightarrow\quad
  \theta\equiv\pm\pi/6\pmod{\pi}.
\]
Choose $\theta_\pm=\pm\pi/6$ and define the two sections by
\[
  \Sigma_\pm\colon S^2\to Q,\qquad
  \Sigma_\pm(n)=(n,\exp(\theta_\pm n)).
\]
We also denote their images by $\Sigma_\pm$.
At $(1,e^{i\theta_\pm})$, equation~\eqref{eq:gH-omegaH} gives
\[
  g_H(X_j,X_j)=g_H(X_\ell,X_\ell)=\tfrac16,\qquad
  \omega_H(X_j,X_\ell)=\pm\tfrac16.
\]
By $\SU(2)$-invariance, the horizontal lift of $T\Sigma_\pm$ is a
$J_H$-invariant complex line on which $\iota_Z\Omega_H$ vanishes
and $\omega_H$ restricts to $\pm\mu_{S^2}/6$.
The chosen zeros $\theta_\pm$ of $C_H$ are simple, since
\begin{equation}\label{eq:CH-prime}
  C_H'(\theta_\pm) = \frac{8}{27}\sin(2\theta_\pm) = \pm\frac{4\sqrt{3}}{27} \neq 0.
\end{equation}
Thus varying $\theta_\pm$ changes $\widehat\rho_H(Z,X_j,X_\ell)$
to first order.

\subsection{Topological transition from \texorpdfstring{$S^3 \times S^3$}{S3 x S3} to \texorpdfstring{$M_k \cong S^2 \times S^4$}{Mk = S2 x S4}}\label{subsec:surgery}

\noindent\emph{Step 1. The $\Z_k$-quotient and the punctured base.}
The quotient by $\Z_k\subset S^1_Z$ is the circle bundle
\[
  H/\Z_k=S(\calO(k))\cong(S^3/\Z_k)\times S^3\longrightarrow Q
\]
of first Chern class $k\frh$ and fibre length $4\pi/(3k)$.
The nearly K\"ahler structure descends since the simultaneous right
action transforms the coframe $z_i,z_j,z_\ell$ by a matrix in $\SO(3)$.
We restrict this bundle to $Q^\circ=Q\setminus(\Sigma_+\cup\Sigma_-)$.

For $(n,b)\in Q$, write
\[
  z_0=\Rea b+i\langle\Ima b,n\rangle,\qquad
  b_\perp=\Ima b-\langle\Ima b,n\rangle n,\qquad
  |z_0|^2+|b_\perp|^2=1.
\]
Write $z_0',b_\perp'$ for the corresponding components of $b'\in S^3$.
Define $\Upsilon\colon Q\to Q$ by $\Upsilon(n,b')=(n,b)$, where
\begin{equation}\label{eq:mobius}
  (z_0,b_\perp)
  =\biggl(\frac{a_0-i z_0'}{1-i a_0 z_0'},\;
    \frac{\sqrt{1-a_0^2}}{|1-i a_0 z_0'|}\,b_\perp'\biggr),
  \qquad a_0=\frac{1}{\sqrt3}.
\end{equation}
The map $z_0'\mapsto z_0$ is a M\"obius automorphism of the unit disk,
and
\[
  |1-i a_0 z_0'|^2-|a_0-i z_0'|^2=(1-a_0^2)|b_\perp'|^2.
\]
Thus $\Upsilon$ is an $\SU(2)$-equivariant diffeomorphism preserving
the orientation of each $S^3$-fibre. We have
\[
  \Upsilon(n,+1)=\Sigma_-(n),\qquad
  \Upsilon(n,-1)=\Sigma_+(n).
\]
The semicircle $b_\perp'=0$, $\Ima z_0'>0$ maps to the arc
$b=\exp(\theta n)$ with $\theta_-<\theta<\theta_+$.

For $(n,b)\in Q^\circ$, write
\[
  (n,b')=\Upsilon^{-1}(n,b),\qquad
  b'=t+\sqrt{1-t^2}\,m,\qquad
  t=\Rea b'\in(-1,1),\quad m\in S(\Ima\Hbb).
\]
Under conjugation by $\SU(2)$, the splitting
$\Ima\Hbb=\R\cdot n\oplus n^\perp$ is equivariant.
The stabilizer of $i\in S^2$ acts on $i^\perp$ with weight $2$.
Thus $n^\perp=T_nS^2$ is the fibre of $\calO(2)$, and
\[
  Q^\circ \;\cong_{\SU(2)}\; (-1, 1) \times S\bigl(\R \oplus \calO(2)\bigr).
\]

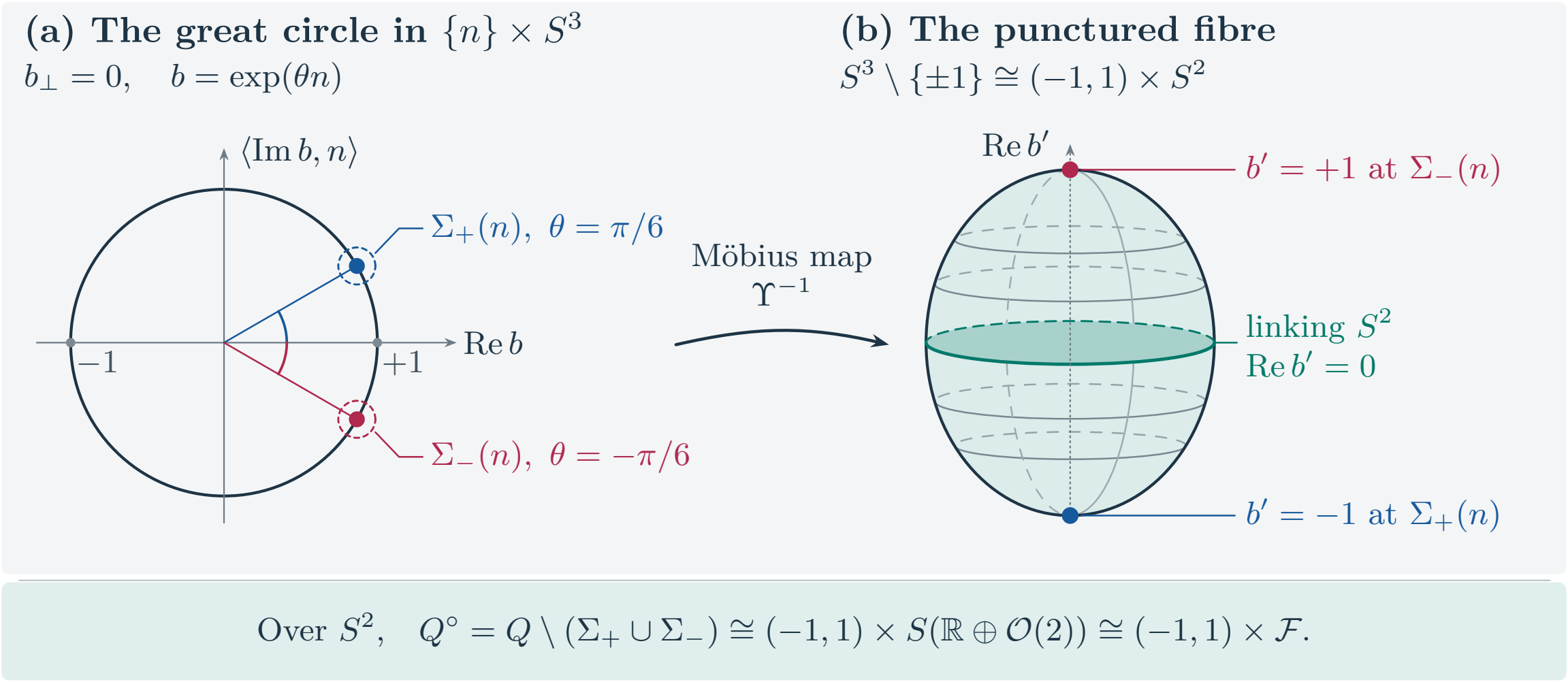
\begin{figure}[tbp]
\centering
\begingroup
\definecolor{mobInk}{HTML}{1D3445}
\definecolor{mobBlue}{HTML}{16599D}
\definecolor{mobRed}{HTML}{AF284E}
\definecolor{mobTeal}{HTML}{007969}
\begin{tikzpicture}[
  x=1cm,y=1cm,>=Stealth,line cap=round,line join=round,
  every node/.style={text=mobInk,font=\footnotesize,inner sep=1.1pt},
  axis/.style={draw=mobInk!65,line width=.42pt,-{Stealth[length=3.4pt]}},
  guide/.style={line width=.47pt},
  rim/.style={draw=mobInk,line width=.8pt},
  heading/.style={anchor=west,font=\small\bfseries}]
  \path[use as bounding box] (0,0) rectangle (15.2,6.65);
  \fill[mobInk!5,rounded corners=2pt] (0,1.08) rectangle (15.2,6.64);
  \fill[mobTeal!12,rounded corners=2pt] (0,.05) rectangle (15.2,1.00);
  \node[heading] at (.17,6.35) {(a) The great circle in $\{n\}\times S^3$};
  \node[anchor=west] at (.17,5.90) {$b_\perp=0,\quad b=\exp(\theta n)$};
  \node[heading] at (8.09,6.35) {(b) The punctured fibre};
  \node[anchor=west] at (8.09,5.90) {$S^3\setminus\{\pm1\}\cong(-1,1)\times S^2$};

  \begin{scope}[shift={(2.16,3.33)}]
    \draw[rim] (0,0) circle[radius=1.49];
    \draw[axis] (-1.82,0)--(2.26,0);
    \draw[axis] (0,-1.75)--(0,1.89);
    \node[anchor=west] at (.10,1.85) {$\langle\Ima b,n\rangle$};
    \node[anchor=west] at (2.28,0) {$\Rea b$};
    \foreach \ang/\col in {30/mobBlue,-30/mobRed}{
      \draw[\col,guide] (0,0)--(\ang:1.49);
      \draw[\col,line width=.7pt] (.61,0) arc[start angle=0,end angle=\ang,radius=.61];
      \draw[\col,dash pattern=on 1.4pt off 1.2pt,line width=.55pt]
        (\ang:1.49) circle[radius=.18];
      \fill[\col] (\ang:1.49) circle[radius=2.2pt];
    }
    \foreach \xx/\lab/\dx in {-1.49/{-1}/.26,1.49/{+1}/.25}{
      \fill[mobInk!58] (\xx,0) circle[radius=1.3pt];
      \node[text=mobInk!85,anchor=north] at (\xx+\dx,-.04) {$\lab$};
    }
    \draw[guide,mobBlue] (1.47,.87)--(1.70,1.11)--(1.93,1.11);
    \draw[guide,mobRed] (1.47,-.87)--(1.70,-1.11)--(1.93,-1.11);
    \node[anchor=west,text=mobBlue] at (1.96,1.11) {$\Sigma_+(n),\ \theta=\pi/6$};
    \node[anchor=west,text=mobRed] at (1.96,-1.11) {$\Sigma_-(n),\ \theta=-\pi/6$};
  \end{scope}

  \draw[mobInk,line width=.85pt,-{Stealth[length=4.9pt]}]
    (6.55,3.31) to[bend left=13] (8.62,3.31);
  \node[align=center] at (7.58,3.99) {M\"obius map\\$\Upsilon^{-1}$};

  \begin{scope}[shift={(10.38,3.33)}]
    \fill[mobTeal!14] (0,0) ellipse[x radius=1.40,y radius=1.68];
    \foreach \height/\wid/\ht in {1.0/1.125/.133,-1.0/1.125/.133,.57/1.317/.17,-.57/1.317/.17}{
      \draw[mobInk!46,dashed,guide] (\wid,\height)
        arc[start angle=0,end angle=180,x radius=\wid,y radius=\ht];
      \draw[mobInk!59,guide] (-\wid,\height)
        arc[start angle=180,end angle=360,x radius=\wid,y radius=\ht];
    }
    \draw[mobInk!42,guide] (0,1.68) arc[start angle=90,end angle=-90,x radius=.62,y radius=1.68];
    \draw[mobInk!42,dashed,guide] (0,1.68) arc[start angle=90,end angle=270,x radius=.62,y radius=1.68];
    \draw[rim] (0,0) ellipse[x radius=1.4,y radius=1.68];
    \fill[mobTeal!34] (0,0) ellipse[x radius=1.4,y radius=.21];
    \draw[mobTeal,densely dashed,line width=.55pt] (1.4,0)
      arc[start angle=0,end angle=180,x radius=1.4,y radius=.21];
    \draw[mobTeal,line width=.9pt] (-1.4,0)
      arc[start angle=180,end angle=360,x radius=1.4,y radius=.21];
    \draw[axis,densely dotted] (0,-1.67)--(0,1.93);
    \draw[mobRed,guide] (.11,1.68)--(1.60,1.68);
    \draw[mobBlue,guide] (.11,-1.68)--(1.60,-1.68);
    \draw[mobTeal,guide] (1.40,0)--(1.62,0);
    \fill[mobRed] (0,1.68) circle[radius=2.3pt];
    \fill[mobBlue] (0,-1.68) circle[radius=2.3pt];
    \node[anchor=west,text=mobRed] at (1.66,1.68) {$b'=+1$ at $\Sigma_-(n)$};
    \node[anchor=west,text=mobBlue] at (1.66,-1.68) {$b'=-1$ at $\Sigma_+(n)$};
    \node[anchor=west,text=mobTeal,align=left] at (1.66,0)
      {linking $S^2$\\$\Rea b'=0$};
    \node[anchor=east] at (-.14,1.94) {$\Rea b'$};
  \end{scope}

  \draw[mobInk!28,line width=.45pt] (.17,1.02)--(15.04,1.02);
  \node at (7.6,.53) {Over $S^2$,\quad
    $Q^\circ=Q\setminus(\Sigma_+\cup\Sigma_-)
       \cong(-1,1)\times S(\R\oplus\calO(2))
       \cong(-1,1)\times\calF$.};
\end{tikzpicture}
\endgroup
\caption{The M\"obius change of coordinates in a single fibre. The dashed
rings in (a) denote small linking two-spheres in $S^3$.
In (b), each latitude between the poles $\pm 1$ represents a two-sphere.
As $n$ varies, the spheres at a fixed height form the Hirzebruch
surface $\calF$.}
\label{fig:mobius}
\end{figure}

\smallskip
\noindent\emph{Step 2. Twisting on the linking spheres.}
Identify $\calF=S(\R\oplus\calO(2))$ with
$\Pbb(\calO\oplus\calO(2))$ by the fibrewise map
\[
  [\lambda:\xi]\longmapsto
  \frac{(|\lambda|^2-|\xi|^2,\,2\bar\lambda\xi)}{|\lambda|^2+|\xi|^2},
  \qquad(\lambda,\xi)\in(\calO\oplus\calO(2))_n\setminus\{0\}.
\]
The map is $\SU(2)$-equivariant. For fixed $n$ and $t$, the projective
fibre $\CP^1$ is a linking sphere in the punctured $S^3$
(Figure~\ref{fig:mobius}). We use its complex orientation.
Section~\ref{subsec:normal-coframes} compares this orientation with
the outward orientation in the normal coordinates at $\Sigma_\pm$.

The tautological bundle $\calS=\calO_{\calF}(-1)$ has degree $-1$
on each projective fibre, whereas $\calO(k)$ is pulled back from
$S^2$ and has degree zero there. We take the circle bundle
\[
  M_k^\circ := S\bigl(\calO(k) \otimes \calS\bigr) \longrightarrow (-1, 1) \times \calF \cong Q^\circ,
\]
with first Chern class $k\frh+c_1(\calS)$. On the two sections of
$\calF\to S^2$ given by $\calO\oplus0$ and $0\oplus\calO(2)$,
$\calS$ restricts to $\calO$ and $\calO(2)$, respectively.
Thus $\calO(k)\otimes\calS$ has degrees $k$ and $k+2$
on these sections.

\smallskip
\noindent\emph{Step 3. Compactification.}
Tensoring each line in $\calO\oplus\calO(2)$ by $\calO(k)$ gives
\[
  \begin{aligned}
    \Pbb(\calO\oplus\calO(2))
      &\cong \Pbb(\calO(k)\oplus\calO(k+2)),\\
    \calO(k)\otimes\calS
      &\cong \calO_{\Pbb(\calO(k)\oplus\calO(k+2))}(-1).
  \end{aligned}
\]
For a Hermitian vector bundle $E$, a unit vector in $E$ determines
the complex line it spans. Thus
$S(\calO_{\Pbb(E)}(-1))\cong S(E)$ and
\[
  M_k^\circ \;\cong\; (-1, 1) \times S\bigl(\calO(k) \oplus \calO(k+2)\bigr).
\]
On $M_k\setminus\{u=v=0\}$ we have $|u|^2+|v|^2=1-x_0^2>0$.
The circle action~\eqref{eq:K-action} sends $(u,\bar v)$ to
$e^{is}(u,\bar v)$ in $\calO(k)\oplus\calO(k+2)$.
The two sections $\calO\oplus0$ and $0\oplus\calO(2)$ of $\calF$
correspond to $\{v=0\}$ and $\{u=0\}$, respectively.
Reparametrize $x_0\in(-1,1)$ by
\begin{equation}\label{eq:t-reparam}
  t=\Rea b'=f(x_0)=x_0\sqrt{2-x_0^2}.
\end{equation}
The $G_k$-equivariant diffeomorphism
$\mathcal I_{\mathrm{ext}}^{(k)}\colon M_k\setminus\{u=v=0\}\to M_k^\circ$
is given by
\begin{equation}\label{eq:I-ext}
  \mathcal I_{\mathrm{ext}}^{(k)}[p,x_0,u,v]
  =\left(f(x_0),\left[p,\frac{u}{\sqrt{1-x_0^2}},
                         \frac{\bar v}{\sqrt{1-x_0^2}}\right]\right).
\end{equation}
On the $S^1_K$-quotient the image is $(n,b)=\Upsilon(n,b')$,
where $n=pip^{-1}$. The $S^1_K$-invariant Hopf map
\begin{equation}\label{eq:hopf-quad}
  \bigl(|u|^2 - |v|^2,\; 2uv\bigr) \in \R \oplus \calO(-2)
\end{equation}
together with complex conjugation from $\calO(-2)$ to $\calO(2)$ gives
\[
  \Ima b'=(|u|^2-|v|^2)n+2\overline{uv}.
\]
Here $\overline{uv}$ is the complex coordinate in $n^\perp$ with
respect to the basis $(pjp^{-1},p\ell p^{-1})$.
By~\eqref{eq:t-reparam} and the definition of $\tilde y$
in~\eqref{eq:tilde-y-def} below,
\[
  |\Ima b'|
    = \sqrt{1 - f(x_0)^2}
    = 1 - x_0^2
    = |u|^2 + |v|^2
    = 2|\tilde y|.
\]
In particular, $\Ima b'$ is linear in $\tilde y$ on each fibre,
as used in Section~\ref{subsec:glue-map}. At the two ends,
\[
  x_0=\mp1\quad\Longrightarrow\quad
  b'=\mp1\quad\Longrightarrow\quad(n,b)=\Sigma_\pm(n).
\]

Fix $0<c<1$. Over each $n\in S^2$, the region $\{|x_0|\le c\}$
corresponds to $[-f(c),f(c)]\times S^3$ in $M_k^\circ$.
Over $S^2$, projection to $(u,v)$ identifies each of the two regions
$\{\pm x_0\ge c\}$ with the disk bundle
\[
   |u|^2+|v|^2\le1-c^2
   \qquad\text{in }\calO(k)\oplus\calO(-k-2).
\]
Attaching these disk bundles along $x_0=\pm c$ gives the sphere
bundle~\eqref{eq:Mk-def} (Figure~\ref{fig:topology}).

\subsection{The orbits of \texorpdfstring{$G_k$}{Gk}}\label{subsec:orbits}
By $\SU(2)$-invariance we may work over $n=i$. Any element of
$\SU(2)\times S^1_K$ fixing $[1,x_0,u,v]$ has the form
$(e^{it},e^{is})$. If $u,v\ne0$, then~\eqref{eq:Mk-equiv}
and~\eqref{eq:K-action} give
\[
  e^{i(s+kt)}=e^{-i(s+(k+2)t)}=1
  \quad\Longrightarrow\quad
  e^{-2it}=1,\qquad e^{is}=e^{-ikt}.
\]
The stabilizer is $\{(1,1),(-1,(-1)^k)\}$, the kernel of the action.
Thus the principal orbits have trivial stabilizer in $G_k$ and
are four-dimensional.

Over $i$, $e^{it}\in\SU(2)$ acts by
\[
  (u,v)\longmapsto(e^{ikt}u,e^{-i(k+2)t}v).
\]
When exactly one coordinate vanishes, the $\SU(2)$-orbit
contains the $S^1_K$-orbit. The three-dimensional $G_k$-orbits are
therefore
\[
  \begin{array}{ll}
    \SU(2)/\Z_k      & \text{on }\{v=0,\ u\ne0\},\\
    \SU(2)/\Z_{k+2}  & \text{on }\{u=0,\ v\ne0\}.
  \end{array}
\]
The two-dimensional orbits are the sections
$\{u=v=0,\,x_0=\pm1\}$ fixed pointwise by $S^1_K$.

\section{Equivariant gluing and the symmetry \texorpdfstring{$W$}{W}}\label{subsec:frames}

We glue $\mathcal D_k^\pm$ to $M_k^\circ$ over punctured tubular
neighbourhoods of $\Sigma_\pm$. The choice of normal coordinates
determines the orientation of each linking sphere and the action of the
stabilizer of $i\in S^2$ on the complex normal coordinate.

\subsection{Normal coframes and outward flux}\label{subsec:normal-coframes}
Choose a local section $p\colon U\to\SU(2)$ of the Hopf bundle
over $U\subset S^2$, so that $pip^{-1}=n$ at $n\in U$.
We call $p$ a local Hopf frame. Let $L_p$ denote diagonal left
multiplication by $p$ on $H$. For $a\in\{j,\ell\}$, put
\[
  X_a^{(p)}
  =dL_p\bigl(X_a(1,e^{i\theta_\pm})\bigr)
  =\tfrac12(pa,pa e^{i\theta_\pm})
  \in T_{(p,pe^{i\theta_\pm})}H.
\]
The vectors $X_j^{(p)},X_\ell^{(p)}$ span the horizontal lift of
$T_{\Sigma_\pm(n)}\Sigma_\pm$. Define the complex coframe
$\bfe=\bfe_1+i\bfe_2$ on this plane by
\[
  \bfe(X_j^{(p)})=1/\sqrt6,\qquad
  \bfe(X_\ell^{(p)})=\pm i/\sqrt6.
\]
By~\eqref{eq:gH-omegaH}, $\bfe_1,\bfe_2$ are orthonormal and
$\frac i2\bfe\wedge\bar{\bfe}=\pm\mu_{S^2}/6$.
Identify covectors on $Q$ with their pullbacks by $\pi_Q$.
To match the coordinates $(Y_1,Y_2,Y_3)$ of~\eqref{eq:TN-model},
define the normal covectors along $\Sigma_\pm$ by
\begin{equation}\label{eq:normal-coframe}
  dy_1 = \iota_Z \omega_H, \qquad
  dy_2+i\,dy_3=-\frac{\Omega_H(Z,X_j^{(p)},\cdot)}{|X_j^{(p)}|_{g_H}}.
\end{equation}
The horizontal lift of $T\Sigma_\pm$ is a complex line orthogonal to
$Z$. By~\eqref{eq:standard-forms}, the $dy_a$ are mutually orthogonal
and have length $|Z|_{g_H}=2/3=v_0^{-1/2}$ in $g_Q$.
For a sufficiently small normal vector $\xi$ at $\Sigma_\pm(n)$, put
\[
  y_a\bigl(\exp_{\Sigma_\pm(n)}\xi\bigr)=dy_a(\xi),
  \qquad a=1,2,3.
\]

First compute the outward flux of $\calS$ in the boundary orientation
of $S^3\subset\Hbb$. In the coordinates $(n,b')=\Upsilon^{-1}(n,b)$,
the basis $(i,j,\ell)$ is positive at $b'=+1$ and negative at $b'=-1$.
By~\eqref{eq:hopf-quad}, the linking sphere at $b'=+1$ has the
complex orientation of $[u:\bar v]\in\CP^1$, and at $b'=-1$ it has
the opposite orientation. Since $\int_{\CP^1}c_1(\calS)=-1$ and
$\Upsilon$ preserves orientation, the outward flux in the
$S^3$-orientation is $+2\pi$ at $\Sigma_-$ and $-2\pi$ at $\Sigma_+$.

To compare the $(y_1,y_2,y_3)$-orientation with the $S^3$-orientation,
choose $p(i)=1$. At $(1,e^{i\theta_\pm})\in H$, put
$\xi_a=(0,e^{i\theta_\pm}a)$ for $a\in\{i,j,\ell\}$.
The projections of $\xi_i,\xi_j,\xi_\ell$ under $\pi_Q$ form a
positively oriented basis of $T_{e^{i\theta_\pm}}S^3$.
Since $\alpha(\xi_a)=0$ and $\beta(\xi_a)=a$,
equation~\eqref{eq:normal-coframe} gives
\[
  dy_1(\xi_i)=\frac{2\sqrt{3}}{9},\qquad
  dy_1(\xi_j)=dy_1(\xi_\ell)=0,
\]
and
\[
  \frac{(dy_2+i\,dy_3)(\xi_\ell)}
       {(dy_2+i\,dy_3)(\xi_j)}
  = \frac{1+\zeta\cos 2\theta_\pm}{\zeta\sin 2\theta_\pm}
  = -i\sgn(\sin 2\theta_\pm).
\]
Thus the $(y_1,y_2,y_3)$-orientation agrees with the $S^3$-orientation
at $\Sigma_-$ and is opposite to it at $\Sigma_+$. In the normal coordinates
the outward flux of $\calS$ is therefore $+2\pi$ at both sections,
as in~\eqref{eq:monopole}.

\subsection{Stabilizer weights}\label{subsec:ray-alignment}
The stabilizer $\{e^{it}\}\subset\SU(2)$ of $\Sigma_\pm(i)$ acts on
$T_iS^2$ by rotation through $2t$. By the definition of $\bfe$ and
the invariance of $\iota_Z\Omega_H=-\bfe\wedge(dy_2+i\,dy_3)$,
\[
  (e^{it})^*\bfe=e^{\pm2it}\bfe,\qquad
  (e^{it})^*(dy_2+i\,dy_3)=e^{\mp2it}(dy_2+i\,dy_3).
\]
On the fibre of $\calO(k)\oplus\calO(-k-2)$ over $i$,
equation~\eqref{eq:Mk-equiv} gives
\[
  (e^{it})^*(du\wedge dv)=e^{-2it}du\wedge dv,\qquad
  (e^{it})^*(d\bar u\wedge d\bar v)=e^{2it}d\bar u\wedge d\bar v.
\]
Thus 
$\bfe\wedge(dy_2+i\,dy_3)$ is invariant under the stabilizer.

\subsection{The interior structure and the gluing map}\label{subsec:glue-map}

\smallskip
\noindent\emph{Step 1. The radial gauge and the interior structure on $\mathcal D_k^\pm$.}
On $Q^\circ$, the exterior circle bundle is $M_k^\circ=S(\calO(k)\otimes\calS)$,
where $\calO(1)\to Q$ has unit circle bundle $H$.
Write $\exp_\pm(n,y)$ for the normal exponential map at $\Sigma_\pm(n)$
in the coordinates~\eqref{eq:normal-coframe}. On a sufficiently small
tubular neighbourhood of $\Sigma_\pm$, the normal projection is
\[
  \pi_{\Sigma_\pm}(\exp_\pm(n,y))=\Sigma_\pm(n),\qquad r=|y|.
\]
Let $T_{\pm,y}$ be $\eta_0$-parallel transport in $\calO(1)$ along
$t\mapsto\exp_\pm(n,ty)$, $0\le t\le1$.
We use $T_{\pm,y}$ to identify $\calO(1)$ with
$\pi_{\Sigma_\pm}^*(\calO(1)|_{\Sigma_\pm})$ over the tubular
neighbourhood. Explicitly, parallel transport extends each local unit
section $s_0$ of $\calO(1)|_{\Sigma_\pm}$ to the local unit
section $s_{\mathrm{rad}}$ given by
\[
  s_{\mathrm{rad}}(\exp_\pm(n,y))=T_{\pm,y}s_0(\Sigma_\pm(n)).
\]
In this frame, the radial component of the connection form vanishes,
\[
  (s_{\mathrm{rad}}^*\eta_0)(\partial_r)=0.
\]
We call this choice of frame the \emph{radial gauge}
along normal geodesics. In this gauge, we set
\[
  \eta_{\mathrm{base}} = \pi_{\Sigma_\pm}^*(\eta_0|_{\Sigma_\pm}),
  \qquad \eta_0 - \eta_{\mathrm{base}} = O(r).
\]
Indeed, $\eta_0-\eta_{\mathrm{base}}$ descends to a smooth one-form
on the tube. Its restriction to $\Sigma_\pm$ vanishes by definition,
and it annihilates every normal vector at $\Sigma_\pm$.

In~\eqref{eq:Mk-def}, let $\mathcal D_k^\pm$ be the disk bundle in
$\calO(k)\oplus\calO(-k-2)$ about the section $x_0=\mp1$. In a local
Hopf frame $p$ over $n=pip^{-1}$ write
\[
  [p,u,v]=[p,x_0,u,v],\qquad x_0=\mp\sqrt{1-|u|^2-|v|^2}.
\]
Write $\mathcal D_k^{\pm,\circ}$ for the complement of the zero
section. The free $S^1_K$-action on $\mathcal D_k^{\pm,\circ}$ has
quotient coordinates
\begin{equation}\label{eq:tilde-y-def}
\begin{aligned}
  \tilde y_1 &= (|u|^2 - |v|^2)/2, &
  \tilde y_2 + i\tilde y_3 &= \overline{uv} && \text{at } \Sigma_-, \\
  \tilde y_1 &= (|v|^2 - |u|^2)/2, &
  \tilde y_2 + i\tilde y_3 &= uv && \text{at } \Sigma_+,
\end{aligned}
\end{equation}
so $|\tilde y|=(|u|^2+|v|^2)/2$. For the rest of Step~1 write
$y=\tilde y$. Step~2 identifies $\tilde y$ with the normal coordinates
$y$ of~\eqref{eq:normal-coframe}.

To extend the Taub--NUT forms from the fibres of
$\mathcal D_k^\pm$ to the total space, we first specify a horizontal
distribution on $\mathcal D_k^\pm\to S^2$.
For the local section $p\colon U\to\SU(2)$ of
Section~\ref{subsec:normal-coframes}, the map
\[
  n\longmapsto (p(n),p(n)e^{i\theta_\pm})
\]
is a lift of $\Sigma_\pm$ to $H$ over $U$. By~\eqref{eq:Q-eta0},
\[
  (p,pe^{i\theta_\pm})^*\eta_0
  =\langle p^{-1}dp,i\rangle=\alpha_i .
\]
The restriction of $\eta_0$ to the circle bundle over $\Sigma_\pm$
induces a connection on $\calO(1)$, and hence on
$\calO(k)\oplus\calO(-k-2)$. In the frame $p$, the covariant
differentials are
\[
  D_{\mathrm{base}}u=du+ik\alpha_i u,\qquad
  D_{\mathrm{base}}v=dv-i(k+2)\alpha_i v .
\]
The horizontal subbundle of $T\mathcal D_k^\pm$ is the common
kernel of $D_{\mathrm{base}}u$ and $D_{\mathrm{base}}v$.

On each punctured fibre of $\mathcal D_k^\pm$, the circle $S^1_K$
acts by scalar multiplication on $(u,\bar v)$. The Hopf connection is
\[
  \eta_{\mathrm{GH}}
  =\frac{\Ima(\bar u\,du-\bar v\,dv)}{|u|^2+|v|^2},
  \qquad \eta_{\mathrm{GH}}(K)=1 .
\]
Writing
\[
  \frac{(u,\bar v)}{\sqrt{|u|^2+|v|^2}}
  =\bigl(e^{it_1}\cos(\beta/2),e^{it_2}\sin(\beta/2)\bigr),
\]
we obtain
\[
  \eta_{\mathrm{GH}}
  =dt_1+\sin^2(\beta/2)\,d(t_2-t_1),\qquad
  d\eta_{\mathrm{GH}}
  =\frac12\sin\beta\,d\beta\wedge d(t_2-t_1).
\]
By~\eqref{eq:tilde-y-def}, on each punctured fibre of either
disk bundle,
\[
  \frac12\left(\frac{y}{|y|}\right)^*\mu_{S^2}
  =d\eta_{\mathrm{GH}}.
\]

Let $\eta_{\mathrm{in}}$ be the one-form on
$\mathcal D_k^{\pm,\circ}$ that restricts to $\eta_{\mathrm{GH}}$
on each punctured fibre and vanishes on the horizontal
subbundle defined above. In the frame $p$, we have
\begin{equation}\label{eq:eta-in-def}
\begin{aligned}
  \eta_{\mathrm{in}}
  &=\frac{\Ima(\bar u\,D_{\mathrm{base}}u
           -\bar v\,D_{\mathrm{base}}v)}{|u|^2+|v|^2}\\
  &=\eta_{\mathrm{GH}}
    +\frac{k|u|^2+(k+2)|v|^2}{|u|^2+|v|^2}\,\alpha_i\\
  &=k\alpha_i+\eta_{\calS,\mathrm{in}},\\
  \eta_{\calS,\mathrm{in}}
  &=\eta_{\mathrm{GH}}
    +\frac{2|v|^2}{|u|^2+|v|^2}\,\alpha_i .
\end{aligned}
\end{equation}
Under a change of frame $p\mapsto pe^{it}$,
equation~\eqref{eq:Mk-equiv} gives
\[
\begin{aligned}
  (u,v)&\longmapsto(e^{-ikt}u,e^{i(k+2)t}v),\\
  \alpha_i&\longmapsto\alpha_i+dt,\qquad
  \eta_{\calS,\mathrm{in}}
  \longmapsto\eta_{\calS,\mathrm{in}}-k\,dt .
\end{aligned}
\]
Hence $\eta_{\mathrm{in}}$ does not depend on the local
frame and defines a connection on the $S^1_K$-bundle
$\mathcal D_k^{\pm,\circ}\to\mathcal D_k^{\pm,\circ}/S^1_K$.

Let $k>0$ and set $\varepsilon=1/k$. On each fibre of
$\mathcal D_k^\pm$, pull back the Taub--NUT metric $g_{\TN}$ and
the hyperk\"ahler triple $\Theta_1,\Theta_2,\Theta_3$
of~\eqref{eq:TN-model} by the dilation
\[
  (u,v)\longmapsto
  \left(\frac{u}{\sqrt\varepsilon},
        \frac{v}{\sqrt\varepsilon}\right),
\]
using the same notation for their pullbacks.
By~\eqref{eq:tilde-y-def}, the corresponding coordinates on
$\R^3$ are
\[
  Y=\frac{y}{\varepsilon},\qquad
  R=\frac{r}{\varepsilon},\qquad
  V(R)=v_0+\frac{\varepsilon}{2r}.
\]
Since the dilation preserves the Hopf connection, the rescaled
metric on each fibre is
\[
  \varepsilon^2 g_{\TN}
  =\varepsilon^2\bigl(V|dY|^2+V^{-1}\eta_{\mathrm{in}}^2\bigr)
  =V|dy|^2+V^{-1}(\varepsilon\eta_{\mathrm{GH}})^2.
\]

Over the domain of the Hopf frame $p$, extend the fibrewise forms
$\varepsilon^2\Theta_a$ by requiring $\iota_X\Theta_a=0$ for every
horizontal vector $X$.
The extensions of $\eta_{\mathrm{GH}}$ and $dy_a$ that vanish on
horizontal vectors are $\eta_{\mathrm{in}}$ and
$D_{\mathrm{base}}y_a$, respectively. By~\eqref{eq:tilde-y-def},
\[
  D_{\mathrm{base}}y_1=dy_1,\qquad
  D_{\mathrm{base}}(y_2+iy_3)
  =d(y_2+iy_3)\mp 2i\alpha_i(y_2+iy_3)
  \quad\text{on }\mathcal D_k^\pm.
\]
Hence~\eqref{eq:TN-model} and~\eqref{eq:Theta23-factor} give
\begin{equation}\label{eq:Theta-in-explicit}
\begin{aligned}
  \varepsilon^2\Theta_1
    &=\varepsilon\eta_{\mathrm{in}}\wedge dy_1
      +V D_{\mathrm{base}}y_2\wedge D_{\mathrm{base}}y_3,\\
  \varepsilon^2(\Theta_2+i\Theta_3)
    &=(\varepsilon\eta_{\mathrm{in}}+iVdy_1)
      \wedge D_{\mathrm{base}}(y_2+iy_3).
\end{aligned}
\end{equation}
Since the Taub--NUT forms are smooth at the nut and the horizontal
distribution is smooth across the zero section, the extended
two-forms are smooth there.

Let $\bfe=\bfe_1+i\bfe_2$ be the pullback to $\mathcal D_k^\pm$
of the local complex coframe on $\Sigma_\pm$ defined in
Section~\ref{subsec:normal-coframes}. Following~\eqref{eq:C-TN-SU3},
we define
\begin{equation}\label{eq:inner-forms}
\begin{aligned}
  \omega_{\mathrm{in}}
    &=\tfrac{i}{2}\bfe\wedge\bar{\bfe}
      +\varepsilon^2\Theta_1,\\
  \Omega_{\mathrm{in}}
    &=\bfe\wedge\varepsilon^2(\Theta_2+i\Theta_3),\\
  \rho_{\mathrm{in}}
    &=\Rea\Omega_{\mathrm{in}},\qquad
  \widehat\rho_{\mathrm{in}}
    =\Ima\Omega_{\mathrm{in}},\qquad
  \sigma_{\mathrm{in}}
    =\tfrac12\omega_{\mathrm{in}}^2.
\end{aligned}
\end{equation}

Under a change of frame $p\mapsto pe^{it}$, the definition of
$\bfe$ and~\eqref{eq:Theta-in-explicit} give
\[
  \bfe\longmapsto e^{\mp2it}\bfe,\qquad
  \Theta_1\longmapsto\Theta_1,\qquad
  \Theta_2+i\Theta_3\longmapsto e^{\pm2it}(\Theta_2+i\Theta_3).
\]
Thus $\omega_{\mathrm{in}}$ and $\Omega_{\mathrm{in}}$ are globally
defined on $\mathcal D_k^\pm$.
In the splitting into horizontal and vertical subspaces, \eqref{eq:inner-forms}
has the form~\eqref{eq:C-TN-SU3} with the Taub--NUT coframe
multiplied by $\varepsilon$. Thus
$\tau_{\mathrm{in}}=(\omega_{\mathrm{in}},\rho_{\mathrm{in}},
\widehat\rho_{\mathrm{in}},\sigma_{\mathrm{in}})$ is a smooth
positive $\SU(3)$-structure on $\mathcal D_k^\pm$. Its metric on
$\mathcal D_k^{\pm,\circ}$ is
\[
  g_{\mathrm{in}}=\bfe_1^2+\bfe_2^2+
       V\sum_{a=1}^3(D_{\mathrm{base}}y_a)^2
       +V^{-1}(\varepsilon\eta_{\mathrm{in}})^2 .
\]

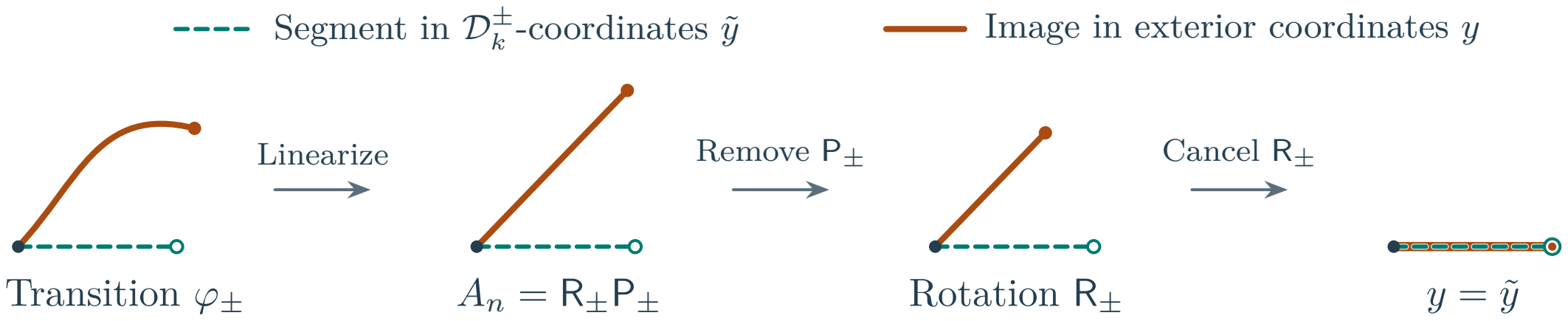
\begin{figure}[!htb]
\centering
\begingroup
\definecolor{isoInk}{HTML}{243E50}
\definecolor{isoCap}{HTML}{007B70}
\definecolor{isoExt}{HTML}{AA4C11}
\begin{tikzpicture}[x=1cm,y=1cm,line cap=round,line join=round,text=isoInk,
  font=\fontsize{9}{10.5}\selectfont,every node/.style={inner sep=1pt},
  capray/.style={draw=isoCap,line width=1.1pt,dash pattern=on 3.1pt off 2pt},
  extray/.style={draw=isoExt,line width=1.55pt},
  isostep/.style={draw=isoInk!75,line width=.75pt,-{Stealth[length=2.1mm]}},
  sub/.style={font=\fontsize{10}{11.5}\selectfont}]
\path[use as bounding box] (0,-.56) rectangle (15.02,2.40);
\draw[capray] (1.97,2.15) -- ++(.70,0);
\node[anchor=west] at (2.81,2.15) {Segment in $\mathcal D_k^\pm$-coordinates $\tilde y$};
\draw[extray] (8.34,2.15) -- ++(.70,0);
\node[anchor=west] at (9.18,2.15) {Image in exterior coordinates $y$};
\newcommand{\capsegment}{%
  \draw[capray] (0,0) -- (1.42,0);
  \draw[draw=isoCap,fill=white,line width=.75pt] (1.42,0) circle (1.55pt);}
\begin{scope}[shift={(.56,.20)}]
  \capsegment
  \draw[extray] (0,0) .. controls (.54,.57) and (.71,1.28) .. (1.58,1.06);
  \fill[isoExt] (1.58,1.06) circle (1.7pt);
  \fill[isoInk] (0,0) circle (1.6pt);
  \node[sub] at (.96,-.45) {Transition $\varphi_\pm$};
\end{scope}
\begin{scope}[shift={(4.67,.20)}]
  \capsegment
  \draw[extray] (0,0) -- (1.35,1.40);
  \fill[isoExt] (1.35,1.40) circle (1.7pt);
  \fill[isoInk] (0,0) circle (1.6pt);
  \node[sub] at (.74,-.45) {$A_n=\mathsf R_\pm\mathsf P_\pm$};
\end{scope}
\begin{scope}[shift={(8.78,.20)}]
  \capsegment
  \draw[extray] (0,0) -- (.987,1.020);
  \fill[isoExt] (.987,1.020) circle (1.7pt);
  \fill[isoInk] (0,0) circle (1.6pt);
  \node[sub] at (.73,-.45) {Rotation $\mathsf R_\pm$};
\end{scope}
\begin{scope}[shift={(12.89,.20)}]
  \draw[extray,line width=2.35pt] (0,0) -- (1.42,0);
  \draw[capray,preaction={draw=white,line width=1.5pt,dash pattern=on 3.1pt off 2pt}] (0,0) -- (1.42,0);
  \draw[draw=isoCap,fill=white,line width=.75pt] (1.42,0) circle (2pt);
  \fill[isoExt] (1.42,0) circle (1.05pt);
  \fill[isoInk] (0,0) circle (1.6pt);
  \node[sub] at (.71,-.45) {$y=\tilde y$};
\end{scope}
\foreach \cx/\lab in {3.29/Linearize,7.40/Remove $\mathsf P_\pm$,11.51/Cancel $\mathsf R_\pm$}{%
  \draw[isostep] (\cx-.43,.71) -- (\cx+.43,.71);
  \node[font=\fontsize{8}{9.4}\selectfont] at (\cx,1.03) {\lab};}
\end{tikzpicture}
\endgroup
\caption{The transition map $\varphi_\pm$ on a segment in the complex
summand of the normal fibre, drawn after parallel transport back to $n$.
Near the zero section the two isotopies replace $\varphi_\pm$ first by
$(n,\tilde y)\mapsto(n,A_n\tilde y)$ and then by
$(n,\tilde y)\mapsto(n,\mathsf R_\pm\tilde y)$.
Precomposition with $\mathsf L_\pm^{-1}$ cancels
the rotation $\mathsf R_\pm$ and gives $y=\tilde y$
for $0<|\tilde y|\le r_1$.}
\label{fig:normal-isotopy}
\end{figure}

\smallskip
\noindent\emph{Step 2. The gluing map.}
Under the diffeomorphism $\mathcal I_{\mathrm{ext}}^{(k)}$ defined in~\eqref{eq:I-ext},
the Hopf quotient coordinates $\tilde y$ in~\eqref{eq:tilde-y-def}
do not agree with the normal coordinates $y$ in~\eqref{eq:normal-coframe}.
To compare the interior and exterior forms, we modify the identification
near $\Sigma_\pm$ so that $y=\tilde y$ (Figure~\ref{fig:normal-isotopy}).

\begin{proposition}\label{prop:gluing-map}
There exists $r_1>0$, independent of $k$, such that for every integer
$k$ there are $G_k$-equivariant circle-bundle isomorphisms
\[
  \mathcal I_{\mathrm{glue}}^{(k),\pm}\colon
  \mathcal D_k^{\pm,\circ}\big|_{0<|\tilde y|\le r_1}
    \longrightarrow M_k^\circ\big|_{\{\exp_\pm(n,y):\,0<|y|\le r_1\}}
\]
covering $(n,\tilde y)\mapsto\exp_\pm(n,\tilde y)$.
The maps extend slightly beyond $|\tilde y|=r_1$.
For each sign the maps are obtained by tensoring the gluing map
for $S(\calS)$ with radial $\eta_0$-parallel transport in $\calO(k)$.
Attaching $\mathcal D_k^\pm$ to $M_k^\circ$ by these maps gives a
smooth manifold $G_k$-equivariantly diffeomorphic to $M_k$.
\end{proposition}

\begin{proof}
\emph{The transition map on the quotient.}
Fix either section $\Sigma_\pm$ in $Q$ and write
$N=N\Sigma_\pm=\R\oplus\calO(\mp2)$ and $s=|\tilde y|$.
In normal coordinates the map induced by $\mathcal I_{\mathrm{ext}}^{(k)}$
on the quotient is independent of $k$. Indeed,
by~\eqref{eq:t-reparam}--\eqref{eq:hopf-quad},
\[
  \begin{aligned}
    \varphi_\pm(n,\tilde y)&=\exp_\pm^{-1}\bigl(\Upsilon(n,b')\bigr),\\
    \Rea b'&=\mp\sqrt{1-4s^2},\qquad
    \Ima b'=(|u|^2-|v|^2)n+2\overline{uv}.
  \end{aligned}
\]
By~\eqref{eq:tilde-y-def}, $\tilde y\mapsto\Ima b'$ is a real linear
isomorphism on each fibre. Since $\Upsilon(n,\mp1)=\Sigma_\pm(n)$,
$\varphi_\pm$ extends to a diffeomorphism between neighbourhoods of
the zero section in $N$ and fixes the zero section pointwise.

Let $A_n\colon N_n\to N_n$ be the map induced by $d\varphi_\pm$ on
$T_{(n,0)}N/T_nS^2=N_n$. At $n=i$ the stabilizer acts trivially on
$\R$ and with weight $\mp2$ on the complex summand. Since $A_i$
commutes with the stabilizer, $A_i$ preserves both summands and
acts by a complex scalar on the second.

To determine the sign on $\R$, take $v=0$ and $u\ne0$.
By~\eqref{eq:mobius} the point
$z_0'=\mp\sqrt{1-4s^2}+i|u|^2$ maps to $e^{i\theta}$ with
$\theta_-<\theta<\theta_+$. Hence
\[
  \sgn(\tilde y_1)=\mp1=\sgn(\theta-\theta_\pm),\qquad
  dy_1(\partial_\theta)\big|_{\theta=\theta_\pm}=\tfrac{2\sqrt3}{9}>0
\]
by~\eqref{eq:tilde-y-def} and Section~\ref{subsec:normal-coframes}.
Thus $A_i$ is positive on $\R$. By $\SU(2)$-equivariance we can write
$A_n=\mathsf R_\pm\mathsf P_\pm$, where $\mathsf P_\pm$ acts by a
positive constant on each summand and $\mathsf R_\pm$ fixes $\R$
and rotates the complex summand through a constant angle $\vartheta_\pm$.

\smallskip
\noindent\emph{Deforming $\varphi_\pm$ to a rotation.}
To replace $\varphi_\pm$ by its normal differential near the zero
section, put $\delta_t(n,\tilde y)=(n,t\tilde y)$. Write
$\varphi_\pm(n,t\tilde y)=(n_t,y_t)$ in a local trivialization.
Since $\varphi_\pm$ fixes the zero section,
$n_0=n$ and $y_0=0$. Taylor's formula gives
$y_t=tA_n\tilde y+O(t^2)$. Thus the family defined for $t>0$ by
\[
  \delta_t^{-1}\circ\varphi_\pm\circ\delta_t(n,\tilde y)
    =(n_t,t^{-1}y_t)
\]
extends smoothly to $t=0$ with value $(n,A_n\tilde y)$.
Decreasing $t$ from $1$ to $0$ gives the first isotopy in
Figure~\ref{fig:normal-isotopy}.
We next replace $A_n$ by $\mathsf R_\pm\mathsf P_\pm^{1-t}$
for $0\le t\le1$. At $t=1$ only the rotation $\mathsf R_\pm$ remains.

We want to leave the identification~\eqref{eq:I-ext} unchanged
away from the two sections. Recall from~\eqref{eq:tilde-y-def} that
\[
  s=|\tilde y|=\tfrac12(|u|^2+|v|^2).
\]
After a smooth reparametrization, the two isotopies combine to give
$\SU(2)$-equivariant embeddings $\varphi_{\pm,t}$, $0\le t\le1$,
of a fixed tube $U=\{s<r_2\}$ into the domain of $\exp_\pm$, with
\[
  \varphi_{\pm,0}=\varphi_\pm,\qquad
  \varphi_{\pm,1}(n,\tilde y)=(n,\mathsf R_\pm\tilde y).
\]
Fix $0<r_1<r_1'<r_2$ independently of $k$. Choose a smooth cutoff
$\chi$ equal to one on $[0,r_1']$ and zero near $r_2$.
For $x=(n,\tilde y)\in U$, define the vector field $X_t$ by
\[
  X_t\bigl(\varphi_{\pm,t}(x)\bigr)
    =\chi(s)\,\partial_t\varphi_{\pm,t}(x).
\]
Extend $X_t$ by zero outside $\varphi_{\pm,t}(U)$.
Since $X_t$ is $\SU(2)$-invariant and supported in a fixed compact
subset of the domain of $\exp_\pm$, its flow $\Psi_t$ is equivariant
and equals the identity outside this subset.

For $s\le r_1'$ the curve $\gamma(t)=\varphi_{\pm,t}(x)$ satisfies
\[
  \dot\gamma(t)=X_t(\gamma(t)),\qquad \gamma(0)=\varphi_\pm(x).
\]
Thus $\gamma(t)=\Psi_t(\varphi_\pm(x))$ by uniqueness. At $t=1$ we obtain
\[
  \Psi_1\bigl(\varphi_\pm(n,\tilde y)\bigr)
    =(n,\mathsf R_\pm\tilde y)
    \qquad (|\tilde y|\le r_1').
\]

\smallskip
\noindent\emph{Lifting the isotopy to the circle bundle.}
Choose an $\SU(2)$-invariant unitary connection $\eta^{\mathrm{ext}}$
on $\calS$ by averaging over $\SU(2)$. Use $\exp_\pm$ to transfer $\Psi_t$ to
disjoint tubular neighbourhoods of $\Sigma_\pm$ in $Q$ and extend
by the identity. The flow fixes $\Sigma_\pm$ pointwise, so it
preserves $Q^\circ$. Let $\widehat\Psi_t^{(k)}$ be the lift of the flow
to $M_k^\circ$ by parallel transport for $k\eta_0+\eta^{\mathrm{ext}}$.
Since the connection is invariant,
\[
 \widetilde{\mathcal I}_{\mathrm{ext}}^{(k)}
     =\widehat\Psi_1^{(k)}\circ\mathcal I_{\mathrm{ext}}^{(k)}
\]
is a $G_k$-equivariant diffeomorphism. For $0<s\le r_1'$ it covers
$(n,\tilde y)\mapsto\exp_\pm(n,\mathsf R_\pm\tilde y)$.

By~\eqref{eq:tilde-y-def} the rotation admits the lift
\[
  \mathsf L_\pm(u,v)=(e^{\pm i\vartheta_\pm}u,v),\qquad
  \tilde y(\mathsf L_\pm(u,v))=\mathsf R_\pm\tilde y(u,v).
\]
To compare the connections in
Section~\ref{subsec:exterior}, we construct the gluing
map on $\calO(k)\otimes\calS$ using radial parallel
transport on the $\calO(k)$ factor and a gluing map on
the $\calS$ factor independent of $k$.

We first take $k=0$, for which
$M_0^\circ=S(\calS)$. Recall that on $0<s\le r_1'$
the map $\widetilde{\mathcal I}_{\mathrm{ext}}^{(0)}$
covers $(n,\tilde y)\mapsto\exp_\pm(n,\mathsf R_\pm\tilde y)$.
Since $\mathsf L_\pm$ lifts the rotation $\mathsf R_\pm$,
we remove this rotation by setting
\[
  \mathcal I_{\calS}^\pm
  =\widetilde{\mathcal I}_{\mathrm{ext}}^{(0)}
    \circ\mathsf L_\pm^{-1}
  \colon\mathcal D_0^{\pm,\circ}\longrightarrow S(\calS).
\]
Then $\mathcal I_{\calS}^\pm$ covers
$(n,\tilde y)\mapsto\exp_\pm(n,\tilde y)$.

For general $k$, recall that the circle fibre of $\mathcal D_k^{\pm,\circ}$ over
$(n,\tilde y)$ is naturally identified with the tensor
product of the unit circle in $\calO(k)_{\Sigma_\pm(n)}$
and the circle fibre of $\mathcal D_0^{\pm,\circ}$ over
the same point. In the Hopf frame $p$, this identification
is given by
\[
  m_k\bigl([p,\xi]\otimes[p,u,v]\bigr)
  =[p,\xi u,\bar\xi v],\qquad |\xi|=1.
\]
Using radial parallel transport on $\calO(k)$, we define
\[
  \mathcal I_{\mathrm{glue}}^{(k),\pm}\circ m_k
     =T_{\pm,\tilde y}^{\otimes k}\otimes\mathcal I_{\calS}^\pm.
\]
Here and below negative tensor powers use the dual bundle.
Write $\eta_{\mathrm{in}}^{(k)}$ for the connection~\eqref{eq:eta-in-def}
on $\mathcal D_k^{\pm,\circ}$ and put $\xi=e^{i\gamma}$ in the frame $p$.
Under $m_k$,~\eqref{eq:eta-in-def} gives on the fibre product
\begin{equation}\label{eq:mk-eta-pullback}
  m_k^*\eta_{\mathrm{in}}^{(k)}
   = (d\gamma+k\alpha_i)+\eta_{\mathrm{in}}^{(0)},
  \qquad \eta_{\mathrm{in}}^{(0)}=\eta_{\calS,\mathrm{in}}.
\end{equation}

\smallskip
\noindent\emph{The smooth compactification.}
Attach the open disk bundles $\{s<r_1\}$ to $M_k^\circ$ by
$\mathcal I_{\mathrm{glue}}^{(k),\pm}$. To extend
$\widetilde{\mathcal I}_{\mathrm{ext}}^{(k)}$ across the zero sections (combine it with $\mathcal I_{\mathrm{glue}}^{(k),\pm}$)
we compare it with $\mathcal I_{\mathrm{glue}}^{(k),\pm}\circ\mathsf L_\pm$.
Both maps cover $(n,\tilde y)\mapsto\exp_\pm(n,\mathsf R_\pm\tilde y)$
and commute with the fibre circle. On each circle fibre they therefore
differ by a rotation. These rotations define a smooth $S^1$-valued function on the
punctured normal disk bundle
\[
  \{(n,\tilde y)\in N\Sigma_\pm:0<|\tilde y|<r_1\}
  \longrightarrow \Sigma_\pm.
\]
Each fibre is a punctured three-ball and hence deformation
retracts onto $S^2$. Since both the fibre and the base
$\Sigma_\pm\cong S^2$ are simply connected, the total space
is simply connected. Hence the rotation has a smooth real argument
$\theta_{\mathrm{glue},\pm}$,
\[
  \widetilde{\mathcal I}_{\mathrm{ext}}^{(k)}
   =e^{i\theta_{\mathrm{glue},\pm}}\,\mathcal I_{\mathrm{glue}}^{(k),\pm}\circ\mathsf L_\pm .
\]
Both maps are $\SU(2)$-equivariant, so $\theta_{\mathrm{glue},\pm}$ can change
only by a multiple of $2\pi$ under $\SU(2)$. Since
$\SU(2)$ is connected, $\theta_{\mathrm{glue},\pm}$ is invariant.

Replace $\theta_{\mathrm{glue},\pm}$ by $\chi_{\mathrm{glue}}(s)\theta_{\mathrm{glue},\pm}$,
where $\chi_{\mathrm{glue}}$ is a smooth cutoff equal to zero for $s\le r_1/3$
and one for $s\ge 2r_1/3$.
The cutoff changes only the rotation on each circle fibre.
The modified map agrees with $\widetilde{\mathcal I}_{\mathrm{ext}}^{(k)}$
for $s\ge 2r_1/3$ and equals
$\mathsf L_\pm$ in the new disk bundle coordinates near $s=0$.
Since $\mathsf L_\pm$ is linear on each disk fibre, the modified map
extends to a $G_k$-equivariant diffeomorphism from $M_k$ onto the
glued manifold.
\end{proof}

\subsection{The symmetry \texorpdfstring{$W$}{W}}\label{subsec:W-sym}

We seek a symmetry of $M_k$ inducing the reflection~\eqref{eq:TN-refl}
near each $\Sigma_\pm$.

On $H=S^3\times S^3$ and $Q=S^2\times S^3$, define
\begin{equation}\label{eq:WH-WQ}
  W_H(p,q)=(qj,pj),\qquad W_Q(n,b)=(-bnb^{-1},\,b^{-1}).
\end{equation}
The map $W_H$ commutes with diagonal left multiplication by $\SU(2)$.
By~\eqref{eq:Q-eta0},
\[
  \pi_Q\circ W_H=W_Q\circ\pi_Q,\qquad
  W_H^2(p,q)=(-p,-q),\qquad W_Q^2=\id.
\]
In the coframe of Section~\ref{subsec:homog},
\[
  W_H^*(z_i,z_j,z_\ell)=\zeta(-\bar z_i,\bar z_j,-\bar z_\ell).
\]
Hence
\begin{equation}\label{eq:WH-action}
  W_H^*\omega_H=-\omega_H,\qquad
  W_H^*\Omega_H=-\overline{\Omega}_H,\qquad W_H^*\eta_0=-\eta_0.
\end{equation}

Thus $W_H$ is an isometry of $g_H$ and induces an isometry $W_Q$ of $g_Q$.
Since $W_Q(n,\exp(\theta n))=(-n,\exp(-\theta n))$, the involution
$W_Q$ restricts to the antipodal map on every section
$\{b=\exp(\theta n)\}$, in particular on $\Sigma_\pm$.
In the coordinates $(n,b)$ of~\eqref{eq:Q-eta0}, the spheres
$\{b=1\}$ and $\{b=-1\}$ lie in $Q^\circ$. By~\eqref{eq:mobius},
\[
  \Upsilon^{-1}(n,\pm1)=(n,\pm n),\qquad t=\Rea b'=0.
\]
Thus $\{b=1\}$ and $\{b=-1\}$ correspond to the sections
$\{v=0\}$ and $\{u=0\}$ of $\calF$ at $t=0$, respectively.
By Section~\ref{subsec:surgery}, the restriction map
\[
  H^2(Q^\circ;\Z)=\Z\frh\oplus\Z c_1(\calS)
   \longrightarrow H^2(\{b=1\};\Z)\oplus H^2(\{b=-1\};\Z)
\]
has matrix $\bigl(\begin{smallmatrix}1&0\\1&2\end{smallmatrix}\bigr)$
and is therefore injective. It follows that
\[
  W_Q^*=-\id\quad\text{on }H^2(Q^\circ;\Z),\qquad
  W_Q^*(k\frh+c_1(\calS))=-k\frh-c_1(\calS).
\]

We compute the action of $W_Q$ on the normal bundle
of $\Sigma_\pm$. Since $W_Q$ sends $\Sigma_\pm(i)$ to
$\Sigma_\pm(-i)$, the isometry
\[
  \widetilde W_Q(x)=e^{i\theta_\pm}j\cdot W_Q(x)
\]
fixes $\Sigma_\pm(i)$.

By~\eqref{eq:WH-action}, $W_H$ reverses both $Z$ and
$\omega_H$. Hence $\widetilde W_Q$ preserves
$dy_1=\iota_Z\omega_H$.
By Section~\ref{subsec:ray-alignment}, the stabilizer
$\{e^{it}\}$ acts on the $(y_2,y_3)$-plane by rotations
through angles $\mp2t$. Since $W_Q$ is $\SU(2)$-equivariant
and $je^{it}=e^{-it}j$, we have
\[
  \widetilde W_Q(e^{it}\cdot x)
  =e^{-it}\cdot\widetilde W_Q(x).
\]
Thus $d\widetilde W_Q$ conjugates each rotation to its
inverse and is therefore an orthogonal reflection on this
plane. In the normal coordinates~\eqref{eq:normal-coframe},
its action is
\begin{equation}\label{eq:normal-refl}
  (y_1,y_2+iy_3)
  \longmapsto
  (y_1,a_\pm(y_2-iy_3)),
  \qquad a_\pm\in S^1.
\end{equation}

\subsection{The lift to \texorpdfstring{$M_k$}{Mk}}\label{subsec:W-lift}
On each $\Sigma_\pm$ the involution $W_Q$ sends $n$ to $-n$.
In a Hopf frame $p$ we have
\[
  (pj)i(pj)^{-1}=-pip^{-1}=-n.
\]
Complex conjugation in both fibre coordinates reverses the circle
action~\eqref{eq:K-action}. We therefore seek a lift of $W_Q$ on
$\mathcal D_k^\pm$ of the form
\begin{equation}\label{eq:W-local}
  W_{\mathrm{in}}^{(k),\pm}[p,x_0,u,v]
    =[pj,x_0,\lambda_\pm\bar u,\lambda'_\pm\bar v],
    \qquad \lambda_\pm,\lambda'_\pm\in S^1.
\end{equation}
By~\eqref{eq:tilde-y-def}, the induced map on the quotient depends
only on the product $\lambda_\pm\lambda'_\pm$. We determine this
product from the reflection~\eqref{eq:normal-refl}. To extend the
lift over $M_k^\circ$, we use the decomposition
$\calO(k)\otimes\calS$ of Proposition~\ref{prop:gluing-map}.
The lift on $\calO(1)$ is given by $W_H$, so it remains
to construct a lift on $\calS$.

\begin{proposition}\label{prop:W-lift}
For every integer $k$, the involution $W_Q$ lifts to a smooth
$\SU(2)$-equivariant diffeomorphism $W$ of $M_k$ satisfying
\[
  W(e^{is}\cdot x)=e^{-is}\cdot W(x),\qquad
  W^2=(-1)^k\in S^1_K,\qquad W^4=\id.
\]
In particular, $W$ has order four for odd $k$ and is an involution
for even $k$. On each disk bundle $\mathcal D_k^\pm$ attached by
$\mathcal I_{\mathrm{glue}}^{(k),\pm}$, the lift is given
by~\eqref{eq:W-local}.
\end{proposition}

\begin{proof}
\emph{Step 1. The reflection on $\mathcal D_k^\pm$.}
We determine the constants $\lambda_\pm,\lambda'_\pm$ in
\eqref{eq:W-local} so that the induced map on the circle
quotient agrees with $W_Q$ in the normal coordinates of
Section~\ref{subsec:normal-coframes}.

For any $\lambda_\pm,\lambda'_\pm\in S^1$,
the map~\eqref{eq:W-local} is well defined,
commutes with left multiplication by $\SU(2)$ and
reverses the fibre circle action~\eqref{eq:K-action}.
Since $j^2=-1$, we have
\[
  \begin{aligned}
    (W_{\mathrm{in}}^{(k),\pm})^2[p,x_0,u,v]
    &=[-p,x_0,u,v]=[p,x_0,(-1)^ku,(-1)^kv].
  \end{aligned}
\]

We compare the induced map on the quotient with $W_Q$.
Since $W_Q$ is an isometry preserving each $\Sigma_\pm$,
\[
  W_Q(\exp_\pm(n,y))
  =\exp_\pm(-n,dW_Q\,y).
\]
Thus it suffices to recover the action of $dW_Q$ on the
normal fibres. By $\SU(2)$-equivariance, we need only
consider the normal fibre over $\Sigma_\pm(i)$.

Recall that $W_Q$ sends $\Sigma_\pm(i)$ to $\Sigma_\pm(-i)$.
In Section~\ref{subsec:W-sym} we composed $W_Q$ with left
multiplication by $g_\pm=e^{i\theta_\pm}j$ to obtain an
isometry $\widetilde W_Q$ fixing $\Sigma_\pm(i)$. 
We therefore compute the action of
$g_\pm\cdot W_{\mathrm{in}}^{(k),\pm}$ on the Hopf
quotient coordinates~\eqref{eq:tilde-y-def}, which are
identified with the normal coordinates $y$ by the gluing map.

Take $p=1$ over $n=i$. Since
$g_\pm j=e^{i(\theta_\pm+\pi)}$, we have
\[
  \begin{aligned}
    g_\pm\cdot W_{\mathrm{in}}^{(k),\pm}[1,x_0,u,v]
    &=[e^{i(\theta_\pm+\pi)},x_0,
          \lambda_\pm\bar u,\lambda'_\pm\bar v]=[1,x_0,u',v'],
  \end{aligned}
\]
where, by the change of frame~\eqref{eq:Mk-equiv},
\[
  u'=e^{ik(\theta_\pm+\pi)}\lambda_\pm\bar u,\qquad
  v'=e^{-i(k+2)(\theta_\pm+\pi)}\lambda'_\pm\bar v.
\]
In particular, $|u'|=|u|$ and $|v'|=|v|$, so $y_1$ is
fixed. Setting $\Lambda_\pm=\lambda_\pm\lambda'_\pm$,
we obtain
\[
  u'v'
  =e^{-2i(\theta_\pm+\pi)}\Lambda_\pm\overline{uv}
  =e^{-2i\theta_\pm}\Lambda_\pm\overline{uv}.
\]

By~\eqref{eq:tilde-y-def}, the complex normal coordinate $z$
is $uv$ at $\Sigma_+$ and $\overline{uv}$ at $\Sigma_-$.
Hence the induced action on $z$ is
\[
  z\longmapsto
  \begin{cases}
    e^{-2i\theta_+}\Lambda_+\bar z
      &\text{at }\Sigma_+,\\
    e^{2i\theta_-}\overline{\Lambda_-}\bar z
      &\text{at }\Sigma_-.
  \end{cases}
\]
Comparing with~\eqref{eq:normal-refl}, we choose
\[
  \Lambda_+=e^{2i\theta_+}a_+,\qquad
  \Lambda_-=e^{2i\theta_-}\bar a_-.
\]
With this choice, $g_\pm\cdot W_{\mathrm{in}}^{(k),\pm}$
induces $d\widetilde W_Q$ on the normal fibre over
$\Sigma_\pm(i)$. Undoing the left multiplication by
$g_\pm$ and using $\SU(2)$-equivariance, we conclude that
$W_{\mathrm{in}}^{(k),\pm}$ covers $W_Q$ on both tubes.

\smallskip
\noindent\emph{Step 2. A lift on $\calS$.}
We first construct an $\SU(2)$-equivariant anti-unitary lift
of $W_Q$ to $\calS$. Such a lift assigns to each $x\in Q^\circ$
an anti-unitary map
\[
  \mathcal W_{0,x}\colon\calS_x\longrightarrow\calS_{W_Q(x)}
\]
depending smoothly on $x$ and satisfying
\[
  \mathcal W_{0,gx}(gv)=g\mathcal W_{0,x}(v)
  \qquad
  (g\in\SU(2),\ v\in\calS_x).
\]
An anti-unitary map from $\calS_x$ to $\calS_{W_Q(x)}$
is the same as a unitary map from $\overline{\calS}_x$
to $(W_Q^*\calS)_x$. Thus it suffices to find an
$\SU(2)$-invariant unit section of the complex line bundle
\[
  E=\operatorname{Hom}_{\C}(\overline{\calS},W_Q^*\calS)
   =(\overline{\calS})^*\otimes W_Q^*\calS.
\]

By Section~\ref{subsec:W-sym}, $W_Q^*$ acts by $-\id$
on $H^2(Q^\circ;\Z)$. Hence
\[
  c_1(E)
  =-c_1(\overline{\calS})+W_Q^*c_1(\calS)
  =c_1(\calS)+W_Q^*c_1(\calS)=0.
\]
It follows that $E$ admits a global unit section, which
need not be $\SU(2)$-invariant. To obtain an invariant
section, we first construct an invariant flat unitary
connection on $E$.

Choose a unitary trivialization of $E$ and let $\nabla^0$
be the associated flat connection. Averaging this connection over $\SU(2)$
with respect to the normalized Haar measure gives an
$\SU(2)$-invariant unitary connection
\[
  \nabla=\int_{\SU(2)}g^*\nabla^0\,dg.
\]
In the chosen trivialization write $g^*\nabla^0=d+iA_g$.
Since each $g^*\nabla^0$ is flat, $dA_g=0$. Thus
\[
  F_\nabla
  =i\,d\int_{\SU(2)}A_g\,dg
  =i\int_{\SU(2)}dA_g\,dg=0.
\]

Recall that $Q^\circ\cong(-1,1)\times\calF$, where
$\calF$ is an $S^2$-bundle over $S^2$. Since both the
base and the fibre are simply connected, so is $Q^\circ$.
Parallel transport with respect to $\nabla$ is therefore
independent of the path. A unit vector in one fibre
of $E$ extends by parallel transport to a global
parallel unit section $s$.

Since $\nabla$ is $\SU(2)$-invariant, $g\cdot s$ is also
a parallel unit section for every $g\in\SU(2)$. The space
of parallel sections of $E$ is one-dimensional over $\C$,
so
\[
  g\cdot s=\chi(g)s
\]
for some character $\chi\colon\SU(2)\to S^1$.
As $\SU(2)$ has no nontrivial characters, $s$ is
$\SU(2)$-invariant. The corresponding maps
\[
  \mathcal W_{0,x}(v)=s_x(\bar v)
\]
define an $\SU(2)$-equivariant anti-unitary lift
$\mathcal W_0$ of $W_Q$ to $\calS$.

We next arrange that the lift on $\calS$ agrees with the local
formula of Step~1 near each section. Take $k=0$ and $(\lambda_\pm,\lambda'_\pm)=(\Lambda_\pm,1)$
in~\eqref{eq:W-local}. On the punctured tubes $0<r\le r_1'$ of
Proposition~\ref{prop:gluing-map} define
\[
  \mathcal W_\pm=\mathcal I_{\calS}^\pm\circ W_{\mathrm{in}}^{(0),\pm}
                         \circ(\mathcal I_{\calS}^\pm)^{-1}.
\]
Since $\mathcal W_\pm$ reverses the fibre circle, it extends
uniquely to an anti-unitary map on each complex line.
Both $\mathcal W_\pm$ and $\mathcal W_0$ cover $W_Q$, so they
differ by a rotation depending only on the base point.
As in the proof of Proposition~\ref{prop:gluing-map}, simple
connectivity of the punctured tube gives an $\SU(2)$-invariant
real angle $\gamma_\pm$ with $\mathcal W_\pm=e^{i\gamma_\pm}\mathcal W_0$. Choose a smooth cutoff $\chi_W$ equal
to one for $r\le r_1$ and zero near $r_1'$. Then
$\mathcal W_1=e^{i\chi_W(r)\gamma_\pm}\mathcal W_0$ agrees with
$\mathcal W_\pm$ for $r\le r_1$ and extends by $\mathcal W_0$
outside the tubes.

We still need the lift on $\calS$ to square to the identity.
Since $W_Q^2=\id$, the square of $\mathcal W_1$ acts by a rotation
on each fibre. By simple connectivity of $Q^\circ$ we can write
$\mathcal W_1^2|_{\calS_x}=e^{i\theta_{\calS}(x)}\id$ with $\theta_{\calS}$ real
and $\SU(2)$-invariant. Choose $\theta_{\calS}=0$ near $\Sigma_+$,
where $\mathcal W_+^2=\id$. By anti-linearity,
\[
 e^{i\theta_{\calS}(W_Qx)}\mathcal W_1
   =\mathcal W_1^3|_{\calS_x}
   =e^{-i\theta_{\calS}(x)}\mathcal W_1
 \qquad\text{on }\calS_x .
\]
Hence $\theta_{\calS}\circ W_Q+\theta_{\calS}$ takes values in $2\pi\Z$ and
vanishes near $\Sigma_+$, so it vanishes everywhere.
On the tube $0<r\le r_1$ about $\Sigma_-$ the function $\theta_{\calS}$
is constant since $\mathcal W_-^2=\id$. As $W_Q$ preserves this tube,
the constant is zero. To cancel the rotation $\mathcal W_1^2$ without changing
either local lift, set
\[
 W_{\calS}(e_x)=e^{i\theta_{\calS}(x)/2}\mathcal W_1(e_x),
 \qquad e_x\in\calS_x.
\]
Anti-linearity gives
\[
 W_{\calS}^2|_{\calS_x}
   =e^{i(\theta_{\calS}(W_Qx)+\theta_{\calS}(x))/2}\id=\id.
\]

\smallskip
\noindent\emph{Step 3. The lift on $M_k$.}
On $S(\calO(k)\otimes\calS)$ put $W=W_H^{\otimes k}\otimes W_{\calS}$,
where $W_H$ extends anti-linearly from $H=S(\calO(1))$ to $\calO(1)$.
For $k=0$ the lift on the trivial factor is complex conjugation.
Since $W_H^2=-1$ and $W_{\calS}^2=\id$, we have $W^2=(-1)^k$.

It remains to check that $W$ extends over the disk bundles.
Along $\Sigma_\pm$ we have
\[
 W_H(p,pe^{i\theta_\pm})=(pj e^{-i\theta_\pm},pj).
\]
We compute $W$ in the disk bundle
coordinates given by $\mathcal I_{\mathrm{glue}}^{(k),\pm}$.
Recall from Proposition~\ref{prop:gluing-map} that the gluing
map is defined by
\[
  \mathcal I_{\mathrm{glue}}^{(k),\pm}\circ m_k
  =T_{\pm,\tilde y}^{\otimes k}\otimes\mathcal I_{\calS}^\pm.
\]
We consider the two factors separately.

For the $\calO(k)$ factor, observe that
\[
  (pj e^{-i\theta_\pm},pj)
  =(pj,pj e^{i\theta_\pm})e^{-i\theta_\pm}.
\]
Thus, in the frames $p$ and $pj$ along $\Sigma_\pm$,
$W_H^{\otimes k}$ acts by
\[
  [p,\xi]\longmapsto[pj,c_\pm\bar\xi],
  \qquad c_\pm=e^{-ik\theta_\pm}.
\]
We claim that the same formula holds throughout the tubular
neighbourhood in the radial gauge. Indeed, by
\eqref{eq:WH-action}, $W_H^*\eta_0=-\eta_0$, so $W_H$
preserves the horizontal distribution of $\eta_0$.
Since $W_Q$ is an isometry preserving $\Sigma_\pm$, it maps
the normal geodesic $t\mapsto\exp_\pm(n,t\tilde y)$ to
$t\mapsto\exp_\pm(-n,t\tilde y')$, where
$\tilde y'=dW_Q\,\tilde y$. It follows that
\[
  W_H\circ T_{\pm,\tilde y}
  =T_{\pm,\tilde y'}\circ W_H.
\]
Taking the $k$-th tensor power, we obtain
\[
  W_H^{\otimes k}\bigl(T_{\pm,\tilde y}^{\otimes k}[p,\xi]\bigr)
  =T_{\pm,\tilde y'}^{\otimes k}[pj,c_\pm\bar\xi].
\]

For the $\calS$ factor, the construction in Step~2 with
$(\lambda_\pm,\lambda'_\pm)=(\Lambda_\pm,1)$ gives
\[
  W_{\calS}\bigl(\mathcal I_{\calS}^\pm[p,u,v]\bigr)
  =\mathcal I_{\calS}^\pm[pj,\Lambda_\pm\bar u,\bar v]
\]
throughout the overlap $0<|\tilde y|<r_1$.

Combining the two formulas and recalling that
\[
  m_k([p,\xi]\otimes[p,u,v])=[p,\xi u,\bar\xi v],
\]
we obtain, with
$\mathcal I=\mathcal I_{\mathrm{glue}}^{(k),\pm}$,
\[
  \begin{aligned}
    &(\mathcal I^{-1}\circ W\circ\mathcal I)
       [p,\xi u,\bar\xi v]=m_k\bigl([pj,c_\pm\bar\xi]
       \otimes[pj,\Lambda_\pm\bar u,\bar v]\bigr)=[pj,c_\pm\Lambda_\pm\overline{\xi u},
                  \bar c_\pm\overline{\bar\xi v}].
  \end{aligned}
\]
This is~\eqref{eq:W-local} with
$\lambda_\pm=c_\pm\Lambda_\pm$ and $\lambda'_\pm=\bar c_\pm$.
In particular, $\lambda_\pm\lambda'_\pm=\Lambda_\pm$ and
\[
 W\circ\mathcal I_{\mathrm{glue}}^{(k),\pm}
   =\mathcal I_{\mathrm{glue}}^{(k),\pm}\circ W_{\mathrm{in}}^{(k),\pm}.
\]
The formula on each disk bundle is smooth across $u=v=0$, as required.
\end{proof}

For every $k$, equations~\eqref{eq:W-local} and~\eqref{eq:eta-in-def}
give, in the frames $p$ and $pj$,
\[
  \alpha_i\longmapsto-\alpha_i,\qquad
  \eta_{\mathrm{GH}}\longmapsto-\eta_{\mathrm{GH}},\qquad
  \eta_{\mathrm{in}}\longmapsto-\eta_{\mathrm{in}}.
\]
For $k>0$ we compute the action on the interior forms.
Along $\Sigma_\pm$, equations~\eqref{eq:normal-coframe} and~\eqref{eq:WH-action} give
\[
  \iota_Z\Omega_H=-\bfe\wedge(dy_2+i\,dy_3),\qquad
  W_H^*(\iota_Z\Omega_H)=\overline{\iota_Z\Omega_H}.
\]
By $\SU(2)$-invariance we may work over $n=i$ and compose the lift
with left multiplication by $e^{i\theta_\pm}j$ as in Step~1.
Since the lift preserves the horizontal distribution, the reflection
in Step~1 gives
\[
  \bfe\longmapsto\bar a_\pm\bar{\bfe},\qquad
  D_{\mathrm{base}}(y_2+iy_3)\longmapsto
  a_\pm D_{\mathrm{base}}(y_2-iy_3).
\]
Since $y_1$ is fixed, equations~\eqref{eq:Theta-in-explicit}
and~\eqref{eq:inner-forms} give
\begin{equation}\label{eq:W-sym-forms}
  (W_{\mathrm{in}}^{(k),\pm})^*\omega_{\mathrm{in}}=-\omega_{\mathrm{in}},
  \qquad
  (W_{\mathrm{in}}^{(k),\pm})^*\Omega_{\mathrm{in}}=-\overline{\Omega}_{\mathrm{in}}.
\end{equation}

\section{Approximate structures and variations of \texorpdfstring{$\Sigma_\pm$}{Sigma+ and Sigma-}}\label{subsec:approx}

For sufficiently large $k$ we construct a smooth positive
$\SU(3)$-structure $\tau_0=(\omega_0,\rho_0,\widehat\rho_0,\sigma_0)$
on $M_k$, together with the two variations $h_\pm$ corresponding to
infinitesimal displacements of $\Sigma_\pm$.

\subsection{The connection and the exterior structure}\label{subsec:exterior}
Let $r_1$ be as in Proposition~\ref{prop:gluing-map}. Fix $0<r_0<r_1/6$
so that the tubular neighbourhoods $\{r\le 2r_0\}$ of $\Sigma_+$ and
$\Sigma_-$ are disjoint. By Propositions~\ref{prop:gluing-map}
and~\ref{prop:W-lift}, the gluing maps $\mathcal I_{\mathrm{glue}}^{(k),\pm}$
identify $y$ with $\tilde y$ and intertwine $W_{\mathrm{in}}^{(k),\pm}$
with $W$.
In the disk bundle coordinates of Proposition~\ref{prop:gluing-map},
the projection $\pi_k\colon M_k^\circ\to Q^\circ$ extends smoothly
over the zero sections by
\[
  \pi_k[p,x_0,u,v]=\exp_\pm(n,\tilde y)\quad(|\tilde y|<r_1),\qquad
  \pi_k[p,\mp1,0,0]=\Sigma_\pm(n),
\]
where $n=pip^{-1}$ and $\tilde y$ is given by~\eqref{eq:tilde-y-def}.
Let $U_\pm=\{r\le r_0\}$ be the closed tube about $\Sigma_\pm$ and set
$\widehat U_\pm=\pi_k^{-1}(U_\pm)$.

On $M_k^\circ=S(\calO(k)\otimes\calS)$ put
$\eta_\varepsilon=\varepsilon(k\eta_0+\eta_{\calS})$, where
$\varepsilon=1/k$ and $\eta_{\calS}$ is a unitary connection on
$\calS$ to be chosen independently of $k$.
Near $\Sigma_\pm$ we want the pullback of $\eta_\varepsilon$
under the gluing map to agree with $\varepsilon\eta_{\mathrm{in}}$
up to the difference $\eta_0-\eta_{\mathrm{base}}$ in the radial gauge.
By~\eqref{eq:mk-eta-pullback} it suffices to match the connections
on the $\calS$ factor.

For $0<r\le 2r_0$ the isomorphism $\mathcal I_{\calS}^\pm$ of
Proposition~\ref{prop:gluing-map} intertwines the two lifts of $W_Q$
by Step~2 of Proposition~\ref{prop:W-lift},
\begin{equation}\label{eq:I_S_pm}
  W_{\calS}\circ\mathcal I_{\calS}^\pm
    =\mathcal I_{\calS}^\pm\circ W_{\mathrm{in}}^{(0),\pm}.
\end{equation}
Define the connection $\eta_{\calS}^{\mathrm{cap}}$ on $\calS$
over the punctured tubes by
\begin{equation}\label{eq:eta_S_cap}
  (\mathcal I_{\calS}^\pm)^*\eta_{\calS}^{\mathrm{cap}}
       =\eta_{\mathrm{in}}^{(0)}=\eta_{\calS,\mathrm{in}}.
\end{equation}
Since $W_{\mathrm{in}}^{(0),\pm}$ reverses $\eta_{\mathrm{in}}^{(0)}$,
equation~\eqref{eq:I_S_pm} gives
$W_{\calS}^*\eta_{\calS}^{\mathrm{cap}}=-\eta_{\calS}^{\mathrm{cap}}$.

Let $\eta^{\mathrm{ext}}$ be the connection on $\calS$ chosen in the
proof of Proposition~\ref{prop:gluing-map}. Choose a smooth radial cutoff
$\tilde\chi$ equal to $1$ for $r\le r_0$ and $0$ for $r\ge 2r_0$.
To make the connection on $Q^\circ$ anti-invariant under
$W_{\calS}$, set
\begin{equation}\label{eq:eta_S}
  \eta'=\eta^{\mathrm{ext}}
       +\tilde\chi(\eta_{\calS}^{\mathrm{cap}}-\eta^{\mathrm{ext}}),
  \qquad
  \eta_{\calS}=\tfrac12(\eta'-W_{\calS}^*\eta'),
\end{equation}
where $\eta'=\eta^{\mathrm{ext}}$ outside the two tubes.
Since $W_{\calS}$ reverses the circle action, $-W_{\calS}^*\eta'$
is again a unitary connection. As $W_{\calS}^2=\id$ and
$r\circ W_Q=r$ on the tubes,
\[
  W_{\calS}^*\eta_{\calS}=-\eta_{\calS},\qquad
  \eta_{\calS}=\eta_{\calS}^{\mathrm{cap}}\quad(0<r\le r_0).
\]

On $M_k^\circ$, Proposition~\ref{prop:W-lift} gives
$W=W_H^{\otimes k}\otimes W_{\calS}$.
Identifying basic forms with forms on $Q^\circ$, we have
\begin{equation}\label{eq:eta-eps}
  \eta_\varepsilon(K)=\varepsilon,\qquad
  d\eta_\varepsilon=d\eta_0+\varepsilon\Xi,\qquad
  \Xi=d\eta_{\calS},\qquad W^*\eta_\varepsilon=-\eta_\varepsilon.
\end{equation}
In the local coordinates $(n,y)$ near $\Sigma_\pm$,
equations~\eqref{eq:tilde-y-def}, \eqref{eq:eta-in-def}
and~\eqref{eq:eta_S_cap} give, for $0<r\le r_0$,
\[
  \frac{2|v|^2}{|u|^2+|v|^2}=1\pm\frac{y_1}{r},\qquad
  \Xi=\frac12\left(\frac y r\right)^*\mu_{S^2}
       +d\left(\left(1\pm\frac{y_1}{r}\right)\alpha_i\right).
\]
Since $|\partial_y^a(y/r)|\le C_a r^{-a}$ and $\alpha_i$ is smooth
on the base, we obtain
\begin{equation}\label{eq:Xi-bound}
  |\nabla^a\Xi|_{g_Q}\le C_a r^{-2-a},\qquad 0<r\le r_0,\quad a\ge0,
\end{equation}
where $\nabla$ is the Levi-Civita connection of $g_Q$.
Away from $U_+\cup U_-$, the curvature $\Xi$ is smooth and independent
of $k$.

On $0<r\le r_0$ use the radial gauge of Section~\ref{subsec:glue-map}
for $\calO(1)$. In this frame,
equations~\eqref{eq:mk-eta-pullback} and~\eqref{eq:eta_S_cap} give
\begin{equation}\label{eq:eta-diff}
  \begin{aligned}
    &\bigl(\mathcal I_{\mathrm{glue}}^{(k),\pm}\bigr)^*\eta_\varepsilon
       -\varepsilon\eta_{\mathrm{in}}\\
    &\qquad=(\eta_0+\varepsilon\eta_{\calS,\mathrm{in}})
       -(\eta_{\mathrm{base}}+\varepsilon\eta_{\calS,\mathrm{in}})
       =\eta_0-\eta_{\mathrm{base}}=O(r).
  \end{aligned}
\end{equation}

For an $S^1_Z$-invariant form $\gamma$ on $H$, write
\[
  \gamma=\gamma_{\mathrm{hor}}+\eta_0\wedge\iota_Z\gamma.
\]
Both $\gamma_{\mathrm{hor}}$ and $\iota_Z\gamma$ descend to $Q$.
Denote the descended forms by the same symbols. On $M_k^\circ$ put
\[
  \tilde\gamma=\pi_k^*\gamma_{\mathrm{hor}}
     +\eta_\varepsilon\wedge\pi_k^*(\iota_Z\gamma).
\]
Differentiating, we obtain
\begin{equation}\label{eq:intertwine}
  d\tilde\gamma-\widetilde{d\gamma}
    =(d\eta_\varepsilon-d\eta_0)\wedge\iota_Z\gamma
    =\varepsilon\Xi\wedge\iota_Z\gamma.
\end{equation}
Replacing $\eta_0$ by $\eta_\varepsilon$ while keeping the basic covectors
fixed sends $\tau_H$ to the positive $\SU(3)$-structure
\[
  \tilde\tau_H=(\tilde\omega_H,\tilde\rho_H,\tilde{\widehat\rho}_H,\tilde\sigma_H),
  \qquad \tilde g_H=\pi_k^*g_Q+v_0^{-1}\eta_\varepsilon^2.
\]
Write $\tilde\Omega_H=\tilde\rho_H+i\tilde{\widehat\rho}_H$
and let $\tilde J_H$ be the almost complex structure of $\tilde\tau_H$.
By~\eqref{eq:WH-action} and~\eqref{eq:eta-eps},
\[
  W^*\tilde\omega_H=-\tilde\omega_H,\qquad
  W^*\tilde\Omega_H=-\overline{\tilde\Omega_H}.
\]
Since $D\tau_H=0$, equations~\eqref{eq:Xi-bound}
and~\eqref{eq:intertwine} give
\[
  D\tilde\tau_H=\varepsilon\Xi\wedge\iota_Z\tau_H,\qquad
  |D\tilde\tau_H|_{\tilde g_H}\le
  \begin{cases}
    C\varepsilon/r^2 &\text{on }0<r\le r_0,\\
    C\varepsilon &\text{outside }\widehat U_+\cup\widehat U_-.
  \end{cases}
\]

\subsection{The gluing regions, cutoff and weight}\label{subsec:weight}
\begin{figure}[!htbp]
\centering
\begingroup
\definecolor{glueInk}{HTML}{1D3445}
\definecolor{glueBlue}{HTML}{16599D}
\definecolor{glueRed}{HTML}{AF284E}
\definecolor{glueTeal}{HTML}{007969}
\definecolor{glueOchre}{HTML}{9A4900}
\begin{tikzpicture}[
  x=1cm,y=1cm,>=Stealth,font=\scriptsize,text=glueInk,line join=round,line cap=round,
  panel/.style={anchor=west,inner sep=0pt,font=\footnotesize},
  brace line/.style={draw=glueInk!72,line width=.55pt},
  axis/.style={draw=glueInk,line width=.65pt},
  guide/.style={draw=glueInk!40,densely dotted,line width=.38pt},
  tag/.style={inner sep=1.5pt,align=center}]
  \path[use as bounding box] (0,0) rectangle (15.05,9.47);
  \def\nut{.94} \def\epspos{2.8} \def\matchpos{8.55}
  \def\outerpos{9.70} \def\tubepos{12.00} \def\unitpos{14.30}
  \foreach \bottom/\top/\guidetop in {5.70/8.12/7.44,1.36/3.94/3.94} {
    \fill[glueBlue!13] (\nut,\bottom) rectangle (\matchpos,\top);
    \fill[orange!25] (\matchpos,\bottom) rectangle (\outerpos,\top);
    \fill[glueTeal!15] (\outerpos,\bottom) rectangle (\unitpos,\top);
    \foreach \x in {\epspos,\matchpos,\outerpos,\tubepos,\unitpos}
      \draw[guide] (\x,\bottom) -- (\x,\guidetop);
  }
  \node[panel] at (.12,9.22)
    {\textbf{(a)}\enspace Circle length along a normal ray from $\Sigma_\pm(n)$};
  \draw[brace line] (\nut,8.25) -- ++(0,.105) -- (9.66,8.355) -- ++(0,-.105);
  \draw[brace line] (9.74,8.25) -- ++(0,.105) -- (\unitpos,8.355) -- ++(0,-.105);
  \node at (5.30,8.66) {$w^a|\nabla^aD\tau_0|\le C_a$};
  \node at (12.00,8.66) {$w^a|\nabla^aD\tau_0|\le C_a\,\varepsilon/w^2$};

  \node[tag,text=glueBlue] at (4.67,7.77) {interior \enspace $\tau_{\mathrm{in}}$};
  \node[tag,text=glueOchre] at (9.12,7.78) {transition annulus\\[-1pt]$\chi(r/r_\varepsilon)$};
  \node[tag,text=glueTeal] at (12.26,7.77) {exterior \enspace $\tilde\tau_H$};

  \def\upperprofile{(\nut,6.87) .. controls (.94,7.13) and (1.47,7.215) ..
    (2.8,7.265) .. controls (4.20,7.315) and (6.38,7.305) ..
    (8.55,7.307) .. controls (8.94,7.307) and (9.34,7.310) .. (9.7,7.310)
    -- (14.30,7.310)}
  \def\lowerprofile{(14.30,6.430) -- (9.7,6.430)
    .. controls (9.34,6.430) and (8.94,6.433) .. (8.55,6.433)
    .. controls (6.38,6.435) and (4.20,6.425) .. (2.8,6.475)
    .. controls (1.47,6.525) and (.94,6.61) .. (\nut,6.87)}
  \begin{scope}
    \clip \upperprofile -- \lowerprofile -- cycle;
    \fill[glueBlue!31] (\nut,6.38) rectangle (\matchpos,7.39);
    \fill[orange!43] (\matchpos,6.38) rectangle (\outerpos,7.39);
    \fill[glueTeal!32] (\outerpos,6.38) rectangle (\unitpos,7.39);
  \end{scope}
  \draw[glueInk,line width=.85pt] \upperprofile;
  \draw[glueInk,line width=.85pt] \lowerprofile;
  \foreach \x/\h/\thick in {\epspos/.395/.10,\matchpos/.437/.105,\outerpos/.44/.105,\tubepos/.44/.105,\unitpos/.44/.105} {
    \draw[draw=glueInk!75,line width=.48pt] (\x,6.87)
      ellipse [x radius=\thick cm,y radius=\h cm];
  }
  \fill[glueBlue] (\nut,6.87) circle (2.2pt);
  \draw[glueBlue!80,line width=.5pt] (\nut,6.76) -- (1.14,6.34);
  \node[anchor=west,text=glueBlue,inner sep=0pt] at (1.15,6.26) {nut};
  \node[tag] at (5.33,6.05) {$2\pi\varepsilon\,V(r/\varepsilon)^{-1/2}$};
  \node[tag,text=glueTeal] at (12.05,6.05) {$4\pi\varepsilon/3$};

  \foreach \y in {5.70,1.36} {
    \draw[axis,->] (\nut,\y) -- (14.70,\y) node[right,inner sep=1pt] {$r$};
    \foreach \x/\mark in {\nut/0,\epspos/\varepsilon,\matchpos/r_\varepsilon,
       \outerpos/2r_\varepsilon,\tubepos/r_0} {
      \draw[axis] (\x,\y) -- ++(0,-.095) node[below,inner sep=1.5pt] {$\mark$};
    }
  }
  \draw[brace line] (\epspos,5.25) -- ++(0,-.095) -- (\tubepos,5.155) -- ++(0,.095);
  \node[tag] at (7.40,4.94) {neck $\mathcal{N}_\varepsilon=\{\varepsilon\le r\le r_0\}$};

  \node[panel] at (.12,4.40)
    {\textbf{(b)}\enspace The terms $r$ and $\varepsilon/r$ in~\eqref{eq:mismatch} on logarithmic scales};
  \draw[axis,->] (\nut,1.36) -- (\nut,4.02);
  \node[rotate=90,inner sep=0pt] at (.55,2.64) {deviation from $\tau_{\mathrm{ref}}$};
  \draw[glueBlue,line width=1.12pt] (\epspos,3.435) -- (\tubepos,1.825);
  \draw[glueRed,dash pattern=on 4pt off 1.5pt,line width=1.18pt] (\epspos,1.4225) -- (\tubepos,3.0325);
  \node[tag,text=glueBlue,anchor=west] at (2.83,3.68)
    {$O(\varepsilon/r)$\enspace from $V-v_0$};
  \node[tag,text=glueRed,anchor=west] at (12.04,3.04) {$O(r)$};
  \node[tag,text=glueRed,anchor=west] at (11.94,2.71) {$\tilde\tau_H-\tau_{\mathrm{ref}}$};
  \draw[glueOchre,line width=.58pt] (\matchpos,2.46) -- (\matchpos,3.14);
  \node[draw=glueOchre!70,fill=white,rounded corners=1.5pt,line width=.5pt,
        inner xsep=4pt,inner ysep=2.5pt,align=center] at (\matchpos,3.48)
    {$r_\varepsilon=\sqrt{\varepsilon}$\\[-1pt]difference $O(\sqrt{\varepsilon})$};
  \fill[glueOchre] (\matchpos,2.429) circle (2.65pt);
  \draw[white,line width=.45pt] (\matchpos,2.429) circle (2.65pt);

  \foreach \start/\stop in {.94/2.76,2.84/11.96,12.04/14.30}
    \draw[brace line] (\start,.93) -- ++(0,-.095) -- (\stop,.835) -- ++(0,.095);
  \node[tag] at (1.87,.45) {blow-up\\[-1pt]$\C\times\TN$};
  \node[tag] at (7.40,.45) {flat product\\[-1pt]$\C\times\R^3\times S^1$};
  \node[tag] at (13.17,.45) {exterior\\[-1pt]$H=S^3\times S^3$};
\end{tikzpicture}
\endgroup
\caption{Each ellipse represents an $S^1_K$-orbit.
The orbit collapses to a point at the nut. Its length in the rescaled Taub--NUT metric
approaches the exterior length $4\pi\varepsilon/3$. The terms $r$ and $\varepsilon/r$
in~\eqref{eq:mismatch} are equal at $r=r_\varepsilon$. On dyadic annuli
$\{t\le r\le 2t\}\subset\mathcal N_\varepsilon$ with
$t\to0$ and $\varepsilon/t\to0$, the coefficients of $\tau_0$ in the rescaled coframe of
Section~\ref{sec:inverse} converge to those of the flat structure
$\tau_{\mathrm f}$ on $\C\times\R^3\times S^1$.
On $\{r\ge r_0\}$, invariant forms are identified with forms on
$H=S^3\times S^3$ by replacing $\eta_\varepsilon$ with $\eta_0$.}
\label{fig:gluing}
\end{figure}
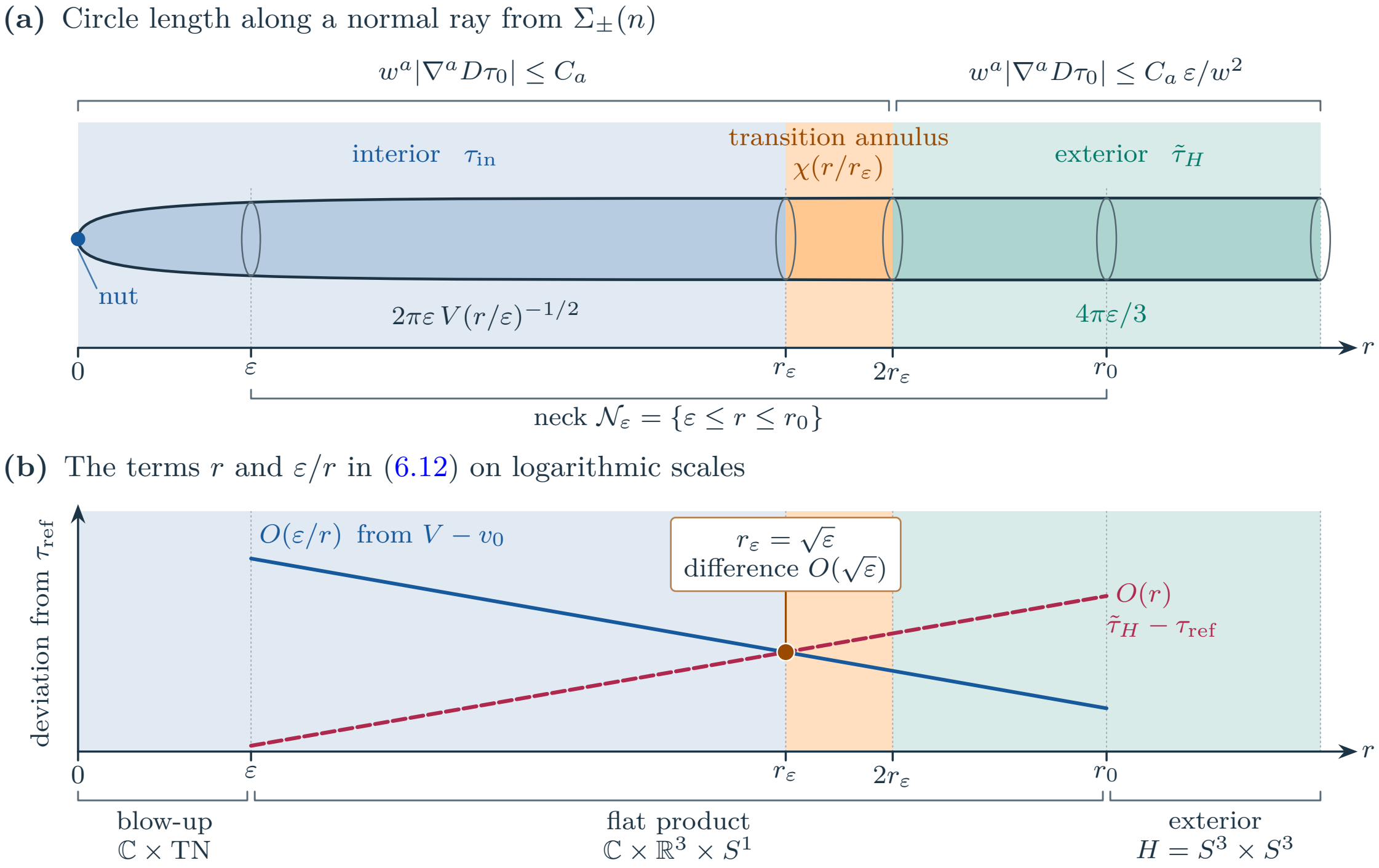

On $\widehat U_+\cup\widehat U_-$ we use the radial coordinate
and scales
\begin{equation}\label{eq:gluing-scales}
  r=|y|=|\tilde y|=\tfrac12(|u|^2+|v|^2),\qquad
  \varepsilon=1/k,\qquad r_\varepsilon=\sqrt\varepsilon.
\end{equation}
For $0<t\le r_0$, $\{r\ge t\}$ denotes the complement of the two open
tubes $\{r<t\}$ in $Q$ or its inverse image in $M_k$ or $H$.
We use the same convention for $\{r>t\}$. Assume $2r_\varepsilon<r_0$.
As in Figure~\ref{fig:gluing}, the \emph{interior} consists of the two
disk bundles $\{r\le r_\varepsilon\}$ and the \emph{exterior} is
$\{r\ge2r_\varepsilon\}$. The \emph{transition annulus}
$\{r_\varepsilon\le r\le2r_\varepsilon\}$ lies in the \emph{neck}
$\mathcal N_\varepsilon=\{\varepsilon\le r\le r_0\}$.

Fix a smooth cutoff $\chi\colon[0,\infty)\to[0,1]$ with
\begin{equation}\label{eq:chi-def}
  \chi(t)=1\quad\text{for }t\le1,\qquad
  \chi(t)=0\quad\text{for }t\ge2.
\end{equation}
Define a smooth $G_k$- and $W$-invariant function on $M_k$ by
\begin{equation}\label{eq:chi-eps-def}
  \chi_\varepsilon(x)=
  \begin{cases}
    \chi\bigl(r(x)/r_\varepsilon\bigr)&\text{if }x\in\widehat U_+\cup\widehat U_-,\\
    0&\text{otherwise}.
  \end{cases}
\end{equation}
Thus $\supp(d\chi_\varepsilon)\subset\{r_\varepsilon\le r\le2r_\varepsilon\}$.

A four-tuple $U=(\phi,\psi,\xi,\upsilon)$ of forms of degrees
$(2,3,3,4)$ is \emph{symmetric} if it is $G_k$-invariant and
\[
  W^*U=(-\phi,-\psi,\xi,\upsilon).
\]
Fix a smooth $G_k$- and $W$-invariant weight $w>0$ on $M_k$ with
\[
  w\asymp
  \begin{cases}
    r+\varepsilon &\text{on }\widehat U_+\cup\widehat U_-,\\
    1 &\text{elsewhere},
  \end{cases}
  \qquad w^a|\nabla^a w|\le C_a w\quad(a\ge0).
\]
For example, take $w=(r^2+\varepsilon^2)^{1/2}$ on $\{r\le r_0/2\}$
and interpolate smoothly to $1$ on $\{r\ge r_0\}$.
Here we use $g_{\mathrm{in}}$ on $\widehat U_+\cup\widehat U_-$
and $\tilde g_H$ elsewhere. The bounds also hold for $g_0$ by
Lemma~\ref{lem:approx}.

We refer to $w^a|\nabla^a(\cdot)|$ as the \emph{$w$-scaled derivatives}.
On the transition annulus, \eqref{eq:chi-eps-def} gives
\[
  w\asymp r\asymp\varepsilon/r\asymp r_\varepsilon,\qquad
  w^a|\nabla^a\chi_\varepsilon|\le C_a\qquad(a\ge0),
\]
where $C_a$ is independent of $k$.

\subsection{Comparison on the neck}
We compare $\tau_{\mathrm{in}}$ with the pullback of $\tilde\tau_H$
by $\mathcal I_{\mathrm{glue}}^{(k),\pm}$ and write $y=\tilde y$.
Along $\pi_Q^{-1}(\Sigma_\pm)$, the coframe~\eqref{eq:normal-coframe}
gives
\begin{equation}\label{eq:tauH-Sigma}
  \begin{aligned}
    \omega_H
      &=\tfrac i2\bfe\wedge\bar{\bfe}
        +\eta_0\wedge dy_1+v_0\,dy_2\wedge dy_3,\\
    \Omega_H
      &=\bfe\wedge(\eta_0+iv_0\,dy_1)\wedge(dy_2+i\,dy_3).
  \end{aligned}
\end{equation}
In a local trivialization of $N\Sigma_\pm$, define $\tau_{\mathrm{ref}}$
on $0<r\le r_0$ by the right-hand sides of~\eqref{eq:tauH-Sigma},
with $\bfe$ pulled back by $\pi_{\Sigma_\pm}$ and $\eta_0$ replaced
by $\eta_\varepsilon$. Its orthonormal coframe is
\[
  \bigl(\bfe_1,\bfe_2,v_0^{-1/2}\eta_\varepsilon,
       v_0^{1/2}dy_1,v_0^{1/2}dy_2,v_0^{1/2}dy_3\bigr).
\]

\begin{lemma}\label{lem:mismatch}
On $\mathcal N_\varepsilon$, for every integer $a\ge0$,
\begin{equation}\label{eq:mismatch}
  w^a|\nabla^a(\tau_{\mathrm{in}}-\tilde\tau_H)|
  \le C_a\left(r+\frac{\varepsilon}{r}\right),
  \qquad \varepsilon\le r\le r_0.
\end{equation}
The norms and covariant derivatives may be taken in either $\tilde g_H$
or $g_{\mathrm{in}}$, with $C_a$ independent of $k$.
In particular, the right-hand side is $O(\sqrt\varepsilon)$ on
the transition annulus.
\end{lemma}

\begin{proof}
Fix $\varepsilon\le t\le r_0/2$ and consider the annulus
$\{t\le r\le2t\}$. We use the disk bundle coordinates
$[p,u,v]$ introduced in Section~\ref{subsec:glue-map}.
The gluing map identifies the Hopf quotient
coordinates $\tilde y$ of~\eqref{eq:tilde-y-def} with
the normal coordinates $y$ about $\Sigma_\pm$.

Identify $\Sigma_\pm$ with $S^2$ and take normal coordinates
at $n_0\in S^2$. We choose a local Hopf frame $p$ by
parallel transport for $\alpha_i$ along radial geodesics
in $S^2$ starting at $n_0$. In particular, the local
connection form $\alpha_i$ vanishes at $n_0$.

To express the fibre coordinates $(u,\bar v)$ in terms
of $y$ and a circle coordinate, choose a local section
$s$ of the Hopf fibration $S^3\to S^2$ over the directions
$y/|y|$. Since $|u|^2+|v|^2=2|y|$, we can write
\[
  (u,\bar v)
  =\sqrt{2|y|}\,e^{i\theta}s(y/|y|),
  \qquad \theta\in\R/2\pi\Z.
\]
We also denote by $s$ the radial extension
$y\mapsto\sqrt{2|y|}\,s(y/|y|)$. Thus $(n,y,\theta)$
give local coordinates on the circle bundle.

To estimate derivatives at scale $t$, we rescale
the metrics by $t^{-2}$. Since the circle fibres have
rescaled length comparable to $\varepsilon/t$, which
may tend to zero, we lift $\theta$ to $\R$ and introduce
the rescaled coordinates
\[
  n=\exp_{n_0}(tx),\qquad y=tz,\qquad
  \vartheta=\varepsilon\theta/t.
\]
We take $C^a$ norms in $(x,z,\vartheta)$ on fixed coordinate balls,
using finitely many such sections $s$ over $1\le |z|\le2$. In the frame $p$,
\[
  \alpha_i=\sum_b t\,a_b(tx)\,dx^b,\qquad a_b(0)=0,\qquad
  \|\alpha_i\|_{C^a}\le C_a t^2 .
\]

Since $\eta_{\mathrm{GH}}=d\theta+s^*\eta_{\mathrm{GH}}$,
equations~\eqref{eq:tilde-y-def} and~\eqref{eq:eta-in-def} give
\[
  \begin{aligned}
    \frac{\varepsilon}{t}\eta_{\mathrm{in}}
      &=d\vartheta+\frac{\varepsilon}{t}s^*\eta_{\mathrm{GH}}
        +\frac1t\left(1+\varepsilon\left(1\pm\frac{z_1}{|z|}\right)\right)\alpha_i,\\
    \frac1t D_{\mathrm{base}}(y_2+iy_3)
      &=d(z_2+iz_3)\mp2i(z_2+iz_3)\alpha_i,\qquad
    V=v_0+\frac{\varepsilon}{2t|z|}.
  \end{aligned}
\]
The one-form $\eta_0-\eta_{\mathrm{base}}$ is smooth and vanishes
at $y=0$. Thus~\eqref{eq:eta-diff} gives
\[
  \left\|t^{-1}(\eta_\varepsilon-\varepsilon\eta_{\mathrm{in}})\right\|_{C^a}
  \le C_a t.
\]
Both $t^{-1}\eta_\varepsilon$ and
$(\varepsilon/t)\eta_{\mathrm{in}}$ have coefficient $1$ in front of
$d\vartheta$. Since $\varepsilon/t\le1$ and $v_0\le V\le v_0+1/2$,
the rescaled coframes and their dual frames have uniformly bounded
derivatives, as do $t^{-2}\tilde g_H$,
$t^{-2}g_{\mathrm{in}}$ and their inverses.

In the coframe of $\tau_{\mathrm{ref}}$, the coefficients of
$\tilde\tau_H$ are smooth functions of $(n,y)$ independent of $k$.
For each such coefficient $f(n,y)$ the value $f(n,0)$ is the
corresponding coefficient of $\tau_{\mathrm{ref}}$. Thus
\[
  f(n,tz)-f(n,0)=t\int_0^1 \partial_y f(n,\lambda tz)\cdot z\,d\lambda,
  \qquad
  \|f(n,tz)-f(n,0)\|_{C^a}\le C_a t.
\]
For $\tau_{\mathrm{in}}$ we use~\eqref{eq:Theta-in-explicit}
and~\eqref{eq:inner-forms}. Comparing the components
$\tilde\gamma_H,\gamma_{\mathrm{in}},\gamma_{\mathrm{ref}}$
of degree $p$ in the three tuples gives
\[
  \begin{aligned}
    \|t^{-p}(\tilde\gamma_H-\gamma_{\mathrm{ref}})\|_{C^a}
      &\le C_a t,\\
    \|t^{-p}(\gamma_{\mathrm{in}}-\gamma_{\mathrm{ref}})\|_{C^a}
      &\le C_a\bigl(t+\|V-v_0\|_{C^a}\bigr)
       \le C_a\left(t+\frac{\varepsilon}{t}\right).
  \end{aligned}
\]
By the bounds on the two rescaled metrics, these estimates also hold for
covariant derivatives. Since $w\asymp t$ on the annulus, we obtain
\eqref{eq:mismatch}.
\end{proof}

\subsection{Interpolation and the torsion estimate}\label{subsec:interpolation}

With $\chi_\varepsilon$ as in~\eqref{eq:chi-eps-def}, set
\begin{equation}\label{eq:raw-glue}
  \begin{aligned}
    \omega_{\mathrm{raw}}
      &=\chi_\varepsilon\omega_{\mathrm{in}}
          +(1-\chi_\varepsilon)\tilde\omega_H,\\
    \rho_{\mathrm{raw}}
      &=\chi_\varepsilon\rho_{\mathrm{in}}
          +(1-\chi_\varepsilon)\tilde\rho_H .
  \end{aligned}
\end{equation}
Each summand is extended by zero where its cutoff vanishes.
Both forms are smooth, $G_k$-invariant and odd under $W^*$.
On $r_\varepsilon\le r\le2r_\varepsilon$, the bounds for
$\chi_\varepsilon$ and Lemma~\ref{lem:mismatch} give
\begin{equation}\label{eq:raw-close}
  w^a|\nabla^a(\omega_{\mathrm{raw}}-\tilde\omega_H)|
  +w^a|\nabla^a(\rho_{\mathrm{raw}}-\tilde\rho_H)|
  \le C_a\sqrt\varepsilon .
\end{equation}

For large $k$, $\rho_0:=\rho_{\mathrm{raw}}$ lies in the open orbit
of $\tilde\rho_H$ on the transition annulus by~\eqref{eq:raw-close}.
Elsewhere $\rho_0$ equals $\rho_{\mathrm{in}}$ or $\tilde\rho_H$.
The orientations induced by $\tau_{\mathrm{in}}$ and $\tilde\tau_H$
agree on the annulus by~\eqref{eq:mismatch}, hence on each connected
overlap.

Let $\widehat\rho_0$ and $J_0$ be the Hitchin dual and almost complex
structure determined by $\rho_0$. Write $\Omega_0=\rho_0+i\widehat\rho_0$
and put
\begin{equation}\label{eq:omega-11}
  \omega_{\mathrm{raw}}^{(1,1)}
    =\tfrac12(\omega_{\mathrm{raw}}+J_0^*\omega_{\mathrm{raw}}).
\end{equation}
By smooth dependence on $\rho_0$ and~\eqref{eq:raw-close}, on the
transition annulus
\[
  |J_0-\tilde J_H|_{\tilde g_H}
  +|\omega_{\mathrm{raw}}^{(1,1)}(\cdot,J_0\cdot)-\tilde g_H|_{\tilde g_H}
  \le C\sqrt\varepsilon .
\]
Thus $\omega_{\mathrm{raw}}^{(1,1)}(\cdot,J_0\cdot)$ is positive
definite. To impose the volume identity in~\eqref{eq:alg}, set
\begin{equation}\label{eq:tau0-def}
  c_{\mathrm{vol}}=\left(\frac{3\rho_0\wedge\widehat\rho_0}
  {2(\omega_{\mathrm{raw}}^{(1,1)})^3}\right)^{1/3},\quad
  \omega_0=c_{\mathrm{vol}}\omega_{\mathrm{raw}}^{(1,1)},
  \quad\sigma_0=\tfrac12\omega_0^2.
\end{equation}

Equations~\eqref{eq:omega-11} and~\eqref{eq:tau0-def} give
\[
  \omega_0\wedge\Omega_0=0,\qquad
  2\omega_0^3=3\rho_0\wedge\widehat\rho_0.
\]
Thus $\tau_0=(\omega_0,\rho_0,\widehat\rho_0,\sigma_0)$ is a smooth
positive $\SU(3)$-structure. Denote its metric by $g_0$.
Where $\chi_\varepsilon=0$ or $1$, the pair
$(\omega_{\mathrm{raw}},\rho_{\mathrm{raw}})$ already satisfies
\eqref{eq:alg}. Thus
\[
  \omega_{\mathrm{raw}}^{(1,1)}=\omega_{\mathrm{raw}},\qquad
  c_{\mathrm{vol}}=1,\qquad
  \tau_0=
  \begin{cases}
    \tau_{\mathrm{in}} & \chi_\varepsilon=1,\\
    \tilde\tau_H & \chi_\varepsilon=0 .
  \end{cases}
\]

The circle coordinate in Lemma~\ref{lem:mismatch} is singular at
the nut. We use $(u,v)$ there. Since $r=(|u|^2+|v|^2)/2$, the
substitution $(u,v)=\sqrt\varepsilon\,(u',v')$ gives $r=\varepsilon R$.

Fix $n\in S^2$ and identify $T_{\Sigma_\pm(n)}\Sigma_\pm$ with $\C$
by $\bfe$. Choose a Hopf frame $p$ by parallel transport along
radial geodesics from $n$ using $\alpha_i$. In this frame we rescale
lengths by $\varepsilon^{-1}$ using the maps
\[
  \Phi_\varepsilon(x,u',v')=
    \bigl(\exp^{\Sigma_\pm}_{\Sigma_\pm(n)}(\varepsilon x),\,
          \sqrt\varepsilon\,u',\,\sqrt\varepsilon\,v'\bigr)
    \in\mathcal D_k^\pm ,
\]
with $x\in\C$ and $(u',v')\in\TN$.
Here $\exp^{\Sigma_\pm}$ is the exponential map of the induced metric.

\theoremstyle{plain}
\newtheorem{auxlemma}{Lemma}[section]
\renewcommand{\theauxlemma}{\thesection.\Alph{auxlemma}}
\begin{auxlemma}[Rescaling at the two sections]\label{lem:cap-rescaling}
For either sign, $\Phi_\varepsilon$ is defined on each fixed compact
subset of $\C\times\TN$ for all sufficiently large $k$. In
$C^\infty_{\mathrm{loc}}(\C\times\TN)$ we have
\[
  \varepsilon^{-2}\Phi_\varepsilon^*g_0\longrightarrow
  g_{\C}+g_{\TN},\qquad
  \varepsilon^{-q}\Phi_\varepsilon^*\gamma_0
       \longrightarrow\gamma_{\C\times\TN}
\]
for each component $\gamma_0$ of degree $q$ in $\tau_0$ and the
corresponding form in~\eqref{eq:C-TN-SU3}. The convergence is
uniform in $n$.
\end{auxlemma}

\begin{proof}
On every compact subset of $\C\times\TN$, for large $k$,
equation~\eqref{eq:tilde-y-def} gives
\[
  \Phi_\varepsilon^*y=\varepsilon Y,\qquad
  r\circ\Phi_\varepsilon
    =\tfrac\varepsilon2(|u'|^2+|v'|^2)=\varepsilon R\le r_\varepsilon .
\]
Thus $\Phi_\varepsilon$ maps into the region where
$\tau_0=\tau_{\mathrm{in}}$. Since $\alpha_i(n)=0$,
$\Phi_\varepsilon^*\alpha_i=O(\varepsilon^2)$ with all derivatives.
Thus
\[
  \begin{aligned}
    \varepsilon^{-1/2}\Phi_\varepsilon^*D_{\mathrm{base}}u
      &=du'+ik u'\Phi_\varepsilon^*\alpha_i=du'+O(\varepsilon),\\
    \varepsilon^{-1/2}\Phi_\varepsilon^*D_{\mathrm{base}}v
      &=dv'-i(k+2)v'\Phi_\varepsilon^*\alpha_i=dv'+O(\varepsilon).
  \end{aligned}
\]
By~\eqref{eq:inner-forms}, the rescaled metric and forms restrict
on each fibre to the Taub--NUT metric and its hyperk\"ahler triple,
including at the nut. The two estimates show that the horizontal
spaces converge to the tangent planes of the $\C$ factor.
The rescaled form $\varepsilon^{-1}\Phi_\varepsilon^*\bfe$ converges to the
constant coframe $\bfe|_{\Sigma_\pm(n)}$. The result follows
from~\eqref{eq:inner-forms}, uniformly in $n$ by $\SU(2)$-invariance.
\end{proof}

\begin{lemma}\label{lem:approx}
For sufficiently large $k$, $\tau_0$ is symmetric. It agrees with $\tau_{\mathrm{in}}$ on
$\{r\le r_\varepsilon\}$ and with $\tilde\tau_H$ on
$\{r\ge2r_\varepsilon\}$. In the metric
$g_0$, for every integer $a\ge0$,
\[
  w^a|\nabla^aD\tau_0|_{g_0}\le
  \begin{cases}
    C_a & r\le2r_\varepsilon,\\
    C_a\varepsilon/w^2 & r\ge2r_\varepsilon,
  \end{cases}
\]
where $C_a$ is independent of $k$.

At each point there are local coordinates at scale $w_0\asymp w$,
using a local cover to lift the circle coordinate when $r\ge\varepsilon$.
On a ball of fixed radius in the rescaled coordinates, for each
$p$-form $\gamma$ in $\tau_0$ and each integer $a\ge0$,
\[
  C^{-1}g_{\mathrm{Euc}}\le w_0^{-2}g_0\le Cg_{\mathrm{Euc}},\qquad
  \|w_0^{-2}g_0\|_{C^a}
     +\|w_0^{-p}\gamma\|_{C^a}\le C_a,
\]
with constants independent of $k$ and the point.
\end{lemma}

\begin{proof}
\emph{Step 1. Symmetry.}
All the operations in~\eqref{eq:raw-glue}--\eqref{eq:tau0-def}
commute with the action of $G_k$.
Since $W^*\tilde\omega_H^3=-\tilde\omega_H^3$, $W$ reverses
orientation. Complex conjugation also reverses the orientation of
a complex coframe in dimension three. Thus $-W^*\overline{\Omega}_0$
induces the chosen orientation and has real part $-W^*\rho_0=\rho_0$.
By uniqueness of the Hitchin dual and~\eqref{eq:omega-11},
\[
  W^*\Omega_0=-\overline{\Omega}_0,\qquad
  W^*J_0=-J_0,\qquad
  W^*\omega_{\mathrm{raw}}^{(1,1)}=-\omega_{\mathrm{raw}}^{(1,1)}.
\]
Hence $W^*c_{\mathrm{vol}}=c_{\mathrm{vol}}$ and $\tau_0$ is symmetric.

\smallskip
\noindent\emph{Step 2. The exterior.}
We estimate $\tilde\tau_H$ on $\{r\ge r_\varepsilon\}$, including
the transition annulus. On $\{r\ge r_0/2\}$ choose local unit sections
$s_0,s_{\calS}$ of $\calO(1),\calS$, respectively. In the frame
$s_0^{\otimes k}\otimes s_{\calS}$ lift the circle coordinate $\theta$
to $\R$ and put $\vartheta=\varepsilon\theta$. Then
\[
  \eta_\varepsilon=d\vartheta+s_0^*\eta_0+\varepsilon s_{\calS}^*\eta_{\calS},
  \qquad
  \tilde g_H=\pi_k^*g_Q+v_0^{-1}\eta_\varepsilon^2.
\]
Since the one-forms $s_0^*\eta_0$ and $s_{\calS}^*\eta_{\calS}$ are smooth
and independent of $k$, the required bounds for
$\tilde g_H$ and $\tilde\tau_H$ hold with $w_0=1$.
On $r_\varepsilon\le r\le r_0$ we use the charts of
Lemma~\ref{lem:mismatch} with $w_0=t$.

In both sets of coordinates, smoothness of $\iota_Z\tau_H$ on $Q$
and~\eqref{eq:Xi-bound} give, in $\tilde g_H$,
\[
  w^b|\nabla^b(\iota_Z\tau_H)|\le C_b,\qquad
  w^b|\nabla^b\Xi|\le C_b w^{-2}.
\]
By~\eqref{eq:intertwine},
\[
  w^a|\nabla^aD\tilde\tau_H|
  \le C_a\varepsilon\sum_{b=0}^a
       w^b|\nabla^b\Xi|\,
       w^{a-b}|\nabla^{a-b}(\iota_Z\tau_H)|
  \le C_a\varepsilon/w^2.
\]

\smallskip
\noindent\emph{Step 3. The interior.}
Rescaling alone gives $|d\omega_{\mathrm{in}}|\le C/w$.
To remove the factor $w^{-1}$ we use that the Taub--NUT forms
are closed on each fibre.
Work in a local Hopf frame on $\mathcal D_k^\pm$.
By~\eqref{eq:eta-in-def} and~\eqref{eq:Theta-in-explicit},
\[
  \begin{aligned}
    \varepsilon\eta_{\mathrm{in}}
      &=\varepsilon\eta_{\mathrm{GH}}
        +(1+\varepsilon\pm\varepsilon y_1/r)\alpha_i,\\
    D_{\mathrm{base}}y_2\wedge D_{\mathrm{base}}y_3
      &=dy_2\wedge dy_3\pm\alpha_i\wedge d(y_2^2+y_3^2).
  \end{aligned}
\]
Since $2r\,dr=2y_1\,dy_1+d(y_2^2+y_3^2)$,
\[
  \begin{aligned}
    \varepsilon^2\Theta_1
      &=\varepsilon\eta_{\mathrm{GH}}\wedge dy_1+V\,dy_2\wedge dy_3+\alpha_i\wedge
       \bigl((1+\varepsilon)dy_1\pm\varepsilon\,dr
                       \pm v_0\,d(y_2^2+y_3^2)\bigr).
  \end{aligned}
\]
In the fixed frame $p$, the sum of the first two terms is the pullback
of the closed form $\varepsilon^2\Theta_1$ on $\TN$ by
$(n,u,v)\mapsto(u/\sqrt\varepsilon,v/\sqrt\varepsilon)$.
Hence
\[
  d\omega_{\mathrm{in}}
    =d\alpha_i\wedge\bigl((1+\varepsilon)dy_1
              \pm\varepsilon\,dr\pm v_0\,d(y_2^2+y_3^2)\bigr).
\]

Fix $n\in S^2$ and choose a local Hopf frame $p$ with $\alpha_i(n)=0$.
We compute $d\Omega_{\mathrm{in}}$ on the full tangent space of
$\mathcal D_k^\pm$ at points over $n$.
By the Maurer--Cartan equations,
\[
  \bfe=\tfrac{2}{\sqrt6}(\alpha_j\pm i\alpha_\ell),\qquad
  d\bfe=\mp2i\alpha_i\wedge\bfe .
\]
Put $\xi=y_2+iy_3$. Since the Taub--NUT forms are closed on
each fibre, \eqref{eq:Theta-in-explicit} gives over $n$
\[
  \varepsilon^2 d(\Theta_2+i\Theta_3)
  =d\alpha_i\wedge
  \bigl((1+\varepsilon\pm\varepsilon y_1/r)d\xi
          \pm2i\xi(\varepsilon\eta_{\mathrm{GH}}+iVdy_1)\bigr).
\]
Now $d\bfe(n)=0$ and $\bfe\wedge d\alpha_i=0$. Thus
\[
  d\Omega_{\mathrm{in}}=0,\qquad
  d\sigma_{\mathrm{in}}=\omega_{\mathrm{in}}\wedge d\omega_{\mathrm{in}}.
\]
The identities extend across the zero section by smoothness.

On $\varepsilon\le r\le r_\varepsilon$ use the coordinates of
Lemma~\ref{lem:mismatch}. For $y=tz$ the formula for $d\omega_{\mathrm{in}}$
becomes
\[
  t^{-3}d\omega_{\mathrm{in}}
  =t^{-2}d\alpha_i\wedge\bigl((1+\varepsilon)dz_1
       \pm\varepsilon\,d|z|\pm t v_0\,d(z_2^2+z_3^2)\bigr).
\]
All coefficients and their derivatives are uniformly bounded on
$1\le|z|\le2$.

On $r\le2\varepsilon$ use the maps $\Phi_\varepsilon$ of
Lemma~\ref{lem:cap-rescaling} with $R\le2$. The functions $Y$ and
$R$ are quadratic in $(u',v')$. Since
$\Phi_\varepsilon^*y=\varepsilon Y$, $r\circ\Phi_\varepsilon=\varepsilon R$
and $\Phi_\varepsilon^*d\alpha_i=O(\varepsilon^2)$ with all derivatives,
the formula for $d\omega_{\mathrm{in}}$ gives
\[
  \|\varepsilon^{-3}\Phi_\varepsilon^*d\omega_{\mathrm{in}}\|_{C^a}
  \le C_a\varepsilon^{-3}\varepsilon^2
          (\varepsilon+\varepsilon^2)\le C_a
\]
on a fixed ball in $\C$ times $\{R\le2\}$.

The rescaled metrics and their inverses have uniformly bounded
derivatives by Lemmas~\ref{lem:cap-rescaling} and~\ref{lem:mismatch}.
Taking $w_0=\varepsilon$ on $r\le2\varepsilon$ and $w_0=t$ on
the annuli, we obtain
\[
  w^a|\nabla^a d\omega_{\mathrm{in}}|\le C_a.
\]
The bounds for the rescaled forms and~\eqref{eq:D-def} give
\[
  \begin{aligned}
    D\tau_0&=(d\omega_{\mathrm{in}}-3\rho_{\mathrm{in}},\,0,\,
       4\sigma_{\mathrm{in}},\,\omega_{\mathrm{in}}\wedge d\omega_{\mathrm{in}}),\\
    w^a|\nabla^aD\tau_0|&\le C_a\qquad (r\le r_\varepsilon).
  \end{aligned}
\]

\smallskip
\noindent\emph{Step 4. The transition annulus.}
By~\eqref{eq:omega-11}--\eqref{eq:tau0-def}, $\tau_0$ and $g_0$
depend smoothly on $(\omega_{\mathrm{raw}},\rho_{\mathrm{raw}})$.
For $(\tilde\omega_H,\tilde\rho_H)$ the same formulas give
$\tilde\tau_H$ and $\tilde g_H$. On $r_\varepsilon\le r\le2r_\varepsilon$,
apply~\eqref{eq:raw-close} and the chain rule in the rescaled coordinates
of Lemma~\ref{lem:mismatch} to obtain
\[
  w^a|\nabla^a(\tau_0-\tilde\tau_H)|
    +w^a|\nabla^a(g_0-\tilde g_H)|\le C_a\sqrt\varepsilon .
\]
These covariant derivatives are taken with respect to $\tilde g_H$. The same bounds
hold in $g_0$ since the rescaled metrics are uniformly equivalent
and their coefficients have uniformly bounded derivatives.
By~\eqref{eq:D-def}, Step~2 and $w\asymp\sqrt\varepsilon$,
\[
  \begin{aligned}
    w^a|\nabla^a D\tau_0|
      &\le w^a|\nabla^a D\tilde\tau_H|
           +w^a|\nabla^a D(\tau_0-\tilde\tau_H)|\\
      &\le C_a\left(\frac{\varepsilon}{w^2}
           +\frac{\sqrt\varepsilon}{w}+\sqrt\varepsilon\right)
       \le C_a .
  \end{aligned}\qedhere
\]
\end{proof}

\subsection{The two variations \texorpdfstring{$h_\pm$}{h+ and h-}}\label{subsec:variations}
Let $\tau=(\omega,\rho,\widehat\rho,\sigma)$ be a positive
$\SU(3)$-structure on an oriented six-manifold $M$ and put
$\Omega=\rho+i\widehat\rho$. We use the bundles
\[
  E^1_\tau\subset\Lambda^2\oplus\Lambda^3\oplus\Lambda^3\oplus\Lambda^4,
  \qquad
  E^2_\tau\subset\Lambda^3\oplus\Lambda^4\oplus\Lambda^4\oplus\Lambda^5.
\]
At $x\in M$ define
\[
  (E^1_\tau)_x
    =T_{\tau(x)}\bigl(\GL^+(T_xM)\cdot\tau(x)\bigr).
\]
The fibres of $E^2_\tau$ consist of the tuples $(f,g,h,f_5)$ satisfying
\begin{equation}\label{eq:E2-def}
  f_5 = \omega \wedge f, \qquad
  \mathfrak{b} = g + ih \in \Lambda^{3,1} \oplus \Lambda^{2,2}, \qquad
  f \wedge \Omega + \omega \wedge \mathfrak{b} = 0,
\end{equation}
where $\Lambda^{p,q}$ denotes forms of bidegree $(p,q)$ with respect to the almost complex structure determined by $\tau$.

Write $\Pi^1_\tau$ for the pointwise $g_\tau$-orthogonal projection
onto $E^1_\tau$, where $g_\tau$ is the metric of $\tau$.
On $M_k$ put $\Pi^1_0=\Pi^1_{\tau_0}$ and let $\Pi_0$ be the
$g_0$-orthogonal projection onto $E^2_{\tau_0}$.

To vary the positions of $\Sigma_\pm$, we use the infinitesimal
change in $\tau_H$ under translation of the parameter $\theta$.
The nonvanishing of $C_H'(\theta_\pm)$ in~\eqref{eq:CH-prime}
will give the pairing in Lemma~\ref{lem:variations}(2).

Let $X_\theta$ be the left-invariant vector field on $H$ with
Maurer--Cartan components $(-i/2,i/2)$. Its flow satisfies
\[
  (p,q)\longmapsto (p e^{-it/2},q e^{it/2}),\qquad
  (n,e^{\theta n})\longmapsto(n,e^{(\theta+t)n})
\]
on $H$ and on the sections of $Q$, respectively.
The flow commutes with diagonal left multiplication by $\SU(2)$,
with $S^1_Z$ and with $W_H$, since $e^{it/2}j=je^{-it/2}$.
Using~\eqref{eq:chi-def}, set
\[
  X_\pm=
  \begin{cases}
     \chi(2r/r_0)X_\theta&\text{on }\pi_Q^{-1}(U_\pm),\\
     0&\text{elsewhere}.
  \end{cases}
\]
The vector fields $X_+$ and $X_-$ have disjoint supports. The cutoffs are
invariant under the same actions, so $\calL_{X_\pm}\tau_H$ is
$\SU(2)\times S^1_Z$-invariant and
\[
  W_H^*(\calL_{X_\pm}\tau_H)=\calL_{X_\pm}(W_H^*\tau_H),\qquad
  D(\calL_{X_\pm}\tau_H)=\calL_{X_\pm}(D\tau_H)=0 .
\]
Replacing $\eta_0$ by $\eta_\varepsilon$ as in
Section~\ref{subsec:exterior} gives
$\widetilde{\calL_{X_\pm}\tau_H}\in\Gamma(M_k^\circ,E^1_{\tilde\tau_H})$
supported in $\widehat U_\pm\cap M_k^\circ$.

Along $\pi_Q^{-1}(\Sigma_\pm)$ let $\calB_\pm$ denote the value of
$\calL_{X_\pm}\tau_H$ on the full tangent space of $H$. By
$\SU(2)\times S^1_Z$-invariance, its coefficients are constant in
the coframe
\[
  \bigl(\bfe_1,\bfe_2,v_0^{-1/2}\eta_0,
        v_0^{1/2}dy_1,v_0^{1/2}dy_2,v_0^{1/2}dy_3\bigr)
\]
of~\eqref{eq:tauH-Sigma}. On $\widehat U_\pm\setminus\{u=v=0\}$
define $\widehat{\calB}_\pm$ by the same coefficients in the coframe
\[
  \bigl(\bfe_1,\bfe_2,V^{-1/2}\varepsilon\eta_{\mathrm{in}},
        V^{1/2}dy_1,V^{1/2}D_{\mathrm{base}}y_2,V^{1/2}D_{\mathrm{base}}y_3\bigr).
\]
By~\eqref{eq:Theta-in-explicit} and~\eqref{eq:inner-forms}, the
change of coframe takes $\tau_H$ to $\tau_{\mathrm{in}}$, hence
$\calB_\pm$ to a section of $E^1_{\tau_{\mathrm{in}}}$.
The two coframes transform in the same way under a change of $p$
by Section~\ref{subsec:ray-alignment}. The same holds for the actions
of $W_H$ on the first coframe and $W_{\mathrm{in}}^{(k),\pm}$ on the
second, as computed after Proposition~\ref{prop:W-lift}.
Thus $\widehat{\calB}_\pm$ is well defined and symmetric.
Cutting off near the zero section gives a smooth section
\[
  h_\pm^{\mathrm{in}} := \bigl(1 - \chi(r/\varepsilon)\bigr)\,\widehat{\calB}_\pm
  \in \Gamma(\widehat{U}_\pm, E^1_{\tau_{\mathrm{in}}}).
\]
Set
\begin{equation}\label{eq:hpm-def}
  h_\pm := \Pi^1_0\Bigl(\chi_\varepsilon\,h_\pm^{\mathrm{in}}
           + (1 - \chi_\varepsilon)\,\widetilde{\calL_{X_\pm}\tau_H}\Bigr)
           \in \Gamma(E^1_{\tau_0}),
\end{equation}
extended by zero outside $\widehat U_\pm$. Off the transition annulus
the tuple in parentheses already lies in $E^1_{\tau_0}$. Thus
\[
  h_\pm=h_\pm^{\mathrm{in}}\quad(r\le r_\varepsilon),\qquad
  h_\pm=\widetilde{\calL_{X_\pm}\tau_H}\quad(r\ge2r_\varepsilon).
\]

Write $\Phi_{\varepsilon,\pm}$ for the maps of Lemma~\ref{lem:cap-rescaling}
centred at $\Sigma_\pm(i)$, with the Hopf frame chosen so that $p(i)=1$.
For a $q$-form $\beta$ put
\begin{equation}\label{eq:R-eps-def}
  \mathcal R_\varepsilon\beta=\varepsilon^{-q}\Phi_\varepsilon^*\beta,
  \qquad
  \mathcal R_{\varepsilon,\pm}\beta
     =\varepsilon^{-q}\Phi_{\varepsilon,\pm}^*\beta .
\end{equation}
We apply these maps componentwise to tuples of forms. Thus
\[
  d_{\C\times\TN}(\mathcal R_\varepsilon\beta)
     =\varepsilon\,\mathcal R_\varepsilon(d\beta).
\]

\begin{lemma}\label{lem:variations}
For all sufficiently large $k$, the sections $h_\pm$ defined
by~\eqref{eq:hpm-def} are smooth, symmetric and supported in
$\widehat U_\pm$, respectively. Write $\one_S$ for the indicator
function of $S\subset M_k$.
\begin{enumerate}
  \item For every integer $a \ge 0$, there exists a constant $C_a > 0$, independent of $k$, such that on $M_k$,
  \[
    w^a |\nabla^a h_\pm| \le C_a, \qquad
    w^a |\nabla^a (D h_\pm)| + w^a |\nabla^a (\Pi_0 D h_\pm)|
    \le C_a \biggl(\frac{\varepsilon}{w^2} + \one_{\{r \le 2r_\varepsilon\}}\biggr).
  \]
  \item As $\varepsilon\to0$, we have smooth convergence on compact
  subsets of $\C\times\TN$,
  \[
    \mathcal R_{\varepsilon,\pm}h_\pm\longrightarrow h_\pm^\infty,
    \qquad
    \varepsilon\,\mathcal R_{\varepsilon,\pm}(D h_\pm)
       \longrightarrow d_{\C\times\TN}h_\pm^\infty ,
  \]
  where $h_\pm^\infty$ is translation-invariant on $\C$.
  Both $d_{\C\times\TN}h_\pm^\infty$ and $(0,0,A\wedge\kappa,0)$
  belong to $L^2(\TN)$ and
  \[
    \int_{\TN} \bigl\langle d_{\C \times \TN} h_\pm^\infty,\,
    (0, 0, A \wedge \kappa, 0)\bigr\rangle_{g_{\C \times \TN}}\,\dvol_{\TN} \neq 0.
  \]
\end{enumerate}
\end{lemma}

\begin{proof}
We prove~(2) first. In the proof of Proposition~\ref{prop:right-inverse},
the limits at $\Sigma_\pm$ after rescaling have the form
$b_\pm(0,0,A\wedge\kappa,0)$ by Proposition~\ref{prop:TN-ker}.
The pairing in~(2) will give $b_\pm=0$.

Pullback by $G_k$ and the action
\[
  (\phi,\psi,\xi,\upsilon)
    \longmapsto (-W^*\phi,-W^*\psi,W^*\xi,W^*\upsilon)
\]
preserve the orbit of positive $\SU(3)$-structures and fix $\tau_0$.
They therefore preserve $E^1_{\tau_0}$. Since they are isometries for $g_0$,
they also commute with $\Pi^1_0$. The symmetry and support of $h_\pm$ follow
from~\eqref{eq:hpm-def}.

\smallskip
\noindent\emph{Step 1. Rescaling $h_\pm$.}
On $\{R>0\}$ let $\widehat{\calB}_\pm^\infty$
have the coefficients of $\calB_\pm$ in the coframe
\[
  \bigl(\bfe_1,\bfe_2,V(R)^{-1/2}\eta,\,
    V(R)^{1/2}dY_1,V(R)^{1/2}dY_2,V(R)^{1/2}dY_3\bigr).
\]
By~\eqref{eq:eta-in-def} and Lemma~\ref{lem:cap-rescaling},
applying $\varepsilon^{-1}\Phi_{\varepsilon,\pm}^*$ to the coframe
defining $\widehat{\calB}_\pm$ gives the displayed coframe in the limit.
Hence $\mathcal R_{\varepsilon,\pm}\widehat{\calB}_\pm\to
\widehat{\calB}_\pm^\infty$ smoothly on compact subsets of $\{R>0\}$. For $0<R\le\varepsilon^{-1/2}$,
\[
  \mathcal R_{\varepsilon,\pm}h_\pm
    =(1-\chi(R))\mathcal R_{\varepsilon,\pm}\widehat{\calB}_\pm.
\]
Since $h_\pm=0$ for $r\le\varepsilon$, the rescaled sections
$\mathcal R_{\varepsilon,\pm}h_\pm$ converge smoothly on compact subsets
of $\C\times\TN$ to
\[
  h_\pm^\infty =
  \begin{cases}
    (1-\chi(R))\widehat{\calB}_\pm^\infty, & R>1,\\
    0, & R\le1.
  \end{cases}
\]
By~\eqref{eq:D-def} and~\eqref{eq:R-eps-def},
\[
  \varepsilon\,\mathcal R_{\varepsilon,\pm}(D h_\pm)
  = d(\mathcal R_{\varepsilon,\pm} h_\pm) + O(\varepsilon)
  \longrightarrow d_{\C \times \TN} h_\pm^\infty
  \qquad (\varepsilon \to 0).
\]
For $R\ge2$ we have $\chi(R)=0$, so
\[
 |d_{\C\times\TN}h_\pm^\infty|
    \le C\bigl(|dV|+|d\eta|\bigr)=O(R^{-2}).
\]
Thus $d_{\C\times\TN}h_\pm^\infty\in L^2(\TN)$, as is
$(0,0,A\wedge\kappa,0)$ by Section~\ref{subsec:TN-kappa}.

\smallskip
\noindent\emph{Step 2. The pairing with $A\wedge\kappa$.}
Only the third component $\Gamma_\pm$ of $h_\pm^\infty$ contributes to the
pairing. Let $A^\sharp$ be the bivector dual to $A$ under $g_\C$.
Since $\Gamma_\pm$ is translation-invariant on $\C$ and
$*_{\TN}\kappa=-\kappa$, we have
\[
  \bigl\langle d_{\C\times\TN}h_\pm^\infty,
             (0,0,A\wedge\kappa,0)\bigr\rangle\,\dvol_{\TN}
     =-d_{\TN}(\iota_{A^\sharp}\Gamma_\pm)\wedge\kappa .
\]
Since $\kappa$ is closed, Stokes' theorem reduces the integral
over $\{R\le R_1\}$ to an integral over its boundary. There $\kappa=V(R_1)^{-1}d\eta$
by~\eqref{eq:kappa-def}. Since the two-form $d\eta$ is pulled back from
$S^2_{R_1}$, only the component of $\iota_{A^\sharp}\Gamma_\pm$
along the circle contributes to the boundary integral,
\[
  (\iota_{A^\sharp}\Gamma_\pm)\wedge\kappa
   =V(R_1)^{-1}(\iota_{A^\sharp}\Gamma_\pm)(K)\,\eta\wedge d\eta .
\]

For $R_1\ge2$ we have $\chi(R_1)=0$, so $\Gamma_\pm$ is the third
component of $\widehat{\calB}_\pm^\infty$ on this boundary.
To compute $(\iota_{A^\sharp}\Gamma_\pm)(K)$, consider the
corresponding component $\calB_\pm^{(3)}=\calL_{X_\pm}\widehat\rho_H$
at $(1,e^{i\theta_\pm})$. The coframe of
Section~\ref{subsec:normal-coframes} identifies $A^\sharp$ with
$\pm6X_j\wedge X_\ell$ on the horizontal plane. Near this point
$X_\pm=X_\theta$, whose flow preserves $Z,X_j,X_\ell$ and
translates $\theta$ by $t$ on the quotient. Hence
\eqref{eq:OmegaH-CH} and~\eqref{eq:CH-prime} give
\[
  (\iota_Z\calB_\pm^{(3)})(\pm6X_j\wedge X_\ell)
  =\pm6C_H'(\theta_\pm)=\frac{8\sqrt3}{9}.
\]
Since $v_0^{-1/2}\eta_0$ corresponds to $V(R_1)^{-1/2}\eta$ in the
product coframe, we obtain
\[
  (\iota_{A^\sharp}\Gamma_\pm)(K)
     =\frac{8\sqrt3}{9}\sqrt{\frac{v_0}{V(R_1)}}.
\]
It follows from~\eqref{eq:monopole} that
\begin{align*}
  \left|\int_{R\le R_1}d_{\TN}(\iota_{A^\sharp}\Gamma_\pm)\wedge\kappa\right|
   &=\frac{8\sqrt3}{9}\frac{\sqrt{v_0}}{V(R_1)^{3/2}}
        \left|\int_{R=R_1}\eta\wedge d\eta\right|\\
   &=\frac{8\sqrt3}{9}\frac{\sqrt{v_0}}{V(R_1)^{3/2}}\,4\pi^2
     \longrightarrow \frac{8\sqrt3}{9}\frac{4\pi^2}{v_0}>0 .
\end{align*}

\smallskip
\noindent\emph{Step 3. The uniform estimates.}
On the support of $\chi_\varepsilon h_\pm^{\mathrm{in}}$ the coframe
defining $\widehat{\calB}_\pm$ has uniformly bounded $w$-scaled
derivatives by Lemma~\ref{lem:mismatch}. On $\{r\ge r_\varepsilon\}$
the same holds for $\widetilde{\calL_{X_\pm}\tau_H}$ by Step~2 in
the proof of Lemma~\ref{lem:approx}. Since $\Pi^1_0$ depends smoothly
on $\tau_0$, the bounds on $\tau_0$ and the cutoffs give
\[
  w^a|\nabla^a h_\pm|\le C_a .
\]

We estimate $D h_\pm$ separately on four regions.
\begin{itemize}
  \item On $\{r\ge2r_\varepsilon\}$, equations~\eqref{eq:intertwine}
  and~\eqref{eq:Xi-bound} give
  \[
    Dh_\pm=\varepsilon\Xi\wedge\iota_Z(\calL_{X_\pm}\tau_H),\qquad
    w^a|\nabla^a(Dh_\pm)|\le C_a\varepsilon/w^2.
  \]

  \item On $\{r_\varepsilon\le r\le2r_\varepsilon\}$, write
  $\calB_\pm^{\mathrm{ref}}$ for the tuple with the coefficients of
  $\calB_\pm$ in the coframe of $\tau_{\mathrm{ref}}$.
  By Lemma~\ref{lem:mismatch}, \eqref{eq:eta-diff} and~\eqref{eq:raw-close},
  for every $a\ge0$ we have
  \[
  \begin{aligned}
    w^a|\nabla^a(h_\pm^{\mathrm{in}}-\calB_\pm^{\mathrm{ref}})|
      &\le C_a(r_\varepsilon+\varepsilon/r_\varepsilon),\\
    w^a|\nabla^a(\widetilde{\calL_{X_\pm}\tau_H}-\calB_\pm^{\mathrm{ref}})|
      &\le C_a r_\varepsilon,\\
    w^a|\nabla^a(\Pi^1_0-\Pi^1_{\tilde\tau_H})|
      &\le C_a\sqrt\varepsilon .
  \end{aligned}
  \]
  Since $\Pi^1_{\tilde\tau_H}$ fixes $\widetilde{\calL_{X_\pm}\tau_H}$,
  \eqref{eq:hpm-def} and~\eqref{eq:intertwine} give
  \[
  \begin{aligned}
    w^a|\nabla^a(h_\pm-\widetilde{\calL_{X_\pm}\tau_H})|
       &\le C_a\sqrt\varepsilon,\\
    w^a|\nabla^a(Dh_\pm)|
       &\le C_a\left(\frac{\sqrt\varepsilon}{r_\varepsilon}
                      +\frac{\varepsilon}{r_\varepsilon^2}\right)
        \le C_a .
  \end{aligned}
  \]

  \item On $\{2\varepsilon\le r\le r_\varepsilon\}$ we have
  $h_\pm=\widehat{\calB}_\pm$. We estimate the exterior derivatives
  of the coframe defining $\widehat{\calB}_\pm$.
  In the coordinates of Lemma~\ref{lem:mismatch}, for
  $\varepsilon\le t\le r_0/2$ and $y=tz$ with $1\le |z|\le2$,
  \[
  \begin{aligned}
    \frac{2|v|^2}{|u|^2+|v|^2}&=1\pm\frac{z_1}{|z|},&
    dV&=-\frac{\varepsilon}{2t|z|^2}\,d|z|,\\
    d\eta_{\mathrm{GH}}&=\tfrac12(z/|z|)^*\mu_{S^2},&
    \|\alpha_i\|_{C^{a+1}}&\le C_a t^2 .
  \end{aligned}
  \]
  Thus~\eqref{eq:eta-in-def} gives
  \[
  \begin{aligned}
    d\left(\frac{\varepsilon}{t}\eta_{\mathrm{in}}\right)
    &=\frac{1}{t}\,d\alpha_i+\frac{\varepsilon}{t}
       \left[d\eta_{\mathrm{GH}}
           +d\left(\left(1\pm\frac{z_1}{|z|}\right)\alpha_i\right)\right],\\
    \left\|d\left(\frac{\varepsilon}{t}\eta_{\mathrm{in}}\right)\right\|_{C^a}
    &\le C_a(t+\varepsilon/t).
  \end{aligned}
  \]
  By the formulas for $d\bfe$ in Step~3 of Lemma~\ref{lem:approx}
  and for $D_{\mathrm{base}}(y_2+iy_3)$ in Lemma~\ref{lem:mismatch},
  \[
    \|d(t^{-1}\bfe)\|_{C^a}
    +\sum_{b=1}^3\|d(t^{-1}D_{\mathrm{base}}y_b)\|_{C^a}
    \le C_a t^2 .
  \]
  Each $p$-form $\gamma$ in $\widehat{\calB}_\pm$ has constant
  coefficients in the interior orthonormal coframe. Hence
  \[
  \begin{aligned}
    \|d(t^{-p}\gamma)\|_{C^a} &\le C_a(t+\varepsilon/t),\\
    w^a|\nabla^a(Dh_\pm)|&\le C_a\bigl(1+t^{-1}(t+\varepsilon/t)\bigr)
                       \le C_a(1+\varepsilon/r^2).
  \end{aligned}
  \]
  \item On $\{r\le\varepsilon\}$ we have $h_\pm=0$. On
  $\{\varepsilon\le r\le2\varepsilon\}$ the rescaled coframe and
  $1-\chi(R)$ have bounded derivatives by Lemma~\ref{lem:cap-rescaling}.
  Hence $w^a|\nabla^a(Dh_\pm)|\le C_a\varepsilon^{-1}$.
\end{itemize}
The same bounds hold for $\Pi_0 Dh_\pm$, since $\Pi_0$ has uniformly
bounded $w$-scaled derivatives by Lemma~\ref{lem:approx}.
\end{proof}

\section{The linearized equations and the kernel on \texorpdfstring{$S^3\times S^3$}{S3 x S3}}\label{sec:operators}

\subsection{Form bundles and compatibility identities}\label{subsec:symbol}

For a four-tuple $F=(f,g,h,f_5)$ of forms of degrees $(3,4,4,5)$, put
\begin{equation}\label{eq:Q-def}
  \sfQ(f, g, h, f_5) = (df + 3g,\, dg,\, dh - 4f_5,\, df_5),
\end{equation}
with values in $E^3=\Lambda^4\oplus\Lambda^5\oplus\Lambda^5\oplus\Lambda^6$.
By~\eqref{eq:D-def}, $\sfQ D=0$ on all four-tuples of degrees
$(2,3,3,4)$.

Let $\tau=(\omega,\rho,\widehat\rho,\sigma)$ be a positive
$\SU(3)$-structure and put $\Omega=\rho+i\widehat\rho$.
We describe $E^1_\tau$ in terms of $\phi=\dot\omega$ and $\psi=\dot\rho$.
By~\eqref{eq:alg} and~\eqref{eq:hitchin-linearization}, a variation
$U=(\phi,\psi,\widehat\psi,\upsilon)$ of $\tau$ satisfies
\begin{enumerate}
  \item $\upsilon=\omega\wedge\phi$,
  \item $\widehat\psi=\calH_3(\psi)$, or equivalently
    $\psi_{\C}=\psi+i\widehat\psi\in\Lambda^{3,0}\oplus\Lambda^{2,1}$,
  \item $\phi\wedge\Omega+\omega\wedge\psi_{\C}=0$,
  \item $\psi\wedge\widehat\rho+\rho\wedge\widehat\psi=2\omega^2\wedge\phi$.
\end{enumerate}
Write $\psi_{\C}=c_3\Omega+\psi^{2,1}$ with $c_3\in\C$. Since
\[
  \phi\wedge\Omega+\omega\wedge\psi_{\C}
  =\phi^{0,2}\wedge\Omega+\omega\wedge\psi^{2,1}\in\Lambda^{3,2},
\]
condition~(3) is equivalent to $\phi\wedge\rho+\omega\wedge\psi=0$.
Since exterior multiplication by $\Omega$ maps $\Lambda^{0,2}$ isomorphically
onto $\Lambda^{3,2}$, (3) determines a unique real form
$\phi_0=\phi^{2,0}+\phi^{0,2}$ for each $\psi_{\C}$.

Define the Lefschetz trace by
$\tfrac12\phi\wedge\omega^2=(\Lambda_\omega\phi)\,\dvol_{g_\tau}$.
By~\eqref{eq:alg} and~\eqref{eq:hitchin-volume-variation}, (4) becomes
\[
  4(\Lambda_\omega\phi)\,\dvol_{g_\tau}
  =2\psi\wedge\widehat\rho
  =8(\Rea c_3)\,\dvol_{g_\tau},
  \qquad \Lambda_\omega\phi=2\Rea c_3 .
\]
Thus $\psi$ and the primitive real $(1,1)$-part of $\phi$ are free.
The solution space of (1)--(4) has real dimension
$20+8=28=\dim\GL^+(6,\R)-\dim\SU(3)$, so it equals $E^1_\tau$.

Next, $D\tau$ is a section of $E^2_\tau$. Indeed, differentiating
a local wedge product of three $(1,0)$-forms yields
$d\Omega\in\Lambda^{3,1}\oplus\Lambda^{2,2}$, and~\eqref{eq:alg} gives
\[
  \begin{aligned}
    d\sigma&=\omega\wedge(d\omega-3\rho),\\
    (d\omega-3\rho)\wedge\Omega+\omega\wedge(d\Omega+2i\omega^2)
      &=d(\omega\wedge\Omega)-3i\rho\wedge\widehat\rho+2i\omega^3=0 .
  \end{aligned}
\]
These are the relations in~\eqref{eq:E2-def}.

\subsection{The augmented operator and principal symbol}\label{subsec:augmented}
Let $\Pi^2_\tau$ be the $g_\tau$-orthogonal projection onto $E^2_\tau$.
Define
\begin{equation}\label{eq:P-A-def}
  P_\tau = \Pi^2_\tau D|_{E^1_\tau}, \qquad \calA_\tau F = (P_\tau^* F,\, \sfQ F) \quad \text{for } F \in \Gamma(E^2_\tau),
\end{equation}
where $P_\tau^*$ is the formal $L^2$-adjoint with respect to $g_\tau$.
For any variation $\tau_t$ through a nearly K\"ahler structure $\tau$
with derivative $U$, we have
\[
  \Pi^2_{\tau_t}D\tau_t=D\tau_t,\qquad
  DU=\Pi^2_\tau DU+\left.\frac{d}{dt}\right|_{t=0}\Pi^2_{\tau_t}\,D\tau
    =\Pi^2_\tau DU .
\] In particular, $P_H:=P_{\tau_H}=D|_{E^1_{\tau_H}}$.
We write $\calA_H=\calA_{\tau_H}$.

On $(M_k,\tau_0)$ write $\Pi_0=\Pi^2_{\tau_0}$, $P=P_{\tau_0}$ and
$\calA=\calA_{\tau_0}$. The operator
\[
  \Gamma(E^1_{\tau_0})\oplus\Gamma(E^3)\longrightarrow\Gamma(E^2_{\tau_0}),
  \qquad (U,B)\longmapsto PU+\Pi_0\sfQ^*B
\]
has formal adjoint $\calA=(P^*,\sfQ)$. In Section~\ref{sec:nonlinear}
we use the fixed metric $g_0$ for $\sfQ^*$ and the projection
$\Pi_{\tau'}$ onto $E^2_{\tau'}$. In particular,
$\Pi_{\tau_0}=\Pi^2_{\tau_0}=\Pi_0$.

\begin{theorem}[{Goto~\cite[Theorem~4-2-5]{Goto}}]\label{thm:goto-symbol}
Let $(\Omega,\omega)$ be an $\SU(3)$-structure on an oriented real vector
space $V$ of dimension six. Let $F^1$ be the tangent space to
$\GL^+(V)\cdot(\Omega,\omega)$ at $(\Omega,\omega)$, and let $F^2$ be the real span of
$\alpha\wedge u$ for $\alpha\in V^*$ and $u\in F^1$, with exterior
multiplication taken componentwise. For every nonzero $\xi\in V^*$,
\[
  \{v\in F^2 : \xi\wedge v=0\}=\xi\wedge F^1.
\]
\end{theorem}

\begin{lemma}\label{lem:symbol}
For any positive $\SU(3)$-structure $\tau$ and any nonzero real covector $\xi$, the principal symbol $\sigma_{\calA_\tau}(\xi)$ is injective.
\end{lemma}

\begin{proof}
Fix a point. The map $U\mapsto(\psi+i\widehat\psi,\phi)$ identifies
$E^1_\tau$ with $F^1$. Write $\mathfrak b=g+ih$ as in~\eqref{eq:E2-def}.
Since $f_5=\omega\wedge f$, we may identify $E^2_\tau$ with its image
under $(f,g,h,f_5)\mapsto(\mathfrak b,f)$. Then $F^2\subset E^2_\tau$, since
wedging the defining relations of $E^1_\tau$ with a real covector gives
the relations in~\eqref{eq:E2-def}.

By~\cite[\S4-2, (9)]{Goto}, the projection $(\mathfrak b,f)\mapsto\mathfrak b$
on $F^2$ has image $\Lambda^{3,1}\oplus\Lambda^{2,2}$. Its kernel
consists of the pairs $(0,f)$ with $f$ real of type $(2,1)+(1,2)$.
Conversely, take $(\mathfrak b,f)\in E^2_\tau$.
By~\eqref{eq:E2-def}, $\mathfrak b\in\Lambda^{3,1}\oplus\Lambda^{2,2}$,
so there is a pair $(\mathfrak b,f')\in F^2$. Then
\[
  (f-f')\wedge\Omega=0,\qquad
  f-f'\in(\Lambda^{2,1}\oplus\Lambda^{1,2})_{\R}.
\]
Thus $(0,f-f')\in F^2$, so $E^2_\tau=F^2$.

For a nonzero real covector $\xi$, $\sigma_{P_\tau}(\xi)$ acts on pairs
by exterior multiplication by $\xi$, and $\sigma_{\sfQ}(\xi)$ vanishes
on $(\mathfrak b,f)$ exactly when $\xi\wedge\mathfrak b=0$ and
$\xi\wedge f=0$. Theorem~\ref{thm:goto-symbol} gives
\[
  \ker(\sigma_{\sfQ}(\xi)|_{E^2_\tau})=\im\sigma_{P_\tau}(\xi),
  \qquad
  \ker\sigma_{\calA_\tau}(\xi)
   =\bigl(\im\sigma_{P_\tau}(\xi)\bigr)^\perp
      \cap\im\sigma_{P_\tau}(\xi)=\{0\}. \qedhere
\]
\end{proof}

\subsection{The kernel on \texorpdfstring{$S^3\times S^3$}{S3 x S3}}\label{subsec:homog-limit}

Write $\tau_H=(\omega,\rho,\widehat\rho,\sigma)$ and let
$\calH_3,\calH_4$ be the differentials of the Hitchin dual maps
in~\eqref{eq:hitchin-linearization}. We use $*$ for the Hodge star of
$g_H$, $d^*$ for the codifferential and $\Delta=dd^*+d^*d$ for the
Hodge Laplacian.

We recall the solvability criterion of Foscolo~\cite[Proposition~4.5]{Foscolo}
for $H$. Given smooth exact forms $\alpha$ and $\beta$ of
degrees three and four, consider the system
\[
  \begin{aligned}
    d\calH_4(\xi_4)-3\xi_3 &= \alpha,\\
    d\calH_3(\xi_3)+4\xi_4+d\bigl(*d(\iota_{X_0}\rho)\bigr) &= \beta.
  \end{aligned}
\]
There exist smooth exact forms $\xi_3,\xi_4$ of degrees three and four
and a smooth vector field $X_0$ solving the system if
\[
  \langle d^*\alpha+3{*}\beta,\eta\rangle_{L^2(H)}=0
\]
for every real primitive $(1,1)$-form $\eta$ satisfying
$d^*\eta=0$ and $\Delta\eta=12\eta$.

The manifold $H=S^3\times S^3$ is compact and simply connected,
with scalar curvature $30$. By~\cite[Theorem~5.3]{MoroianuSemmelmann},
the space of these eigenforms
is isomorphic to the space of infinitesimal nearly K\"ahler deformations
of $\tau_H$. Moroianu and Semmelmann~\cite[Theorem~5.6]{MoroianuSemmelmann}
proved that the homogeneous nearly K\"ahler structure on $S^3\times S^3$
admits no such deformations. Hence
\[
  \bigl\{\eta\in\Omega^{1,1}(H;\R):
    \eta\wedge\omega^2=0,\ d^*\eta=0,\ \Delta\eta=12\eta\bigr\}=\{0\}.
\]
Thus the system is solvable for every pair of smooth exact
forms $(\alpha,\beta)$.

\begin{lemma}\label{lem:homog-ker}
On the homogeneous nearly K\"ahler manifold $H = S^3 \times S^3$ equipped with $\tau_H$, every smooth section $F = (f, g, h, f_5) \in \Gamma(E^2_{\tau_H})$ satisfying $\sfQ F = 0$ is of the form $F = DU$ for some smooth $U \in \Gamma(E^1_{\tau_H})$. In particular, $\ker \calA_H = 0$ on $H$.
\end{lemma}

\begin{proof}
\emph{Step 1. Reduction to Foscolo's system.}
By~\eqref{eq:Q-def} and~\eqref{eq:E2-def},
\[
  df=-3g,\qquad dh=4f_5=4\omega\wedge f.
\]
Thus the second and fourth equations of $DU=F$ follow by
differentiating the first and third. For
$U=(\phi,\psi,\widehat\psi,\upsilon)$ it suffices to solve
\[
  \psi+\tfrac13 f=\tfrac13 d\phi,\qquad
  \upsilon-\tfrac14 h=-\tfrac14 d\widehat\psi .
\]
This suggests taking the exact forms $\xi_3=\psi+\tfrac13 f$
and $\xi_4=\upsilon-\tfrac14 h$ as unknowns. Apply Foscolo's criterion with
\[
  \alpha=-\tfrac14 d\calH_4(h),\qquad
  \beta=\tfrac13 d\calH_3(f).
\]
For a solution $(\xi_3,\xi_4,X_0)$, put
\[
  \psi=\xi_3-\tfrac13 f,\qquad
  \upsilon=\xi_4+\tfrac14 h,\qquad
  \phi=\calH_4(\upsilon),\qquad
  \widehat\psi=\calH_3(\psi).
\]
Since $d\xi_3=d\xi_4=0$, we obtain
\begin{equation}\label{eq:foscolo-eqs}
  \begin{aligned}
    d\phi &= f+3\psi, & d\psi &= g,\\
    d\widehat\psi &= h-4\upsilon-d\bigl(*d(\iota_{X_0}\rho)\bigr),
      & d\upsilon &= \omega\wedge f .
  \end{aligned}
\end{equation}

The definitions of $\phi$ and $\widehat\psi$ give conditions~(1) and~(2)
of Section~\ref{subsec:symbol}. To check~(3), use $\upsilon=\omega\wedge\phi$
and~\eqref{eq:foscolo-eqs} to obtain
\[
  0=d\upsilon-\omega\wedge f
   =3(\phi\wedge\rho+\omega\wedge\psi).
\]
As in Section~\ref{subsec:symbol},
$\phi\wedge\Omega+\omega\wedge(\psi+i\widehat\psi)$ has type $(3,2)$
and is therefore determined by its real part. Hence
\begin{equation}\label{eq:mixed-both}
  \phi\wedge\rho+\omega\wedge\psi=0,\qquad
  \phi\wedge\widehat\rho+\omega\wedge\widehat\psi=0.
\end{equation}

\smallskip
\noindent\emph{Step 2. Removing the term involving $X_0$.}
To obtain $d\widehat\psi+4\upsilon=h$, it suffices to show that
$d(\iota_{X_0}\rho)=0$. We compute its $L^2$ norm using Hitchin's
volume functional.

Let $\widetilde\rho$ be a stable three-form of complex type on $H$.
For any vector field $X$ with flow
$\Phi_s$, diffeomorphism invariance and~\eqref{eq:hitchin-volume-variation}
give
\[
  \begin{aligned}
    0&=\left.\frac{d}{ds}\right|_{s=0}
        \frac12\int_H\Phi_s^*
        \bigl(\widetilde\rho\wedge\widehat{\widetilde\rho}\bigr)
      =\int_H\calL_X\widetilde\rho\wedge\widehat{\widetilde\rho}\\
     &=\int_H\bigl((\iota_Xd\widetilde\rho)\wedge\widehat{\widetilde\rho}
          -(\iota_X\widetilde\rho)\wedge d\widehat{\widetilde\rho}\bigr).
  \end{aligned}
\]
Set $\widetilde\rho=\rho+t\psi$ and differentiate at $t=0$.
By $d\rho=0$, $d\widehat\rho=-2\omega^2$ and~\eqref{eq:foscolo-eqs},
\begin{equation}\label{eq:vol-var}
  \begin{aligned}
    0 &= \int_H \bigl((\iota_X g)\wedge\widehat\rho-(\iota_X\rho)\wedge h\bigr)\\
      &\quad+\int_H\bigl(2(\iota_X\psi)\wedge\omega^2
                     +4(\iota_X\rho)\wedge\omega\wedge\phi\bigr)\\
      &\quad+\int_H(\iota_X\rho)\wedge d\bigl(*d(\iota_{X_0}\rho)\bigr).
  \end{aligned}
\end{equation}
The first integral vanishes by type. Since
$g+ih\in\Lambda^{3,1}\oplus\Lambda^{2,2}$ and
$\iota_X\Omega\in\Lambda^{2,0}$, we have
$(g+ih)\wedge\iota_X\Omega=0$. Thus
\[
  (\iota_Xg)\wedge\widehat\rho
    =-g\wedge\iota_X\widehat\rho
    =h\wedge\iota_X\rho.
\]
For the second integral, $\omega\wedge\rho=0$ and~\eqref{eq:mixed-both} give
\[
  \begin{aligned}
    0&=\iota_X\bigl(\omega^2\wedge\psi+2\omega\wedge\phi\wedge\rho\bigr)\\
     &=2(\iota_X\omega)\wedge(\omega\wedge\psi+\phi\wedge\rho)
        +2(\iota_X\phi)\wedge\omega\wedge\rho\\
     &\quad+(\iota_X\psi)\wedge\omega^2+2(\iota_X\rho)\wedge\omega\wedge\phi\\
     &=(\iota_X\psi)\wedge\omega^2+2(\iota_X\rho)\wedge\omega\wedge\phi.
  \end{aligned}
\]
Taking $X=X_0$ in~\eqref{eq:vol-var}, we obtain
\[
  0=\int_H(\iota_{X_0}\rho)\wedge d\bigl(*d(\iota_{X_0}\rho)\bigr)
    =-\|d(\iota_{X_0}\rho)\|_{L^2(H)}^2.
\]
Hence $d\widehat\psi+4\upsilon=h$ and $DU=F$.

\smallskip
\noindent\emph{Step 3. The volume identity.}
It remains to check condition~(4) of Section~\ref{subsec:symbol}.
The imaginary part of the last identity in~\eqref{eq:E2-def} gives
$f\wedge\widehat\rho+\omega\wedge h=0$.
Differentiating the second identity in~\eqref{eq:mixed-both}, we obtain
\[
  \begin{aligned}
    0&=d(\phi\wedge\widehat\rho+\omega\wedge\widehat\psi)\\
     &=f\wedge\widehat\rho+\omega\wedge h
        +3(\psi\wedge\widehat\rho+\rho\wedge\widehat\psi)-6\omega^2\wedge\phi\\
     &=3(\psi\wedge\widehat\rho+\rho\wedge\widehat\psi-2\omega^2\wedge\phi).
  \end{aligned}
\]
Thus $U\in\Gamma(E^1_{\tau_H})$ and $P_H U=DU=F$.
If also $P_H^*F=0$, then
\[
  \|F\|_{L^2(H)}^2=\langle P_H^*F,U\rangle_{L^2(H)}=0. \qedhere
\]
\end{proof}

\section{The linearized equations on \texorpdfstring{$\C \times \TN$}{C x TN}}\label{subsec:TN-limit}

\subsection{Invariant forms and weighted Sobolev spaces}\label{subsec:weighted}

On the copy of $\C\times\TN$ at $\Sigma_\pm(i)$, a form is
\emph{invariant} if it is invariant under translations of $\C$, the
circle $S^1_K$ on $\TN$ and the stabilizer $\{e^{it}\}$ of $i\in S^2$
in $\SU(2)$. By Section~\ref{subsec:ray-alignment}, the stabilizer acts by
\[
  (e^{it})^*\bfe=e^{\pm2it}\bfe,\qquad
  (e^{it})^*(Y_2+iY_3)=e^{\mp2it}(Y_2+iY_3).
\]
All integrals on $\C\times\TN$ are taken per unit area of $\C$.

\begin{definition}[Weighted Sobolev spaces]\label{def:weighted-spaces}
Let $a\ge 0$ be an integer and $\nu\in\R$. On $M_k$, let $g_0$ be the
metric of $\tau_0$, let $w$ be the weight from Section~\ref{subsec:weight},
and put $d\mu_\varepsilon=\varepsilon^{-1}\dvol_{g_0}$. For a bundle
$E$ of tensors or tuples of forms, $H^a_\nu(M_k;E)$, also written
$H^a_\nu(E)$, is the completion of smooth sections in the norm
\begin{equation}\label{eq:weighted-norm}
  \|\mathbf{u}\|_{H^a_\nu(M_k;E)}^2
    = \sum_{b=0}^a \int_{M_k}
      \bigl|w^{b-\nu}\nabla^b\mathbf{u}\bigr|_{g_0}^2\,
      w^{-3}\,d\mu_\varepsilon .
\end{equation}
Here $\nabla$ is the Levi--Civita connection of $g_0$ on the tensor bundles. When a symmetry is prescribed, we complete the smooth sections
with that symmetry.

On $\C\times\TN$, we complete the smooth invariant forms
whose support projects to a compact subset of $\TN$. With $R=|Y|$ on the base $\R^3$ of $\TN$ and $\nabla$ the product connection, the norm is
\[
  \|\mathbf{u}\|_{H^a_\nu(\C\times\TN)}^2
    = \sum_{b=0}^a\int_{\TN}
       (1+R)^{2b-2\nu-3}\,|\nabla^b\mathbf{u}|^2\,\dvol_{\TN}.
\]
For $a\ge0$ we use the duality
\[
  (H^a_\nu)^*=H^{-a}_{-3-\nu}
\]
under the $L^2$ pairing with respect to $d\mu_\varepsilon$ on $M_k$
and $\dvol_{\TN}$ on $\C\times\TN$.
\end{definition}

For $2\varepsilon\le t\le r_0/2$, the annulus
$\{t/2<r<2t\}$ lies in $\mathcal N_\varepsilon$ and $w\asymp t$ there.
The circle fibres have length $O(\varepsilon)$, so
\[
  \int_{\{t/2<r<2t\}}w^{-3}\,d\mu_\varepsilon
  \le C\varepsilon^{-1}t^{-3}\varepsilon
       \int_{t/2}^{2t}r^2\,dr\le C .
\]

A smooth invariant form $\mathbf u$ on $\C\times\TN$ has
\emph{order $\nu$ at infinity} if
\[
  |\nabla^b\mathbf u|=O(R^{\nu-b})\qquad (R\to\infty,\ b\ge0).
\]
In particular, a form of order $s=-15/8$ belongs to $H^a_{-5/3}$
for every $a\ge0$, since $s<-5/3$.

\subsection{Decaying harmonic forms on \texorpdfstring{$\C \times \TN$}{C x TN}}

\begin{lemma}\label{lem:TN-harm}
Every invariant harmonic form on $\C\times\TN$ tending to zero at
infinity is a constant multiple of $\kappa$ in degree two or of
$A\wedge\kappa$ in degree four, and vanishes in all other degrees.
\end{lemma}

\begin{proof}
A translation-invariant form on $\C\times\TN$ has a unique expansion
in $1,\bfe_1,\bfe_2,A$ with coefficients in the space of forms on $\TN$. Since
$\Delta$ acts on each coefficient by $\Delta_{\TN}$, we first determine
the decaying $S^1_K$-invariant harmonic forms on $\TN$.

By the maximum principle, such forms vanish in degrees zero and one.
Indeed, for a harmonic one-form $\xi_1$ the Weitzenb\"ock formula and
$\Ric(g_{\TN})=0$ give
\[
  \tfrac12\Delta_{\TN}|\xi_1|^2=-|\nabla\xi_1|^2 .
\]
Applying the Hodge star gives vanishing in degrees three and four. In degree
two the coefficients of the self-dual part in the parallel frame
$(\Theta_1,\Theta_2,\Theta_3)$ are decaying harmonic functions and
hence vanish.

Denote the anti-self-dual part by $\xi_2$. Since $\xi_2$
is $S^1_K$-invariant, we may write
\[
  \xi_2=\sum_{a=1}^3 u_a(Y)
    \bigl(\eta\wedge dY_a-V*_3dY_a\bigr),
  \qquad |\xi_2|^2=2\sum_{a=1}^3|u_a|^2.
\]
Put $u=(u_1,u_2,u_3)$. The Hodge Laplacian preserves
anti-self-duality.
Since
\[
  g_{\TN}^{-1}(dY_a,dY_b)=V^{-1}\delta_{ab},
\]
the equation $\Delta_{\TN}\xi_2=0$ takes the form
\[
  V^{-1}\Delta_3 u
  +\sum_{a=1}^3 B_a(Y)\partial_{Y_a}u+B_0(Y)u=0,
\]
where $\Delta_3$ acts componentwise and the $B_a$ are
matrix-valued functions. By~\eqref{eq:TN-model}
and~\eqref{eq:GH-eq}, their entries involve only
$V$, $V^{-1}$ and their derivatives. On $\{R\ge1\}$,
\[
  v_0\le V\le v_0+\tfrac12,
\]
and all derivatives of $V$ are uniformly bounded.
Thus the system is uniformly elliptic with uniformly
bounded coefficients and derivatives.

The interior gradient estimate on unit balls in $\R^3$
gives, for $R(x)\ge2$,
\[
  \begin{aligned}
    |d^*\xi_2(x)|
    &\le C\bigl(|\partial_Yu(Y(x))|+|u(Y(x))|\bigr)\\
    &\le C\sup_{|Y(q)-Y(x)|<1}|\xi_2(q)|
      \longrightarrow0
      \qquad(R(x)\to\infty).
  \end{aligned}
\]
Since $\Delta d^*\xi_2=d^*\Delta\xi_2=0$, the degree-one case
gives $d^*\xi_2=0$, and anti-self-duality then implies $d\xi_2=0$. Since
\[
  d(\iota_K\xi_2)=\calL_K\xi_2-\iota_Kd\xi_2=0,
\]
the basic form $\iota_K\xi_2$ descends to a closed one-form on
$\R^3\setminus\{0\}$. This space is simply connected, so we may write
$\iota_K\xi_2=d\varphi_0$ for a function $\varphi_0$ of $Y$.
By anti-self-duality,
\[
  \xi_2=\eta\wedge d\varphi_0-V*_3d\varphi_0,\qquad
  |\xi_2|^2=2|d\varphi_0|_{\R^3}^2.
\]
On $\R^3\setminus\{0\}$, \eqref{eq:GH-eq} and $\Delta_3V=0$ give
\[
  0=*_3\bigl(d\eta\wedge d\varphi_0-d(V*_3d\varphi_0)\bigr)
   =-V^{-1}\divop(V^2\nabla\varphi_0)
   =\Delta_3(V\varphi_0).
\]

Since $\xi_2$ is smooth at the nut, $|d\varphi_0|_{\R^3}$ is bounded
near $0$. Hence $\varphi_0$ extends continuously to $0$ and
\[
  \varphi_0(Y)=\varphi_0(0)+O(R),\qquad
  V\varphi_0-\frac{\varphi_0(0)}{2R}=O(1)\qquad(R\to0).
\]
At infinity $|d\varphi_0|_{\R^3}\to0$, so $\varphi_0=o(R)$.
By removability at $0$ and the sublinear Liouville theorem on $\R^3$,
$V\varphi_0-\varphi_0(0)/(2R)$ is constant. For some $c\in\R$,
\[
  \varphi_0=\varphi_0(0)+cV^{-1},\qquad
  \xi_2=-c\kappa
\]
by~\eqref{eq:kappa-def}.

The stabilizer of $i$ preserves $\kappa$ and $A$ but fixes no nonzero
one-form on $\C$. Thus only $\kappa$ and $A\wedge\kappa$ remain.
\end{proof}

\subsection{Weighted Fredholm property and right inverse \texorpdfstring{$\calT_\nu$}{Tnu}}

In Lemma~\ref{lem:TN-primitive} we solve $\Delta u=\beta$ first at
weight $\nu=1/3$ and then at $\nu=4/3$. 

For an integer $m\ge0$ and $\nu\in\R$,
let $H^m_\nu(\R^3\setminus\{0\})$ be the completion of
$C_c^\infty(\R^3\setminus\{0\})$ in the norm
\[
  \|f\|_{H^m_\nu(\R^3\setminus\{0\})}^2
  =\sum_{|\beta|\le m}\int_{\R^3\setminus\{0\}}
       R^{2|\beta|-2\nu-3}|\partial_Y^\beta f|^2\,dY .
\]

\begin{theorem}[{Bartnik~\cite[Theorem~1.7]{Bartnik}}]\label{thm:bartnik-end}
For every integer $a\ge0$ and every $\nu\in\R\setminus\Z$, the map
\[
  \Delta_3\colon H^{a+2}_\nu(\R^3\setminus\{0\})
    \longrightarrow H^a_{\nu-2}(\R^3\setminus\{0\})
\]
is an isomorphism. There exists $C_{a,\nu}>0$ such that every
$f\in H^{a+2}_\nu(\R^3\setminus\{0\})$ satisfies
\[
  \|f\|_{H^{a+2}_\nu(\R^3\setminus\{0\})}
  \le C_{a,\nu}\|\Delta_3 f\|_{H^a_{\nu-2}(\R^3\setminus\{0\})}.
\]
\end{theorem}

\begin{lemma}\label{lem:TN-fredholm}
For each $\nu \in \{1/3, 4/3\}$ and integer $a \ge 0$, the Hodge Laplacian
\[
  \Delta \colon H^{a+2}_\nu(\C \times \TN) \longrightarrow H^a_{\nu - 2}(\C \times \TN)
\]
on invariant forms is Fredholm.
\begin{enumerate}
  \item At $\nu = 1/3$, a form $\beta \in H^a_{-5/3}$ lies in $\im\Delta$ if and only if $\beta$ is $L^2$-orthogonal to $\kappa$ (degree $2$) and $A \wedge \kappa$ (degree $4$).
  \item At $\nu = 4/3$, $\Delta$ is surjective in every degree.
\end{enumerate}
The inverse of $\Delta$ on the $H^{a+2}_\nu$-orthogonal complement of
its kernel defines a bounded right inverse
\[
  \calT_\nu\colon \im\Delta\subset H^a_{\nu-2}
       \longrightarrow(\ker\Delta)^\perp\subset H^{a+2}_\nu .
\]
It preserves $(p,q)$-type and commutes with complex conjugation.
We suppress the dependence of $\calT_\nu$ on the Sobolev order $a$.
\end{lemma}

\begin{proof}
We first prove that the range is closed for $a=0$. Interior
estimates on rescaled annuli then reduce the case $a>0$ to this
one.

\smallskip
\noindent\emph{Step 1. Closed range for $a=0$.}
We compare $\Delta$ with the Euclidean Laplacian on the end.
For $R\ge1$ write an invariant form $u$ in the coframe
$(\bfe_1,\bfe_2,\eta,dY_1,dY_2,dY_3)$. Its coefficients depend only
on $Y$. Denote by $\partial_Y$ and $\Delta_3$ the Euclidean derivatives
and Laplacian applied to these coefficients. By~\eqref{eq:TN-model}
and~\eqref{eq:GH-eq},
\[
  \Delta u=V^{-1}\Delta_3u+
       O(R^{-2})\,\partial_Y u+O(R^{-3})\,u .
\]
Indeed, the connection coefficients involve $dV$ and $d\eta$, and
their derivatives of order $b$ are $O(R^{-2-b})$. Since $V\asymp1$
and $\dvol_{\TN}=V\eta\wedge dY_1\wedge dY_2\wedge dY_3$, the weighted
norms of $u$ are uniformly equivalent to those of its coefficients
on $\R^3$ for $R\ge1$.

Suppose first that $u$ is smooth and its coefficients are compactly
supported in $\{R>R_0\}$, with $R_0\ge1$. Extend the coefficients by
zero to $\R^3\setminus\{0\}$. Since $V^{-1}-v_0^{-1}=O(R^{-1})$,
\[
  R^{2-\nu}|(\Delta-v_0^{-1}\Delta_3)u|
  \le \frac{C}{R_0}\sum_{b=0}^2 R^{b-\nu}|\partial_Y^b u|.
\]
By Theorem~\ref{thm:bartnik-end} with $a=0$,
\[
  \|u\|_{H^2_\nu}
  \le C_\nu\|\Delta_3u\|_{H^0_{\nu-2}}
  \le C_\nu\|\Delta u\|_{H^0_{\nu-2}}
       + C_\nu R_0^{-1}\|u\|_{H^2_\nu}.
\]
Fix $R_0$ large enough to absorb the last term. For a general smooth
invariant $u$ with compact support in the $\TN$ directions, apply
the estimate to $\chi u$, where $\chi$ is a smooth radial cutoff,
zero for $R\le R_0$ and one for $R\ge2R_0$. Put $K_0=\{R\le3R_0\}$.
Since $[\Delta,\chi]$ has order one and is supported in
$\{R_0\le R\le2R_0\}$, the interior estimate gives
\[
  \|(1-\chi)u\|_{H^2}+\|[\Delta,\chi]u\|_{L^2}
  \le C\bigl(\|\Delta u\|_{L^2(K_0)}+\|u\|_{L^2(K_0)}\bigr).
\]
Using $\Delta(\chi u)=\chi\Delta u+[\Delta,\chi]u$ and density, we obtain
\[
  \|u\|_{H^2_\nu}
  \le C\bigl(\|\Delta u\|_{H^0_{\nu-2}}+\|u\|_{L^2(K_0)}\bigr)
  \qquad(u\in H^2_\nu).
\]
By Rellich's theorem, the restriction $H^2_\nu\to L^2(K_0)$ is compact.
Hence the kernel is finite-dimensional and the range is closed.

\smallskip
\noindent\emph{Step 2. Higher regularity.}
Suppose $u\in H^2_\nu$ and $\Delta u=\beta\in H^a_{\nu-2}$.
We show that $u\in H^{a+2}_\nu$. For $T_d=2^dR_0$, $d\ge0$,
consider the annuli
\[
  U_T=\{T<R<2T\},\qquad U_T'=\{T/2<R<4T\}\qquad(T=T_d).
\]
In the coordinates $z=Y/T$, the principal part of $T^2\Delta$ is
$-V(T|z|)^{-1}\sum_{c=1}^3\partial_{z_c}^2$. The coefficients have
uniform $C^a$ bounds on $\{1/2<|z|<4\}$. For the coefficients of $u$ in the coframe above,
\[
  \|u\|_{H^a_\nu(U_T)}
  \asymp T^{-\nu}\|u(T\,\cdot)\|_{H^a(1<|z|<2)} .
\]
The interior estimate for $T^2\Delta u=T^2\beta$ therefore gives
\[
  \|u\|_{H^{a+2}_\nu(U_T)}
  \le C\bigl(\|\beta\|_{H^a_{\nu-2}(U_T')}
              +\|u\|_{H^0_\nu(U_T')}\bigr),
\]
with $C$ independent of $d$. Each point lies in at most three
of the enlarged annuli, since $R/4<T_d<2R$ on $U_{T_d}'$.
Summing the squares over $d\ge0$ and using interior regularity on
$K_0$, we obtain
\[
  \|u\|_{H^{a+2}_\nu}
  \le C\bigl(\|\beta\|_{H^a_{\nu-2}}+\|u\|_{H^0_\nu}\bigr).
\]
Thus the kernel is independent of $a$ and
\[
  \Delta(H^{a+2}_\nu)=H^a_{\nu-2}\cap\Delta(H^2_\nu).
\]

\smallskip
\noindent\emph{Step 3. The cokernel.}
It remains to identify the annihilator of $\Delta(H^2_\nu)$.
By Definition~\ref{def:weighted-spaces},
\[
  (H^0_{\nu-2})^*=H^0_\mu,\qquad
  \mu=-3-(\nu-2)=-1-\nu .
\]
By formal self-adjointness,
a form $F\in H^0_\mu$ annihilates the range precisely when
$\Delta F=0$ in distributions. Indeed, averaging a test form over
$S^1_K$ and the stabilizer of $i$ preserves its pairing with $F$
and commutes with $\Delta$. By elliptic regularity, $F$ is smooth.

To apply Lemma~\ref{lem:TN-harm} we need decay of $F$.
Sobolev embedding on $\{1<|z|<2\}\subset\R^3$ and the annular
estimate of Step~2 with $a=0$ and weight $\mu$ give
\[
  T^{-\mu}\sup_{U_T}|F|
  \le C\|F\|_{H^2_\mu(U_T)}
  \le C'\|F\|_{H^0_\mu(U_T')}\longrightarrow0
  \qquad(T\to\infty).
\]
Since $\mu<0$, Lemma~\ref{lem:TN-harm} leaves only $\kappa$ and
$A\wedge\kappa$ in degrees two and four respectively. By~\eqref{eq:kappa-def},
\[
  \|\kappa\|^2_{H^0_\mu(R>1)}
  =\|A\wedge\kappa\|^2_{H^0_\mu(R>1)}
  \asymp\int_1^\infty R^{-2\mu-5}\,dR .
\]
The integral converges precisely when $\mu>-2$. Hence the annihilator of
$\Delta(H^2_\nu)$ is
\[
  \begin{cases}
    \spn\{\kappa,A\wedge\kappa\} & (\nu=1/3,\ \mu=-4/3),\\
    \{0\} & (\nu=4/3,\ \mu=-7/3).
  \end{cases}
\]
Since the range is closed at $a=0$, (1) and (2) hold for all $a$.

It follows that $\Delta$ is Fredholm at both weights. It maps
$(\ker\Delta)^\perp\subset H^{a+2}_\nu$ bijectively onto its
closed range, and the bounded inverse theorem gives $\calT_\nu$.
By the K\"ahler identities $\Delta$ preserves $(p,q)$-type, and it
commutes with complex conjugation. The type projections are parallel
and conjugation is isometric in $H^{a+2}_\nu$, so both preserve the
kernel and its orthogonal complement. The inverse $\calT_\nu$
therefore preserves type and commutes with conjugation.
\end{proof}

\subsection{Kernel of \texorpdfstring{$\calA_{\C \times \TN}$}{A} on \texorpdfstring{$\C \times \TN$}{C x TN}}\label{subsec:product-kernel}

Let $\tau_{\C\times\TN}$ be the structure in~\eqref{eq:C-TN-SU3}.
Write $\omega=A+\Theta_1$ and $\Omega=\bfe\wedge(\Theta_2+i\Theta_3)$.
We use the bundles $E^1_{\C\times\TN}$ and $E^2_{\C\times\TN}$ of
Section~\ref{subsec:symbol} and~\eqref{eq:E2-def}. Since $\omega$ and
$\Omega$ are parallel, componentwise exterior differentiation defines
\[
  P_{\C\times\TN}=d|_{E^1_{\C\times\TN}}\colon
  \Gamma(E^1_{\C\times\TN})\longrightarrow\Gamma(E^2_{\C\times\TN}).
\]
Let $P_{\C\times\TN}^*$ denote its formal adjoint for the product metric,
with integration per unit area of $\C$. Put
\begin{equation}\label{eq:A-TN-def}
  \calA_{\C \times \TN} F := \bigl(P_{\C \times \TN}^* F,\, dF\bigr),
  \qquad F \in \Gamma(E^2_{\C \times \TN}).
\end{equation}

\begin{lemma}\label{lem:TN-primitive}
Let $a\ge2$ be an integer and $F=(f,g,h,f_5)\in H^a_{-5/3}(E^2_{\C\times\TN})$
a smooth invariant tuple. Suppose that
\[
  dF=0,\qquad
  \langle g+ih,A\wedge\kappa\rangle_{L^2(\TN)}=0 .
\]
Then there exists an invariant tuple $U\in H^{a+1}_{-2/3}(E^1_{\C\times\TN})$
such that
\[
  P_{\C\times\TN}U=F,\qquad |U|=O(R^{-2/3})\quad(R\to\infty).
\]
\end{lemma}

\begin{proof}
We seek $U=(\phi,\Rea\psi_{\C},\Ima\psi_{\C},\omega\wedge\phi)$ with
\[
  d\psi_{\C}=\mathfrak b:=g+ih,\qquad d\phi=f.
\]
Then $d(\omega\wedge\phi)=\omega\wedge f=f_5$ by~\eqref{eq:E2-def}.
By Section~\ref{subsec:symbol}, $\psi_{\C}$ must have type $(3,0)+(2,1)$.
Once we have chosen $\psi_{\C}$, the same algebraic conditions determine
both the $(2,0)+(0,2)$-part and the trace of $\phi$.

To check decay we use the Sobolev inequality of Step~3 in the
proof of Lemma~\ref{lem:TN-fredholm}. For any invariant
$u\in H^2_\gamma$ and large $T$,
\[
  T^{-\gamma}\sup_{T<R<2T}|u|
     \le C_\gamma\|u\|_{H^2_\gamma(T<R<2T)} .
\]

\smallskip
\noindent\emph{Step 1. Solving $d\psi_{\C}=\mathfrak b$.}
By~\eqref{eq:E2-def} and $dF=0$,
\[
  \mathfrak b=\mathfrak b^{3,1}+\mathfrak b^{2,2},\qquad
  \bar\partial\mathfrak b^{2,2}=0,\qquad
  \bar\partial\mathfrak b^{3,1}=-\partial\mathfrak b^{2,2}.
\]
We first solve $\bar\partial\psi^{2,1}=\mathfrak b^{2,2}$ and then
$\bar\partial\psi^{3,0}=\mathfrak b^{3,1}-\partial\psi^{2,1}$.
For both equations we use the same formula. Let $\beta\in H^a_{-5/3}$
be an invariant $\bar\partial$-closed four-form orthogonal to
$A\wedge\kappa$. Lemma~\ref{lem:TN-fredholm}(1)
and the K\"ahler identities give
\[
  \calT_{1/3}\beta\in H^{a+2}_{1/3},\qquad
  \Delta(\bar\partial\calT_{1/3}\beta)
  =\bar\partial\beta=0 .
\]
The five-form $\bar\partial\calT_{1/3}\beta\in H^{a+1}_{-2/3}$ decays
and hence vanishes by Lemma~\ref{lem:TN-harm}. Thus
\[
  \bar\partial(2\bar\partial^*\calT_{1/3}\beta)
   =(\Delta-2\bar\partial^*\bar\partial)\calT_{1/3}\beta=\beta .
\]

Since $A\wedge\kappa$ has type $(2,2)$, the orthogonality hypothesis
on $\mathfrak b$ applies to $\mathfrak b^{2,2}$. Put
\[
  \psi^{2,1}=2\bar\partial^*\calT_{1/3}\mathfrak b^{2,2},
  \qquad \mathfrak b_1=\mathfrak b^{3,1}-\partial\psi^{2,1}.
\]
Now $\mathfrak b_1\in H^a_{-5/3}$ is orthogonal to $A\wedge\kappa$
by type and
\[
  \bar\partial\mathfrak b_1
  =\bar\partial\mathfrak b^{3,1}+\partial\mathfrak b^{2,2}=0 .
\]
Taking $\beta=\mathfrak b_1$ gives
$\psi^{3,0}=2\bar\partial^*\calT_{1/3}\mathfrak b_1$ with
$\bar\partial\psi^{3,0}=\mathfrak b_1$. Hence
\[
  \psi_{\C}=\psi^{3,0}+\psi^{2,1}\in H^{a+1}_{-2/3},\qquad
  d\psi_{\C}=\mathfrak b_1+\partial\psi^{2,1}+\mathfrak b^{2,2}
           =\mathfrak b .
\]

\smallskip
\noindent\emph{Step 2. Solving $d\phi_1=f-d\phi_0$.}
By Section~\ref{subsec:symbol}, $\psi_{\C}$ determines a unique real
$(2,0)+(0,2)$-form $\phi_0$ satisfying
$\phi_0\wedge\Omega+\omega\wedge\psi_{\C}=0$.
Since $\omega$ and $\Omega$ are parallel, $\phi_0\in H^{a+1}_{-2/3}$.
Set $f_0=f-d\phi_0\in H^a_{-5/3}$. Then
\[
  df_0=0,\qquad
  f_0\wedge\Omega=f\wedge\Omega+\omega\wedge\mathfrak b=0
\]
by~\eqref{eq:E2-def}. Thus $f_0$ is real of type $(2,1)+(1,2)$.

We first construct a real two-form $\phi_1$ satisfying
$d\phi_1=f_0$. In Step~3 we modify $\phi_1$ by an exact
form to obtain a solution of type $(1,1)$. 
By Lemma~\ref{lem:TN-fredholm}(1) in degree three,
\[
  \Delta\calT_{1/3}f_0=f_0,\qquad
  \Delta(d\calT_{1/3}f_0)=df_0=0 .
\]
The four-form $d\calT_{1/3}f_0\in H^{a+1}_{-2/3}$ decays and hence
is a multiple of $A\wedge\kappa$ by Lemma~\ref{lem:TN-harm}. Since
$A\wedge\kappa$ is coclosed, the real two-form
$\phi_1=d^*\calT_{1/3}f_0\in H^{a+1}_{-2/3}$ satisfies
\[
  d\phi_1=(\Delta-d^*d)\calT_{1/3}f_0=f_0 .
\]

\smallskip
\noindent\emph{Step 3. Correcting the type of $\phi_1$.}
If $\lambda$ is a $(1,0)$-form with $\partial\lambda=\phi_1^{2,0}$,
subtracting $d(\lambda+\bar\lambda)$ from $\phi_1$ removes the
$(2,0)$- and $(0,2)$-parts without changing $d\phi_1$.
Since $\partial\phi_1^{2,0}=f_0^{3,0}=0$,
Lemma~\ref{lem:TN-fredholm}(2) gives
\[
  \calT_{4/3}\phi_1^{2,0}\in H^{a+3}_{4/3},\qquad
  \Delta(\partial\calT_{4/3}\phi_1^{2,0})
    =\partial\phi_1^{2,0}=0.
\]
Write $\partial\calT_{4/3}\phi_1^{2,0}=c_0\Omega$.
As $\Omega$ is parallel, $c_0\in H^{a+2}_{1/3}$ is harmonic.
The sublinear growth of $c_0$ shows that it is constant.
By invariance and the estimate at the start of the proof,
\[
  V^{-1}\Delta_3 c_0=\Delta_{\TN}c_0=0\quad(R>0),\qquad
  |c_0|=O(R^{1/3})\quad(R\to\infty).
\]
Since $c_0$ is smooth on $\TN$, it is bounded near the nut.
Thus $c_0$, viewed as a function of $Y$, extends harmonically across
$0\in\R^3$ and is constant by the sublinear Liouville theorem.
Hence $\partial^*(c_0\Omega)=0$, and the K\"ahler identities give
\[
  \lambda=2\partial^*\calT_{4/3}\phi_1^{2,0}\in H^{a+2}_{1/3},
  \qquad
  \partial\lambda=(\Delta-2\partial^*\partial)\calT_{4/3}\phi_1^{2,0}
  =\phi_1^{2,0}.
\]
It follows that $\phi_2=\phi_1-d(\lambda+\bar\lambda)\in H^{a+1}_{-2/3}$
is real of type $(1,1)$ and satisfies $d\phi_2=f_0$.

\smallskip
\noindent\emph{Step 4. The trace of $\phi$.}
Write $\psi^{3,0}=c_3\Omega$. The remaining condition is
$\Lambda_\omega\phi=2\Rea c_3$. Put $d^c=i(\bar\partial-\partial)$.
Adding $dd^c\varphi$ to $\phi_0+\phi_2$ changes the trace by
$-\Delta\varphi$ and preserves both the $(2,0)+(0,2)$-part and the
exterior derivative. By Lemma~\ref{lem:TN-fredholm}(2), the function
\[
  \varphi=\calT_{4/3}\bigl(\Lambda_\omega(\phi_0+\phi_2)-2\Rea c_3\bigr)
       \in H^{a+3}_{4/3}
\]
is real. For $\phi=\phi_0+\phi_2+dd^c\varphi$ we have
\[
  \begin{aligned}
    \Lambda_\omega\phi&=\Lambda_\omega(\phi_0+\phi_2)-\Delta\varphi
       =2\Rea c_3,\\
    \phi\wedge\Omega&=\phi_0\wedge\Omega=-\omega\wedge\psi_{\C},\\
    d\phi&=d\phi_0+f_0=f,\qquad d(\omega\wedge\phi)=\omega\wedge f=f_5 .
  \end{aligned}
\]
Hence, by Section~\ref{subsec:symbol},
\[
  U\in H^{a+1}_{-2/3}(E^1_{\C\times\TN}),\qquad
  P_{\C\times\TN}U=F .
\]
The Sobolev estimate at the start of the proof gives $|U|=O(R^{-2/3})$.
\end{proof}

\begin{proposition}\label{prop:TN-ker}
The invariant solutions of $\calA_{\C\times\TN}F=0$ of order
$s=-15/8$ at infinity form a two-dimensional real vector space.
A basis is given by the tuples $F=(f,g,h,f_5)$ with $f=f_5=0$ and
\begin{equation}\label{eq:TN-sources}
  g + ih = A \wedge \kappa \qquad \text{or} \qquad g + ih = i A \wedge \kappa.
\end{equation}
Under the reflection~\eqref{eq:TN-refl} induced by $W$ in
Proposition~\ref{prop:W-lift}, the $W$-symmetric subspace is
$\R(0,0,A\wedge\kappa,0)$.
\end{proposition}

\begin{proof}
By Section~\ref{subsec:TN-kappa}, $\kappa$ is a closed, coclosed
primitive $(1,1)$-form. Hence
\[
  \omega\wedge A\wedge\kappa=A\wedge\Theta_1\wedge\kappa=0,\qquad
  d(A\wedge\kappa)=d^*(A\wedge\kappa)=0 .
\]
The tuples in~\eqref{eq:TN-sources} therefore belong to
$E^2_{\C\times\TN}$ and satisfy $dF=P_{\C\times\TN}^*F=0$.
By~\eqref{eq:kappa-def} they have order $-2$ at infinity.

Conversely, suppose that $F=(f,g,h,f_5)$ is an invariant solution of
order $s=-15/8$. Since $s<-5/3$, we have $F\in H^a_{-5/3}$ for every
$a\ge0$. Subtracting real multiples of the two tuples
in~\eqref{eq:TN-sources}, we may assume
$\langle g+ih,A\wedge\kappa\rangle_{L^2(\TN)}=0$.
By Lemma~\ref{lem:TN-primitive}, $F=P_{\C\times\TN}U$ with
$|U|=O(R^{-2/3})$. Since $P_{\C\times\TN}^*F=0$, integration by parts
on $\{R\le R_1\}$ gives
\[
  \begin{aligned}
    \int_{R\le R_1}|F|^2\,\dvol_{\TN}
    &=\int_{R\le R_1}\langle dU,F\rangle\,\dvol_{\TN}\\
    &\le C\int_{R=R_1}|U|\,|F|\,dS
     \le C R_1^{2+s-2/3}=C R_1^{-13/24}\longrightarrow0 .
  \end{aligned}
\]
Here $dS$ is the measure induced by $g_{\TN}$ on $\{R=R_1\}$,
whose volume is $O(R_1^2)$ by~\eqref{eq:TN-model}. Thus $F=0$
after the subtraction.

Finally, the reflection~\eqref{eq:TN-refl} induced by $W$ reverses both
$A$ and $\kappa$, and therefore preserves $A\wedge\kappa$.
The $W$-symmetry requires $g$ to be odd and $h$ to be even.
Thus only the real span of $(0,0,A\wedge\kappa,0)$ remains.
\end{proof}

\section{Uniform right inverse on \texorpdfstring{$M_k$}{Mk}}\label{sec:inverse}

In this section and in Proposition~\ref{prop:nonlinear-sol} we work
with $G_k$-invariant sections on $M_k$. On $E^1_{\tau_0}$,
$E^2_{\tau_0}$ and $E^3$ we require the first two components to be
odd under $W$ and the last two to be even. We fix
\[
  m=10,\qquad \delta=-\tfrac18,\qquad s=-2-\delta=-\tfrac{15}{8}.
\]
Thus $-2<s<-5/3$ and $1+3\delta>0$. Under the
$L^2(d\mu_\varepsilon)$ pairing, Definition~\ref{def:weighted-spaces}
gives
\[
  (H^b_{\delta-1})^*=H^{-b}_s,\qquad
  (H^b_\delta)^*=H^{-b}_{s-1}
  \qquad (b=m,m+1).
\]
For fixed $k$ we also have $H^{m+1}(M_k)\hookrightarrow C^7(M_k)$.

\subsection{The estimate on the neck}\label{subsec:neck-estimate}

Put $t_d=2^d\varepsilon$ for $d\in\Z$, where $\varepsilon=1/k$.
On $M_k$ we use the scales $t_2,\ldots,t_{d_k}$, with
\[
  t_2=4\varepsilon,\qquad r_0/4\le t_{d_k}<r_0/2 .
\]
Set
\[
  I_k=\{(\mathrm{cap},\pm)\}\cup
      \{(d,\pm):2\le d\le d_k\}\cup\{\mathrm{ext}\}.
\]
For $\alpha\in I_k$ define the open sets $\mathcal U_\alpha$
and the scales $w_\alpha$ by
\[
  \begin{array}{ll}
    \mathcal U_{\mathrm{cap},\pm}=\widehat U_\pm\cap\{r<4\varepsilon\},
       & w_\alpha=\varepsilon,\\[2pt]
    \mathcal U_{d,\pm}=\widehat U_\pm\cap\{t_d/2<r<2t_d\},
       & w_\alpha=t_d,\\[2pt]
    \mathcal U_{\mathrm{ext}}=\{r>r_0/4\},
       & w_\alpha=1 .
  \end{array}
\]
Since $t_{d+1}=2t_d$,
\[
  \bigcup_{d=2}^{d_k}(t_d/2,2t_d)=(2\varepsilon,2t_{d_k}),\qquad
  t_d/2<r<2t_d\ \Longleftrightarrow\ r/2<t_d<2r .
\]
The first annulus overlaps the cap and the last overlaps
$\mathcal U_{\mathrm{ext}}$. Each point lies in at most two annuli
and hence in at most three sets of the cover. On $\mathcal U_\alpha$
we have $w\asymp w_\alpha$. Using fixed cutoffs in $r/t_d$ on the
annuli, choose a smooth radial partition of unity
$\{\psi_\alpha\}_{\alpha\in I_k}$ subordinate to the cover with
\[
  w_\alpha^a|\nabla^a\psi_\alpha|_{g_0}\le C_a
  \qquad(a\ge0)
\]
uniformly in $k$ and $\alpha$.

For $b>0$ choose $q\in\Z$ with $t_q\le b<t_{q+1}$. The annular
scales on either side of $b$ satisfy
\[
  t_{q-h}=2^{-h}t_q,\qquad
  t_{q+1+h}=2^h t_{q+1}\qquad(h\ge0).
\]
Including the two caps and the exterior gives, for every $\gamma>0$,
\[
  \begin{aligned}
    \sum_{\alpha:\,w_\alpha\le b} w_\alpha^\gamma
       &\le 3b^\gamma+2t_q^\gamma\sum_{h\ge0}2^{-h\gamma}
        \le C_\gamma b^\gamma,\\
    \sum_{\alpha:\,w_\alpha>b} w_\alpha^{-\gamma}
       &\le 3b^{-\gamma}+2t_{q+1}^{-\gamma}\sum_{h\ge0}2^{-h\gamma}
        \le C_\gamma b^{-\gamma}.
  \end{aligned}
\]

Below, $E$ denotes one of the bundles
$E^1_{\tau_0}$, $E^2_{\tau_0}$, $E^3$, or one of the
full bundles of forms
\[
  \Lambda^2\oplus\Lambda^3\oplus\Lambda^3\oplus\Lambda^4,
  \qquad
  \Lambda^3\oplus\Lambda^4\oplus\Lambda^4\oplus\Lambda^5
\]
containing $E^1_{\tau_0}$ and $E^2_{\tau_0}$, respectively.
We equip each bundle with the metric induced by $g_0$. For a smooth invariant section $\mathbf v$ on
$\mathcal U_\alpha$ and an integer $a\ge0$, we define
$\|\mathbf v\|_{a,\alpha}$ as follows. Since $\SU(2)$ acts transitively on $\Sigma_\pm$, every
$\SU(2)$-invariant section $\mathbf v$ on $\mathcal D_k^\pm$
is determined by its values along the four-dimensional
disk fibre over $\Sigma_\pm(i)=(i,e^{i\theta_\pm})$. Choose the Hopf frame as in~\eqref{eq:R-eps-def}.

\emph{On $\mathcal U_{\mathrm{cap},\pm}$}, evaluate
$\mathcal R_{\varepsilon,\pm}\mathbf v$ at $0\in\C$, retaining all
components on $T_0\C\oplus T\TN$. With $\nabla_{\TN}$ acting in the
$\TN$ directions, set
\[
  \|\mathbf v\|_{a,\alpha}^2
  =\sum_{b=0}^a\int_{\{R<4\}}
   |\nabla_{\TN}^b\mathcal R_{\varepsilon,\pm}\mathbf v|_{g_{\C\times\TN}}^2
   \,\dvol_{\TN}.
\]

\emph{On $\mathcal U_{d,\pm}$}, put
\[
  t=t_d,\qquad y=tz,\qquad
  z\in A_1:=\{z\in\R^3:1/2<|z|<2\}.
\]
For each $p$-form $\gamma$ in $\mathbf v$, take the coefficients of
$t^{-p}\gamma$ at $y=tz$ in the coframe
\[
  t^{-1}\bigl(\bfe_1,\bfe_2,\sqrt{v_0}\,dy_1,
         \sqrt{v_0}\,D_{\mathrm{base}}y_2,\sqrt{v_0}\,D_{\mathrm{base}}y_3,
         v_0^{-1/2}\varepsilon\eta_{\mathrm{in}}\bigr).
\]
Denote this tuple of coefficients by $\mathbf v_{(d)}(z)$. It is independent of
the circle coordinate by $S^1_K$-invariance. Set
\[
  \|\mathbf v\|_{a,\alpha}^2
  =\sum_{|\beta|\le a}\int_{A_1}|\partial_z^\beta\mathbf v_{(d)}|^2\,dz.
\]

\emph{On $\mathcal U_{\mathrm{ext}}$}, we use the identification of
Section~\ref{subsec:exterior}. More generally, on $\pi_k^{-1}(U)$
for $U\subset Q^\circ$ open, write
\[
  \begin{aligned}
    \mathbf v&=\pi_k^*\mathbf v_{\mathrm{hor}}
       +\eta_\varepsilon\wedge\pi_k^*\mathbf v_{\mathrm{vert}},\\
    \mathbf v_H&=\pi_Q^*\mathbf v_{\mathrm{hor}}
       +\eta_0\wedge\pi_Q^*\mathbf v_{\mathrm{vert}}.
  \end{aligned}
\]
For $U=\{r>r_0/4\}\subset Q^\circ$ we have
$\mathcal U_{\mathrm{ext}}=\pi_k^{-1}(U)$, and we set
\[
  \|\mathbf v\|_{a,\mathrm{ext}}
     =\|\mathbf v_H\|_{H^a(\pi_Q^{-1}(U),g_H)} .
\]

We now define the local norms of negative order.
Let $\langle\cdot,\cdot\rangle_{0,\alpha}$ denote the
$L^2$ inner product associated with the local norm
$\|\cdot\|_{0,\alpha}$. Explicitly,
\[
  \langle\mathbf v,\varphi\rangle_{0,\alpha}
  =
  \begin{cases}
    \displaystyle
    \int_{\{R<4\}}
    \langle\mathcal R_{\varepsilon,\pm}\mathbf v,
           \mathcal R_{\varepsilon,\pm}\varphi
    \rangle_{g_{\C\times\TN}}\,\dvol_{\TN},
      &\alpha=(\mathrm{cap},\pm),\\[10pt]
    \displaystyle
    \int_{A_1}
    \langle\mathbf v_{(d)},\varphi_{(d)}\rangle_{\mathrm{Euc}}\,dz,
      &\alpha=(d,\pm),\\[10pt]
    \displaystyle
    \int_{\pi_Q^{-1}(U)}
    \langle\mathbf v_H,\varphi_H\rangle_{g_H}\,\dvol_{g_H},
      &\alpha=\mathrm{ext}.
  \end{cases}
\]
In the first integral we evaluate both rescaled tuples at
$0\in\C$, retaining all components on $T_0\C\oplus T\TN$.

For every positive integer $b$, define
\[
  \|\mathbf v\|_{-b,\alpha}
  =\sup_{\varphi\ne0}
    \frac{|\langle\mathbf v,\varphi\rangle_{0,\alpha}|}
         {\|\varphi\|_{b,\alpha}},
\]
where the supremum is taken over all nonzero smooth
sections $\varphi$ of $E$ compactly supported in
$\mathcal U_\alpha$ and satisfying the same symmetry
conditions as $\mathbf v$.

\begin{auxlemma}[Comparison of norms]\label{lem:local-norms}
For $a\in\Z$, $\nu\in\R$ and $\mathbf u\in H^a_\nu(M_k;E)$,
\begin{equation}\label{eq:local-equiv}
  \|\mathbf u\|_{H^a_\nu(M_k;E)}^2
  \asymp\sum_{\alpha\in I_k} w_\alpha^{-2\nu}
    \|\psi_\alpha\mathbf u\|_{a,\alpha}^2 .
\end{equation}
The same holds with $\mathbf u|_{\mathcal U_\alpha}$ in place of
$\psi_\alpha\mathbf u$. If $\supp\mathbf u\subset\pi_k^{-1}(K)$
for $K\Subset Q^\circ$, then, extending $\mathbf u_H$ by zero,
\[
  \|\mathbf u\|_{H^a_\nu(M_k;E)}\asymp\|\mathbf u_H\|_{H^a(H,g_H)} .
\]
For fixed $a,\nu$ and $K$ the constants are uniform for large $k$.
\end{auxlemma}

\begin{proof}
\emph{Nonnegative orders.}
Let $\mathbf v,\varphi$ be smooth invariant sections supported in
$\mathcal U_\alpha$. For $a\ge0$ we show
\[
  \|\mathbf v\|_{H^a_\nu}
  \asymp w_\alpha^{-\nu}\|\mathbf v\|_{a,\alpha} .
\]
\emph{On $\mathcal U_{\mathrm{cap},\pm}$}, we have $g_0=g_{\mathrm{in}}$.
In the coordinates of Lemma~\ref{lem:cap-rescaling}, $\alpha_i(i)=0$.
Hence at $0\in\C$ the metric $\varepsilon^{-2}\Phi_{\varepsilon,\pm}^*g_0$
equals $g_{\C\times\TN}$ on $T_0\C\oplus T\TN$. By~\eqref{eq:inner-forms},
in the fibre coordinates $(u,v)=\sqrt\varepsilon\,(u',v')$,
\[
  \dvol_{g_0}=\tfrac16\mu_{S^2}\,\varepsilon^4\dvol_{\TN},\qquad
  \varepsilon^{-3}d\mu_\varepsilon=\tfrac16\mu_{S^2}\,\dvol_{\TN}.
\]
By $\SU(2)$-invariance,
\[
  \varepsilon^{-3}\langle\mathbf v,\varphi\rangle_{d\mu_\varepsilon}
  =\frac{2\pi}{3}\int_{R<4}
    \langle\mathcal R_{\varepsilon,\pm}\mathbf v,\mathcal R_{\varepsilon,\pm}\varphi
    \rangle_{g_{\C\times\TN}}\,\dvol_{\TN}.
\]
Use left multiplication by $p(n)$ to translate a smooth frame of forms
from the fibre over $\Sigma_\pm(i)$ to the fibre over $\Sigma_\pm(n)$. The components of $\mathbf v$ in this
frame are independent of $n$. The rescaled metric, the change of frame
and their inverses have uniformly bounded derivatives by
Lemma~\ref{lem:cap-rescaling}. Comparing covariant derivatives with
coordinate derivatives in $(u',v')$ gives
\[
  \|\mathbf v\|_{H^a_\nu}^2\asymp
  \varepsilon^{-2\nu}\sum_{b=0}^a\int_{R<4}
  |\nabla_{\TN}^b\mathcal R_{\varepsilon,\pm}\mathbf v|^2_{g_{\C\times\TN}}\,\dvol_{\TN}.
\]

\emph{On $\mathcal U_{d,\pm}$}, the projection $\pi_k$ has circle
fibres. By~\eqref{eq:inner-forms} and $y=tz$,
\[
  (\pi_k)_*\dvol_{g_{\mathrm{in}}}
     =\tfrac{2\pi\varepsilon}{6}V\,\mu_{S^2}\,dy,\qquad dy=t^3\,dz .
\]
Thus
\[
  t^{-3}\langle\mathbf v,\varphi\rangle_{d\mu_\varepsilon}
  =\frac{4\pi^2}{3}\int_{A_1}
    \left(v_0+\frac{\varepsilon}{2t|z|}\right)
    \left.\left(\sqrt{\det(g_{\mathrm{in}}^{-1}g_0)}
          \,\langle\mathbf v,\varphi\rangle_{g_0}\right)\right|_{n=i,\,y=tz}dz .
\]
In the coframe defining $\mathbf v_{(d)}$, the coefficients of
$\mathbf v$ depend only on $z$. Since $t\ge4\varepsilon$, the functions
$(v_0+\varepsilon/(2t|z|))^{\pm1}$ and all their derivatives
are uniformly bounded on $A_1$. By Lemmas~\ref{lem:mismatch} and~\ref{lem:approx},
the matrices of $t^{-2}g_{\mathrm{in}}$ and $t^{-2}g_0$
in the rescaled coframe defining $\mathbf v_{(d)}$ are
uniformly equivalent to the identity and have uniformly
bounded derivatives of every order on $A_1$.
Hence the function $\sqrt{\det(g_{\mathrm{in}}^{-1}g_0)}$,
the matrix representing the $g_0$-inner product on coefficient
tuples, and their inverses all have uniformly bounded derivatives
of every order on $A_1$.
The orthogonal projections onto $E^1_{\tau_0}$ and $E^2_{\tau_0}$
depend smoothly on $\tau_0$. Comparing covariant derivatives for
$t^{-2}g_0$ with derivatives in $z$ therefore gives
\[
  \|\mathbf v\|_{H^a_\nu}^2
  \asymp t^{-2\nu}\sum_{|\beta|\le a}
             \int_{A_1}|\partial_z^\beta\mathbf v_{(d)}|^2\,dz .
\]

\emph{On $\pi_k^{-1}(U)$}, with $U\Subset Q^\circ$ fixed and $k$
sufficiently large, $w\asymp1$ and $g_0=\tilde g_H$. We have
\[
  (\pi_k)_*d\mu_\varepsilon
  =\frac{2\pi}{\sqrt{v_0}}\dvol_{g_Q}
  =(\pi_Q)_*\dvol_{g_H}.
\]
The substitution $\eta_\varepsilon\mapsto\eta_0$ preserves pointwise
inner products. In the lifted coordinates of Step~2 of
Lemma~\ref{lem:approx} the connection forms differ by
$\varepsilon s_{\calS}^*\eta_{\calS}$. Hence
\[
  \langle\mathbf v,\varphi\rangle_{d\mu_\varepsilon}
  =\langle\mathbf v_H,\varphi_H\rangle_H,\qquad
  \|\mathbf v\|_{H^a_\nu}\asymp\|\mathbf v_H\|_{H^a(H,g_H)} .
\]
This applies to $\mathcal U_{\mathrm{ext}}$ and to sections supported
over a fixed compact set $K\subset U$.

For a general section $\mathbf u$, the same comparisons on each
$\mathcal U_\alpha$ identify $w_\alpha^{-2\nu}\|\mathbf u\|_{a,\alpha}^2$,
up to uniform constants, with the integral in~\eqref{eq:weighted-norm}
over $\mathcal U_\alpha$. Summing over the cover proves the estimate for restrictions.
Since at most three cutoffs overlap and $\sum_\alpha\psi_\alpha=1$,
the product rule gives~\eqref{eq:local-equiv}.

\emph{Negative orders.}
Let $a=-b<0$ and $\mu=-3-\nu$. Take smooth invariant test sections
$\varphi_\alpha$ compactly supported in $\mathcal U_\alpha$.
We first compare the global pairing with respect to
$d\mu_\varepsilon$ with the local $L^2$ pairing
$\langle\cdot,\cdot\rangle_{0,\alpha}$ used to define
the negative-order norms. On the caps and the exterior,
the integration formulas above give
\[
  w_\alpha^{-3}
  \langle\mathbf v,\varphi_\alpha\rangle_{d\mu_\varepsilon}
  =
  \begin{cases}
    \dfrac{2\pi}{3}
    \langle\mathbf v,\varphi_\alpha\rangle_{0,\alpha},
      &\alpha=(\mathrm{cap},\pm),\\[6pt]
    \langle\mathbf v,\varphi_\alpha\rangle_{0,\alpha},
      &\alpha=\mathrm{ext}.
  \end{cases}
\]

On an annulus $\mathcal U_{d,\pm}$, put $t=t_d$ and
$y=tz$. Let $G_\alpha(z)$ be the positive self-adjoint
endomorphism of the coefficient space of $E$ representing
the $g_0$-inner product relative to the Euclidean inner
product, so that
\[
  \left.\langle\mathbf v,\varphi_\alpha\rangle_{g_0}
  \right|_{n=i,\,y=tz}
  =
  \langle\mathbf v_{(d)}(z),
  G_\alpha(z)(\varphi_\alpha)_{(d)}(z)\rangle_{\mathrm{Euc}}.
\]
Writing
\[
  J_\alpha(z)=
  \frac{4\pi^2}{3}
  \left(v_0+\frac{\varepsilon}{2t|z|}\right)
  \left.\sqrt{\det(g_{\mathrm{in}}^{-1}g_0)}
  \right|_{n=i,\,y=tz},
\]
we obtain
\[
  t^{-3}\langle\mathbf v,\varphi_\alpha\rangle_{d\mu_\varepsilon}
  =
  \int_{A_1}
  \langle\mathbf v_{(d)},
  J_\alpha G_\alpha(\varphi_\alpha)_{(d)}
  \rangle_{\mathrm{Euc}}\,dz.
\]

By the estimates above, $J_\alpha^{\pm1}$ and
$G_\alpha^{\pm1}$ have uniformly bounded $C^b$ norms
on $A_1$. Both inner products and the density
are invariant under the stabilizer action. Thus replacing
$(\varphi_\alpha)_{(d)}$ by
$J_\alpha G_\alpha(\varphi_\alpha)_{(d)}$ preserves
the prescribed symmetries and compact support, and changes
the $H^b(A_1)$ norm by at most a uniform factor in either
direction. The pairing identities extend to distributional
sections by duality. Thus in all three cases
\[
  \sup_{\|\varphi_\alpha\|_{b,\alpha}\le1}
    |\langle\mathbf u,\varphi_\alpha\rangle_{d\mu_\varepsilon}|
  \asymp w_\alpha^3
      \|\mathbf u\|_{-b,\alpha} .
\]

Take either $\lambda_\alpha=\psi_\alpha$ for every $\alpha$ or
$\lambda_\alpha=1$ for every $\alpha$. In both cases
\[
  \varphi=\sum_\alpha\lambda_\alpha
    \frac{\psi_\alpha\varphi}{\sum_\beta\lambda_\beta\psi_\beta},
  \qquad \sum_\beta\lambda_\beta\psi_\beta\ge\tfrac13 .
\]
By the positive-order estimates and the product rule,
\[
  \begin{aligned}
    \Big\|\sum_\alpha\lambda_\alpha\varphi_\alpha\Big\|_{H^b_\mu}^2
    &\le C\sum_\alpha w_\alpha^{-2\mu}\|\varphi_\alpha\|_{b,\alpha}^2,\\
    \sum_\alpha w_\alpha^{-2\mu}
    \left\|\frac{\psi_\alpha\varphi}{\sum_\beta\lambda_\beta\psi_\beta}
    \right\|_{b,\alpha}^2
    &\le C\|\varphi\|_{H^b_\mu}^2 .
  \end{aligned}
\]
Hence
\[
  \begin{aligned}
    \|\mathbf u\|_{H^{-b}_\nu}
    &\asymp\sup_{\sum_\alpha w_\alpha^{-2\mu}\|\varphi_\alpha\|_{b,\alpha}^2\le1}
       \left|\sum_\alpha
       \langle\lambda_\alpha\mathbf u,\varphi_\alpha\rangle_{d\mu_\varepsilon}\right|\\
    &\asymp\left(\sum_\alpha w_\alpha^{2(\mu+3)}
       \|\lambda_\alpha\mathbf u\|_{-b,\alpha}^2
       \right)^{1/2},\qquad \mu+3=-\nu .
  \end{aligned}
\]

Finally, for $\supp\mathbf u\subset\pi_k^{-1}(K)$ choose an invariant
$\chi_K\in C_c^\infty(Q^\circ)$ equal to one near $K$. Then
\[
  (\chi_K\circ\pi_k)\mathbf u=\mathbf u,\qquad
  (\chi_K\circ\pi_Q)\mathbf u_H=\mathbf u_H .
\]
The two cutoffs act boundedly on $H^b_\mu(M_k)$ and $H^b(H,g_H)$,
uniformly in $k$. On $H$ we may average the test sections over
$\langle\SU(2)\times S^1_Z,W_H\rangle$ with the prescribed signs,
since the action is isometric. The exterior comparison on a fixed
$U\Subset Q^\circ$ containing $\supp\chi_K$ applies to both dual norms.
\end{proof}

To rule out concentration on the neck, we estimate $F$ there
in terms of $\calA F$ and the values of $F$ at the two ends.

\begin{lemma}\label{lem:neck-est}
There are $L>8$ and $0<r_{\mathrm{out}}<r_0/8$ such that the
following estimates hold for $F\in H^{-m}_s(E^2_{\tau_0})$ and
all sufficiently large $k$, with constants independent of $k$.
\begin{enumerate}
  \item If $\supp F\subset\{L\varepsilon<r<r_{\mathrm{out}}\}$, then
  \[
    \|F\|_{H^{-m}_s}\le C\|\calA F\|_{H^{-m-1}_{s-1}} .
  \]
  \item For general $F$,
  \begin{equation}\label{eq:neck-bound}
    \|\chi_{\mathrm{neck}}F\|_{H^{-m}_s}
    \le C\bigl(\|\calA F\|_{H^{-m-1}_{s-1}}
           +\|\chi_{\mathrm{end}}F\|_{H^{-m-1}_s}\bigr).
  \end{equation}
  Here $\chi_{\mathrm{neck}}$ and $\chi_{\mathrm{end}}$ are smooth
  radial cutoffs satisfying
  \[
    \begin{aligned}
      \chi_{\mathrm{neck}}&=1
        \quad\text{on }\{2L\varepsilon\le r\le r_{\mathrm{out}}/2\},\\
      \supp\chi_{\mathrm{neck}}
        &\subset\{L\varepsilon<r<r_{\mathrm{out}}\},\\[3pt]
      \chi_{\mathrm{end}}&=1
        \quad\text{on }\supp(d\chi_{\mathrm{neck}}),\\
      \supp\chi_{\mathrm{end}}
        &\subset\{L\varepsilon/2<r<3L\varepsilon\}
           \cup\{r_{\mathrm{out}}/3<r<2r_{\mathrm{out}}\}.
    \end{aligned}
  \]
  The constant $C$ may depend on uniform bounds for the $w$-scaled
  derivatives of the two cutoffs.
\end{enumerate}
\end{lemma}

We prove~(1) by comparison with a flat model.
Recall that on each annulus $\mathcal U_{d,\pm}$ we write
$t=t_d$ and $y=tz$. By $\SU(2)$- and $S^1_K$-invariance,
a section $F$ is determined on this annulus by the coefficient
tuple $F_{(d)}(z)$. Since $\calA$ is a first-order
operator, the rescaled operator is $t\calA$.

We show in the proof of Lemma~\ref{lem:neck-est} that,
after identifying the form bundles with those of the flat model,
the coefficients of $t\calA$ in the $z$-coordinates differ from
those of a constant-coefficient operator $\calA_{\mathrm f}$
by $O(t+\varepsilon/t)$ in $C^{m+1}(A_1)$.
On the neck this error can be made uniformly small by choosing
$r_{\mathrm{out}}$ sufficiently small and $L$ sufficiently large.
We first prove the analogue of~(1) for $\calA_{\mathrm f}$
on $\R^3\setminus\{0\}$.

\begin{lemma}\label{lem:flat-neck-estimate}
Let $\tau_{\mathrm f}$ be the flat structure on $\C\times\R^3\times S^1$
given by~\eqref{eq:TN-model} and~\eqref{eq:C-TN-SU3} with
$V=v_0$ and $\eta=d\vartheta_{\mathrm f}$, where $\vartheta_{\mathrm f}\in\R/2\pi\Z$.
Write $E^1_{\mathrm f},E^2_{\mathrm f}$ for the form bundles of
Section~\ref{subsec:symbol} at $\tau_{\mathrm f}$. On tuples whose
coefficients depend only on $y\in\R^3$, put
\[
  \calA_{\mathrm f}G=\bigl((d|_{E^1_{\mathrm f}})^*G,\,dG\bigr).
\]
Use the weight $|y|$ and the dual pairing with respect to $dy$.
For $m=10$, $s=-15/8$ and every
$G\in C_c^\infty(\R^3\setminus\{0\};E^2_{\mathrm f})$,
\begin{equation}\label{eq:neck-flat-estimate}
  \|G\|_{H^{-m}_s}\le C\|\calA_{\mathrm f}G\|_{H^{-m-1}_{s-1}} .
\end{equation}
\end{lemma}

\begin{proof}
By duality it suffices to solve $\calA_{\mathrm f}^*\mathbf v=\varphi$
with $\|\mathbf v\|_{H^{m+1}_\delta}\le C\|\varphi\|_{H^m_{\delta-1}}$
for every compactly supported smooth test section $\varphi$.
We reduce this to a sequence of scalar Poisson equations.

Let $N=\operatorname{rank}E^2_{\mathrm f}$. At a real covector $\zeta$
of the flat product, let $\sigma(\zeta)$ be the Fourier symbol of
$G\mapsto((d|_{E^1_{\mathrm f}})^*G,dG)$ in all six variables.
By Lemma~\ref{lem:symbol}, the symbol is injective for $\zeta\ne0$.
Since it is $\SU(3)$-equivariant and $\SU(3)$ acts transitively on
the unit covectors, $\det(\sigma(\zeta)^*\sigma(\zeta))$ is
positive and constant on the unit sphere. For a covector
$\xi=\sum_a\xi_a\,dy_a$ on $\R^3$, homogeneity gives
\[
  |\xi|_{g_{\tau_{\mathrm f}}}^2=v_0^{-1}\sum_a\xi_a^2,\qquad
  \det\bigl(\sigma(\xi)^*\sigma(\xi)\bigr)
    =c\Bigl(\sum_a\xi_a^2\Bigr)^N,\qquad c>0 .
\]
In a constant orthonormal frame the entries of
$\calA_{\mathrm f}^*\calA_{\mathrm f}$ are commuting differential operators.
By the matrix identity $M\operatorname{adj}(M)=(\det M)\id$,
\[
  B_{\mathrm f}:=c^{-1}\calA_{\mathrm f}\operatorname{adj}
       (\calA_{\mathrm f}^*\calA_{\mathrm f}),\qquad
  \calA_{\mathrm f}^*B_{\mathrm f}=\Delta_3^N\id ,
\]
where $\Delta_3$ is the nonnegative Euclidean Laplacian.

We can therefore take $\mathbf v=B_{\mathrm f}u$ once we have solved
$\Delta_3^N u=\varphi$. For $1\le b\le N$ put
\[
  a=m+2b-2,\qquad \nu=\delta-1+2b=-\tfrac98+2b\notin\Z .
\]
By Theorem~\ref{thm:bartnik-end} applied successively to each component,
there exists $u$ such that
\[
  \Delta_3^N u=\varphi,\qquad
  \|u\|_{H^{m+2N}_{\delta-1+2N}}
     \le C\|\varphi\|_{H^m_{\delta-1}} .
\]
Since $B_{\mathrm f}$ is a homogeneous constant-coefficient operator of order $2N-1$,
\[
  \|B_{\mathrm f}u\|_{H^{m+1}_{\delta}}
  \le C\|u\|_{H^{m+2N}_{\delta-1+2N}}
  \le C\|\varphi\|_{H^m_{\delta-1}} .
\]
Since $s=-2-\delta$, integration by parts gives
\[
  |\langle G,\varphi\rangle_{dy}|
  =|\langle\calA_{\mathrm f}G,B_{\mathrm f}u\rangle_{dy}|
  \le C\|\calA_{\mathrm f}G\|_{H^{-m-1}_{s-1}}
        \|\varphi\|_{H^m_{\delta-1}} .
\]
Taking the supremum over $\|\varphi\|_{H^m_{\delta-1}}\le1$
proves~\eqref{eq:neck-flat-estimate}.
\end{proof}

\begin{proof}[Proof of Lemma~\ref{lem:neck-est}]
\emph{(1) Sections supported in the neck.}
Take $F$ smooth, $L>8$ and $r_{\mathrm{out}}<r_0/8$. It suffices to
work near one of $\Sigma_\pm$, since the two tubes are disjoint.
On each $\mathcal U_{d,\pm}$ meeting $\supp F$,
\[
  t=t_d,\qquad
  \tfrac12 L\varepsilon<t<2r_{\mathrm{out}},\qquad
  t+\varepsilon/t\le2(r_{\mathrm{out}}+L^{-1}).
\]

Identify the coframe defining $\mathbf v_{(d)}$ with the orthonormal
coframe of $\tau_{\mathrm f}$ in Lemma~\ref{lem:flat-neck-estimate},
in the order
\[
  \bigl(\bfe_1,\bfe_2,\sqrt{v_0}\,dy_1,\sqrt{v_0}\,dy_2,
          \sqrt{v_0}\,dy_3,v_0^{-1/2}d\vartheta_{\mathrm f}\bigr).
\]
Here $\bfe_1,\bfe_2$ are the coordinate covectors on $\C$.
By~\eqref{eq:mismatch} and~\eqref{eq:raw-glue}--\eqref{eq:tau0-def},
in the coordinates of Lemma~\ref{lem:mismatch} with $y=tz$,
\[
  V-v_0=\frac{\varepsilon}{2t|z|},\qquad
  \|(\tau_0)_{(d)}-\tau_{\mathrm f}\|_{C^{m+2}(A_1)}\le C(t+\varepsilon/t).
\]
For $h=1,2$ let $J_h:E^h_{\tau_0}\to E^h_{\mathrm f}$ be the restriction
of the flat orthogonal projection. For $t+\varepsilon/t$ sufficiently
small, $J_h$ is invertible and $J_h^{\pm1}$ are uniformly bounded in
$C^{m+2}$. On the normal space at $\Sigma_\pm(i)$ set
\[
  G(tz)=J_2 F_{(d)}(z),\qquad
  T(tz)=(J_1\oplus\id)(\calA F)_{(d)}(z),
\]
where $\id$ acts on $E^3$. The coefficients of $t^{-p}\gamma$ in
the rescaled coframe are those of $\gamma$ in the unscaled coframe.
Hence neither definition depends on the choice of annulus at $y$.
Extend both tuples by zero to $\R^3$.

We claim that on $A_1$,
\[
  \begin{aligned}
    t\bigl(T(tz)-(\calA_{\mathrm f}G)(tz)\bigr)
      &=\sum_{a=1}^3 c_{a,t}(z)\partial_{z_a}[G(tz)]
         +c_{0,t}(z)G(tz),\\
    \sum_{a=0}^3\|c_{a,t}\|_{C^{m+1}(A_1)}
      &\le C(t+\varepsilon/t).
  \end{aligned}
\]
Indeed, $t\partial_{y_a}=\partial_{z_a}$ and
$P^*F=\Pi^1_0D^*F$. For a smooth function $f$,
\[
  [\calA,f]F
    =\bigl(-\Pi^1_0\iota_{(df)^{\sharp_{g_0}}}F,\,df\wedge F\bigr).
\]
Since $\alpha_i(i)=0$, we have $D_{\mathrm{base}}y_a=dy_a$
over $\Sigma_\pm(i)$. Hence the first-order coefficients
\[
  c_{a,t}=(J_1\oplus\id)[\calA,y_a]J_2^{-1}
                       -[\calA_{\mathrm f},y_a]\qquad(1\le a\le3)
\]
satisfy the claimed bound by smooth dependence on $\tau_0$.

For the zeroth-order coefficient, the algebraic terms of $tD^*$ and
$t\sfQ$ are $O(t)$. Differentiating the metric coefficients and $J_2^{-1}$
in the rescaled coframe gives $O(t+\varepsilon/t)$ in $C^{m+1}$.
The formulas in the proof of Lemma~\ref{lem:variations}(1) hold
on $A_1$ since $t/2\ge\varepsilon$. They give
\[
  \begin{aligned}
  \|d(t^{-1}\bfe)\|_{C^{m+1}}+
    \sum_{a=1}^3\|d(t^{-1}D_{\mathrm{base}}y_a)\|_{C^{m+1}}
       &\le Ct^2,\\
  \|d((\varepsilon/t)\eta_{\mathrm{in}})\|_{C^{m+1}}
       &\le C(t+\varepsilon/t).
  \end{aligned}
\]
This proves the bound for $c_{0,t}$.

\emph{Summation over the annuli.}
For $b=m,m+1$ we use the pairing with respect to $dz$ and write
\[
  H^b_0(A_1)=\overline{C_c^\infty(A_1)}^{\,H^b(A_1)},\qquad
  H^{-b}(A_1)=(H^b_0(A_1))^* .
\]
The local norms of Lemma~\ref{lem:local-norms} use invariant test sections.
To compare them with $H^{-b}(A_1)$, average a test tuple $\varphi$ over the
stabilizer of $\Sigma_\pm(i)$ in $\langle G_k,W\rangle$, with the
prescribed signs for $W$. The stabilizer acts by orthogonal maps on
$z$ and on the coframe, and $J_1,J_2$ commute with these actions.
For $U=G(t\cdot)$ or $T(t\cdot)$ the average $\bar\varphi$ therefore satisfies
\[
  \langle U,\bar\varphi\rangle_{dz}=\langle U,\varphi\rangle_{dz},
  \qquad \|\bar\varphi\|_{H^b(A_1)}\le C_b\|\varphi\|_{H^b(A_1)} .
\]
The averaged tuple extends by $\SU(2)$-translation to the whole annulus.
Since the transposes of $J_h^{\pm1}$ are uniformly bounded on
$H^b_0(A_1)$ for $b\le m+1$, Lemma~\ref{lem:local-norms} applied
to the restrictions gives
\[
  \begin{aligned}
   \|F\|_{H^{-m}_s}^2
      &\asymp \sum_{d=2}^{d_k} t_d^{-2s}\|G(t_d\cdot)\|_{H^{-m}(A_1)}^2,\\
   \|\calA F\|_{H^{-m-1}_{s-1}}^2
      &\asymp \sum_{d=2}^{d_k} t_d^{2(1-s)}\|T(t_d\cdot)\|_{H^{-m-1}(A_1)}^2 .
  \end{aligned}
\]
Since $\supp F\subset\{L\varepsilon<r<r_{\mathrm{out}}\}$,
every annulus meeting $\supp F$ satisfies
\[
  t_2=4\varepsilon
  <\tfrac12 L\varepsilon<t_d
  <2r_{\mathrm{out}}<r_0/4\le t_{d_k}.
\]
Both $G$ and $T$ vanish outside the corresponding region in
$\R^3$. Hence extending the two sums above to all $d\in\Z$
adds only zero terms.

We compare these sums with the weighted Sobolev norms on
$\R^3\setminus\{0\}$. For $b=m,m+1$ and $\nu\in\R$, we have
\begin{equation}\label{eq:euclidean-negative-norm}
\|U\|_{H^{-b}_\nu(\R^3\setminus\{0\})}^2
  \asymp
  \sum_{d\in\Z}t_d^{-2\nu}
     \|U(t_d\cdot)\|_{H^{-b}(A_1)}^2 .
\end{equation}

Indeed, put $\mu=-3-\nu$. Since the annuli $t_d A_1$
have bounded overlap and $|y|\asymp t_d$ on $t_d A_1$,
the change of variables $y=t_dz$ gives
\[
  \|\varphi\|_{H^b_\mu(\R^3\setminus\{0\})}^2
  \asymp
  \sum_{d\in\Z}t_d^{-2\mu}
     \|\varphi(t_d\cdot)\|_{H^b(A_1)}^2 .
\]
Using a smooth partition of unity subordinate to these annuli,
as in the proof of Lemma~\ref{lem:local-norms}, we may therefore
compute the dual norm with test functions of the form $\varphi(y)=\sum_{d\in\Z}\varphi_d(y/t_d),\
 \varphi_d\in C_c^\infty(A_1),$
with only finitely many nonzero terms and
\[
  \sum_{d\in\Z}t_d^{-2\mu}
       \|\varphi_d\|_{H^b(A_1)}^2\le1,
\]
up to a uniform constant. Since
\[
  \langle U,\varphi\rangle_{dy}
  =\sum_{d\in\Z}t_d^3
     \langle U(t_d\cdot),\varphi_d\rangle_{dz},
\]
duality gives~\eqref{eq:euclidean-negative-norm}.

Applying this equivalence to $(U,b,\nu)=(G,m,s)$ and
$(T,m+1,s-1)$ gives
\[
  \begin{aligned}
    \|F\|_{H^{-m}_s(M_k)}
    &\asymp
    \|G\|_{H^{-m}_s(\R^3\setminus\{0\})},\\
    \|\calA F\|_{H^{-m-1}_{s-1}(M_k)}
    &\asymp
    \|T\|_{H^{-m-1}_{s-1}(\R^3\setminus\{0\})}.
  \end{aligned}
\]

By duality, $\partial_{z_a}:H^{-m}(A_1)\to H^{-m-1}(A_1)$ is
bounded. Thus the coefficient estimates give
\[
  t^{1-s}\|(\calA_{\mathrm f}G)(t\cdot)-T(t\cdot)\|_{H^{-m-1}(A_1)}
  \le C(t+\varepsilon/t)t^{-s}\|G(t\cdot)\|_{H^{-m}(A_1)} .
\]
Since $t_d+\varepsilon/t_d\le2(r_{\mathrm{out}}+L^{-1})$ whenever
$t_d A_1$ meets $\supp G$, summing the squared estimates over $d$ and
using~\eqref{eq:neck-flat-estimate} gives
\[
  \begin{aligned}
    \|F\|_{H^{-m}_s}
    &\le C\|G\|_{H^{-m}_s(\R^3\setminus\{0\})}
     \le C\|\calA_{\mathrm f}G\|_{H^{-m-1}_{s-1}(\R^3\setminus\{0\})}\\
    &\le C_1\|\calA F\|_{H^{-m-1}_{s-1}}
       +C_2(r_{\mathrm{out}}+L^{-1})\|F\|_{H^{-m}_s}.
  \end{aligned}
\]
The constant $C_2$ is independent of the number of annuli.
Choose $r_{\mathrm{out}}$ small and $L$ large enough that
$C_2(r_{\mathrm{out}}+L^{-1})\le1/2$. Absorbing the last term
and using density proves~(1).

\emph{(2) General sections.}
Apply~(1) to $\chi_{\mathrm{neck}}F$. The derivative of the cutoff
is supported at the two ends, where $\chi_{\mathrm{end}}=1$. Thus
\[
  \calA(\chi_{\mathrm{neck}}F)
  =\chi_{\mathrm{neck}}\calA F
      +[\calA,\chi_{\mathrm{neck}}](\chi_{\mathrm{end}}F).
\]
By the commutator formula and the cutoff bounds,
\[
  \|t[\calA,\chi_{\mathrm{neck}}]\|_{C^{m+1}(A_1)}\le C,\qquad
  t^{1-s}t^{-1}=t^{-s}.
\]
The commutator has order zero. Lemma~\ref{lem:local-norms} therefore
bounds its contribution by $C\|\chi_{\mathrm{end}}F\|_{H^{-m-1}_s}$,
which gives~\eqref{eq:neck-bound}.
\end{proof}

\subsection{The right inverse}\label{subsec:right-inverse}

Set
\[
  L_0(U, B) = P U + \Pi_0 \sfQ^* B
\]
on $H^{m+1}_\delta(E^1_{\tau_0})\oplus H^{m+1}_\delta(E^3)$.
For the two variations $h_\pm$ of Lemma~\ref{lem:variations}
and $t=(t_+,t_-)\in\R^2$, put
\begin{equation}\label{eq:L-def}
  \begin{aligned}
    \calL(U, B, t)
      &= L_0\bigl(U + \varepsilon^\delta(t_+ h_+ + t_- h_-),\, B\bigr) \\
      &= P U + \Pi_0 \sfQ^* B + \varepsilon^\delta\bigl(t_+ P h_+ + t_- P h_-\bigr).
  \end{aligned}
\end{equation}
For fixed $k$, the sections $h_\pm$ belong to $H^{m+1}_\delta(E^1_{\tau_0})$,
so $\calL$ and $L_0$ have the same image. By Lemma~\ref{lem:variations}(1)
and~\eqref{eq:local-equiv},
\[
  \|\varepsilon^\delta P h_\pm\|_{H^m_{\delta-1}}\le C .
\]
The choice $s=-2-\delta$ gives $\varepsilon^{\delta+2+s}=1$
in the pairings with $P h_\pm$ in Step~4 below.

\begin{proposition}\label{prop:right-inverse}
For all sufficiently large $k$, the bounded linear operator
\[
  \calL \colon H^{m+1}_\delta(E^1_{\tau_0}) \oplus H^{m+1}_\delta(E^3) \oplus \R^2 \longrightarrow H^m_{\delta - 1}(E^2_{\tau_0})
\]
defined by~\eqref{eq:L-def} admits a bounded right inverse $S_\varepsilon$ whose operator norm is bounded independently of $k$.
\end{proposition}

\begin{proof}
Under the $L^2(d\mu_\varepsilon)$ pairing, the transpose of $\calL$ is
\[
  F\longmapsto\bigl(P^*F,\,\sfQ F,\,
    \varepsilon^\delta\langle P h_+,F\rangle_{d\mu_\varepsilon},\,
    \varepsilon^\delta\langle P h_-,F\rangle_{d\mu_\varepsilon}\bigr).
\]
By Hilbert space duality it suffices to prove that for every
$F\in H^{-m}_s(E^2_{\tau_0})$,
\begin{equation}\label{eq:dual-est}
  \begin{aligned}
    \|F\|_{H^{-m}_s} \le C \Bigl(&\|\calA F\|_{H^{-m-1}_{s-1}}
      + \varepsilon^\delta\bigl|\langle P h_+, F\rangle_{d\mu_\varepsilon}\bigr| + \varepsilon^\delta\bigl|\langle P h_-, F\rangle_{d\mu_\varepsilon}\bigr|\Bigr),
  \end{aligned}
\end{equation}
with $C$ independent of $k$. See Figure~\ref{fig:weights-obstruction}
for the choices of weights.
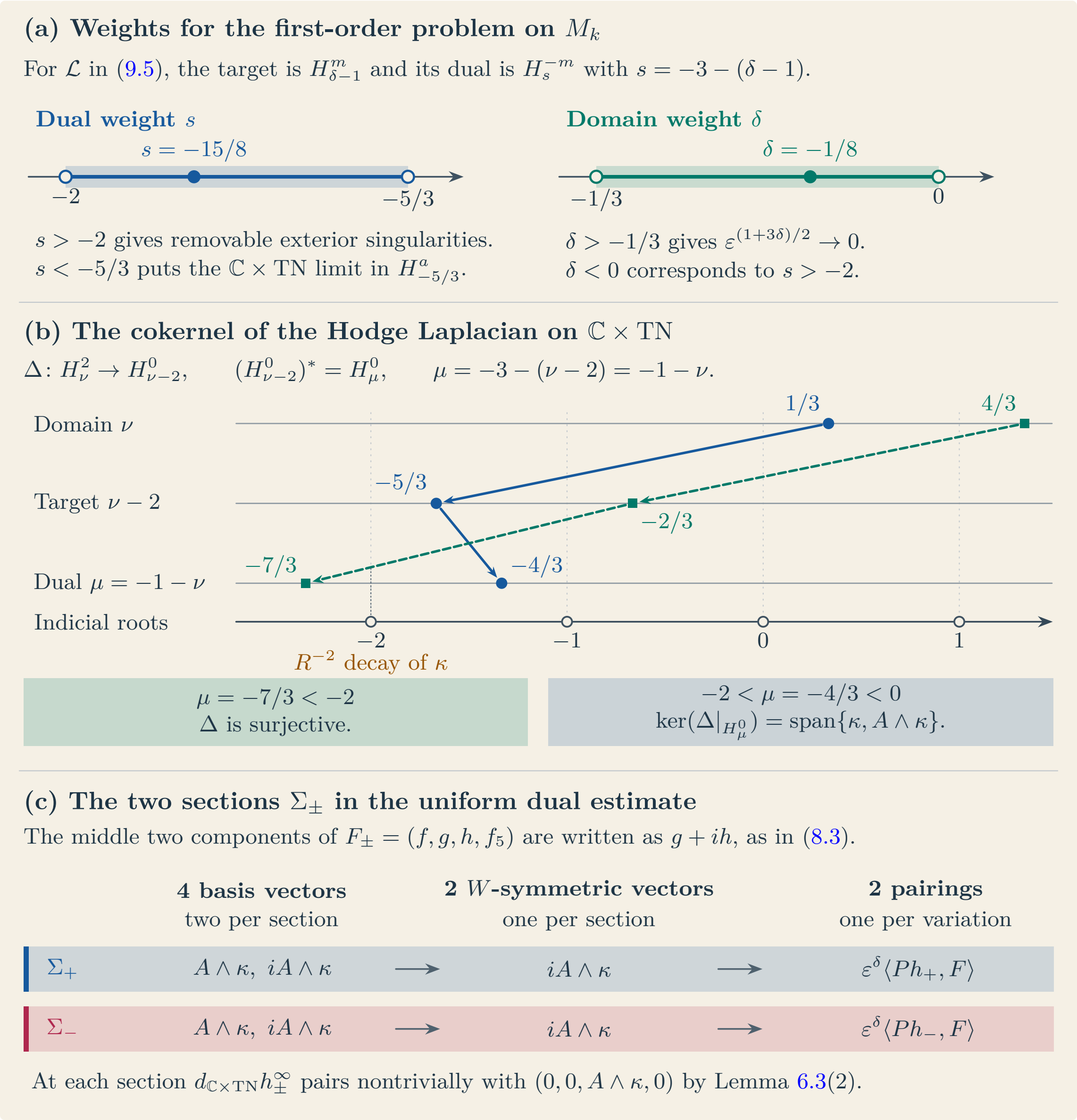
\begin{figure}[!htbp]
\centering
\begingroup
\definecolor{wtPaper}{HTML}{F5F0E5}
\definecolor{wtInk}{HTML}{1D3445}
\definecolor{wtBlue}{HTML}{16599D}
\definecolor{wtRed}{HTML}{AF284E}
\definecolor{wtTeal}{HTML}{007969}
\definecolor{wtOchre}{HTML}{965300}
\begin{tikzpicture}[x=1cm,y=1cm,>=Stealth,font=\footnotesize,
  text=wtInk,inner sep=1.5pt,line cap=round,line join=round,
  head/.style={anchor=west,font=\small\bfseries},
  lefttext/.style={anchor=west},level/.style={wtInk!50,line width=.5pt},
  traceA/.style={wtBlue,line width=1pt,-{Stealth[length=4.4pt]}},
  traceB/.style={wtTeal,line width=1pt,dash pattern=on 3pt off 1.5pt,-{Stealth[length=4.4pt]}}]
  \path[use as bounding box] (0,0) rectangle (15.1,15.7);
  \fill[wtPaper,rounded corners=2pt] (0,0) rectangle (15.1,15.7);
  \node[head] at (.27,15.29) {(a) Weights for the first-order problem on $M_k$};
  \node[lefttext] at (.27,14.73)
    {For $\calL$ in~\eqref{eq:L-def}, the target is $H^m_{\delta-1}$ and its dual is $H^{-m}_s$ with $s=-3-(\delta-1)$.};
  \node[lefttext,text=wtBlue] at (.44,14.02) {\textbf{Dual weight $s$}};
  \node[lefttext,text=wtTeal] at (7.88,14.02) {\textbf{Domain weight $\delta$}};
  \foreach \base/\col/\lo/\hi/\here/\pick in
    {.0/wtBlue/{-2}/{-5/3}/2.72/{s=-15/8},7.44/wtTeal/{-1/3}/{0}/3.92/{\delta=-1/8}}{
    \begin{scope}[shift={(\base,0)}]
      \fill[\col!18!wtPaper] (.92,13.08) rectangle (5.72,13.38);
      \draw[wtInk!85,->,line width=.65pt] (.40,13.23) -- (6.50,13.23);
      \draw[\col,line width=1.45pt] (.92,13.23) -- (5.72,13.23);
      \foreach \pos/\mark in {.92/\lo,5.72/\hi}{
        \draw[\col,fill=wtPaper,line width=.85pt] (\pos,13.23) circle[radius=2.4pt];
        \node[below] at (\pos,13.12) {$\mark$};}
      \fill[\col] (\here,13.23) circle[radius=2.6pt];
      \node[above,text=\col] at (\here,13.38) {$\pick$};
    \end{scope}}
  \node[lefttext] at (.43,12.33) {$s>-2$ gives removable exterior singularities.};
  \node[lefttext] at (.43,11.90) {$s<-5/3$ puts the $\C\times\TN$ limit in $H^a_{-5/3}$.};
  \node[lefttext] at (7.87,12.33) {$\delta>-1/3$ gives $\varepsilon^{(1+3\delta)/2}\to0$.};
  \node[lefttext] at (7.87,11.90) {$\delta<0$ corresponds to $s>-2$.};
  \draw[wtInk!28] (.27,11.47)--(14.83,11.47);

  \node[head] at (.27,11.04) {(b) The cokernel of the Hodge Laplacian on $\C\times\TN$};
  \node[lefttext] at (.27,10.51)
    {$\Delta\colon H^2_\nu\to H^0_{\nu-2}$,\qquad $(H^0_{\nu-2})^*=H^0_\mu$,\qquad $\mu=-3-(\nu-2)=-1-\nu$.};
  \def\plotx#1{10.70+2.75*(#1)}
  \foreach \rootval in {-2,-1,0,1}{
    \draw[wtInk!27,dotted] ({\plotx{\rootval}},7.04) -- ({\plotx{\rootval}},9.93);}
  \foreach \y/\lbl in {9.77/{Domain $\nu$},8.65/{Target $\nu-2$},7.53/{Dual $\mu=-1-\nu$}}{
    \node[lefttext] at (.41,\y) {\lbl};
    \draw[level] (3.31,\y)--(14.75,\y);}
  \foreach \dom/\tgt/\du/\col/\style in
       {{1/3}/{-5/3}/{-4/3}/wtBlue/traceA,{4/3}/{-2/3}/{-7/3}/wtTeal/traceB}{
    \draw[\style,shorten <=2.8pt,shorten >=2.8pt] ({\plotx{\dom}},9.77)--({\plotx{\tgt}},8.65);
    \draw[\style,shorten <=2.8pt,shorten >=2.8pt] ({\plotx{\tgt}},8.65)--({\plotx{\du}},7.53);
    \foreach \y/\w in {9.77/\dom}{
      \node[anchor=south east,text=\col,inner sep=1.2pt]
        at ({\plotx{\w}-.07},\y+.06) {$\w$};}
  }
  \foreach \y/\w in {9.77/{1/3},8.65/{-5/3},7.53/{-4/3}}{
    \fill[wtBlue] ({\plotx{\w}},\y) circle[radius=2.25pt];}
  \foreach \y/\w in {9.77/{4/3},8.65/{-2/3},7.53/{-7/3}}{
    \fill[wtTeal] ({\plotx{\w}-.065},\y-.065) rectangle ({\plotx{\w}+.065},\y+.065);}
  \node[anchor=south east,text=wtBlue] at ({\plotx{-5/3}-.07},8.71) {$-5/3$};
  \node[anchor=north west,text=wtTeal] at ({\plotx{-2/3}+.05},8.60) {$-2/3$};
  \node[anchor=south west,text=wtBlue] at ({\plotx{-4/3}+.06},7.55) {$-4/3$};
  \node[anchor=south east,text=wtTeal] at ({\plotx{-7/3}-.06},7.55) {$-7/3$};
  \draw[wtInk!75,densely dotted] ({\plotx{-2}},6.99) -- ({\plotx{-2}},7.74);
  \draw[wtInk!90,->,line width=.65pt] (3.31,6.99)--(14.76,6.99);
  \foreach \rootval in {-2,-1,0,1}{
    \draw[wtInk!85,fill=wtPaper,line width=.7pt] ({\plotx{\rootval}},6.99) circle[radius=2pt];
    \node[below] at ({\plotx{\rootval}},6.89) {$\rootval$};}
  \node[lefttext] at (.42,6.99) {Indicial roots};
  \node[text=wtOchre] at ({\plotx{-2}},6.42) {$R^{-2}$ decay of $\kappa$};
  \fill[wtTeal!19!wtPaper] (.33,5.25) rectangle (7.40,6.20);
  \fill[wtBlue!19!wtPaper] (7.69,5.25) rectangle (14.77,6.20);
  \node[align=center] at (3.865,5.73)
    {$\mu=-7/3<-2$\\$\Delta$ is surjective.};
  \node[align=center] at (11.23,5.73)
    {$-2<\mu=-4/3<0$\\$\ker(\Delta|_{H^0_\mu})=\spn\{\kappa,A\wedge\kappa\}$.};
  \draw[wtInk!28] (.27,4.90)--(14.83,4.90);

  \node[head] at (.27,4.45) {(c) The two sections $\Sigma_\pm$ in the uniform dual estimate};
  \node[lefttext] at (.27,3.96)
    {The middle two components of $F_\pm=(f,g,h,f_5)$ are written as $g+ih$, as in~\eqref{eq:TN-sources}.};
  \node at (3.67,3.23) {\textbf{4 basis vectors}};
  \node at (8.12,3.23) {\textbf{2 $W$-symmetric vectors}};
  \node at (12.98,3.23) {\textbf{2 pairings}};
  \node at (3.67,2.79) {two per section};
  \node at (8.12,2.79) {one per section};
  \node at (12.98,2.79) {one per variation};
  \foreach \y/\pmode/\colour in {2.12/+/wtBlue,1.28/-/wtRed}{
    \fill[\colour!17!wtPaper] (.33,\y-.315) rectangle (14.77,\y+.315);
    \fill[\colour] (.33,\y-.315) rectangle (.40,\y+.315);
    \node[text=\colour] at (.88,\y) {$\Sigma_{\pmode}$};
    \node at (3.68,\y) {$A\wedge\kappa,\ iA\wedge\kappa$};
    \draw[->,wtInk!78,line width=.65pt] (5.55,\y)--(6.17,\y);
    \node at (8.12,\y) {$iA\wedge\kappa$};
    \draw[->,wtInk!78,line width=.65pt] (10.07,\y)--(10.69,\y);
    \node at (12.88,\y) {$\varepsilon^\delta\langle Ph_{\pmode},F\rangle$};}
  \node[lefttext] at (.38,.52) {At each section $d_{\C\times\TN}h_\pm^\infty$ pairs nontrivially with $(0,0,A\wedge\kappa,0)$ by Lemma~\ref{lem:variations}(2).};
\end{tikzpicture}
\endgroup
\caption{The weight intervals and the adjoint kernels on $\C\times\TN$ in the gluing argument. In (a) the shift $-3$ in the dual weight arises from the three normal variables. In (b) the horizontal scale is common to all three rows.
The indicial roots shown are those of $\Delta_3$. Since $|\kappa|\asymp R^{-2}$ and the Taub--NUT volume
grows as $R^2\,dR$, the two decaying forms $\kappa$ and $A\wedge\kappa$ lie in $H^0_\mu$ precisely for $\mu>-2$. In (c) the
$W$-symmetry retains the imaginary component, and the variations $h_\pm$ give the two
pairings in~\eqref{eq:dual-est}.}
\label{fig:weights-obstruction}
\end{figure}

Suppose~\eqref{eq:dual-est} fails along $k_n\to\infty$ and put
$\varepsilon_n=1/k_n$. By density we may choose smooth symmetric
sections $F_n$ of $E^2_{\tau_0}$ with $\|F_n\|_{H^{-m}_s}=1$ for which
the right-hand side of~\eqref{eq:dual-est} tends to zero.
To contradict $\|F_n\|_{H^{-m}_s}=1$, it suffices by~\eqref{eq:neck-bound}
to find a subsequence converging strongly to zero in $H^{-m}_{\mathrm{loc}}$
on the exterior and, after rescaling at each section, on $\C\times\TN$.

\emph{Step 1. The limit on $\pi_Q^{-1}(Q^\circ)$.}
Fix $K\Subset Q^\circ$. Since $r_{\varepsilon_n}\to0$,
Lemma~\ref{lem:approx} gives $\tau_0=\tilde\tau_H$ over a neighbourhood
of $K$ for all sufficiently large $n$. As in Lemma~\ref{lem:local-norms},
we identify $F_n$ over this neighbourhood with $(F_n)_H$ by
\[
  F_n=\pi_{k_n}^*\alpha_n+\eta_{\varepsilon_n}\wedge\pi_{k_n}^*\beta_n
  \quad\longmapsto\quad
  (F_n)_H=\pi_Q^*\alpha_n+\eta_0\wedge\pi_Q^*\beta_n ,
\]
where $\alpha_n,\beta_n$ are tuples of forms on the base.
The same identification takes $\Pi_0$ to $\Pi^2_{\tau_H}$.
For $S^1_Z$-invariant sections $U$ of $E^1_{\tau_H}$
and $F$ of $E^2_{\tau_H}$, equation~\eqref{eq:intertwine} gives
\[
  \begin{aligned}
    (P\tilde U)_H-P_HU
      &=\varepsilon_n\Pi^2_{\tau_H}(\pi_Q^*\Xi\wedge\iota_Z U),\\
    (\sfQ\tilde F)_H-\sfQ F
      &=\varepsilon_n\pi_Q^*\Xi\wedge\iota_Z F .
  \end{aligned}
\]
By the proof of Lemma~\ref{lem:local-norms}, the identification
preserves the $L^2$ pairing. Thus the difference
$(P^*\tilde F)_H-P_H^*F$ is the pointwise adjoint of
$U\mapsto\varepsilon_n\Pi^2_{\tau_H}(\pi_Q^*\Xi\wedge\iota_Z U)$ applied
to $F$. In particular, $(\calA\tilde F)_H-\calA_HF$ is of order zero
with coefficients tending to zero in $C^\infty$ on $\pi_Q^{-1}(K)$.

Since $K\Subset Q^\circ$ was arbitrary, Lemma~\ref{lem:local-norms}
gives on $\pi_Q^{-1}(Q^\circ)$
\[
  (F_n)_H\ \text{bounded in }H^{-m}_{\mathrm{loc}},\qquad
  \calA_H(F_n)_H\longrightarrow0\quad\text{in }H^{-m-1}_{\mathrm{loc}}.
\]
By Rellich compactness a subsequence converges in
$H^{-m-1}_{\mathrm{loc}}$ to $F_{\mathrm{ext}}$.
Since $\calA_H$ has injective symbol by Lemma~\ref{lem:symbol},
the interior estimate on $U\Subset U'\Subset\pi_Q^{-1}(Q^\circ)$ is
\[
  \|F\|_{H^{-m}(U)}
  \le C\bigl(\|\calA_H F\|_{H^{-m-1}(U')}
             +\|F\|_{H^{-m-1}(U')}\bigr).
\]
Applying this estimate to differences of terms in the subsequence gives strong convergence
in $H^{-m}_{\mathrm{loc}}$. The limit is a smooth
$\SU(2)\times S^1_Z$-invariant solution of $\calA_HF_{\mathrm{ext}}=0$.

\emph{Step 2. The rescaled limits at $\Sigma_+$ and $\Sigma_-$.}
At $\Sigma_\pm(i)$ use the rescaling~\eqref{eq:R-eps-def}.
On the expanding domains of $\Phi_{\varepsilon_n,\pm}$ in
$\C\times\TN$ put
\[
  F_{n,\pm}=\varepsilon_n^{-s}\mathcal R_{\varepsilon_n,\pm}F_n .
\]
Fix a disk $B\subset\C$ about $0$ and set $U=\{R<M\}\subset\TN$
for fixed $M>0$. For large $n$ use the frames obtained by $\SU(2)$-translation
from the fibre over $\Sigma_\pm(i)$. In these frames the coefficients
$f$ of $F_{n,\pm}$ and $\mathcal R_{\varepsilon_n,\pm}(\calA F_n)$
are independent of $x\in B$.
For $b=m,m+1$ we have
\[
  \|f\|_{H^{-b}(B\times U)}\asymp\|f(0,\cdot)\|_{H^{-b}(U)}.
\]
Indeed, for $\chi_{\C}\in C_c^\infty(B)$ with $\int_B\chi_{\C}\,dx=1$,
the two maps on test functions
\[
  \varphi\longmapsto\int_B\varphi(x,\cdot)\,dx,\qquad
  \psi\longmapsto\chi_{\C}\otimes\psi
\]
are bounded in $H^b$ and give the two inequalities by duality.

On $B\times U$ we have $r\circ\Phi_{\varepsilon_n,\pm}
=\varepsilon_n R<M\varepsilon_n$.
Thus only the cap and the annuli with $2^{d-1}<M$ meet the image
of this product under $\Phi_{\varepsilon_n,\pm}$. On these sets $w_\alpha\asymp\varepsilon_n$.
Averaging the test sections on the fibre as in the proof of
Lemma~\ref{lem:neck-est}(1) and applying Lemma~\ref{lem:local-norms},
we obtain
\[
  \begin{aligned}
    \|F_{n,\pm}\|_{H^{-m}(B\times U)}
       &\le C\|F_n\|_{H^{-m}_s}=C,\\
    \|\varepsilon_n^{1-s}\mathcal R_{\varepsilon_n,\pm}(\calA F_n)\|_{H^{-m-1}(B\times U)}
       &\le C\|\calA F_n\|_{H^{-m-1}_{s-1}}\longrightarrow0,
  \end{aligned}
\]
where $C$ depends on $B$ and $M$. By Lemma~\ref{lem:cap-rescaling},
the rescaled form bundles converge smoothly on
compact sets to the bundles of $\tau_{\C\times\TN}$. After identifying
the bundles by orthogonal projection, the coefficients satisfy
\[
  \varepsilon_n\mathcal R_{\varepsilon_n,\pm}\calA
     \mathcal R_{\varepsilon_n,\pm}^{-1}
   \longrightarrow\calA_{\C\times\TN}
   \quad\text{in }C^\infty_{\mathrm{loc}}.
\]
Thus $\calA_{\C\times\TN}F_{n,\pm}\to0$ in $H^{-m-1}_{\mathrm{loc}}$.
The compactness argument of Step~1 gives a further subsequence with
\[
  F_{n,\pm}\longrightarrow F_\pm
     \quad\text{strongly in } H^{-m}_{\mathrm{loc}}(\C\times\TN),
  \qquad \calA_{\C\times\TN}F_\pm=0 .
\]
By elliptic regularity, $F_\pm$ are smooth. The translated
frames converge smoothly on compact sets to product frames, so
$F_\pm$ are translation-invariant on $\C$.
By the norm comparison on $B\times U$, the restrictions to the
fibre over $0$ also converge strongly in $H^{-m}_{\mathrm{loc}}(\TN)$.
The $S^1_K$-action and the stabilizer
of $i$ in $\SU(2)$ give the remaining invariances in
Section~\ref{subsec:weighted}.

Let $W_\pm$ denote the reflection on $\C\times\TN$ given
by~\eqref{eq:TN-refl} with $e^{i\vartheta}=a_\pm$ and
$\bfe\mapsto\bar a_\pm\bar{\bfe}$.
By Step~1 of the proof of Proposition~\ref{prop:W-lift},
after composing $W$ with left multiplication by
$e^{i\theta_\pm}j$, its action on the rescaled fibre agrees
with $W_\pm$ up to an $S^1_K$-rotation.
By $\SU(2)$- and $S^1_K$-invariance, the components of
$F_\pm$ have the same parity under $W_\pm$ as those of
$F_n$ under $W$.

We need bounds on the growth of $F_{\mathrm{ext}}$ near the two orbits in $H$
and the decay of $F_\pm$ at infinity. Both bounds follow from
Lemma~\ref{lem:local-norms} by choosing the annuli differently.
To estimate $F_{\mathrm{ext}}$ at $r=t$ for fixed small $t>0$,
choose $d=d(n)$ with $t/\sqrt2\le2^d\varepsilon_n\le\sqrt2\,t$.
To estimate $F_\pm$ at infinity, keep $d$ fixed as $n\to\infty$.
In the coordinates $y=2^d\varepsilon_n z$, we have
\[
  r=t\ \Longrightarrow\ 1/\sqrt2\le|z|\le\sqrt2
      \quad(d=d(n)),\qquad
  Y=2^d z\quad(d\text{ fixed}).
\]
Since $\|F_n\|_{H^{-m}_s}=1$, the estimate for restrictions gives
\[
  \begin{aligned}
    \|F_n\|_{-m,(d,\pm)}
       &\le C(2^d\varepsilon_n)^s\le C't^s
          &&(2^d\varepsilon_n\asymp t),\\
    \varepsilon_n^{-s}\|F_n\|_{-m,(d,\pm)}
       &\le C\varepsilon_n^{-s}(2^d\varepsilon_n)^s=C2^{ds}
          &&(d\text{ fixed}).
  \end{aligned}
\]
By Lemmas~\ref{lem:mismatch} and~\ref{lem:approx}, the coefficient
bounds in the proof of Lemma~\ref{lem:neck-est}(1) hold for derivatives
of any fixed order. Passing to the limit and applying the
interior estimates on $1/\sqrt2\le|z|\le\sqrt2$ gives, for every
$a\ge0$,
\[
  |\nabla^a F_{\mathrm{ext}}|_{g_H}=O(r^{s-a})
      \quad(r\to0),\qquad
  |\nabla^a F_\pm|_{g_{\C\times\TN}}=O(R^{s-a})
      \quad(R\to\infty).
\]

\emph{Step 3. Vanishing of the exterior limit.}
The two orbits $\pi_Q^{-1}(\Sigma_\pm)$ have codimension three in $H$,
so $\{r=t\}$ has area $O(t^2)$. Since $F_{\mathrm{ext}}=O(r^s)$
and $s>-2$, the limit is locally integrable across both orbits.
For any smooth section $\varphi$ of $E^1_{\tau_H}\oplus E^3$ on $H$,
integration by parts in the equation of Step~1 gives
\[
  \left|\int_{\{r>t\}}
  \langle F_{\mathrm{ext}},\calA_H^*\varphi\rangle_{g_H}\,\dvol_{g_H}\right|
  \le C\|\varphi\|_{C^0(H)}\,t^{s+2}\longrightarrow0 .
\]
Hence $\calA_H F_{\mathrm{ext}}=0$ distributionally on all of $H$.
By elliptic regularity for $\calA_H^*\calA_H$, the limit is smooth, so
Lemma~\ref{lem:homog-ker} gives $F_{\mathrm{ext}}=0$.

\emph{Step 4. Vanishing of the rescaled limits.}
By Step~2 and Proposition~\ref{prop:TN-ker},
\[
  F_\pm=(0,d_\pm A\wedge\kappa,b_\pm A\wedge\kappa,0),
  \qquad d_\pm,b_\pm\in\R .
\]
Since $W_\pm$ reverses both $A$ and $\kappa$, it preserves
$A\wedge\kappa$. The second component of $F_\pm$ is odd
under $W_\pm$, hence $d_\pm=0$.

It remains to show that $b_\pm=0$. Since $h_+$ and $h_-$ have
disjoint supports, each pairing in~\eqref{eq:dual-est} involves
only one section. The convergence in Step~2 is local, so we first
compute the pairing on $\{R<2L'\}$ for fixed $L'>4$.
Write
\[
  \langle\mathbf u,\mathbf v\rangle_{\TN}
  =\int_{\TN}\langle\mathbf u,\mathbf v\rangle_{g_{\C\times\TN}}
      \,\dvol_{\TN}
\]
for the pairing on the fibre over $0\in\C$, retaining all components.
Put $\chi_{L'}=\chi(r/(L'\varepsilon_n))$ on
$\widehat U_+\cup\widehat U_-$, extended by zero elsewhere,
with $\chi$ as in~\eqref{eq:chi-def}.
For large $n$, $2L'\varepsilon_n<r_{\varepsilon_n}$, so the pairing
formula in the proof of Lemma~\ref{lem:local-norms} applies on
$\{R<2L'\}$. Since $\Pi_0 F_n=F_n$ and $\delta+s+2=0$,
\begin{align*}
  &\varepsilon_n^\delta
     \langle\chi_{L'}P h_\pm,F_n\rangle_{d\mu_{\varepsilon_n}}=\varepsilon_n^\delta
     \langle\chi_{L'}D h_\pm,F_n\rangle_{d\mu_{\varepsilon_n}}=\frac{2\pi}{3}\varepsilon_n^{\delta+3+s-1}
     \bigl\langle\chi(R/L')\,\varepsilon_n
      \mathcal R_{\varepsilon_n,\pm}(D h_\pm),F_{n,\pm}\bigr\rangle_{\TN}\\
  &\qquad\longrightarrow\frac{2\pi}{3}
     \bigl\langle\chi(R/L')\,d_{\C\times\TN}h_\pm^\infty,F_\pm\bigr\rangle_{\TN}
\end{align*}
by Lemma~\ref{lem:variations}(2) and the strong convergence on
the rescaled fibres in Step~2.

It remains to bound the part of the pairing outside this region.
By duality and $\|F_n\|_{H^{-m}_s}=1$,
\[
  \varepsilon_n^\delta
    |\langle(1-\chi_{L'})P h_\pm,F_n\rangle_{d\mu_{\varepsilon_n}}|
  \le\varepsilon_n^\delta\|(1-\chi_{L'})P h_\pm\|_{H^m_{\delta-1}} .
\]
On $\supp(d\chi_{L'})$ we have $w\asymp L'\varepsilon_n$, so
the $w$-scaled derivatives of $\chi_{L'}$ are bounded independently
of $n$ and $L'$. On an annulus $w_\alpha/2<r<2w_\alpha$,
\[
  r>L'\varepsilon_n\ \Longrightarrow\ w_\alpha>L'\varepsilon_n/2,\qquad
  r\le2r_{\varepsilon_n}\ \Longrightarrow\ w_\alpha\le4r_{\varepsilon_n}.
\]
Applying~\eqref{eq:local-equiv} to the two terms in the bound for
$P h_\pm$ in Lemma~\ref{lem:variations}(1), we obtain
\begin{align*}
  &\varepsilon_n^{2\delta}\|(1-\chi_{L'})P h_\pm\|_{H^m_{\delta-1}}^2\\
  &\quad\le C\sum_{w_\alpha>L'\varepsilon_n/2}
                \left(\frac{\varepsilon_n}{w_\alpha}\right)^{2(1+\delta)}
      + C\varepsilon_n^{2\delta}\sum_{w_\alpha\le4r_{\varepsilon_n}}
                w_\alpha^{2(1-\delta)}\\
  &\quad\le C\bigl((L')^{-2(1+\delta)}+\varepsilon_n^{1+\delta}\bigr).
\end{align*}
The last inequality follows from the dyadic estimates in
Section~\ref{subsec:neck-estimate} and $r_{\varepsilon_n}=\sqrt{\varepsilon_n}$.
Since $\varepsilon_n^\delta\langle P h_\pm,F_n\rangle_{d\mu_{\varepsilon_n}}
\to0$, letting $n\to\infty$ gives
\[
  \bigl|\langle\chi(R/L')\,d_{\C\times\TN}h_\pm^\infty,
                F_\pm\rangle_{\TN}\bigr|\le C(L')^{-1-\delta}.
\]
Both $d_{\C\times\TN}h_\pm^\infty$ and $F_\pm$ are in $L^2(\TN)$
by Lemma~\ref{lem:variations}(2) and Proposition~\ref{prop:TN-ker}.
Since $1+\delta>0$, letting $L'\to\infty$ gives
\[
  0=b_\pm\bigl\langle d_{\C\times\TN}h_\pm^\infty,
                 (0,0,A\wedge\kappa,0)\bigr\rangle_{\TN}.
\]
The pairing is nonzero by Lemma~\ref{lem:variations}(2).
Hence $b_+=b_-=0$.

\emph{Step 5. The neck estimate.}
The supports of $1-\chi_{\mathrm{neck}}$ and $\chi_{\mathrm{end}}$
lie in $\{r\le 3L\varepsilon_n\}\cup\{r\ge r_{\mathrm{out}}/3\}$.
The first region becomes $\{R\le3L\}$ after rescaling. Only the caps
and annuli with $2^d\le6L$ meet it, and $w_\alpha^{-s}\asymp
\varepsilon_n^{-s}$ there. The second region projects to a fixed
compact subset of $Q^\circ$. By Lemma~\ref{lem:local-norms} and the
strong convergence to zero on both regions proved in Steps~1--4,
\[
  \|(1-\chi_{\mathrm{neck}})F_n\|_{H^{-m}_s}
  +\|\chi_{\mathrm{end}}F_n\|_{H^{-m-1}_s}\longrightarrow0 .
\]
By~\eqref{eq:neck-bound} and $\|\calA F_n\|_{H^{-m-1}_{s-1}}\to0$,
\[
  1=\|F_n\|_{H^{-m}_s}
  \le\|(1-\chi_{\mathrm{neck}})F_n\|_{H^{-m}_s}
    +\|\chi_{\mathrm{neck}}F_n\|_{H^{-m}_s}\longrightarrow0,
\]
a contradiction.
\end{proof}

\section{Exact nearly K\"ahler structures and their automorphisms}\label{sec:nonlinear}

\subsection{The nonlinear equations}\label{subsec:nonlinear-equations}

\begin{proposition}\label{prop:nonlinear-sol}
For all sufficiently large integers $k$, there exists a $G_k$-invariant and $W$-symmetric positive $\SU(3)$-structure $\tau' \in H^{11}(M_k) \hookrightarrow C^7(M_k)$ solving the nearly K\"ahler equations~\eqref{eq:nk}, with $\|\tau' - \tau_0\|_{C^0} = O(\varepsilon^{7/16})$.
\end{proposition}

\begin{proof}
We first parametrize the positive $\SU(3)$-structures near $\tau_0$
so that the algebraic identities~\eqref{eq:alg} hold throughout.
Fix $x\in M_k$ and choose a coframe adapted to $\tau_0(x)$.
For each $u\in(E^1_{\tau_0})_x$, there is a unique
$A_u\in\mathfrak{su}(3)^\perp\subset\mathfrak{gl}(6,\R)$ whose
infinitesimal action on $\tau_0(x)$ equals $u$. Set
\[
  \Phi_x(u)=\exp(A_u)\cdot\tau_0(x).
\]
The orthogonal complement $\mathfrak{su}(3)^\perp$ is invariant under
conjugation by changes of adapted coframe and by the anti-unitary
differential of $W$. Hence $\Phi$ is a smooth $G_k$- and
$W$-equivariant fibre chart near the zero section, with
\[
  \Phi_x(0)=\tau_0(x),\qquad (d\Phi_x)_0(u)=u.
\]
On four-tuples the symmetry condition is invariance under
\[
  (f,g,h,f_5)\longmapsto(-W^*f,-W^*g,W^*h,W^*f_5).
\]
By~\eqref{eq:Q-def}, $\sfQ$ commutes with this action, and so does
$\sfQ^*$ since $W$ is a $g_0$-isometry. For any $W$-symmetric
structure $\tau'$, this action preserves $E^2_{\tau'}$ by~\eqref{eq:E2-def}.
As an isometry, it also preserves the $g_0$-orthogonal complement and hence commutes
with the $g_0$-orthogonal projection $\Pi_{\tau'}$.

For $\mathbf x=(U,B,t)$ in the domain of $\calL$ write
\[
  \|\mathbf x\|=\|U\|_{H^{m+1}_\delta}+\|B\|_{H^{m+1}_\delta}+|t|,
  \qquad t=(t_+,t_-).
\]
For $\mathbf x$ near zero set
\[
  U_{\mathbf x}=U+\varepsilon^\delta(t_+h_++t_-h_-),
  \qquad \tau'=\Phi(U_{\mathbf x}).
\]
We project the augmented equation onto the fixed bundle $E^2_{\tau_0}$
and put
\[
  \calG(\mathbf x)=\Pi_0\bigl(D\tau'+\Pi_{\tau'}\sfQ^*B\bigr).
\]
Since $D\tau_0$ takes values in $E^2_{\tau_0}$ and $d\Phi(0)=\id$,
\[
  \calG(0)=D\tau_0,\qquad
  \calG'(0)\mathbf x=P U_{\mathbf x}+\Pi_0\sfQ^*B=\calL\mathbf x.
\]
Let $S_\varepsilon$ be the right inverse of $\calL$ in
Proposition~\ref{prop:right-inverse}, with $\|S_\varepsilon\|\le C_S$
independently of $k$. Write
\[
  N(\mathbf x)=\calG(\mathbf x)-\calG(0)-\calL\mathbf x.
\]
Since $\calL S_\varepsilon=\id$, to solve $\calG(\mathbf x)=0$
it suffices to find a fixed point of
\[
  \mathbf x\longmapsto -S_\varepsilon\bigl(\calG(0)+N(\mathbf x)\bigr).
\]

The norm of $\calG(0)$ determines the radius of the ball on which
we apply the contraction mapping theorem. We first prove
\begin{equation}\label{eq:init-error}
  \|\calG(0)\|_{H^m_{\delta-1}}
    \le C_1\varepsilon^{(1-\delta)/2}=C_1\varepsilon^{9/16}.
\end{equation}
Set $b_k=2C_SC_1\varepsilon^{9/16}$, so that
$\|S_\varepsilon\calG(0)\|\le b_k/2$.
To make the map a contraction on the closed ball $\|\mathbf x\|\le b_k$,
we also prove
\begin{equation}\label{eq:quad-lip}
  \|N(\mathbf x_1)-N(\mathbf x_2)\|_{H^m_{\delta-1}}
  \le C_2\varepsilon^{2\delta}b_k\|\mathbf x_1-\mathbf x_2\|.
\end{equation}
Here $C_1$ and $C_2$ are independent of $k$.

\emph{Step 1. The initial error.}
By Lemma~\ref{lem:approx} and the bounds on the cutoffs $\psi_\alpha$,
\[
  \|\psi_\alpha D\tau_0\|_{m,\alpha}
  \le C\min\{1,\varepsilon w_\alpha^{-2}\}.
\]
Indeed, $w\asymp w_\alpha$ on $\mathcal U_\alpha$, and
$w_\alpha\asymp\sqrt\varepsilon$ on each annulus meeting
$\{r=2\sqrt\varepsilon\}$. Splitting the sum in~\eqref{eq:local-equiv}
at $w_\alpha=\sqrt\varepsilon$ gives
\[
  \|D\tau_0\|_{H^m_{\delta-1}}^2
  \le C\sum_{\alpha:\,w_\alpha\le\sqrt\varepsilon}
           w_\alpha^{2(1-\delta)}
     +C\varepsilon^2
       \sum_{\alpha:\,w_\alpha>\sqrt\varepsilon}
           w_\alpha^{-2(1+\delta)} .
\]
The first term is bounded by $C(\sqrt\varepsilon)^{2(1-\delta)}$
and the second by $C\varepsilon^2(\sqrt\varepsilon)^{-2(1+\delta)}$.
Both are $O(\varepsilon^{1-\delta})$, proving~\eqref{eq:init-error}.

\emph{Step 2. The nonlinear terms.}
By Lemmas~\ref{lem:local-norms} and~\ref{lem:variations}(1),
\[
  \|U\|_{m+1,\alpha}+\|B\|_{m+1,\alpha}
     \le Cw_\alpha^\delta\|\mathbf x\|,\qquad
  \|h_\pm\|_{m+1,\alpha}\le C .
\]
Since $w_\alpha\ge\varepsilon$ and $\delta<0$, we obtain
\[
  \|U_{\mathbf x}\|_{m+1,\alpha}+\|B\|_{m+1,\alpha}
    \le C\varepsilon^\delta\|\mathbf x\|.
\]
On the ball $\|\mathbf x\|\le b_k$, Sobolev embedding in the rescaled
coordinates gives $\|U_{\mathbf x}\|_{C^0}\le C\varepsilon^\delta b_k
=O(\varepsilon^{7/16})$. Thus $\Phi(U_{\mathbf x})$ is defined
throughout the ball for large $k$.

To prove~\eqref{eq:quad-lip}, we estimate the derivative of $N$.
For a variation $\dot{\mathbf x}=(\dot U,\dot B,\dot t)$ put
$V=U_{\mathbf x}$, $\dot V=U_{\dot{\mathbf x}}$ and
$\dot\Pi=\left.\frac{d}{d\lambda}\right|_{\lambda=0}
  \Pi_{\Phi(V+\lambda\dot V)}$.
Since $D$ is linear,
\[
  N'(\mathbf x)\dot{\mathbf x}
  =\Pi_0\Bigl(D\bigl((d\Phi(V)-\id)\dot V\bigr)
      +\dot\Pi\,\sfQ^*B
      +(\Pi_{\Phi(V)}-\Pi_0)\sfQ^*\dot B\Bigr).
\]
In the rescaled coframes, Lemma~\ref{lem:approx} gives
\[
  w_\alpha\bigl(\|DU\|_{m,\alpha}+\|\sfQ^*B\|_{m,\alpha}\bigr)
  \le C\bigl(\|U\|_{m+1,\alpha}+\|B\|_{m+1,\alpha}\bigr)
\]
for any tuple $U$ of degrees $(2,3,3,4)$ and any section $B$ of $E^3$.
Applying the standard composition estimates
to the matrix entries of $d\Phi$ and
$V\mapsto\Pi_{\Phi(V)}$, we obtain
\[
\begin{aligned}
  \|d\Phi(V)-\id\|_{m+1,\alpha}
    +\|\Pi_{\Phi(V)}-\Pi_0\|_{m+1,\alpha}
      &\le C\|V\|_{m+1,\alpha},\\
  \|\dot\Pi\|_{m+1,\alpha}&\le C\|\dot V\|_{m+1,\alpha}.
\end{aligned}
\]
Since $m>6/2$, both $H^m$ and $H^{m+1}$ are Banach
algebras on the rescaled domains, so the preceding estimates give
\[
\begin{aligned}
  w_\alpha\|\psi_\alpha N'(\mathbf x)\dot{\mathbf x}\|_{m,\alpha}
  &\le C\bigl(\|V\|_{m+1,\alpha}+\|B\|_{m+1,\alpha}\bigr)
         \bigl(\|\dot V\|_{m+1,\alpha}+\|\dot B\|_{m+1,\alpha}\bigr)\\
  &\le C\varepsilon^{2\delta}b_k\|\dot{\mathbf x}\|.
\end{aligned}
\]
As $\delta<0$, the geometric series in
Section~\ref{subsec:neck-estimate} gives
$\sum_{\alpha\in I_k}w_\alpha^{-2\delta}\le C_\delta$.
Hence~\eqref{eq:local-equiv} with weight $\delta-1$ yields
\[
  \|N'(\mathbf x)\dot{\mathbf x}\|_{H^m_{\delta-1}}
  \le C_2\varepsilon^{2\delta}b_k\|\dot{\mathbf x}\|.
\]
Integrating along the segment from $\mathbf x_2$ to $\mathbf x_1$
proves~\eqref{eq:quad-lip}.

\emph{Step 3. The fixed point.}
By~\eqref{eq:quad-lip} the Lipschitz constant of the fixed-point map
on the ball is at most
\[
  C_SC_2\varepsilon^{2\delta}b_k
    =O(\varepsilon^{(1+3\delta)/2})=O(\varepsilon^{5/16}).
\]
For large $k$ this bound is at most $1/2$. Since $N(0)=0$ and
$\|S_\varepsilon\calG(0)\|\le b_k/2$, the map sends the ball into
itself. Its unique fixed point $\mathbf x=(U,B,t)$ in the ball
satisfies $\calG(\mathbf x)=0$. By Step~2,
$\tau'=\Phi(U_{\mathbf x})$ belongs to $H^{11}(M_k)$ and
\[
  \|\tau'-\tau_0\|_{C^0}\le C\|U_{\mathbf x}\|_{C^0}
  \le C\varepsilon^\delta b_k=O(\varepsilon^{7/16}).
\]

It remains to remove the auxiliary term $\Pi_{\tau'}\sfQ^*B$.
By Section~\ref{subsec:symbol}, both $D\tau'$ and
$\Pi_{\tau'}\sfQ^*B$ take values in $E^2_{\tau'}$. The $C^0$ bound
above makes $\Pi_0|_{E^2_{\tau'}}\colon E^2_{\tau'}\to E^2_{\tau_0}$
an isomorphism for large $k$. Hence
\[
  \calG(\mathbf x)=0\quad\Longrightarrow\quad
  D\tau'+\Pi_{\tau'}\sfQ^*B=0.
\]
Since $\Pi_{\tau'}$ is self-adjoint in $g_0$,
$\Pi_{\tau'}D\tau'=D\tau'$ and $\sfQ D=0$, taking the
$L^2(d\mu_\varepsilon)$ inner product with $D\tau'$ gives
\begin{equation}\label{eq:gauge-cancel}
  \begin{aligned}
    0 &= \|D\tau'\|_{L^2(d\mu_\varepsilon)}^2 + \langle \Pi_{\tau'}\sfQ^* B, D\tau'\rangle_{d\mu_\varepsilon} \\
      &= \|D\tau'\|_{L^2(d\mu_\varepsilon)}^2 + \langle B, \sfQ D\tau'\rangle_{d\mu_\varepsilon}
      = \|D\tau'\|_{L^2(d\mu_\varepsilon)}^2.
  \end{aligned}
\end{equation}
Thus $D\tau'=0$ and $\Pi_{\tau'}\sfQ^*B=0$, so $\tau'$ solves~\eqref{eq:nk}.
\end{proof}

\subsection{Equivariant smoothing}

\begin{theorem}[{DeTurck--Kazdan~\cite[Theorem~5.2]{DeTurckKazdan}}]\label{thm:einstein-harmonic}
A $C^2$ Einstein metric on a connected manifold of dimension at least three
is real analytic in harmonic coordinates.
\end{theorem}

\begin{theorem}[{Palais~\cite[Theorem~A]{Palais}}]\label{thm:palais-smoothing}
Let a compact Lie group $G$ act smoothly on closed manifolds $X$ and $Y$.
If there is a $G$-equivariant $C^1$ diffeomorphism $X\to Y$, then there is
a smooth $G$-equivariant diffeomorphism $X\to Y$.
\end{theorem}

\begin{proposition}\label{prop:smoothing}
Let $\tau' \in H^{11}(M_k)$ be a $G_k$-invariant positive $\SU(3)$-structure solving~\eqref{eq:nk}. There is a $G_k$-equivariant $C^4$ diffeomorphism $\Psi$ of $M_k$ for which $\tilde{\tau} = (\Psi^{-1})^*\tau'$ is a smooth $G_k$-invariant nearly K\"ahler structure on $M_k$. If $\tau'$ has the prescribed $W$-symmetry, $\Psi$ may also be chosen to commute with $W$.
\end{proposition}

\begin{proof}
The metric $g'$ of $\tau'$ is $C^7$ by Sobolev embedding and satisfies
$\Ric(g')=5g'$. Let $M_{\mathrm h}$ denote $M_k$
with the harmonic coordinate atlas of $g'$. The identity
$I\colon M_k\to M_{\mathrm h}$ is a $C^4$ diffeomorphism
by~\cite[Lemma~1.2]{DeTurckKazdan}. By Theorem~\ref{thm:einstein-harmonic},
the metric $g_{\mathrm h}=(I^{-1})^*g'$ is real analytic on $M_{\mathrm h}$.

Take $G=G_k$, or $G=\langle G_k,W\rangle$ when $\tau'$ is $W$-symmetric.
By Proposition~\ref{prop:W-lift}, $G$ is compact. Conjugation by $I$
defines a continuous homomorphism $G\to\operatorname{Isom}(M_{\mathrm h},g_{\mathrm h})$.
By Myers--Steenrod the isometry group is a Lie group acting smoothly.
The homomorphism is smooth, so $G$ acts smoothly on $M_{\mathrm h}$.
Since $I$ is $G$-equivariant,
Theorem~\ref{thm:palais-smoothing} gives a smooth $G$-equivariant
diffeomorphism $F\colon M_{\mathrm h}\to M_k$. Thus $\Psi=F\circ I$ is a
$G$-equivariant $C^4$ diffeomorphism of $M_k$, and
$\tilde g=(\Psi^{-1})^*g'=(F^{-1})^*g_{\mathrm h}$ is smooth on $M_k$.

Write $\tilde\tau=(\Psi^{-1})^*\tau'=
(\tilde\omega,\tilde\rho,\tilde{\widehat\rho},\tilde\sigma)$.
For the orientation induced by $\tilde\tau$,
\[
  *_{\tilde g}\tilde\omega=\tilde\sigma,\qquad
  *_{\tilde g}\tilde\rho=\tilde{\widehat\rho},\qquad
  *_{\tilde g}\tilde\sigma=\tilde\omega .
\]
By~\eqref{eq:nk} and $d^*=-*_{\tilde g}d*_{\tilde g}$,
\begin{align*}
  d^*\tilde{\omega} &= -*_{\tilde{g}} d\tilde{\sigma} = 0, \\
  \Delta_{\tilde{g}}\tilde{\omega} &= d^* d\tilde{\omega} = 3 d^*\tilde{\rho} = -3*_{\tilde{g}} d\tilde{\widehat{\rho}} = 12\tilde{\omega}.
\end{align*}
By elliptic regularity for $\Delta_{\tilde{g}}\tilde{\omega} = 12\tilde{\omega}$, $\tilde{\omega}$ is smooth, and so are $\tilde{\rho} = \frac{1}{3}d\tilde{\omega}$, its Hitchin dual $\tilde{\widehat{\rho}}$, and $\tilde{\sigma} = \tilde{\omega}^2/2$. Thus $\tilde{\tau}$ is a smooth $G_k$-invariant nearly K\"ahler structure on $M_k$.
\end{proof}

\subsection{The connected automorphism group}

\begin{proposition}\label{prop:aut-group}
For every integer $k \ge 4$ and every smooth $G_k$-invariant nearly K\"ahler structure $\tilde{\tau}$ on $M_k$, the connected automorphism group $\Aut_0(M_k, \tilde{\tau})$ coincides with $G_k$.
\end{proposition}

\begin{proof}
Let $G=\Aut_0(M_k,\tilde\tau)$. It is a compact connected Lie
group of isometries containing $G_k$. Every torus in $G$ has a fixed
point since $\chi(M_k)=4$. At such a point the isotropy representation
is faithful and preserves $\tilde\tau$, so the torus embeds in $\SU(3)$.
Thus $\operatorname{rank}G\le2$.
Let $T$ be the image of $\{e^{it}\}\times S^1_K$ in $G_k$.
Then $T$ is a maximal torus of both $G_k$ and $G$.

Choose a $T$-fixed point $p_0$ over $i\in S^2$ with $u=v=0$.
Write $H_k=[G_k,G_k]$ and let $\varpi_0$ be the positive root of
$G_k$ with respect to $T$. Since $T$ is maximal in $G$,
$\varpi_0$ is also a root of $G$, with the same root space and
coroot $\varpi_0^\vee$. The circle $\exp(\R\varpi_0^\vee)$ in $H_k$
is covered by $\{e^{it}\}\subset\SU(2)$. By~\eqref{eq:Mk-equiv},
its action on
\[
  T_{p_0}M_k=T_iS^2\oplus\calO(k)_i\oplus\calO(-k-2)_i
\]
has absolute coroot weights $2,k,k+2$, respectively.

Write $\mathfrak g$ for the Lie algebra of $G$ and
$\mathfrak g_{p_0}$ for that of the stabilizer $G_{p_0}$.
Evaluating fundamental vector fields at $p_0$ gives a
$T$-equivariant map
\[
  \operatorname{ev}_{p_0}\colon\mathfrak g_{\C}
    \longrightarrow T_{p_0}M_k\otimes\C,\qquad
  \ker\operatorname{ev}_{p_0}=(\mathfrak g_{p_0})_{\C}.
\]
For every root $\varpi$ of $G$, the Cartan integer satisfies
$|\langle\varpi,\varpi_0^\vee\rangle|\le3<k$. Hence
$\operatorname{ev}_{p_0}(\mathfrak g_\varpi)\subset T_iS^2\otimes\C$.
The only $T$-weights on the complexified plane are
$\pm\varpi_0$. It follows that
\[
  \mathfrak g_\varpi\subset(\mathfrak g_{p_0})_{\C}
  \qquad(\varpi\ne\pm\varpi_0).
\]

Suppose $G$ has a root $\varpi\ne\pm\varpi_0$. Then the rank-one
root subgroup $G_\varpi$ lies in $G_{p_0}$. If $\varpi$ is not orthogonal
to $\varpi_0$, choose a representative $n_\varpi\in G_\varpi\cap N_G(T)$
of the Weyl reflection $s_\varpi$. Then
\[
  s_\varpi(\varpi_0)\ne\pm\varpi_0,\qquad
  \operatorname{Ad}_{n_\varpi}\mathfrak g_{\varpi_0}
   =\mathfrak g_{s_\varpi(\varpi_0)}
   \subset(\mathfrak g_{p_0})_{\C}.
\]
Since $n_\varpi$ fixes $p_0$, we obtain
$\mathfrak g_{\varpi_0}\subset(\mathfrak g_{p_0})_{\C}$,
contrary to the transitivity of $H_k$ on the two-sphere through $p_0$.

If $\varpi$ is orthogonal to $\varpi_0$, then $G_\varpi$ centralizes
$\exp(\R\varpi_0^\vee)$. The weights $2,k,k+2$ are nonzero and distinct,
so in $\SO(T_{p_0}M_k)$ the centralizer of this circle has
identity component $\SO(2)^3$. The faithful isotropy representation
would embed the connected nonabelian group $G_\varpi$ in a torus.

Thus $G$ and $G_k$ have the same maximal torus and the same root spaces.
Since both groups are connected, $G=G_k$.
\end{proof}

\section{Collapse and the limits at the two sections}\label{sec:metric-limits}

Let $g_0$ and $g'$ be the metrics of $\tau_0$ and $\tau'$,
respectively. With $\Psi$ as in Proposition~\ref{prop:smoothing}, set
\[
  g_k=\tilde g=(\Psi^{-1})^*g'.
\]
The isometry $\Psi\colon(M_k,g')\to(M_k,g_k)$ is $G_k$-equivariant
and preserves the $S^1_K$-fixed set. By Proposition~\ref{prop:nonlinear-sol}
and smooth dependence of the metric on the structure,
\begin{equation}\label{eq:limit-relative-metrics}
 (1-C\varepsilon^{7/16})g_0
 \ \le\ g'\ \le\
 (1+C\varepsilon^{7/16})g_0 ,
\end{equation}
with $C>0$ independent of $k$.

\begin{proposition}\label{prop:nk-global-collapse}
As $k\to\infty$, $(M_k,g_k)$ collapses to the Riemannian quotient
$(Q,g_Q)=(H,g_H)/S^1_Z$ in the Gromov--Hausdorff topology. Moreover,
\[
 \lim_{k\to\infty} k\,\operatorname{Vol}(M_k,g_k)=\operatorname{Vol}(H,g_H).
\]
\end{proposition}

\begin{proof}
By~\eqref{eq:limit-relative-metrics} it suffices to work with $g_0$.
Put $a_\varepsilon=2\sqrt\varepsilon$. On $\{r\ge a_\varepsilon\}$
we have $g_0=\pi_k^*g_Q+v_0^{-1}\eta_\varepsilon^2$ and
$\eta_\varepsilon(K)=\varepsilon$. Thus $\pi_k\colon M_k\to Q$
is a Riemannian submersion there with fibres of length $4\pi\varepsilon/3$.

\emph{Distances.}
We first bound the length of a projected curve. For
$0<r\le\sqrt\varepsilon$, the quotient metric is
\[
  g_\Sigma+V(r/\varepsilon)|D_{\mathrm{base}}y|^2,\qquad
  V(r/\varepsilon)=v_0+\frac{\varepsilon}{2r},
\]
by~\eqref{eq:Theta-in-explicit}--\eqref{eq:inner-forms}. Here $g_\Sigma$
is the pullback of the induced metric on $\Sigma_\pm$ and
$D_{\mathrm{base}}y$ is the covariant differential in its normal bundle.
By~\eqref{eq:normal-coframe} and~\eqref{eq:tauH-Sigma},
$g_\Sigma+v_0|D_{\mathrm{base}}y|^2$ agrees with $g_Q$ along
$\Sigma_\pm$. Since $V\ge v_0$, the quotient metric is bounded
below by $(1-Cr)g_Q$.
On $\sqrt\varepsilon\le r\le a_\varepsilon$ we have
$(1-C\sqrt\varepsilon)\tilde g_H\le g_0\le
(1+C\sqrt\varepsilon)\tilde g_H$
by~\eqref{eq:raw-close}--\eqref{eq:tau0-def}. Hence, by continuity
across the two sections,
\[
  d_{g_Q}(\pi_k x,\pi_k x')\le(1+C\sqrt\varepsilon)d_{g_0}(x,x').
\]

Conversely, fix $0<a<r_0/4$ and lift a finite $a$-net
$\{q_\alpha\}$ in $Q_a=\{r\ge a\}$ for $d_{g_Q}$ to points $p_\alpha$.
Since $\Sigma_\pm$ have codimension three, we can perturb a minimizing
geodesic between each pair of net points to avoid both sections,
increasing its length by at most $a$. For large $k$ these finitely many paths lie
in $\{r\ge a_\varepsilon\}$. A horizontal lift from $p_\alpha$
followed by the shorter arc in the fibre over $q_\beta$ gives
\[
  d_{g_0}(p_\alpha,p_\beta)
  \le d_{g_Q}(q_\alpha,q_\beta)+a+2\pi\varepsilon/3 .
\]

To see that the lifted points are $Ca$-dense, recall that
$d_{g_Q}(\exp_\pm(n,y),\Sigma_\pm)=3r/2$
(Section~\ref{subsec:normal-coframes}). Hence for large $k$ a geodesic
of length at most $a$ from a point of $Q_a$ stays in the exterior.
Lifting a shortest path to the net gives the required bound over $Q_a$.
For $r<a$ we first lift a radial segment out to $r=a$. The lift
extends to the nut at $r=0$, and its length is at most
\[
  C\int_0^a\sqrt{v_0+\frac{\varepsilon}{2r}}\,dr
  \le C\bigl(a+\sqrt{\varepsilon a}\bigr).
\]
Thus the two nets are $Ca$-dense in $M_k$ and $Q$, with corresponding
distances differing by at most $Ca$. Let $a\downarrow0$.

\emph{Volume.}
On $0<r\le\sqrt\varepsilon$ the volume form is
$\varepsilon V(r/\varepsilon)\,d\theta\,d^3y\,\dvol_{g_\Sigma}$,
where $\theta$ has period $2\pi$. On the transition annulus the
comparison with $\tilde g_H$ gives the same upper bound up to a
constant factor. Hence
\[
  \varepsilon^{-1}\operatorname{Vol}_{g_0}(\{r<a_\varepsilon\})
  \le C\int_0^{a_\varepsilon}
        \left(v_0+\frac{\varepsilon}{2r}\right)r^2\,dr
  \longrightarrow0 .
\]
Since the fibres of $H\to Q$ have length $4\pi/3$, integration
along the exterior fibres gives
\[
  k\,\operatorname{Vol}_{g_0}(M_k)
  =\frac{4\pi}{3}\operatorname{Vol}_{g_Q}(Q_{a_\varepsilon})+o(1)
  \longrightarrow\operatorname{Vol}(H,g_H). \qedhere
\]
\end{proof}

\begin{proposition}\label{prop:nk-pointed-cap-limit}
Let $x_k$ lie on either fixed $S^2$-section $\{u=v=0,\,x_0=\pm 1\}\subset M_k$. The pointed spaces $(M_k,k^2g_k,x_k)$ converge in the pointed Gromov--Hausdorff topology to the Riemannian product of a Euclidean plane and the one-centre Taub--NUT space with $V(R)=9/4+1/(2R)$, based at $(0,\mathrm{nut})$.
\end{proposition}
\begin{proof}
Since $\Psi$ preserves the fixed set, we may centre
$\Phi_\varepsilon$ at $\Psi^{-1}(x_k)$. Put
$F_k=\Psi\circ\Phi_\varepsilon$ and $o=(0,\mathrm{nut})$.
Then $F_k(o)=x_k$, and Lemma~\ref{lem:cap-rescaling}
together with~\eqref{eq:limit-relative-metrics} gives
\[
  F_k^*(k^2g_k)
  =\varepsilon^{-2}\Phi_\varepsilon^*g'
  \longrightarrow g_{\C\times\TN}
  \qquad\text{in } C^0_{\mathrm{loc}}(\C\times\TN).
\]

Fix $b>0$ and denote by $B_r$ and $B_r^k$ the closed
balls of radius $r$ about $o$ and $x_k$, respectively.
For large $k$, the map $F_k$ is an embedding on $B_{4b}$
and changes lengths there by a factor $1+o(1)$.

Any curve starting in $F_k(B_b)$ and reaching the boundary of
$F_k(B_{4b})$ has length at least $(1-o(1))3b$.
On the other hand, we can join any two points of $F_k(B_b)$
by a curve through $x_k$ of length at most
$(1+o(1))2b$. Hence every minimizing geodesic between
these points stays in $F_k(B_{4b})$.
Comparing lengths in both directions, we obtain
\[
  d_{k^2g_k}(F_k(p),F_k(q))
  =(1+o(1))d_{\C\times\TN}(p,q)
\]
uniformly for $p,q\in B_b$.
The same length estimates, together with $F_k(o)=x_k$, give
\[
  B^k_{(1-o(1))b}\subset F_k(B_b)
  \subset B^k_{(1+o(1))b}.
\]
Since $b$ is arbitrary, this proves the pointed
Gromov--Hausdorff convergence.

\end{proof}

\begin{proof}[Completion of the proof of Theorem~\ref{thm:main}]
Propositions~\ref{prop:nonlinear-sol} and~\ref{prop:smoothing} give a
smooth nearly K\"ahler structure on $M_k$ for all sufficiently large $k$.
Since $M_k\cong S^2\times S^4$, the metric is not the round metric on
$S^6$. Every Killing field therefore preserves the nearly K\"ahler
structure~\cite[\S3.4]{Foscolo}. By Proposition~\ref{prop:aut-group}
and Section~\ref{subsec:orbits}, for $x=[p,x_0,u,v]$ with $uv\ne0$,
\[
  \operatorname{Isom}_0(M_k,g_k)=\Aut_0(M_k,\tilde\tau)=G_k,
  \qquad \dim(G_k\cdot x)=4.
\]

Suppose $(M_k,g_k)$ and $(M_{k'},g_{k'})$ are isometric.
Since $\Ugrp(2)$ and $\SO(3)\times S^1$ are not isomorphic,
$k\equiv k'\pmod 2$. An isometry conjugates $H_k=[G_k,G_k]$ to
$H_{k'}$, so corresponding finite stabilizers have the same order.
By Section~\ref{subsec:orbits}, the largest finite stabilizer in
$\SU(2)$ has order $k+2$, attained when $u=0$ and $v\ne0$.
The kernel of $\SU(2)\to H_k$ has order $\gcd(k,2)$. Thus
\[
  \frac{k+2}{\gcd(k,2)}=\frac{k'+2}{\gcd(k',2)}
  \quad\Longrightarrow\quad k=k'.
\]
Propositions~\ref{prop:nk-global-collapse} and~\ref{prop:nk-pointed-cap-limit}
give the two metric limits and the volume asymptotics.

It remains to bound the curvature away from the two sections.
Fix $0<a<r_0/4$ and put $Q_a=\{r\ge a\}\subset Q$.
On $\pi_k^{-1}(Q_a)$ the weight $w$ is bounded below independently
of $k$. In the lifted charts of Lemma~\ref{lem:approx}, the local
$H^{11}$ bound in the proof of Proposition~\ref{prop:nonlinear-sol}
and Sobolev embedding give
\[
  \|g'-g_0\|_{C^2}
  \le C_a\|U_{\mathbf x}\|_{H^{11}}
  \le C_a\varepsilon^\delta b_k
  \le C_a\varepsilon^{7/16}.
\]
The metric bounds in Lemma~\ref{lem:approx} therefore give
$|\mathrm{Rm}(g')|_{g'}\le C_a$ on $\pi_k^{-1}(Q_a)$.

Since $\Psi(S_k)=S_k$, for $r(x)<a$ the radial length estimate in the proof of
Proposition~\ref{prop:nk-global-collapse} and~\eqref{eq:limit-relative-metrics}
give
\[
  d_{g_k}(\Psi x,S_k)=d_{g'}(x,S_k)
  \le C\bigl(a+\sqrt{\varepsilon a}\bigr).
\]
Given $d>0$, choose $a$ small and then $k$ large so that the last
bound is less than $d$. The curvature estimate follows since
$\Psi\colon(M_k,g')\to(M_k,g_k)$ is an isometry.
\end{proof}

\newcommand{\surgerydiagram}[1]{%
  \begingroup
  \centering
    \definecolor{ink}{HTML}{183348}
  \definecolor{muted}{HTML}{496477}
  \definecolor{blue}{HTML}{175EA5}
  \definecolor{rose}{HTML}{AF2D55}
  \definecolor{sea}{HTML}{00796D}
  \definecolor{ochre}{HTML}{A95908}
  \definecolor{violet}{HTML}{7D429D}
  \definecolor{paper}{HTML}{FFFFFF}
\providecommand{\TN}{\mathrm{TN}}
\newcommand{\smalltype}{\fontsize{9.5}{11.0}\selectfont}
\newcommand{\medtype}{\fontsize{10}{11.5}\selectfont}
\newcommand{\captype}{\fontsize{10.6}{12.1}\selectfont\bfseries}
\tikzset{edge/.style={draw=ink,line width=.82pt},fine/.style={draw=ink,line width=.47pt},
 flow/.style={draw=ink,line width=.9pt,-{Stealth[length=2.32mm,width=1.85mm]}},
 tip/.style={draw=ink,line width=.6pt,-{Stealth[length=1.72mm,width=1.42mm]}},
 ghost/.style={draw=muted,line width=.55pt,dash pattern=on 2.6pt off 2.1pt},
 note/.style={font=\smalltype}}
\newcommand{\stephead}[4]{\node[font=\captype] at (#1,#2) {(\textcolor{sea}{#3})\enspace #4};}
\newcommand{\txt}[3]{\node at (#1,#2) {#3};}
\newcommand{\sm}[3]{\node[note] at (#1,#2) {#3};}
\newcommand{\arr}[4]{\draw[flow] (#1,#2)--(#3,#4);}
\newcommand{\ptmark}[3]{\fill[#3] (#1,#2) circle (2.05pt);}
\newcommand{\ball}[4]{%
 \begin{scope}[shift={(#1,#2)},scale=#3]
 \draw[edge,draw=#4,fill=#4!7!paper] (0,0) circle (1);
 \draw[fine,draw=#4!80!paper] (1,0) arc[start angle=0,end angle=-180,x radius=1,y radius=.215];
 \draw[ghost,draw=#4!60!paper] (1,0) arc[start angle=0,end angle=180,x radius=1,y radius=.215];
 \end{scope}}
\newcommand{\nutradius}{2.05pt}
\newcommand{\capTN}[4]{%
 \begin{scope}[shift={(#1,#2)},scale=#3]
 \draw[edge,draw=#4,fill=#4!29!paper] (-.7,0) ..controls(-.69,.39)and(-.35,.75)..(0,.75)
 ..controls(.35,.75)and(.69,.39)..(.7,0) arc[start angle=0,end angle=-180,x radius=.70,y radius=.135]--cycle;
 \draw[fine,draw=#4!80!paper] (-.604,.31) arc[start angle=180,end angle=360,x radius=.604,y radius=.115];
 \draw[fine,draw=#4!80!paper] (-.406,.56) arc[start angle=180,end angle=360,x radius=.406,y radius=.08];
 \draw[ghost,draw=#4!68!paper] (-.70,0) arc[start angle=180,end angle=0,x radius=.70,y radius=.135];
 \fill[#4] (0,.75) circle (\nutradius);
 \end{scope}}
\newcommand{\tube}[4]{%
 \begin{scope}[shift={(#1,#2)},scale=#3]
 \draw[edge,draw=#4,fill=#4!15!paper] (-.76,-.7)--(-.76,.70)--(.76,.70)--(.76,-.7)
 arc[start angle=0,end angle=-180,x radius=.76,y radius=.15]--cycle;
 \draw[edge,draw=#4,fill=#4!24!paper] (0,.7) ellipse (.76 and .15);
 \draw[ghost,draw=#4!68!paper] (.76,-.7) arc[start angle=0,end angle=180,x radius=.76,y radius=.15];
 \end{scope}}
\newcommand{\toruspic}[4]{%
 \begin{scope}[shift={(#1,#2)},scale=#3]
 \draw[edge,draw=#4,fill=#4!18!paper] (0,0) ellipse (1.1 and .62);
 \draw[fine,draw=#4] (-.62,.13) ..controls(-.36,-.16)and(.36,-.16)..(.62,.13);
 \draw[fine,draw=#4,fill=paper] (-.48,.018) ..controls(-.28,.19)and(.28,.19)..(.48,.018)
 ..controls(.28,-.128)and(-.28,-.128)..(-.48,.018)--cycle;
 \draw[fine,draw=#4!75!paper] (-.7,.47) ..controls(-.99,.19)and(-.64,-.11)..(-.49,.015);
 \draw[ghost,draw=#4!64!paper] (-.49,.015)..controls(-.54,.32)and(-.59,.45)..(-.7,.47);
 \draw[fine,draw=#4!75!paper] (.27,-.598)..controls(.12,-.42)and(.085,-.23)..(.18,-.076);
 \end{scope}}

\newenvironment{drawing}{%
  \begin{tikzpicture}[x=1cm,y=1cm,>=Stealth,font=\medtype,text=ink,line join=round,line cap=round,
   every node/.style={inner sep=1pt,align=center}]
  \path[use as bounding box] (0,0) rectangle (17.6,8.2);
  \begin{pgfinterruptboundingbox}
}{\end{pgfinterruptboundingbox}\end{tikzpicture}}
%
\newcommand{\nkMarkedCircle}[3]{%
  \begin{scope}[shift={(#1,6.32)}]
    \draw[fine,draw=muted!68!paper] (0,0) circle (.94);
    \foreach \ang in {#3}{
      \draw[edge,draw=ochre] (\ang:.83)--(\ang:1.05);
      \foreach \sgn/\tone in {1/blue,-1/rose}{
        \draw[edge,draw=\tone] (\ang:.94)
          arc[start angle=\ang,delta angle=30*\sgn,radius=.94];
        \fill[\tone] (\ang+30*\sgn:.94) circle (2.08pt);}}
    \txt{0}{0}{$#2$}
  \end{scope}}
\newcommand{\nkSphereStage}[5]{%
  \begin{scope}[shift={(#1,#2)},scale=#3]
    \ifnum#5=0
      \ball{0}{0}{1}{ink}
    \else
      \ball{0}{0}{1}{sea}
    \fi
    \foreach \ang/\tone in {#4}{
      \begin{scope}[rotate=\ang]
        \ifcase#5
          \draw[draw=\tone,fill=paper,line width=.91pt] (1,0) circle (2.03pt);
        \or
          \path[fill=sea!7!paper] (.93,-.206)--(.979,-.206)
            .. controls (1.09,-.132) and (1.17,-.152) .. (1.28,-.152)
            --(1.28,.152) ..controls (1.17,.152) and (1.09,.132) .. (.979,.206)
            --(.93,.206)--cycle;
          \foreach \sgn in {-1,1}{
            \draw[edge,draw=sea] (.979,.206*\sgn)
              .. controls (1.09,.132*\sgn) and (1.17,.152*\sgn) .. (1.28,.152*\sgn);
            \draw[ghost,draw=sea,dash pattern=on 1.6pt off 1.1pt]
              (1.28,.152*\sgn)--(1.53,.152*\sgn);}
          \draw[tip,draw=\tone,line width=.75pt] (.99,0)--(1.73,0);
        \or
          \begin{scope}[shift={(.981,0)},rotate=-90]
            \capTN{0}{0}{.258}{\tone}
          \end{scope}
        \fi
      \end{scope}}
  \end{scope}}
\newcommand{\nkSphereSurgery}[6]{%
  \stephead{2.06}{7.90}{a}{The labels $h\in\Lambda$}
  \arr{3.76}{6.32}{5.97}{6.32}
  \sm{4.865}{6.91}{Mark a pair\\for each $h$}
  \stephead{8.64}{7.90}{b}{The points at $n=i$}
  \sm{8.64}{4.95}{\textcolor{blue}{$h e^{\pi i/6}$}\qquad\textcolor{rose}{$h e^{-\pi i/6}$}}
  \arr{11.27}{6.32}{13.43}{6.32}
  \sm{12.35}{6.90}{Delete all\\#1 points}
  \stephead{15.24}{7.90}{c}{The punctured fibre}
  \nkSphereStage{15.24}{6.32}{.99}{#2}{0}
  \txt{15.24}{6.79}{$S^3_b$}
  \sm{15.24}{4.95}{$#1$ punctures}
  \nkSphereFilling{#1}{#2}{#3}{#4}{#5}{#6}{(16.58,6.32)--(17.39,6.32)}}
\newcommand{\nkSphereFilling}[7]{%
  \draw[flow,draw=muted,line width=.62pt,rounded corners=1.9mm]
    #7--(17.39,4.25)--(.12,4.25)--(.12,3.58)--(.37,3.58);
  \node[note,fill=paper,inner xsep=6pt] at (8.8,4.25)
    {Twist the circle bundle. Each linking sphere carries the Hopf fibration $S^3\to S^2$.};
  \stephead{2.86}{3.58}{d}{The twisted bundle}
  \nkSphereStage{2.53}{1.92}{.78}{#2}{1}
  \sm{2.53}{.27}{#1 ends of type $(0,r_0)\times S^3$}
  \node[font=\fontsize{21}{22}\selectfont] at (5.17,1.92) {$+$};
  \stephead{8.04}{3.58}{e}{#1 Taub--NUT caps}
  \begin{scope}[shift={(7.92,1.92)}]
    \foreach \ang/\tone in {#2}{
      \begin{scope}[rotate=\ang]
        \begin{scope}[shift={(#3,0)},rotate=-90]
          \capTN{0}{0}{#4}{\tone}
        \end{scope}
      \end{scope}}
    \txt{0}{0}{$\varepsilon\,\TN$}
  \end{scope}
  \sm{7.92}{.27}{One single-centre model per end}
  \arr{10.34}{1.92}{13.08}{1.92}
  \sm{11.71}{2.50}{Truncate and\\glue at $r=r_\ast$}
  \stephead{15.24}{3.58}{f}{The closed fibre}
  \nkSphereStage{15.24}{1.92}{1.09}{#2}{2}
  \txt{15.24}{2.37}{$#5$}
  \txt{15.24}{.27}{$#5\cong #6$}}
%
\newcommand{\revRP}[4]{%
  \begin{scope}[shift={(#1,#2)},scale=#3]
    \draw[edge,draw=#4,fill=#4!12!paper] (0,0) circle (.64);
    \draw[tip,draw=#4,line width=.95pt] (58:.64) arc[start angle=58,end angle=99,radius=.64];
    \draw[tip,draw=#4,line width=.95pt] (238:.64) arc[start angle=238,end angle=279,radius=.64];
    \fill[#4] (-.64,0) circle (1.35pt) (.64,0) circle (1.35pt);
  \end{scope}}
\newcommand{\revEnd}[4]{%
  \begin{scope}[shift={(#1,#2)},scale=#3]
    \draw[edge,draw=#4,fill=#4!9!paper] (-.7,-.55)--(-.7,.55)--(.7,.55)--(.7,-.55)
      arc[start angle=0,end angle=-180,x radius=.7,y radius=.135]--cycle;
    \draw[edge,draw=#4,fill=#4!21!paper] (0,.55) ellipse (.7 and .135);
    \draw[ghost,draw=#4!68!paper] (.7,-.55) arc[start angle=0,end angle=180,x radius=.7,y radius=.135];
    \ifrevtruncated\else\draw[ghost,draw=#4!68!paper] (-.7,.56)--(-.7,.85) (.7,.56)--(.7,.85);\fi
  \end{scope}}
\newcommand{\revCap}[3]{%
  \begin{scope}[shift={(#1,#2)},scale=#3]
    \draw[edge,draw=violet,fill=violet!19!paper] (-.7,0) ..controls(-.67,.32)and(-.47,.52)..(-.34,.74)
      --(.34,.74)..controls(.47,.52)and(.67,.32)..(.7,0)
      arc[start angle=0,end angle=-180,x radius=.70,y radius=.135]--cycle;
    \draw[ghost,draw=violet!75!paper] (-.70,0) arc[start angle=180,end angle=0,x radius=.70,y radius=.135];
    \draw[fine,draw=violet] (-.59,.33) arc[start angle=180,end angle=360,x radius=.59,y radius=.12];
    \draw[edge,draw=rose,fill=rose!13!paper] (0,.73) ellipse (.36 and .155);
    \draw[tip,draw=rose] (.25,.84) arc[start angle=45,end angle=125,x radius=.36,y radius=.155];
    \draw[tip,draw=rose] (-.25,.62) arc[start angle=225,end angle=305,x radius=.36,y radius=.155];
  \end{scope}}
\newif\ifrevtruncated
\newcommand{\revJoined}[4]{\begingroup\revtruncatedtrue\revEnd{#1}{#2}{#3}{#4}\endgroup}
  \noindent\resizebox{\linewidth}{!}{\ignorespaces#1\unskip}\par
  \endgroup
}
\makeatletter
\newcommand{\surgerycontinuedanchor}[1]{%
  \phantomsection\edef\@currentlabel{\thefigure}\def\@currentlabelname{#1}}
\newcommand{\surgerycontinued}[1]{%
  \@parboxrestore
  \@makecaption{\figurename~\thefigure\space\textup{(continued)}}{#1}}
\makeatother

\section{Further constructions}\label{sec:further}
In this section, we aim to formulate a general method based on our earlier constructions. To this end, we first examine three aspects of the surgery: why we remove the two spherical sections, how the twist should be performed, and why we use the Taub--NUT space in the gluing construction.
\subsection{The choice of the surgery locus and the local model}\label{subsec:more-local}
Start with the homogeneous nearly K\"ahler structure on $H=S^3\times S^3$.
Quotienting by the subgroup of order $k$ in the diagonal right
circle gives the circle bundle
\[
 H/\Z_k\longrightarrow Q=H/S^1_Z\cong S^2\times S^3.
\]
The fibres have length $4\pi/(3k)$ and collapse as $k\to\infty$.
A fibre generates $\pi_1(H/\Z_k)\cong\Z_k$. We want to make this
loop contractible by local surgery while changing the nearly
K\"ahler structure as little as possible elsewhere.

Suppose we remove a submanifold of dimension $s$ from $Q$ and want to
twist the circle bundle on its complement. The normal link is $S^{4-s}$, and
circle bundles on this sphere are classified by
$H^2(S^{4-s};\Z)$, which is nonzero only for $s=2$. A twist of degree $\pm1$
on the linking $S^2$ then gives the Hopf fibration. The fibre now
bounds a disk in the Hopf three-sphere.

What should we glue in over the surface? A nearly
K\"ahler metric satisfies $\Ric(g)=5g$ (Section~\ref{subsec:nk-equations}),
so any smooth blow-up limit is Ricci-flat. If we look for a product
limit $\R^s\times X^{6-s}$, the factor $X$ must
be Ricci-flat. For
$s=2$ we can take a nonflat four-dimensional hyperk\"ahler
gravitational instanton.

On the manifold $M$ obtained by surgery, let $\Phi_t\colon M\to M$
denote the action of $e^{it}$ in the fibre circle. Suppose the circle
preserves the nearly K\"ahler structure and acts freely off its fixed set.
At a fixed point $x$, the differential $(d\Phi_t)_x\colon T_xM\to T_xM$
preserves $\omega_x$ and $\Omega_x$, so it lies in
$\SU(3)$ (Section~\ref{subsec:positive-su3}). In a suitable unitary
basis of $T_xM\cong\C^3$ we have
\[
 (d\Phi_t)_x(u,v,z)=(e^{iat}u,e^{ibt}v,e^{ict}z),\qquad a,b,c\in\Z.
\]
The determinant is $e^{i(a+b+c)t}=1$ for all $t$, so $a+b+c=0$.

Since $\Phi_t$ is an isometry, $\Phi_t(\exp_x\xi)=\exp_x((d\Phi_t)_x\xi)$.
Take a small nonzero vector $\xi$ on a coordinate axis of weight
$m\ne0$. The stabilizer of $\exp_x\xi$ is $\{e^{it}:e^{imt}=1\}$,
of order $|m|$. Since $m\ne0$, the point lies outside the fixed set.
The action there is free, so $|m|=1$. Up to permutation the only
nontrivial triple is $(1,-1,0)$. Thus in exponential coordinates
the fixed set is the complex $z$-axis and the normal action is
$(u,v)\mapsto(e^{it}u,e^{-it}v)$.

The one-centre Taub--NUT space has this action at the nut and the
Hopf fibration at infinity. With the normalization of
Section~\ref{subsec:TN-geom}, the circle length in $\varepsilon^2g_{\TN}$
tends to $4\pi\varepsilon/3$ at infinity. For $\varepsilon=1/k$
this limit equals the circle length on $H/\Z_k$.

\smallskip
\noindent\emph{Finding the surfaces.}
How can we find closed surfaces in $Q$ whose tangent planes lift
horizontally to complex lines in $H$? These lines will give the
$\C$ factor in $\C\times\TN$. We look for two-dimensional orbits
of groups preserving $\tau_H$ and commuting with $S^1_Z$. Since
these groups preserve the horizontal distribution, it suffices to
test one tangent plane on each orbit.

For horizontal vectors $X,Y$ spanning the lifted plane, the test is
\[
 \omega_H(Z,X)=\omega_H(Z,Y)=0,\qquad \Omega_H(Z,X,Y)=0.
\]
Indeed, a horizontal complex line is orthogonal to both $J_HZ$
and $Z$. The first two equalities put $X,Y$ in the complex
two-plane $\{Z,J_HZ\}^\perp$. On this plane $\iota_Z\Omega_H$
is a complex volume form, so the last equality is equivalent to
complex linear dependence.

For example, the diagonal left $\SU(2)$ acts on $Q$ by
$g\cdot(n,b)=(gng^{-1},gbg^{-1})$. A two-dimensional orbit has
a one-dimensional stabilizer. At $n=i$ this means that
$e^{it}be^{-it}=b$ for all $t$, so $b=e^{i\theta}$. Thus the
candidate orbits and their inverse images are
\[
 \begin{aligned}
 \Sigma_\theta&=\SU(2)\cdot(i,e^{i\theta})
       =\{(n,e^{\theta n}):n\in S^2\},\\
 \calO_\theta&=\pi_Q^{-1}(\Sigma_\theta)
       =\{(p,pe^{i\theta}):p\in S^3\}.
 \end{aligned}
\]
At $(1,e^{i\theta})\in\calO_\theta$ the horizontal lifts $X_j,X_\ell$
of Section~\ref{subsec:homog} satisfy the first two equalities.
By~\eqref{eq:OmegaH-CH},
\[
 \Omega_H(Z,X_j,X_\ell)=\frac{2i}{27}(1-2\cos 2\theta).
\]
Thus $\cos 2\theta=1/2$, giving four sections with
\[
 \theta=\frac{\pi}{6},\quad\frac{5\pi}{6},\quad
        \frac{7\pi}{6},\quad\frac{11\pi}{6}\pmod{2\pi}.
\]

\smallskip
\noindent\emph{The circle bundle on the complement.}
For $M_k$ we used the two sections $\Sigma_\pm$ with $\theta=\pm\pi/6$.
Why could we not use just one? Removing one point from
each $S^3$-fibre leaves $\R^3$, where every circle bundle is trivial.
Removing two leaves $(-1,1)\times S^2$, to which we can pull back
the Hopf fibration.
Orient the two linking spheres outwards from the punctures.
By Stokes' theorem on the intervening cylinder, the two
linking degrees must be opposite.

In general, remove disjoint closed connected oriented surfaces
$\Sigma_1,\ldots,\Sigma_d$ from $Q$ and write
$Q'=Q\setminus\bigcup_\alpha\Sigma_\alpha$. We twist $H/\Z_k$
over $Q'$ by a line bundle $L_0$ to obtain $S(\calO(k)\otimes L_0)$.
Since $H/\Z_k$ is trivial over each normal three-ball, the twisted
bundle and $L_0$ have the same degree on the boundary of the ball.
We can prescribe the linking degrees $a_\alpha=\pm1$ precisely when
\begin{equation}\label{eq:more-charge}
 \sum_{\alpha=1}^d a_\alpha[\Sigma_\alpha]=0
 \qquad\text{in }H_2(Q;\Z).
\end{equation}
Indeed, in the exact sequence of $(Q,Q')$ the map
$H^2(Q';\Z)\to H^3(Q,Q';\Z)\cong\Z^d$ records the linking degrees.
The next map sends the $\alpha$th generator to the Poincar\'e dual
of $[\Sigma_\alpha]$.

\begin{figure}[!htbp]
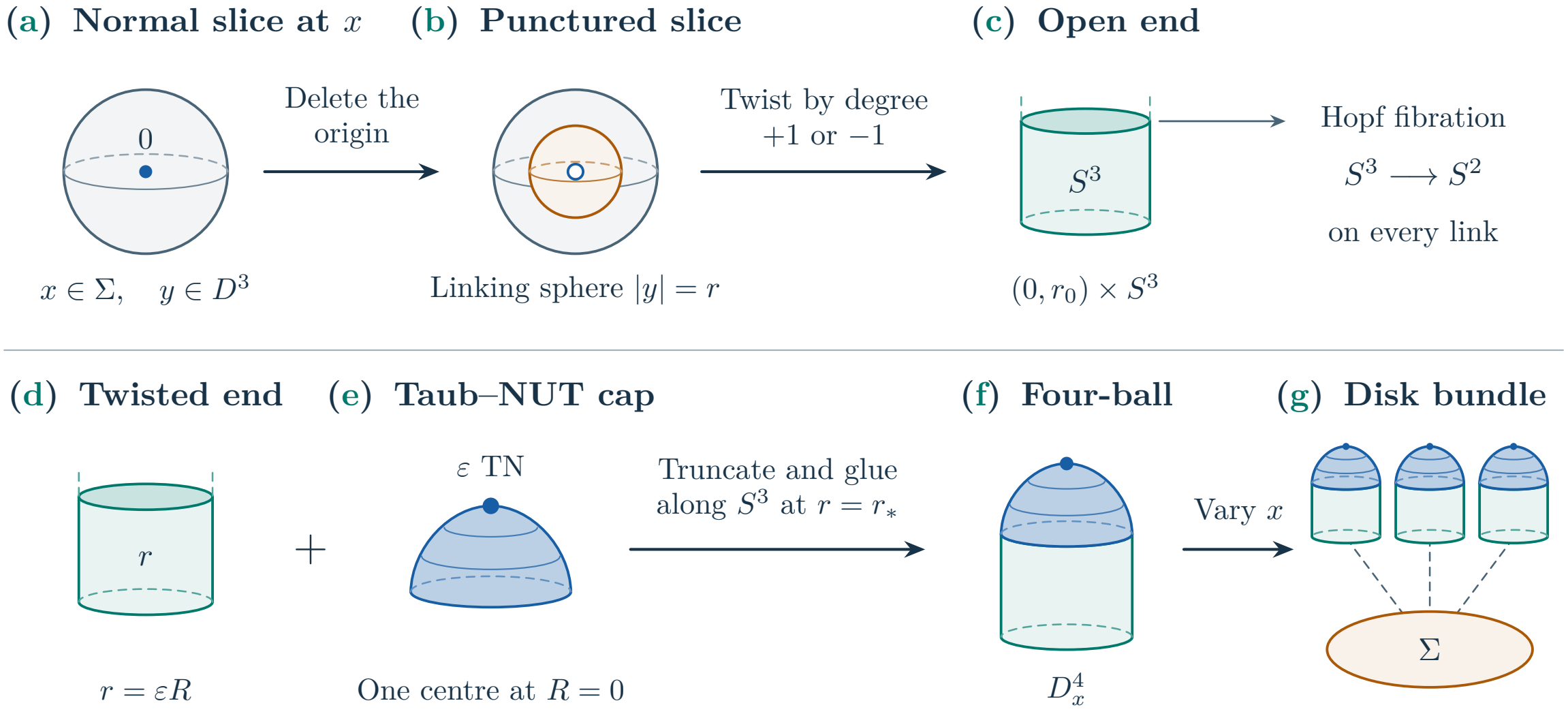

  \begingroup
  \centering
  \input{figures/selected/art}%
  \input{figures/selected/sphere-art}%
  \input{figures/selected/reverse-art}%
  \noindent\resizebox{\linewidth}{!}{\ignorespaces\input{figures/selected/local}\unskip}\par
  \endgroup

\caption{Surgery at a point $x$ of a surface $\Sigma$.
The top row shows the normal three-ball and the circle bundle over
the punctured ball. In the bottom row we glue in a Taub--NUT four-ball.
Throughout these diagrams $r_\ast$ denotes the gluing radius.}\label{fig:more-local}
\end{figure}

As in the construction of $M_k$, we perform the Taub--NUT
surgery along each $\Sigma_\alpha$ (Figure~\ref{fig:more-local}).

\begin{figure}[!htbp]
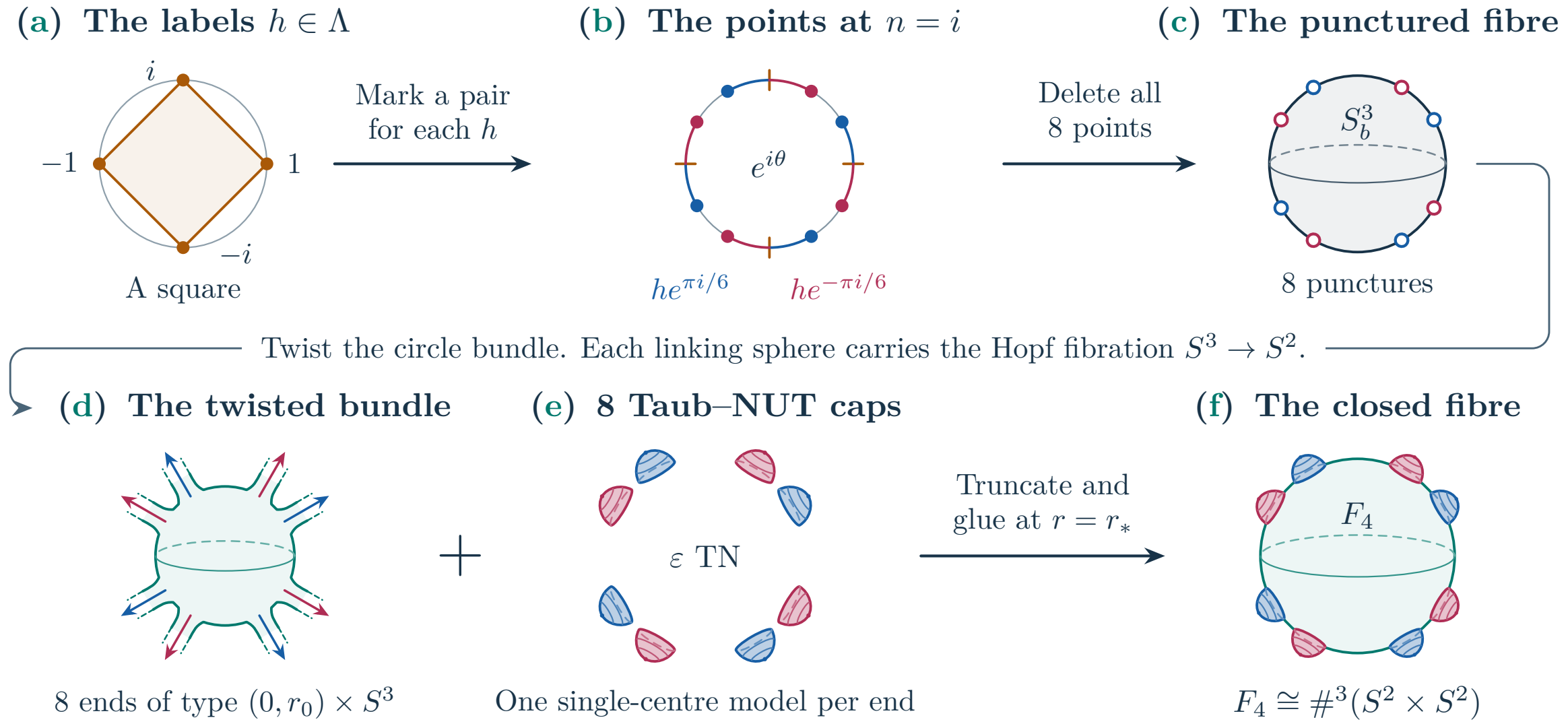

  \begingroup
  \centering
  \input{figures/selected/art}%
  \input{figures/selected/sphere-art}%
  \input{figures/selected/reverse-art}%
  \noindent\resizebox{\linewidth}{!}{\ignorespaces\input{figures/selected/C}\unskip}\par
  \endgroup

\caption{The square. Each vertex gives two punctures in the
fibre over $n=i$, with linking degrees $+1$ (blue) and $-1$
(red).}\label{fig:more-C}
\end{figure}

\begin{figure}[!htbp]
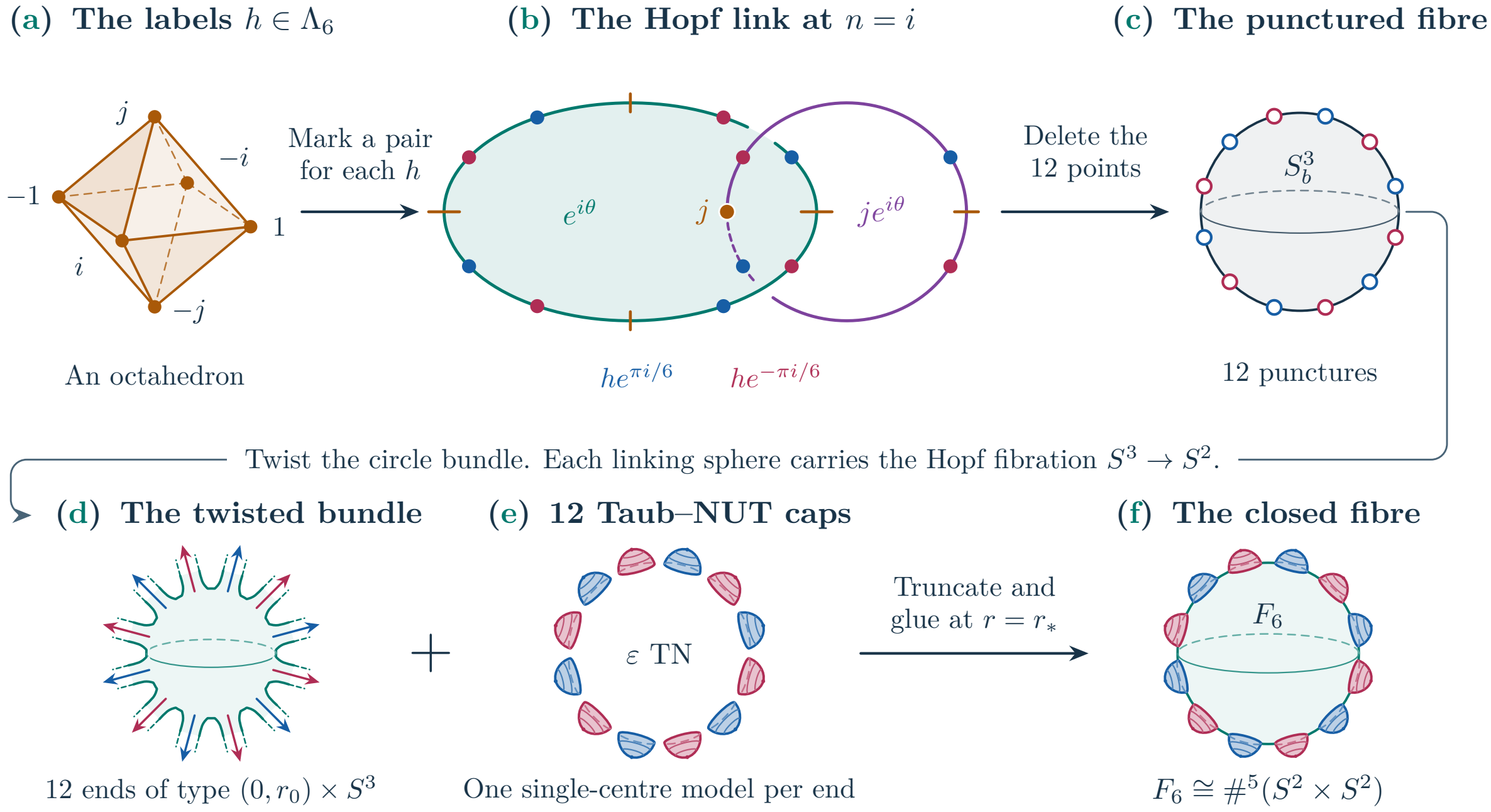

  \begingroup
  \centering
  \input{figures/selected/art}%
  \input{figures/selected/sphere-art}%
  \input{figures/selected/reverse-art}%
  \noindent\resizebox{\linewidth}{!}{\ignorespaces\begin{tikzpicture}[x=1cm,y=1cm,>=Stealth,font=\medtype,text=ink,
 line join=round,line cap=round,every node/.style={inner sep=1pt,align=center}]
  \path[use as bounding box] (0,0) rectangle (17.6,9.88);
  \stephead{2.06}{9.52}{a}{The labels $h\in\Lambda_6$}
  \begin{scope}[shift={(1.85,7.23)},scale=1.12]
    \coordinate (north) at (0,1.02);
    \coordinate (south) at (0,-1.02);
    \coordinate (west) at (-1.03,.16);
    \coordinate (east) at (1.03,-.16);
    \coordinate (front) at (-.35,-.31);
    \coordinate (back) at (.35,.31);
    \path[fill=ochre!9!paper] (north)--(west)--(south)--(east)--cycle;
    \path[fill=ochre!18!paper] (north)--(front)--(west)--cycle;
    \path[fill=ochre!15!paper] (south)--(front)--(east)--cycle;
    \foreach \vtx in {north,south,east,west}{
      \draw[ghost,draw=ochre!80!paper] (back)--(\vtx);
      \draw[edge,draw=ochre] (front)--(\vtx);}
    \draw[edge,draw=ochre] (north)--(west)--(south)--(east)--cycle;
    \foreach \vtx in {north,south,east,west,front,back}{
      \fill[ochre] (\vtx) circle (2.05pt);}
    \sm{-.34}{1.06}{$j$}\sm{.37}{-1.07}{$-j$}
    \sm{1.34}{-.16}{$1$}\sm{-1.41}{.16}{$-1$}
    \sm{-.81}{-.58}{$i$}\sm{.85}{.58}{$-i$}
  \end{scope}
  \sm{1.85}{5.27}{An octahedron}
  \arr{3.62}{7.23}{5.03}{7.23}
  \sm{4.325}{7.93}{Mark a pair\\for each $h$}

  \stephead{8.54}{9.52}{b}{The Hopf link at $n=i$}
  \begin{scope}[shift={(7.57,7.23)},xscale=2.24,yscale=1.31]
    \fill[sea!11!paper] (0,0) circle (1);
    \draw[draw=sea,line width=1.05pt] (51:1)
      arc[start angle=51,end angle=399,radius=1];
    \foreach \ang in {0,90,180,270}{
      \draw[draw=ochre,line width=1pt] (\ang:.917)--(\ang:1.083);
      \foreach \sgn/\tone in {1/blue,-1/rose}{
        \node[circle,fill=\tone,inner sep=0pt,minimum size=4.8pt]
          at (\ang+30*\sgn:1) {};
      }
    }
  \end{scope}
  \begin{scope}[shift={(10.172,7.23)},xscale=1.44,yscale=1.31]
    \draw[draw=violet,line width=1.05pt] (232:1)
      arc[start angle=232,end angle=540,radius=1];
    \draw[draw=violet,line width=.91pt,dash pattern=on 2.2pt off 1.7pt]
      (180:1) arc[start angle=180,end angle=219,radius=1];
    \draw[draw=ochre,line width=1pt] (.9,0)--(1.10,0);
    \node[circle,draw=paper,line width=.6pt,fill=ochre,inner sep=0pt,
          minimum size=5.4pt] at (-1,0) {};
    \foreach \ang in {0,180}{
      \foreach \sgn/\tone in {1/blue,-1/rose}{
        \node[circle,fill=\tone,inner sep=0pt,minimum size=4.8pt]
          at (\ang+30*\sgn:1) {};
      }
    }
  \end{scope}
  \node[anchor=east,text=ochre] at (8.57,7.23) {$j$};
  \node[text=sea] at (6.97,7.23) {$e^{i\theta}$};
  \node[text=violet] at (10.60,7.23) {$je^{i\theta}$};
  \sm{8.54}{5.27}{\textcolor{blue}{$h e^{\pi i/6}$}\qquad\textcolor{rose}{$h e^{-\pi i/6}$}}
  \arr{12.04}{7.23}{14.05}{7.23}
  \sm{13.045}{7.93}{Delete the\\12 points}
  \stephead{15.62}{9.52}{c}{The punctured fibre}
  \nkSphereStage{15.62}{7.23}{1.19}{15/blue,45/rose,75/blue,105/rose,135/blue,165/rose,
    195/blue,225/rose,255/blue,285/rose,315/blue,345/rose}{0}
  \txt{15.62}{7.76}{$S^3_b$}
  \sm{15.62}{5.27}{12 punctures}
  \nkSphereFilling{12}{15/blue,45/rose,75/blue,105/rose,135/blue,165/rose,
    195/blue,225/rose,255/blue,285/rose,315/blue,345/rose}
    {1.055}{.316}{F_6}{\#^{5}(S^2\times S^2)}{(16.90,7.23)--(17.39,7.23)}
\end{tikzpicture}%
\unskip}\par
  \endgroup

\caption{The octahedron. In (b) the circle $je^{i\theta}$ passes
through the disk bounded by $e^{i\theta}$ at $j$. The dashed arc
lies behind the disk. Only the blue and red points are excised.}\label{fig:more-D}
\end{figure}

Every section of $Q\to S^2$, oriented by the base, represents the
same generator of $H_2(Q;\Z)$. Thus we can add sections in pairs
of opposite degrees. Four, eight and twelve sections give
\hyperref[fig:more-A]{A}, \hyperref[fig:more-C]{C} and
\hyperref[fig:more-D]{D} in Table~\ref{tab:further}
(Section~\ref{subsec:more-spheres}). For a single surface,~\eqref{eq:more-charge}
requires that it be null-homologous. In \hyperref[fig:more-B]{B}
each of the two tori bounds a solid torus. Filling one gives $W_1$
and filling both gives $W_2$. By changing the circle after each pair
we can repeat the construction and obtain $W_r$ for all $r\ge1$
(Section~\ref{subsec:more-tori}).

In A--D the equivariant correction preserves the fibre circle action.
To obtain cohomogeneity six
in \hyperref[fig:more-E]{E} we take
a quotient by an involution reversing this circle. Its fixed torus
in $Q$ requires a different filling (Section~\ref{subsec:more-reversal}).

\subsection{More sections of the three-sphere bundle}\label{subsec:more-spheres}
What happens if we use all four sections found above? The two
unused sections are the images of $\Sigma_\pm$ under $b\mapsto-b$.
This suggests translating the original pair by other unit quaternions.

For $h\in S^3$ the map $(p,q)\mapsto(p,hq)$ preserves $\tau_H$
and commutes with $S^1_Z$. Hence the translated sections
\[
 \Sigma_{h,\pm}(n)=(n,h e^{\pm\pi n/6})
\]
still satisfy the complex line condition. Each is an orbit of
the conjugate subgroup $\{(g,hgh^{-1}):g\in\SU(2)\}$ acting on the left.
To choose $N$ pairs it remains to find a set $\Lambda$ of $N$
unit quaternions for which all $2N$ sections are disjoint.

Two sections with the same sign and distinct labels are disjoint.
For opposite signs,
\[
 h e^{\pi n/6}=h'e^{-\pi n/6}
 \quad\Longleftrightarrow\quad h^{-1}h'=e^{\pi n/3}.
\]
As $n$ varies in $S^2$, $e^{\pi n/3}$ runs through all
unit quaternions with real part $1/2$. Thus we need only exclude
$\langle h,h'\rangle=1/2$. 

We give $\Sigma_{h,+}$ and $\Sigma_{h,-}$ linking degrees $+1$ and
$-1$, respectively, using the outward orientations in the same $S^3_b$.
Since the linking degrees are Chern numbers, the curvature fluxes in
Section~\ref{subsec:normal-coframes} have the opposite signs.
Each pair satisfies~\eqref{eq:more-charge}.

Over each $n$ we have $2N$ punctures and hence $2N$ four-balls
to attach. Denote the closed four-dimensional fibre by $F_N$.
The punctured three-sphere is simply connected, and the fibre circle
bounds a disk in the Hopf three-sphere over any link. Thus $F_N$ is
simply connected. Its tangent bundle is trivial away from the nuts,
so $F_N$ is spin. The circle has $2N$ fixed points, giving
$\chi(F_N)=2N$. The classification of simply connected four-manifolds
with a circle action~\cite[Theorem~2.1]{FinePanov} gives
\[
 F_1=S^4,\qquad F_N\cong\#^{\,N-1}(S^2\times S^2)\quad(N\ge2).
\]
The result is an $F_N$-bundle over $S^2$. The base contributes one
more generator in degree two, so $b_2=2N-1$ and $b_3=0$.

\smallskip
\noindent\emph{The symmetries of the configuration.}
Each section is an $\SU(2)$-orbit, but the subgroup depends on
$h$. To see which left translations preserve the whole
configuration, let $(a,c)\in\SU(2)\times\SU(2)$. Its action on
$Q$ takes $\Sigma_{h,\pm}$ to $\Sigma_{cha^{-1},\pm}$, since
\[
 c h e^{\pm\pi n/6} a^{-1}
    =(cha^{-1})e^{\pm\pi(ana^{-1})/6}.
\]
A connected group preserving the finite set $\Lambda$ must fix
each label. After translating the labels we may assume $1\in\Lambda$.
Fixing $1$ forces $c=a$, so the remaining condition is
\[
 aha^{-1}=h\qquad\text{for all }h\in\Lambda.
\]
Thus the imaginary parts of the labels determine which rotations
fix every label. Real labels impose no restriction. One nonzero
imaginary part fixes the axis of rotation, while two linearly
independent imaginary parts rule out all nontrivial rotations. The fibre
circle remains in all three cases.

\begin{figure}[!htbp]
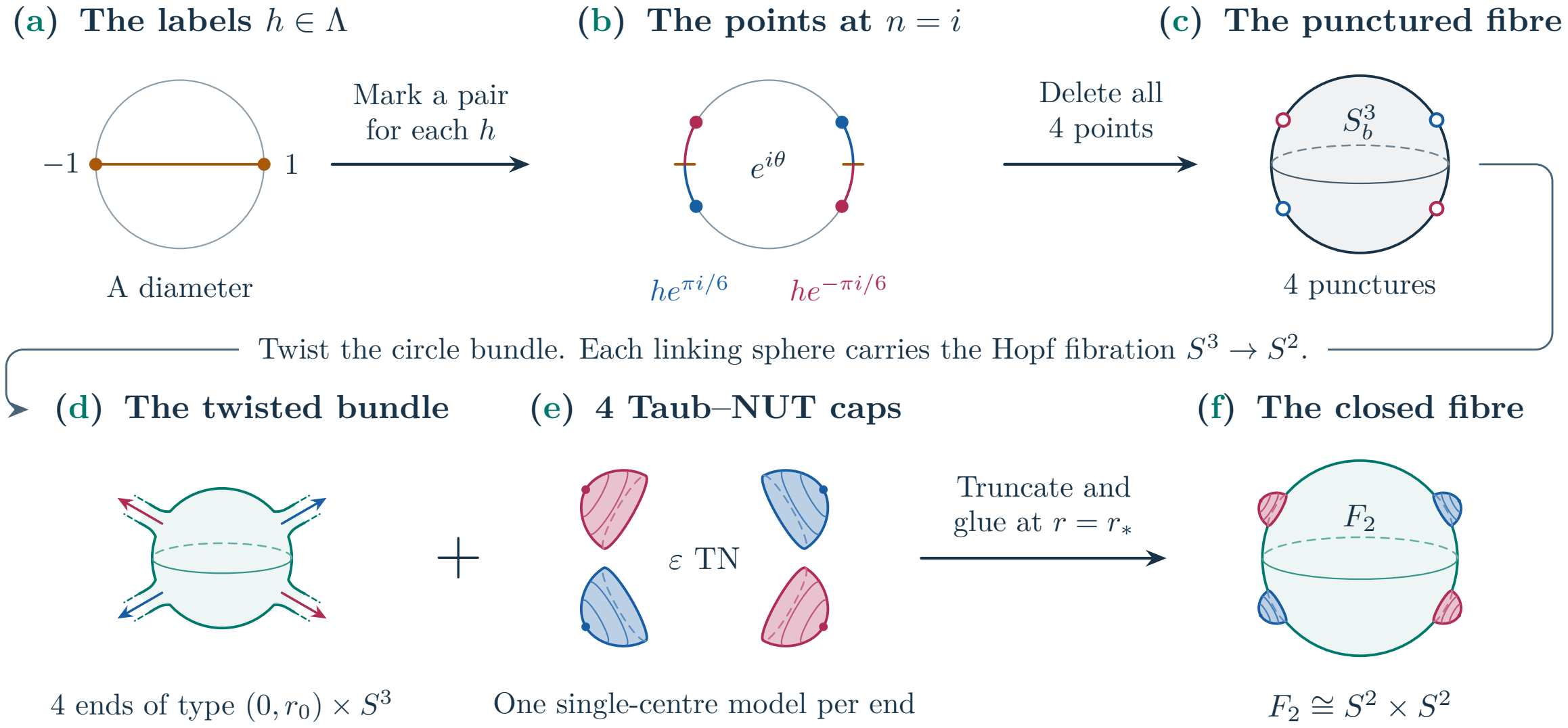

  \begingroup
  \centering
  \input{figures/selected/art}%
  \input{figures/selected/sphere-art}%
  \input{figures/selected/reverse-art}%
  \noindent\resizebox{\linewidth}{!}{\ignorespaces\input{figures/selected/A}\unskip}\par
  \endgroup

\caption{The endpoints of a diameter give four sections.
The gold marks in (b) are the original labels. The blue and red
points have linking degrees $+1$ and $-1$, respectively. Filling
all four ends gives $S^2\times S^2$ over each $n$.}\label{fig:more-A}
\end{figure}

\medskip
\noindent\emph{A. Four sections.}
Take $\Lambda=\{1,-1\}$. The two pairs $\Sigma_{1,\pm}$ and
$\Sigma_{-1,\pm}$ are precisely the four orbits found in
Section~\ref{subsec:more-local}. All four are invariant under the
same diagonal $\SU(2)$. Over $n=i$ the four points $e^{i\theta}$
have alternating linking degrees (Figure~\ref{fig:more-A}).
We glue in four Taub--NUT four-balls in each fibre and obtain
$F_2\cong S^2\times S^2$.

To see how these fibres fit together, write the two spheres as
$t_s^2+|v_s|^2=1$, with $t_s\in\R$, $v_s\in\C$ and $s=1,2$.
As in~\eqref{eq:K-action}, the fibre circle acts by
\[
 (v_1,v_2)\longmapsto(e^{i\phi}v_1,e^{-i\phi}v_2).
\]
Consider the projection onto the square $[-1,1]^2$ given by
the two heights $(t_1,t_2)$. Over each interior point the fibre
is a two-torus. On the boundary of the square at least one
of $v_1,v_2$ vanishes, so each fibre consists of a single orbit.
The four corners correspond to the four fixed points. This gives $S^3$ as the orbit space. 

The stabilizer $e^{it}$ of $i\in S^2$ acts on $b$ by conjugation,
rotating the plane spanned by $j,\ell$ through $2t$. Thus $v_1v_2$
has weight two. We choose the lift with weights $k+2$ and $-k$ on
$v_1$ and $v_2$, so $k$ is the smaller absolute weight. Thus we obtain the fibre product
\[
 X_k=S(\R\oplus\calO(k+2))
      \times_{S^2}S(\R\oplus\calO(-k)).
\]
Since we take the fibre product over the common base $S^2$,
$X_k$ is an $S^2\times S^2$-bundle over $S^2$.
Both sphere bundles have clutching class $k\bmod 2$ in
$\pi_1(\SO(3))$. For even $k$ they are trivial, whereas
for odd $k$ they are both isomorphic to the nontrivial oriented sphere bundle
$E=S(\R\oplus\calO(1))\to S^2$. Hence
\[
 X_k\cong\begin{cases}
 (S^2)^3 & \text{for even }k,\\
 E\times_{S^2} E & \text{for odd }k.
 \end{cases}
\]
As in~\eqref{eq:Mk-equiv}, the central element $-1$ of $\SU(2)$
acts on both coordinates by $(-1)^k$. Together with the fibre
circle, the diagonal $\SU(2)$ therefore gives
\[
  \operatorname{Isom}_0(X_k,g)=\Aut_0(X_k,\tau)=
  \begin{cases}
    \SO(3)\times S^1 & \text{for even }k,\\
    \Ugrp(2) & \text{for odd }k.
  \end{cases}
\]
Both actions have cohomogeneity two.

\medskip
\noindent\emph{C. A square.}
To retain just one circle of diagonal rotations we add a second
diameter perpendicular to the first. Take $\Lambda_4=\{\pm1,\pm i\}$.
In the fibre over $n=i$ all eight punctures lie on the circle
$\{e^{i\theta}\mid \theta\in \R\}$. Each vertex gives two punctures
of opposite linking degrees, one on either side of the vertex. Filling the eight ends gives
$F_4\cong\#^3(S^2\times S^2)$.

The local degrees determine the circle bundle over each punctured
fibre. To specify it over the whole complement we also fix its degree
on the constant section $b=\ell$, which misses all eight sections.
We take $L_0$ to have degree zero there, so the twisted bundle has
degree $k$. Denote the resulting $F_4$-bundle over $S^2$ by $Y_{4,k}$.
As $n$ varies over $S^2$, the eight nuts trace out eight disjoint
two-spheres in $Y_{4,k}$ fixed pointwise by the fibre circle.
Each projects onto one of the sections $\Sigma_{h,\pm}$ in $Q$.

The remaining diagonal rotations fix $i$, rotate
$\spn\{j,\ell\}$ and lift to $Y_{4,k}$. Together with the fibre
circle they give
\[
  \operatorname{Isom}_0(Y_{4,k},g)=\Aut_0(Y_{4,k},\tau)=T^2.
\]
The action has cohomogeneity four.

\medskip
\noindent\emph{D. An octahedron.}
To eliminate the remaining diagonal rotations, add a third
diameter with endpoints $\pm j$. The vertices
$\Lambda_6=\{\pm1,\pm i,\pm j\}$ have pairwise inner products $0$
or $-1$, so all twelve sections are disjoint.

In the fibre over $n=i$ we mark the twelve points $he^{\pm\pi i/6}$.
Write $b=z_1+z_2j$ and consider the Hopf map $b\mapsto[z_1:z_2]$
on this three-sphere. The eight points from C lie on the fibre
$z_2=0$ over $[1:0]$. Since $je^{i\theta}=e^{-i\theta}j$, the four
new points lie on the fibre $z_1=0$ over $[0:1]$.

Filling all twelve ends gives $F_6\cong\#^5(S^2\times S^2)$.
As in C, we prescribe degree $k$ for the twisted circle bundle on
the constant section $b=\ell$, which still misses all twelve punctures
in each fibre. This gives an $F_6$-bundle $Y_{6,k}\to S^2$.
The twelve nuts trace out twelve disjoint fixed two-spheres in $Y_{6,k}$.

Since the identity is the only rotation fixing both $i$ and $j$,
the fibre circle is the entire identity component,
\[
  \operatorname{Isom}_0(Y_{6,k},g)=\Aut_0(Y_{6,k},\tau)=S^1.
\]
Its action has cohomogeneity five.

\smallskip
\noindent\emph{The topology of $Y_{N,k}$.}
For $N=4,6$ the fibre is independent of $k$, but the total space
varies with $k$. We have $b_2(Y_{4,k})=7$, $b_2(Y_{6,k})=11$ and
$b_3=0$ in both cases. 

\subsection{Surgery along tori}\label{subsec:more-tori}
\leavevmode\par\nopagebreak\smallskip
\noindent\emph{B. One or two tori.}
Can we perform the surgery along a single connected surface?
By~\eqref{eq:more-charge} such a surface must be null-homologous.
No section of $Q\to S^2$ has this property. We look instead for
two-dimensional torus orbits in $Q$.

The two left circles $(p,q)\mapsto(e^{iu}p,e^{iv}q)$ together with
$S^1_Z$ generate a three-torus on $H$. By~\eqref{eq:Q-eta0} the
residual two-torus acts on $Q$ by
\[
 (n,b)\longmapsto(e^{iu}ne^{-iu},e^{iv}be^{-iu}).
\]
Every orbit projects to a circle or a point in $S^2$. Since
$Q\to S^2$ induces an isomorphism on $H_2$, each two-dimensional
orbit is null-homologous.

For which orbits do the tangent planes lift to complex lines?
Put $a_1=p^{-1}ip$ and $a_2=q^{-1}iq$. The generators of the two
left circles and the right circle have Maurer--Cartan components
\[
 E_1=(a_1,0),\qquad E_2=(0,a_2),\qquad Z=(i,i).
\]
Subtracting multiples of $Z$ to make $E_1,E_2$ horizontal does not
change the contractions in Section~\ref{subsec:more-local}.
The coframe of Section~\ref{subsec:homog} gives
\[
 \begin{aligned}
 \bigl(\omega_H(Z,E_1),\omega_H(Z,E_2)\bigr)
    &=\frac{2\sqrt3}{9}\bigl(-\langle i,a_1\rangle,\langle i,a_2\rangle\bigr),\\
 \Omega_H(Z,E_1,E_2)&=-\frac{8i}{27}\det(i,a_1,a_2).
 \end{aligned}
\]
The three contractions vanish precisely when $a_1,a_2\perp i$
and $\det(i,a_1,a_2)=0$.
For unit vectors $a_1,a_2$ these conditions reduce to
$a_1\perp i$ and $a_2=\pm a_1$. Now $n=pip^{-1}$ and $q=bp$, so
\[
 a_1\perp i\quad\Longleftrightarrow\quad n\perp i,\qquad
 a_2=\pm a_1\quad\Longleftrightarrow\quad ib=\pm bi.
\]
The first condition selects the equator $L=\{n\in S^2:n\perp i\}$.
The unit quaternions commuting with $i$ form $C_i=\exp(i\R)$,
and those anticommuting with $i$ form $C_i j$. We obtain two orbits
\[
 T_+=L\times C_i,\qquad T_-=L\times(C_i j).
\]
Indeed, the first left circle moves $n$ around $L$ and the second
moves $b$ around either circle. At $n\in L$ the only pairs fixing
$(n,b)$ are $(1,1)$ and $(-1,-1)$, the kernel of the action on $Q$.
Thus both tori are regular orbits. For a hemisphere $B^2$ bounded by $L$,
\[
 T_+=\partial(B^2\times C_i),\qquad T_-=\partial(B^2\times(C_i j)).
\]
Thus we may choose either torus or both.

First remove only $T_+$. Every fibre over $S^2\setminus L$ remains
intact. Over each $n\in L$ we delete the circle $C_i$ from $S^3$.

If we also remove $T_-$, we delete a Hopf link from each fibre over
$L$. Write $b=z_1+z_2j$ with $(z_1,z_2)\in S^3\subset\C^2$.
The circles $C_i$ and $C_i j$ are the fibres of the Hopf map
$b\mapsto[z_1:z_2]$ over $[1:0]$ and $[0:1]$. Hence
\[
 S^3\setminus(C_i\cup C_i j)\cong T^2\times(0,1).
\]

\begin{figure}[!htbp]
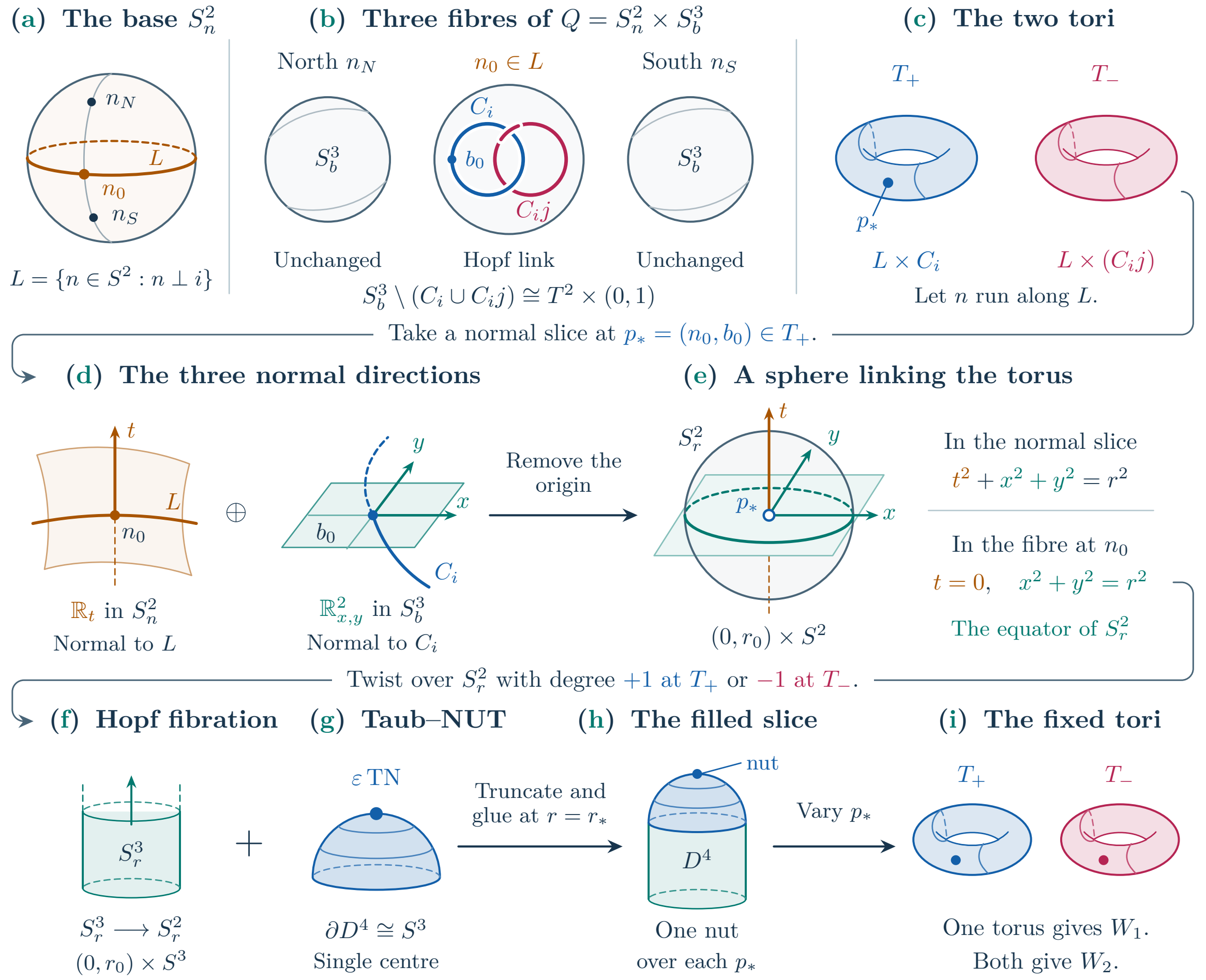

\centering
\begingroup
\input{figures/selected/art}
\noindent\resizebox{\linewidth}{!}{\input{figures/selected/B}\unskip}\par
\endgroup
  \caption{The Hopf link in (b) lies in the original $S^3$.
The Hopf fibration in (f) lies over the normal sphere in (e).
The degrees use a common orientation of the orbit space, chosen
to give $+1$ at $T_+$.}\label{fig:more-B}
\end{figure}

At the point $p_\ast=(n_0,b_0)\in T_+$ in Figure~\ref{fig:more-B}, take
the latitude $t$ on $S^2$ and write
$z_2=x+iy$ near $C_i$. Then
\[
 N_{p_\ast}T_+\cong
 \underbrace{\R_t}_{\text{normal to }L\text{ in }S^2}
 \ \oplus\
 \underbrace{\R^2_{(x,y)}}_{\text{normal to }C_i\text{ in }S^3}.
\]
Together with the two circle coordinates on $T_+$ these give
\[
 Q\cong_{\rm loc}\R^2\times\R^3,\qquad
 Q\setminus T_+\cong_{\rm loc}\R^2\times(\R^3\setminus\{0\}).
\]
In this slice $T_+$ meets $\R^3$ only at the origin. Its link is the
two-sphere $t^2+x^2+y^2=r^2$. The fibre over $n_0$ meets this sphere
only in the equator $t=0$.

Take a sufficiently large positive integer $k_1$ and put $\varepsilon=1/k_1$.
Twist $H/\Z_{k_1}$ by degree $+1$ at $T_+$ and, if we also remove
$T_-$, by degree $-1$ there.

Over each point of $T_+$ we glue in a four-ball from $\varepsilon\,\TN$
along the Hopf fibration over the normal sphere. The nuts form a
fixed torus. Filling $T_+$ gives $W_1$. Filling $T_-$ as well, with
$z_1$ in place of $z_2$, gives $W_2$ (Figure~\ref{fig:more-B}).

The two left circles lift to the twisted bundle. Their lifts commute
with the fibre circle and act by translations on the fixed tori.
Since $b_2(W_1)=1$ and $b_2(H)=0$, $W_1$ alone would disprove
the conjecture of Moroianu and Nagy~\cite[Section~1]{MN}.

\smallskip
\noindent\emph{Repeating the surgery.}
On $W_2$ the fibre circle fixes the two new tori. To repeat
the construction we need a different free circle and two
regular orbits adapted to it. We first determine how these
orbits vary with the circle direction.

Put $W_0=H$. On $W_{2s}$ write $T^3=\mathfrak t/(2\pi\Lambda)$
for the effective torus and $(\omega,\Omega)$ for the nearly
K\"ahler forms. For a primitive $v\in\Lambda$ generating a free
circle $K_v$, consider
\[
 W_{2s}\xrightarrow{\ /K_v\ } Q_v=W_{2s}/K_v
 \xrightarrow{\ \pi_v\ } X=W_{2s}/T^3 .
\]
On a regular orbit $\calO_\xi$ the action identifies each tangent
space with $\mathfrak t$. Under this identification the restricted
invariant forms are constant along the orbit since $T^3$ is abelian.
By Section~\ref{subsec:more-local}, the tangent planes of
$\pi_v^{-1}(\xi)=\calO_\xi/K_v$ lift horizontally to complex
lines precisely when
\begin{equation}\label{eq:more-orbit}
 \Omega|_{\calO_\xi}=0,\qquad
 \ker(\omega|_{\calO_\xi})=\R v .
\end{equation}
Indeed, evaluating on $v$ and two horizontal lifts gives the
three contractions there, and $\omega$ is nonzero on a complex
line. Wherever $\omega|_{\calO_\xi}\ne0$, put
$P(\xi)=\ker(\omega|_{\calO_\xi})\in\Pbb(\mathfrak t)$.
We seek two preimages of $[v]$ among the orbits on which
$\Omega$ vanishes.

\smallskip
\noindent\emph{The two families on $H$.}
Dividing by the two left circles gives $(a_1,a_2)\in S^2\times S^2$.
For heights $x=\langle i,a_1\rangle$, $y=\langle i,a_2\rangle$
in $(-1,1)$ write
\[
 \begin{aligned}
 a_1&=xi+\sqrt{1-x^2}(\cos\theta_1\,j+\sin\theta_1\,\ell),\\
 a_2&=yi+\sqrt{1-y^2}(\cos\theta_2\,j+\sin\theta_2\,\ell).
 \end{aligned}
\]
The right circle sends $a_r$ to $e^{-it}a_re^{it}$, subtracting
$2t$ from both angles. Thus $\theta=\theta_2-\theta_1$ modulo
$2\pi$ parametrizes the orbits over $(x,y)$. Over each boundary point of
the square there is only one orbit, since at least one vector
is a pole. This gives $X\cong S^3$ as in A.
Only at the four corners does the right circle fix both vectors.

The three circles act with kernel generated by $(-1,-1,-1)$, and
$Z=xE_1+yE_2$ along the four singular orbits. Hence the period
lattice and primitive stabilizer vectors in the basis $(E_1,E_2,Z)$ are
\[
 \Lambda_0=\Z^3+\Z\,\tfrac12(1,1,1),\qquad
 w_{x,y}=\tfrac12(-x,-y,1),\qquad x,y\in\{1,-1\}.
\]

Since $\det(i,a_1,a_2)=\sqrt{(1-x^2)(1-y^2)}\sin\theta$,
the first condition in~\eqref{eq:more-orbit} cuts out two
disks $U_+=D\times\{0\}$ and $U_-=D\times\{\pi\}$ over a small
disk $D$ about $(0,0)$. Their centres are the images of $T_\pm$
under $\pi_Z$. In the basis above, the kernel of the restricted
two-form is spanned by
\[
 \begin{aligned}
 \mu_\pm
 &=\tfrac9{2\sqrt3}
   \bigl(\omega_H(E_2,Z),\omega_H(Z,E_1),\omega_H(E_1,E_2)\bigr)\\
 &=\bigl(-y,-x,xy\pm\sqrt{(1-x^2)(1-y^2)}\bigr).
 \end{aligned}
\]
Thus $P_\pm=P|_{U_\pm}$ sends $(x,y)$ to $[\mu_\pm(x,y)]$.
At the centres $\mu_\pm=\pm Z$ and the first two components
have independent differentials. Thus, after shrinking the disks,
$P_\pm$ are diffeomorphisms onto a common disk $V$ about $[Z]$.
At $[Z]$ the two values of $\omega_H(E_1,E_2)$ are
$\pm2\sqrt3/9$. By continuity the two forms over each $[a]\in V$
induce opposite orientations on $\mathfrak t/\R a$.

Simultaneous conjugation by $j$ preserves the structure,
reverses the torus generators and acts on $X$ by
$(x,y,\theta)\mapsto(x,y,-\theta)$. It fixes $U_\pm$ pointwise
in $X$. On any orbit preserved by this involution, the restriction
of $\Omega$ to $\mathfrak t$ equals its negative, since all
three arguments change sign. This ensures the first
condition in~\eqref{eq:more-orbit} at each step.

\smallskip
\noindent\emph{From $W_{2s}$ to $W_{2s+2}$.}
At each step we use $X,\Lambda,\omega,\Omega,P$ for the current
manifold and primes for the next one. Suppose $X\cong S^3$ and
the involution fixes two disjoint disks $U_\pm$ of regular orbits
pointwise in $X$, with $P_\pm$ diffeomorphisms onto a common disk
$V$ and the induced orientations opposite as above.
Fix a primitive $v\in\Lambda$ with $K_v$ free and $[v]\in V$,
starting with $v=Z$. The two points and the tori for this surgery are
\[
 x_\pm=P_\pm^{-1}([v]),\qquad \Sigma_\pm=\pi_v^{-1}(x_\pm).
\]

Let $w_1,\ldots,w_N$ be the primitive generators of the circle
stabilizers, where $N=4+2s$. On $H$ these are the four $w_{x,y}$.
The circle $K_v$ acts freely if and only if $T^3\to T^3/K_v$ is injective on
each stabilizer, or, equivalently, when each $w_\alpha$ projects
to a primitive vector in $\Lambda/\Z v$.

To construct $W_r$ with $r>2s+2$, we need a new free
circle action on $W_{2s+2}$. We first choose a vector
$a\in\Lambda$ with $[a]\in V\setminus\{[v]\}$ and then
use the change in the period lattice under the finite
quotient to obtain a free circle generated by $a+v/k$.
Let $\bar w_\alpha$ denote the image of $w_\alpha$ in
$\Lambda/\Z v$. Choose a basis $(\bar a,\bar u)$ of this
rank-two lattice such that $\bar a$ is not parallel to
any of the $\bar w_\alpha$. Lifting $\bar a$
and $\bar u$ to $a,u\in\Lambda$, we obtain a basis
$(a,u,v)$ of $\Lambda$. Then
\[
 w_\alpha=A_\alpha a+B_\alpha u+C_\alpha v,\qquad
 B_\alpha\ne0,\qquad \gcd(A_\alpha,B_\alpha)=1
\]
by the choice of $a$ and the freeness of $K_v$. Since $[a+mv]\to[v]\in V$ as $m\to\infty$, we may
choose the lift $a$ so that $[a]\in V$. Fix $a$ and a closed disk
$B\subset V$ about $[a]$ missing $[v]$. The next pair will
lie near $y_\pm=P_\pm^{-1}([a])$ in $D_\pm=P_\pm^{-1}(B)$.
Since the disks miss $x_\pm$, they avoid the surgery regions
for large $k$.

Now divide by $\Z_k\subset K_v$ for sufficiently large $k=k_{s+1}$,
taking $k$ divisible by every $|B_\alpha|$ if we are to continue.
On $X\setminus\{x_+,x_-\}\cong S^2\times\R$ take the line bundle
$L_0$ of degrees $+1,-1$ on the two outward linking spheres.
Twist by $\pi_v^*L_0$ and fill both ends as in
Figure~\ref{fig:more-B}. If the field generated by $v$ has
length $\ell_\pm$ on $\calO_{x_\pm}$, the quotient circle has
length $2\pi\ell_\pm/k$. We take $\varepsilon=1/k$ and
$v_0=\ell_\pm^{-2}$ in~\eqref{eq:TN-V}.
The action of the quotient torus on the twisted bundle extends
over the fillings. The Hopf quotient of each four-ball is
a three-ball, so $X'\cong S^3$.

\smallskip
\noindent\emph{The next pair of orbits.}
The quotient by $\Z_k$ shortens the period of $v$ to $2\pi/k$,
so the new lattice in $\mathfrak t$ is
$\Lambda'=\Lambda+\Z(v/k)$. The fibre circle fixes both new
tori, giving $w_{N+1}=w_{N+2}=v/k$. The twist is trivial near
the old singular orbits. Each $w_\alpha$ remains primitive,
since replacing $v$ by $v/k$ in a basis of $\Lambda$ containing
$v,w_\alpha$ gives a basis of $\Lambda'$.

To continue, put $v'=a+v/k$. In the basis $(v',u,v/k)$ of
$\Lambda'$ we have
\[
 w_\alpha=A_\alpha v'+B_\alpha u+(kC_\alpha-A_\alpha)\frac vk.
\]
Since $B_\alpha$ divides $k$, we have
$\gcd(B_\alpha,kC_\alpha-A_\alpha)=\gcd(B_\alpha,A_\alpha)=1$.
Thus all the stabilizer generators, including $v/k$, project
to primitive vectors modulo $v'$, so $K_{v'}$ acts freely.

We now find the two orbits for $K_{v'}$ near $y_\pm$.
The involution on $W_{2s}$ descends to $W_{2s}/\Z_k$,
lifts to the twisted circle bundle and extends over
both Taub--NUT fillings. Away from the fillings we identify $D_\pm$ with the same disks
in $X'$. The lifted involution fixes these disks pointwise in $X'$
and still reverses the torus generators. With the correction
made equivariantly, the argument on $H$ gives
$\Omega'|_{\calO_\xi}=0$ for every $\xi\in D_\pm$.
Recall that $\omega=\omega_{\mathrm{hor}}
+\eta\wedge\iota_v\omega$, where $\eta$ is the connection
form with $\eta(v)=1$. The twist replaces $\eta$ by
$\eta+\beta$, where $\beta$ is locally pulled back from $X$.
Since each orbit projects to a point in $X$, the additional
term $\beta\wedge\iota_v\omega$ vanishes on the orbit.
Thus before correction the twist leaves the restriction of
$\omega$ to each orbit unchanged. Since the correction tends to zero in $C^1$
over $D_\pm$, the kernel map $P'$ of $\omega'$ satisfies
\[
 P'\circ P_\pm^{-1}\longrightarrow\id\quad\text{in }C^1(B),
 \qquad [v']=[a+v/k]\longrightarrow[a].
\]
By the inverse function theorem $P'(D_+)$ and $P'(D_-)$ contain
a common fixed neighbourhood of $[a]$ for all sufficiently
large such $k$. Thus $P'(x'_\pm)=[v']$
has solutions $x'_\pm\to y_\pm$, one in each disk. Restricting
the local inverses to a common disk $V'$ about $[v']$ gives
$U'_\pm$, and the induced orientations remain opposite by continuity.
We fix $k$ and hence $v'$ and $x'_\pm$ before choosing $k_{s+2}$.
The two candidate tori are $\Sigma'_\pm=\pi_{v'}^{-1}(x'_\pm)$.

\smallskip
\noindent\emph{The last surgery.}
To obtain $W_{2s+1}$, replace $x_-$ by the image $x_0$ of a
singular orbit. Its preimage $C$ in $Q_v$ is a circle.
The stabilizer acts freely on the unit normal sphere, so both
weights have absolute value one. Thus near $C$ the map
$\pi_v$ is $S^1\times D^4\to D^3$, $(\lambda,z)\mapsto h(z)$,
where $h$ is the quotient by $z\mapsto e^{it}z$.
Join $x_+$ to $x_0$ by an embedded arc with regular interior,
radial near $x_0$. The radial segment lifts under $h$ to a disk
in a complex line, and the rest of the arc adds a collar.
Thus $\Sigma_+$ bounds a solid torus in $Q_v$ and satisfies
\eqref{eq:more-charge} on its own.

Pull back the line bundle of linking degrees $+1,-1$ at
$x_+,x_0$. Near $\Sigma_+$ the orbit map is a product
projection, so the pullback has
degree $+1$ on the normal link. Near $C$ the pullback extends
equivariantly. Indeed, in the unit frame $z/|z|$ of the
pullback of the tautological line on $\CP^1$ the stabilizer
acts by $(z,w)\mapsto(e^{it}z,e^{-it}w)$. This action extends
over $z=0$, with the opposite fibre weight for the dual.
The twisted bundle therefore needs a Taub--NUT filling only
over $\Sigma_+$.

For either parity the last step allows any sufficiently large $k$.
The resulting manifold is simply connected and spin with
$H_2(W_r;\Z)=\Z^r$, $b_3=2r+2$, vanishing first Pontryagin class
and vanishing cup products of degree-two classes. Wall's
classification~\cite{Wall} gives the connected sum in the introduction.
For every $r\ge1$ we obtain
\[
 \operatorname{Isom}_0(W_r,g)=\Aut_0(W_r,\tau)=T^3
\]
acting with cohomogeneity three.

Dixon~\cite[Corollary~1.2]{Dixon} proved that a complete toric
nearly K\"ahler six-manifold has at least four singular orbits.
The homogeneous example $S^3\times S^3$ attains this bound.
Since each torus surgery adds one singular orbit,
$W_r$ has exactly $4+r$ singular orbits.

\subsection{Reversing the circle}\label{subsec:more-reversal}
To eliminate the circle symmetry of Example D we conjugate both
factors of $H$ by $j$. Since $je^{it}j^{-1}=e^{-it}$, this reverses
$S^1_Z$ and by~\eqref{eq:Q-eta0} induces
\[
 \iota(n,b)=(-Tn,Tb),\qquad T=\Ad_j.
\]
We use circle bundles on which $\iota$ lifts to an involution
$\widetilde\iota$ with $\widetilde\iota z\widetilde\iota^{-1}=z^{-1}$
for $z\in S^1$. Thus a fibre rotation $z$ descends to the quotient
precisely when $z=z^{-1}$, that is, when $z=\pm1$.

The $+1$ and $-1$ eigenspaces of $T$ are $U=\spn_\R\{1,j\}$ and $V=Ui$. Thus
\[
 D=\mathrm{Fix}(\iota)=\{n\in S^2:n\perp j\}\times C_j,\qquad C_j=\exp(j\R)=S(U).
\]
This torus is a translate of $T_+$ in B. For each unit quaternion $a$, $\iota$ exchanges
\[
 \Sigma_{a,+}\colon b=a e^{\pi n/6},\qquad
 \Sigma_{Ta,-}\colon b=(Ta)e^{-\pi n/6}.
\]
The lift reverses the fibre, so the linking degrees must be opposite.
As in Section~\ref{subsec:more-spheres}, $p$ distinct labels
$a_1,\ldots,a_p$ give $2p$ disjoint sections precisely when
\begin{equation}\label{eq:more-incidence}
 w_{rs}:=\langle a_r,Ta_s\rangle\ne\tfrac12
 \qquad (1\le r,s\le p).
\end{equation}
Each pair gives a sphere $\Sigma_a\subset Q_\iota=Q/\langle\iota\rangle$
disjoint from $D$.

\smallskip
\noindent\emph{Step 1. Twist along the $p$ pairs.}
Remove only the $2p$ sections from $Q$, leaving $D$ in place.

\begin{figure}[!htbp]
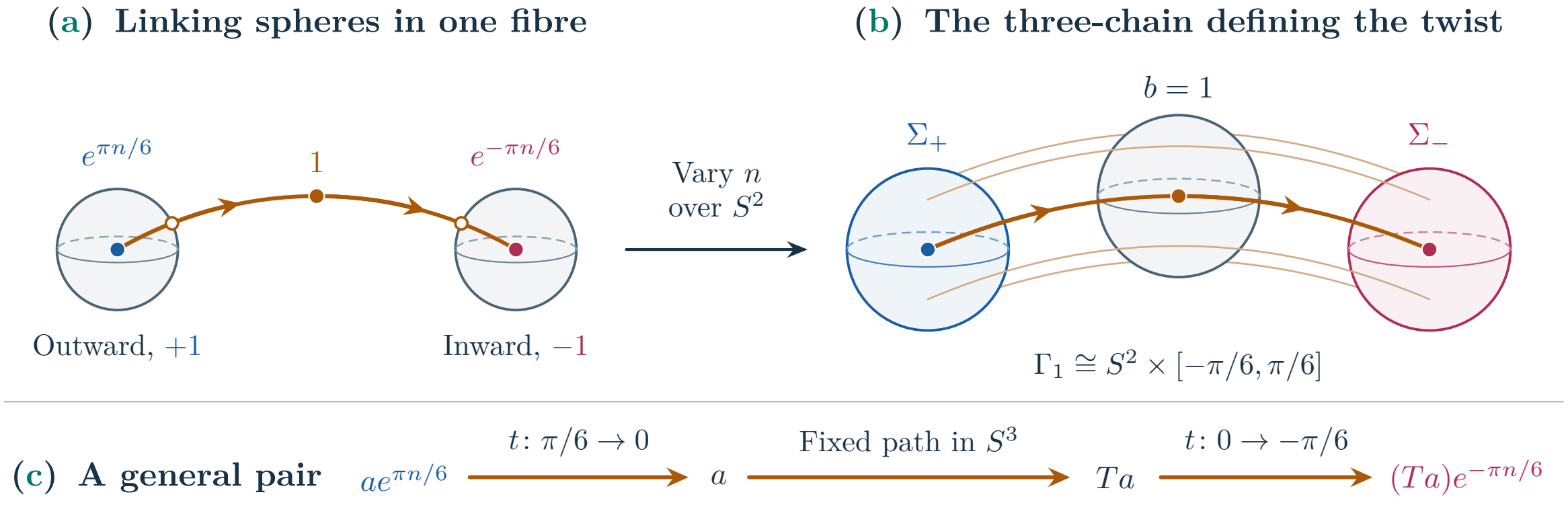

  \begingroup
  \centering
  \input{figures/selected/art}%
  \input{figures/selected/sphere-art}%
  \input{figures/selected/reverse-art}%
  \noindent\resizebox{\linewidth}{!}{\ignorespaces\def\showSphereTwist{}
\begin{tikzpicture}[x=1cm,y=1cm,>=Stealth,text=ink,line join=round,line cap=round,
    font=\fontsize{10}{11.6}\selectfont,
    every node/.style={align=center,inner sep=1.1pt},
    ef title/.style={font=\fontsize{10.8}{12}\selectfont\bfseries},
    ef label/.style={font=\fontsize{9.5}{11.1}\selectfont},
    ef rule/.style={draw=muted!44,line width=.5pt}]

\newcommand{\efTitle}[4]{\node[ef title] at (#1,#2) {(\textcolor{sea}{#3})\enspace #4};}
\newcommand{\efText}[3]{\node[ef label] at (#1,#2) {#3};}
\newcommand{\efBolt}[3]{%
  \begin{scope}[shift={(#1,#2)},scale=#3]
   \draw[edge,draw=violet,fill=violet!7] (-.7,0)
     .. controls (-.83,1.0) and (-.44,1.36) .. (0,1.36)
     .. controls (.44,1.36) and (.83,1.0) .. (.7,0)
     arc[start angle=0,end angle=-180,x radius=.7,y radius=.135]--cycle;
   \draw[ghost,draw=violet!78] (.7,0)
     arc[start angle=0,end angle=180,x radius=.7,y radius=.135];
   \revRP{0}{.698}{.68}{rose}
  \end{scope}}
\ifdefined\showSphereTwist
\path[use as bounding box] (0,11.57) rectangle (17.6,17.34);
\efTitle{3.55}{17.03}{a}{Linking spheres in one fibre}
\efTitle{13.24}{17.03}{b}{The three-chain defining the twist}
\tikzset{ef arc/.style={draw=ochre,line width=1.25pt},
         ef direction/.style={ef arc,-{Stealth[length=2.45mm,width=2.15mm]}},
         ef track/.style={draw=ochre!50!paper,line width=.58pt}}
\begin{scope}[shift={(3.55,14.49)}]
  \ball{-2.24}{0}{.68}{muted}
  \ball{2.24}{0}{.68}{muted}
  \node[text=blue] at (-2.24,1.10) {$e^{\pi n/6}$};
  \node[text=rose] at (2.24,1.10) {$e^{-\pi n/6}$};
  \coordinate (leftEnd) at (-2.24,0);
  \coordinate (midArc) at (0,.6002);
  \coordinate (rightEnd) at (2.24,0);
  \draw[ef arc] (leftEnd) arc[start angle=120,end angle=60,radius=4.48];
  \draw[ef direction] (leftEnd) arc[start angle=120,end angle=101,radius=4.48];
  \draw[ef direction] (midArc) arc[start angle=90,end angle=74,radius=4.48];
  \foreach \ang in {111.295,68.705}{
    \filldraw[draw=ochre,line width=.8pt,fill=paper]
       (0,-3.8798) ++(\ang:4.48) circle (1.95pt);}
  \foreach \point/\tone in {leftEnd/blue,midArc/ochre,rightEnd/rose}{
    \filldraw[draw=white,line width=.5pt,fill=\tone] (\point) circle (2.45pt);}
  \node[text=ochre] at (0,.98) {$1$};
  \efText{-2.24}{-1.10}{Outward, \textcolor{blue}{$+1$}}
  \efText{2.24}{-1.10}{Inward, \textcolor{rose}{$-1$}}
\end{scope}
\arr{7.03}{14.49}{9.07}{14.49}
\efText{8.05}{15.17}{Vary $n$\\over $S^2$}

\begin{scope}[shift={(13.24,14.49)}]
  \foreach \dy in {-.72,.72}{
    \draw[ef track] (-2.82,\dy) .. controls (-.94,{.80+\dy}) and
      (.94,{.80+\dy}) .. (2.82,\dy);}
  \ball{-2.82}{0}{.91}{blue}
  \ball{0}{.60}{.91}{muted}
  \ball{2.82}{0}{.91}{rose}
  \foreach \dy in {-.56,.56}{
    \draw[ef track] (-2.82,\dy) .. controls (-.94,{.80+\dy}) and
      (.94,{.80+\dy}) .. (2.82,\dy);}
  \draw[ef arc] (-2.82,0) .. controls (-.94,.8) and (.94,.8) .. (2.82,0);
  \draw[ef direction] (-2.82,0) .. controls (-2.35,.20) and (-1.88,.35) .. (-1.41,.45);
  \draw[ef direction] (0,.6) .. controls (.47,.60) and (.94,.55) .. (1.41,.45);
  \foreach \x/\y/\tone in {-2.82/0/blue,0/.60/ochre,2.82/0/rose}{
    \filldraw[draw=white,line width=.5pt,fill=\tone] (\x,\y) circle (2.45pt);}
  \node[text=blue] at (-2.82,1.26) {$\Sigma_+$};
  \node at (0,1.83) {$b=1$};
  \node[text=rose] at (2.82,1.26) {$\Sigma_-$};
  \efText{0}{-1.30}{$\Gamma_1\cong S^2\times[-\pi/6,\pi/6]$}
\end{scope}
\draw[ef rule] (.04,12.78)--(17.56,12.78);

\efTitle{1.86}{11.93}{c}{A general pair}
\node[text=blue] at (4.54,11.93) {$ae^{\pi n/6}$};
\node at (8.07,11.93) {$a$};
\node at (12.53,11.93) {$Ta$};
\node[text=rose] at (16.48,11.93) {$(Ta)e^{-\pi n/6}$};
\draw[ef direction] (5.27,11.93)--(7.73,11.93);
\draw[ef direction] (8.41,11.93)--(12.02,11.93);
\draw[ef direction] (13.04,11.93)--(15.42,11.93);
\efText{6.50}{12.33}{$t\colon\pi/6\to0$}
\efText{10.21}{12.33}{Fixed path in $S^3$}
\efText{14.23}{12.33}{$t\colon 0\to-\pi/6$}
\else
\path[use as bounding box] (0,0) rectangle (17.6,11.15);

\efTitle{8.8}{10.79}{d}{Over each of the six spheres}
\ball{1.17}{9.01}{.92}{sea}
\fill[blue] (1.57,9.37) circle (2.2pt);
\node[text=blue] at (1.36,9.54) {$z$};
\node at (1.17,8.55) {$\Sigma_a$};
\arr{2.29}{9.01}{4.15}{9.01}
\efText{3.22}{9.60}{Remove\\$\Sigma_a$}
\ball{5.22}{9.01}{.83}{sea}
\node at (5.22,9.42) {$S^2$};
\arr{6.30}{9.01}{8.51}{9.01}
\efText{7.40}{9.60}{Twist with\\degree $+1$}
\revEnd{9.47}{9.01}{1.02}{sea}
\node at (9.47,9.00) {$S^3$};
\node at (10.74,9.01) {\large $+$};
\capTN{12.00}{8.61}{1.10}{blue}
\node at (12.00,9.87) {$\varepsilon\,\TN$};
\arr{13.03}{9.01}{15.48}{9.01}
\efText{14.25}{9.61}{Truncate and\\glue along $S^3$}
\revJoined{16.59}{8.77}{1.02}{sea}
\capTN{16.59}{9.331}{1.02}{blue}
\draw[fine,draw=blue] (16.65,10.07)--(16.94,10.24);
\node[anchor=west,text=blue] at (16.94,10.25) {nut};
\efText{1.17}{7.43}{A point $z$\\on $\Sigma_a$}
\efText{5.22}{7.43}{Normal sphere\\at $z$}
\efText{9.47}{7.43}{Hopf fibration\\$S^3\to S^2$}
\efText{12.00}{7.43}{One-centre\\Taub--NUT}
\efText{16.59}{7.43}{One nut\\over $z$}
\draw[ef rule] (.04,6.83)--(17.56,6.83);

\efTitle{8.8}{6.28}{e}{Over the fixed torus}
\toruspic{1.26}{4.41}{1.04}{ochre}
\fill[ochre] (1.83,4.04) circle (2.25pt);
\node[text=ochre] at (2.23,3.78) {$x$};
\node at (1.26,4.77) {$D$};
\arr{2.56}{4.41}{4.12}{4.41}
\efText{3.34}{5.00}{Remove\\$D$}
\revRP{5.22}{4.41}{1.30}{violet}
\node[text=violet] at (5.22,4.41) {$\mathbb{RP}^2$};
\arr{6.30}{4.41}{8.51}{4.41}
\efText{7.40}{5.18}{Twist with\\degree $-4$\\on $S^2$}
\revEnd{9.47}{4.41}{1.02}{violet}
\node at (9.47,4.41) {$S^3/Q_8$};
\node at (10.74,4.41) {\large $+$};
\efBolt{12.00}{3.77}{.99}
\node at (12.00,5.52) {$\varepsilon N_0$};
\arr{13.00}{4.41}{15.52}{4.41}
\efText{14.26}{5.16}{Truncate and\\glue along\\$S^3/Q_8$}
\revJoined{16.59}{4.02}{.99}{violet}
\efBolt{16.59}{4.5645}{.99}
\draw[fine,draw=rose] (16.94,5.48)--(17.13,5.96);
\node[text=rose] at (17.13,6.14) {bolt};
\efText{1.26}{2.72}{A point $x$\\on $D$}
\efText{5.22}{2.72}{Normal link at $x$\\$S^2/(y\sim-y)$}
\efText{9.47}{2.72}{Circle bundle\\$S^3/Q_8\to\mathbb{RP}^2$}
\efText{12.00}{2.72}{Atiyah--Hitchin\\quotient}
\efText{16.59}{2.72}{One $\mathbb{RP}^2$\\over $x$}
\draw[ef rule] (.04,2.00)--(17.56,2.00);

\foreach \x in {.55,1.51,2.47,3.43,4.39,5.35}{\ball{\x}{.94}{.37}{sea}}
\node[anchor=west] at (6.03,.94) {Six spheres of nuts};
\draw[ef rule] (9.70,.25)--(9.70,1.64);
\toruspic{11.23}{.94}{.94}{ochre}
\node at (12.75,.94) {$\times$};
\revRP{13.74}{.94}{.79}{rose}
\node[anchor=west] at (14.64,.94) {$D\times\mathbb{RP}^2$};
\fi
\end{tikzpicture}%
\unskip}\par
  \endgroup

\caption{The twist along a pair of sections. For $a=1$ the gold arc
in (a) crosses the two linking spheres with opposite signs. As $n$
varies, its endpoints trace $\Sigma_\pm$ in (b).}\label{fig:more-E-twist}
\end{figure}

For $a=1$ join $e^{\pi n/6}$ to $e^{-\pi n/6}$ through $1$ along
$b=e^{tn}$ in each $S^3_b$. As $n$ varies, these arcs sweep out a
three-chain $\Gamma_1$ joining $\Sigma_+$ to $\Sigma_-$ (Figure~\ref{fig:more-E-twist}(a)--(b)).

For general $a$ follow Figure~\ref{fig:more-E-twist}(c), keeping the path from
$a$ to $Ta$ independent of $n$. Let $L_a$ have first Chern class
Poincar\'e dual to the resulting three-chain $\Gamma_a$. Its degree
counts signed intersections with $\Gamma_a$. The path crosses the
two links outwards at $\Sigma_{a,+}$ and inwards at $\Sigma_{Ta,-}$,
giving degrees $+1$ and $-1$, respectively. This gives the twisted bundle
$S(\calO(k)\otimes L_{a_1}\otimes\cdots\otimes L_{a_p})$.

\noindent\emph{Step 2. The filling at a point of $D$.}
Write
\[
 L_\ast=\calO(k)\otimes L_{a_1}\otimes\cdots\otimes L_{a_p}
\]
for the line bundle constructed in Step~1.
Recall that $L_\ast$ is still defined over $D$.

Fix $x\in D$ and let $S_x^2$ be a small normal sphere in $Q$.
Since $\iota$ acts antipodally on $S_x^2$, the link of $D$ in
$Q_\iota$ is $\mathbb{RP}^2$. Going around the nontrivial loop
in $\mathbb{RP}^2$ reverses the orientation of the circle fibre.
The Hopf fibration at infinity of Taub--NUT cannot match this end.

We take $N_0$ to be the quotient of the Atiyah--Hitchin manifold
by the free isometric involution acting antipodally on its
central two-sphere. This is the complete hyperk\"ahler
four-manifold of centred two-monopoles
in~\cite[Section~1.4]{SchroersSinger}.
It retracts onto a central $\mathbb{RP}^2$.
The circle fibration at infinity
\[
 S^3/Q_8\longrightarrow\mathbb{RP}^2,
\]
where $Q_8$ is the quaternion group, has the required
reversal of the circle fibre.

Pulling back this fibration to the double cover
$S_x^2\to\mathbb{RP}^2$ gives
\[
 S^3/\Z_4\longrightarrow S_x^2.
\]
Dividing each Hopf fibre by $\Z_4$ gives this fibration,
so its degree is $-4$.

We now remove $D$ and twist $L_\ast$ by a line bundle $B$
on $Q\setminus D$ of degree $-4$ on each normal sphere and
degree zero on the constant section $b=(1+i)/\sqrt2$.
Over $S_x^2$ we identify $S(B)$ with the pullback above,
with $\iota$ lifted by the deck transformation of
$S^3/\Z_4\to S^3/Q_8$.

The exterior circle bundle is now $S(L_\ast\otimes B)$.
Since $L_\ast$ extends across $D$, radial parallel transport
for an invariant unitary connection identifies its fibres
over $S_x^2$ with the complex line $(L_\ast)_x$.
Thus a unit vector $e_x\in(L_\ast)_x$ gives the gluing map
over $S_x^2$
\[
 \Phi_{e_x}\colon
 \underbrace{S(B)}_{\text{model}}
 \longrightarrow
 \underbrace{S((L_\ast)_x\otimes B)}_{\text{exterior}},
 \qquad
 u\longmapsto e_x\otimes u.
\]
The map $\Phi_{e_x}$ descends to the quotient precisely when $e_x$ is
fixed by the anti-linear lift of $\iota$ on $(L_\ast)_x$.

\medskip
\noindent\emph{Step 3. Gluing over the whole torus.}
At each $x\in D$ the anti-linear involution on $(L_\ast)_x$
acts by complex conjugation in a suitable unitary frame.
Its fixed vectors form a real line with two unit vectors
$\pm e_x$. These real lines form a line bundle $L_{\R}$
over $D$.

To glue in a family of copies of $N_0$ parametrized by $D$,
we must choose the maps $\Phi_{e_x}$ continuously in $x$.
The two choices of unit vector give
\[
 \Phi_{e_x}(u)=e_x\otimes u,\qquad
 \Phi_{-e_x}(u)=\Phi_{e_x}(-u).
\]
Multiplication by $-1$ on $S(B)$ descends to the rotation $R_\pi$
through $\pi$ on each circle fibre of $S^3/Q_8\to\mathbb{RP}^2$.
If $e_x$ returns to $-e_x$ along a loop in $D$, the gluing maps
at the two ends of the loop differ by $R_\pi$. To identify the two
copies of $N_0$ we would have to extend $R_\pi$ over $N_0$. We show below that no such extension exists, so the gluing
is possible only if $e_x$ returns to itself along every
loop in $D$.

\medskip
\noindent\emph{Why $R_\pi$ does not extend over $N_0$.}
Following~\cite[Section~1.4]{SchroersSinger}, represent a point of
$S^3/Q_8$ by two perpendicular unoriented lines $(\lambda,\nu)$ in $\R^3$.
The retraction of $N_0$ sends $(\lambda,\nu)$ to $\lambda$ on the central
surface, whereas the circle fibration sends $(\lambda,\nu)$
to $\nu$ on the normal link. Figure~\ref{fig:more-E}(e) shows the central surface in red
and the normal link in purple.

For fixed $\nu$ the fibre consists of the unoriented lines
$\lambda\subset\nu^\perp$. As the angle of $\lambda$ runs from
$0$ to $\pi$, the line goes once around the fibre. Thus $R_\pi$
rotates $\lambda$ through $\pi/2$ to the perpendicular line
$\lambda'=(\lambda\oplus\nu)^\perp$.

\medskip
  \begingroup
  \centering
    \definecolor{ink}{HTML}{183348}
  \definecolor{muted}{HTML}{496477}
  \definecolor{blue}{HTML}{175EA5}
  \definecolor{rose}{HTML}{AF2D55}
  \definecolor{sea}{HTML}{00796D}
  \definecolor{ochre}{HTML}{A95908}
  \definecolor{violet}{HTML}{7D429D}
  \definecolor{paper}{HTML}{FFFFFF}
\providecommand{\TN}{\mathrm{TN}}
\newcommand{\smalltype}{\fontsize{9.5}{11.0}\selectfont}
\newcommand{\medtype}{\fontsize{10}{11.5}\selectfont}
\newcommand{\captype}{\fontsize{10.6}{12.1}\selectfont\bfseries}
\tikzset{edge/.style={draw=ink,line width=.82pt},fine/.style={draw=ink,line width=.47pt},
 flow/.style={draw=ink,line width=.9pt,-{Stealth[length=2.32mm,width=1.85mm]}},
 tip/.style={draw=ink,line width=.6pt,-{Stealth[length=1.72mm,width=1.42mm]}},
 ghost/.style={draw=muted,line width=.55pt,dash pattern=on 2.6pt off 2.1pt},
 note/.style={font=\smalltype}}
\newcommand{\stephead}[4]{\node[font=\captype] at (#1,#2) {(\textcolor{sea}{#3})\enspace #4};}
\newcommand{\txt}[3]{\node at (#1,#2) {#3};}
\newcommand{\sm}[3]{\node[note] at (#1,#2) {#3};}
\newcommand{\arr}[4]{\draw[flow] (#1,#2)--(#3,#4);}
\newcommand{\ptmark}[3]{\fill[#3] (#1,#2) circle (2.05pt);}
\newcommand{\ball}[4]{%
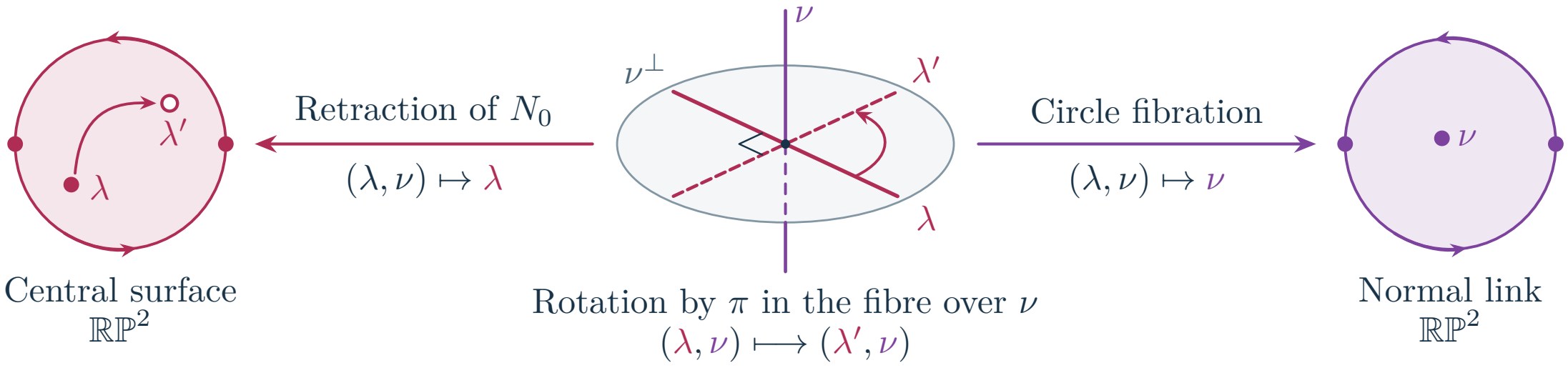
 \begin{scope}[shift={(#1,#2)},scale=#3]
 \draw[edge,draw=#4,fill=#4!7!paper] (0,0) circle (1);
 \draw[fine,draw=#4!80!paper] (1,0) arc[start angle=0,end angle=-180,x radius=1,y radius=.215];
 \draw[ghost,draw=#4!60!paper] (1,0) arc[start angle=0,end angle=180,x radius=1,y radius=.215];
 \end{scope}}
\newcommand{\nutradius}{2.05pt}
\newcommand{\capTN}[4]{%
 \begin{scope}[shift={(#1,#2)},scale=#3]
 \draw[edge,draw=#4,fill=#4!29!paper] (-.7,0) ..controls(-.69,.39)and(-.35,.75)..(0,.75)
 ..controls(.35,.75)and(.69,.39)..(.7,0) arc[start angle=0,end angle=-180,x radius=.70,y radius=.135]--cycle;
 \draw[fine,draw=#4!80!paper] (-.604,.31) arc[start angle=180,end angle=360,x radius=.604,y radius=.115];
 \draw[fine,draw=#4!80!paper] (-.406,.56) arc[start angle=180,end angle=360,x radius=.406,y radius=.08];
 \draw[ghost,draw=#4!68!paper] (-.70,0) arc[start angle=180,end angle=0,x radius=.70,y radius=.135];
 \fill[#4] (0,.75) circle (\nutradius);
 \end{scope}}
\newcommand{\tube}[4]{%
 \begin{scope}[shift={(#1,#2)},scale=#3]
 \draw[edge,draw=#4,fill=#4!15!paper] (-.76,-.7)--(-.76,.70)--(.76,.70)--(.76,-.7)
 arc[start angle=0,end angle=-180,x radius=.76,y radius=.15]--cycle;
 \draw[edge,draw=#4,fill=#4!24!paper] (0,.7) ellipse (.76 and .15);
 \draw[ghost,draw=#4!68!paper] (.76,-.7) arc[start angle=0,end angle=180,x radius=.76,y radius=.15];
 \end{scope}}
\newcommand{\toruspic}[4]{%
 \begin{scope}[shift={(#1,#2)},scale=#3]
 \draw[edge,draw=#4,fill=#4!18!paper] (0,0) ellipse (1.1 and .62);
 \draw[fine,draw=#4] (-.62,.13) ..controls(-.36,-.16)and(.36,-.16)..(.62,.13);
 \draw[fine,draw=#4,fill=paper] (-.48,.018) ..controls(-.28,.19)and(.28,.19)..(.48,.018)
 ..controls(.28,-.128)and(-.28,-.128)..(-.48,.018)--cycle;
 \draw[fine,draw=#4!75!paper] (-.7,.47) ..controls(-.99,.19)and(-.64,-.11)..(-.49,.015);
 \draw[ghost,draw=#4!64!paper] (-.49,.015)..controls(-.54,.32)and(-.59,.45)..(-.7,.47);
 \draw[fine,draw=#4!75!paper] (.27,-.598)..controls(.12,-.42)and(.085,-.23)..(.18,-.076);
 \end{scope}}

\newenvironment{drawing}{%
  \begin{tikzpicture}[x=1cm,y=1cm,>=Stealth,font=\medtype,text=ink,line join=round,line cap=round,
   every node/.style={inner sep=1pt,align=center}]
  \path[use as bounding box] (0,0) rectangle (17.6,8.2);
  \begin{pgfinterruptboundingbox}
}{\end{pgfinterruptboundingbox}\end{tikzpicture}}
%
\newcommand{\nkMarkedCircle}[3]{%
  \begin{scope}[shift={(#1,6.32)}]
    \draw[fine,draw=muted!68!paper] (0,0) circle (.94);
    \foreach \ang in {#3}{
      \draw[edge,draw=ochre] (\ang:.83)--(\ang:1.05);
      \foreach \sgn/\tone in {1/blue,-1/rose}{
        \draw[edge,draw=\tone] (\ang:.94)
          arc[start angle=\ang,delta angle=30*\sgn,radius=.94];
        \fill[\tone] (\ang+30*\sgn:.94) circle (2.08pt);}}
    \txt{0}{0}{$#2$}
  \end{scope}}
\newcommand{\nkSphereStage}[5]{%
  \begin{scope}[shift={(#1,#2)},scale=#3]
    \ifnum#5=0
      \ball{0}{0}{1}{ink}
    \else
      \ball{0}{0}{1}{sea}
    \fi
    \foreach \ang/\tone in {#4}{
      \begin{scope}[rotate=\ang]
        \ifcase#5
          \draw[draw=\tone,fill=paper,line width=.91pt] (1,0) circle (2.03pt);
        \or
          \path[fill=sea!7!paper] (.93,-.206)--(.979,-.206)
            .. controls (1.09,-.132) and (1.17,-.152) .. (1.28,-.152)
            --(1.28,.152) ..controls (1.17,.152) and (1.09,.132) .. (.979,.206)
            --(.93,.206)--cycle;
          \foreach \sgn in {-1,1}{
            \draw[edge,draw=sea] (.979,.206*\sgn)
              .. controls (1.09,.132*\sgn) and (1.17,.152*\sgn) .. (1.28,.152*\sgn);
            \draw[ghost,draw=sea,dash pattern=on 1.6pt off 1.1pt]
              (1.28,.152*\sgn)--(1.53,.152*\sgn);}
          \draw[tip,draw=\tone,line width=.75pt] (.99,0)--(1.73,0);
        \or
          \begin{scope}[shift={(.981,0)},rotate=-90]
            \capTN{0}{0}{.258}{\tone}
          \end{scope}
        \fi
      \end{scope}}
  \end{scope}}
\newcommand{\nkSphereSurgery}[6]{%
  \stephead{2.06}{7.90}{a}{The labels $h\in\Lambda$}
  \arr{3.76}{6.32}{5.97}{6.32}
  \sm{4.865}{6.91}{Mark a pair\\for each $h$}
  \stephead{8.64}{7.90}{b}{The points at $n=i$}
  \sm{8.64}{4.95}{\textcolor{blue}{$h e^{\pi i/6}$}\qquad\textcolor{rose}{$h e^{-\pi i/6}$}}
  \arr{11.27}{6.32}{13.43}{6.32}
  \sm{12.35}{6.90}{Delete all\\#1 points}
  \stephead{15.24}{7.90}{c}{The punctured fibre}
  \nkSphereStage{15.24}{6.32}{.99}{#2}{0}
  \txt{15.24}{6.79}{$S^3_b$}
  \sm{15.24}{4.95}{$#1$ punctures}
  \nkSphereFilling{#1}{#2}{#3}{#4}{#5}{#6}{(16.58,6.32)--(17.39,6.32)}}
\newcommand{\nkSphereFilling}[7]{%
  \draw[flow,draw=muted,line width=.62pt,rounded corners=1.9mm]
    #7--(17.39,4.25)--(.12,4.25)--(.12,3.58)--(.37,3.58);
  \node[note,fill=paper,inner xsep=6pt] at (8.8,4.25)
    {Twist the circle bundle. Each linking sphere carries the Hopf fibration $S^3\to S^2$.};
  \stephead{2.86}{3.58}{d}{The twisted bundle}
  \nkSphereStage{2.53}{1.92}{.78}{#2}{1}
  \sm{2.53}{.27}{#1 ends of type $(0,r_0)\times S^3$}
  \node[font=\fontsize{21}{22}\selectfont] at (5.17,1.92) {$+$};
  \stephead{8.04}{3.58}{e}{#1 Taub--NUT caps}
  \begin{scope}[shift={(7.92,1.92)}]
    \foreach \ang/\tone in {#2}{
      \begin{scope}[rotate=\ang]
        \begin{scope}[shift={(#3,0)},rotate=-90]
          \capTN{0}{0}{#4}{\tone}
        \end{scope}
      \end{scope}}
    \txt{0}{0}{$\varepsilon\,\TN$}
  \end{scope}
  \sm{7.92}{.27}{One single-centre model per end}
  \arr{10.34}{1.92}{13.08}{1.92}
  \sm{11.71}{2.50}{Truncate and\\glue at $r=r_\ast$}
  \stephead{15.24}{3.58}{f}{The closed fibre}
  \nkSphereStage{15.24}{1.92}{1.09}{#2}{2}
  \txt{15.24}{2.37}{$#5$}
  \txt{15.24}{.27}{$#5\cong #6$}}
%
\newcommand{\revRP}[4]{%
  \begin{scope}[shift={(#1,#2)},scale=#3]
    \draw[edge,draw=#4,fill=#4!12!paper] (0,0) circle (.64);
    \draw[tip,draw=#4,line width=.95pt] (58:.64) arc[start angle=58,end angle=99,radius=.64];
    \draw[tip,draw=#4,line width=.95pt] (238:.64) arc[start angle=238,end angle=279,radius=.64];
    \fill[#4] (-.64,0) circle (1.35pt) (.64,0) circle (1.35pt);
  \end{scope}}
\newcommand{\revEnd}[4]{%
  \begin{scope}[shift={(#1,#2)},scale=#3]
    \draw[edge,draw=#4,fill=#4!9!paper] (-.7,-.55)--(-.7,.55)--(.7,.55)--(.7,-.55)
      arc[start angle=0,end angle=-180,x radius=.7,y radius=.135]--cycle;
    \draw[edge,draw=#4,fill=#4!21!paper] (0,.55) ellipse (.7 and .135);
    \draw[ghost,draw=#4!68!paper] (.7,-.55) arc[start angle=0,end angle=180,x radius=.7,y radius=.135];
    \ifrevtruncated\else\draw[ghost,draw=#4!68!paper] (-.7,.56)--(-.7,.85) (.7,.56)--(.7,.85);\fi
  \end{scope}}
\newcommand{\revCap}[3]{%
  \begin{scope}[shift={(#1,#2)},scale=#3]
    \draw[edge,draw=violet,fill=violet!19!paper] (-.7,0) ..controls(-.67,.32)and(-.47,.52)..(-.34,.74)
      --(.34,.74)..controls(.47,.52)and(.67,.32)..(.7,0)
      arc[start angle=0,end angle=-180,x radius=.70,y radius=.135]--cycle;
    \draw[ghost,draw=violet!75!paper] (-.70,0) arc[start angle=180,end angle=0,x radius=.70,y radius=.135];
    \draw[fine,draw=violet] (-.59,.33) arc[start angle=180,end angle=360,x radius=.59,y radius=.12];
    \draw[edge,draw=rose,fill=rose!13!paper] (0,.73) ellipse (.36 and .155);
    \draw[tip,draw=rose] (.25,.84) arc[start angle=45,end angle=125,x radius=.36,y radius=.155];
    \draw[tip,draw=rose] (-.25,.62) arc[start angle=225,end angle=305,x radius=.36,y radius=.155];
  \end{scope}}
\newif\ifrevtruncated
\newcommand{\revJoined}[4]{\begingroup\revtruncatedtrue\revEnd{#1}{#2}{#3}{#4}\endgroup}
  \noindent\resizebox{\linewidth}{!}{\ignorespaces%
\begin{tikzpicture}[x=1cm,y=1cm,>=Stealth,text=ink,
    line join=round,line cap=round,font=\fontsize{10.6}{12}\selectfont,
    every node/.style={align=center,inner sep=1pt}]
\path[use as bounding box] (0,-2.40) rectangle (17.6,1.62);
\begin{scope}[shift={(8.80,0)}]
  \filldraw[fill=muted!6,draw=muted!68,line width=.6pt]
    (0,0) ellipse (1.78 and .83);
  \draw[draw=violet,dashed,line width=.85pt] (0,0)--(0,-.83);
  \draw[draw=violet,line width=1.0pt] (0,-.83)--(0,-1.35) (0,0)--(0,1.41);
  \node[text=violet] at (.20,1.37) {$\nu$};
  \draw[draw=rose,line width=1.15pt] (-1.185,.553)--(1.185,-.553);
  \draw[draw=rose,dash pattern=on 3.1pt off 1.6pt,line width=1.0pt]
        (-1.185,-.553)--(1.185,.553);
  \node[text=rose] at (1.49,-.78) {$\lambda$};
  \node[text=rose] at (1.49,.79) {$\lambda'$};
  \node[text=muted] at (-1.48,.80) {$\nu^\perp$};
  \draw[tip,draw=rose,line width=.82pt] (.735,-.343)
       arc[start angle=-45,end angle=45,x radius=1.04,y radius=.485];
  \draw[draw=ink,line width=.52pt] (-.245,.1143)--(-.49,0)--(-.245,-.1143);
  \fill[ink] (0,0) circle (1.4pt);
  \revRP{-7.03}{0}{1.74}{rose}
  \fill[rose] (-7.55,-.43) circle (2.35pt);
  \node[text=rose] at (-7.25,-.46) {$\lambda$};
  \draw[tip,draw=rose,line width=.82pt]
      (-7.51,-.31) ..controls(-7.46,.22) and (-7.23,.45)..(-6.65,.43);
  \filldraw[draw=rose,fill=paper,line width=.95pt] (-6.51,.43) circle (2.35pt);
  \node[text=rose] at (-6.47,.13) {$\lambda'$};
  \revRP{7.03}{0}{1.74}{violet}
  \fill[violet] (6.94,.06) circle (2.35pt);
  \node[text=violet] at (7.21,.06) {$\nu$};
  \draw[flow,draw=rose] (-2.04,0)--(-5.61,0);
  \draw[flow,draw=violet] (2.04,0)--(5.61,0);
  \node at (-3.82,.35) {Retraction of $N_0$};
  \node at (3.82,.35) {Circle fibration};
  \node at (-3.82,-.39) {$(\lambda,\nu)\mapsto\textcolor{rose}{\lambda}$};
  \node at (3.82,-.39) {$(\lambda,\nu)\mapsto\textcolor{violet}{\nu}$};
  \node at (-7.03,-1.75) {Central surface\\$\mathbb{RP}^2$};
  \node at (7.03,-1.75) {Normal link\\$\mathbb{RP}^2$};
  \node at (0,-1.92) {Rotation by $\pi$ in the fibre over $\nu$\\
     $(\textcolor{rose}{\lambda},\textcolor{violet}{\nu})\longmapsto
      (\textcolor{rose}{\lambda'},\textcolor{violet}{\nu})$};
\end{scope}
\end{tikzpicture}\unskip}\par
  \endgroup

\medskip

Now hold $\lambda$ fixed and let $\nu$ run once around
$\mathbb{P}(\lambda^\perp)$. The resulting loop in $S^3/Q_8$
contracts in $N_0$ because the retraction sends it to the single point
$\lambda$.
Under $R_\pi$ the loop becomes $(\lambda',\nu)$, whose image
$\lambda'$ under the retraction runs once around $\mathbb{P}(\lambda^\perp)$ and hence
generates $\pi_1(\mathbb{RP}^2)$. Thus $R_\pi$ sends a contractible
loop in $N_0$ to a noncontractible loop and cannot extend over $N_0$.

\medskip
\noindent\emph{The two circles of $D$.}
Since $R_\pi$ does not extend over $N_0$, the gluing
maps $\Phi_{e_x}$ require a continuous choice of unit
vector $e_x\in(L_{\R})_x$ over the whole torus $D$.
Such a choice exists precisely when a unit vector
returns to itself after travelling once around each
of the two circle factors of $D$.

To compute the change of sign along either circle,
we first realize it as the fixed equator of an
$\iota$-invariant two-sphere $S$. Let
$d=\deg(L_\ast|_S)$. Choose a unit frame $e$ on one
hemisphere and its conjugate on the other. Along the
equator the two frames differ by a transition function
$e^{i\phi}$ of winding number $d$. A unit vector $ze$
is fixed by the anti-linear involution precisely when
\[
 z=e^{i\phi}\bar z,\qquad
 \text{or equivalently}\qquad z=\pm e^{i\phi/2}.
\]
Thus after one circuit the vector returns multiplied
by $(-1)^d$.

First fix a generic $b\in C_j$ and let $n$ run around
the equator $n\perp j$. This is the fixed equator of
$S^2_n\times\{b\}$, on which $\calO(k)$ has degree $k$.
To compute the contribution of $L_a$, recall that
$c_1(L_a)$ is Poincar\'e dual to the three-chain
$\Gamma_a$ constructed in Step~1. We may choose the
path from $a$ to $Ta$ to avoid $b$. Since $Tb=b$,
\[
 b=ae^{tn}
 \quad\Longleftrightarrow\quad
 b=(Ta)e^{-t(-Tn)}.
\]
Hence the intersections of $S^2_n\times\{b\}$ with
the two remaining pieces of $\Gamma_a$ occur in pairs.
Each $L_a$ therefore contributes an even degree, and
the change of sign along the $n$-circle is $(-1)^k$.

Next fix $n\perp j$ and let $b$ run around $C_j$.
Choose a great two-sphere in $S^3_b$ containing $C_j$
and avoiding the $2p$ punctures. The involution $T$
fixes $C_j$ pointwise and interchanges the two
three-balls bounded by this sphere, so each ball
contains exactly one puncture from each pair.
Since the two punctures of each pair have linking
degrees $+1$ and $-1$, each $L_a$ has degree $\pm1$
on the sphere. The factor $\calO(k)$ is trivial on
$S^3_b$, so the change of sign along the $b$-circle
is $(-1)^p$.

Recall that along a closed curve $\gamma$ in $D$, a unit
vector in $L_{\R}$ returns multiplied by
$(-1)^{\langle w_1(L_{\R}),[\gamma]\rangle}$.
The two signs computed above give
\[
 w_1(L_{\R})=(k,p)\pmod2
\]
in the dual basis of $H^1(D;\Z_2)$.
Thus $L_{\R}$ admits a continuous unit section if and
only if both $k$ and $p$ are even.

Fix such a unit section and set $\varepsilon=1/k$.
In the quotient by $\widetilde\iota$ we glue in
$\varepsilon\TN$ over each $\Sigma_a$ and $\varepsilon N_0$
over $D$ (Figure~\ref{fig:more-E}(d)--(e)).
The resulting six-manifold is simply connected with
$b_2=p-1$ and $b_3=0$.

\begin{figure}[!htbp]
\surgerycontinuedanchor{The square and the diameter}\label{fig:more-E}%
  \begingroup
  \centering
  \input{figures/selected/art}%
  \input{figures/selected/sphere-art}%
  \input{figures/selected/reverse-art}%
  \noindent\resizebox{\linewidth}{!}{\ignorespaces
\begin{tikzpicture}[x=1cm,y=1cm,>=Stealth,text=ink,line join=round,line cap=round,
    font=\fontsize{10}{11.6}\selectfont,
    every node/.style={align=center,inner sep=1.1pt},
    ef title/.style={font=\fontsize{10.8}{12}\selectfont\bfseries},
    ef label/.style={font=\fontsize{9.5}{11.1}\selectfont},
    ef rule/.style={draw=muted!44,line width=.5pt}]

\newcommand{\efTitle}[4]{\node[ef title] at (#1,#2) {(\textcolor{sea}{#3})\enspace #4};}
\newcommand{\efText}[3]{\node[ef label] at (#1,#2) {#3};}
\newcommand{\efBolt}[3]{%
  \begin{scope}[shift={(#1,#2)},scale=#3]
   \draw[edge,draw=violet,fill=violet!7] (-.7,0)
     .. controls (-.83,1.0) and (-.44,1.36) .. (0,1.36)
     .. controls (.44,1.36) and (.83,1.0) .. (.7,0)
     arc[start angle=0,end angle=-180,x radius=.7,y radius=.135]--cycle;
   \draw[ghost,draw=violet!78] (.7,0)
     arc[start angle=0,end angle=180,x radius=.7,y radius=.135];
   \revRP{0}{.698}{.68}{rose}
  \end{scope}}
\ifdefined\showSphereTwist
\path[use as bounding box] (0,11.57) rectangle (17.6,17.34);
\efTitle{3.55}{17.03}{a}{Linking spheres in one fibre}
\efTitle{13.24}{17.03}{b}{The three-chain defining the twist}
\tikzset{ef arc/.style={draw=ochre,line width=1.25pt},
         ef direction/.style={ef arc,-{Stealth[length=2.45mm,width=2.15mm]}},
         ef track/.style={draw=ochre!50!paper,line width=.58pt}}
\begin{scope}[shift={(3.55,14.49)}]
  \ball{-2.24}{0}{.68}{muted}
  \ball{2.24}{0}{.68}{muted}
  \node[text=blue] at (-2.24,1.10) {$e^{\pi n/6}$};
  \node[text=rose] at (2.24,1.10) {$e^{-\pi n/6}$};
  \coordinate (leftEnd) at (-2.24,0);
  \coordinate (midArc) at (0,.6002);
  \coordinate (rightEnd) at (2.24,0);
  \draw[ef arc] (leftEnd) arc[start angle=120,end angle=60,radius=4.48];
  \draw[ef direction] (leftEnd) arc[start angle=120,end angle=101,radius=4.48];
  \draw[ef direction] (midArc) arc[start angle=90,end angle=74,radius=4.48];
  \foreach \ang in {111.295,68.705}{
    \filldraw[draw=ochre,line width=.8pt,fill=paper]
       (0,-3.8798) ++(\ang:4.48) circle (1.95pt);}
  \foreach \point/\tone in {leftEnd/blue,midArc/ochre,rightEnd/rose}{
    \filldraw[draw=white,line width=.5pt,fill=\tone] (\point) circle (2.45pt);}
  \node[text=ochre] at (0,.98) {$1$};
  \efText{-2.24}{-1.10}{Outward, \textcolor{blue}{$+1$}}
  \efText{2.24}{-1.10}{Inward, \textcolor{rose}{$-1$}}
\end{scope}
\arr{7.03}{14.49}{9.07}{14.49}
\efText{8.05}{15.17}{Vary $n$\\over $S^2$}

\begin{scope}[shift={(13.24,14.49)}]
  \foreach \dy in {-.72,.72}{
    \draw[ef track] (-2.82,\dy) .. controls (-.94,{.80+\dy}) and
      (.94,{.80+\dy}) .. (2.82,\dy);}
  \ball{-2.82}{0}{.91}{blue}
  \ball{0}{.60}{.91}{muted}
  \ball{2.82}{0}{.91}{rose}
  \foreach \dy in {-.56,.56}{
    \draw[ef track] (-2.82,\dy) .. controls (-.94,{.80+\dy}) and
      (.94,{.80+\dy}) .. (2.82,\dy);}
  \draw[ef arc] (-2.82,0) .. controls (-.94,.8) and (.94,.8) .. (2.82,0);
  \draw[ef direction] (-2.82,0) .. controls (-2.35,.20) and (-1.88,.35) .. (-1.41,.45);
  \draw[ef direction] (0,.6) .. controls (.47,.60) and (.94,.55) .. (1.41,.45);
  \foreach \x/\y/\tone in {-2.82/0/blue,0/.60/ochre,2.82/0/rose}{
    \filldraw[draw=white,line width=.5pt,fill=\tone] (\x,\y) circle (2.45pt);}
  \node[text=blue] at (-2.82,1.26) {$\Sigma_+$};
  \node at (0,1.83) {$b=1$};
  \node[text=rose] at (2.82,1.26) {$\Sigma_-$};
  \efText{0}{-1.30}{$\Gamma_1\cong S^2\times[-\pi/6,\pi/6]$}
\end{scope}
\draw[ef rule] (.04,12.78)--(17.56,12.78);

\efTitle{1.86}{11.93}{c}{A general pair}
\node[text=blue] at (4.54,11.93) {$ae^{\pi n/6}$};
\node at (8.07,11.93) {$a$};
\node at (12.53,11.93) {$Ta$};
\node[text=rose] at (16.48,11.93) {$(Ta)e^{-\pi n/6}$};
\draw[ef direction] (5.27,11.93)--(7.73,11.93);
\draw[ef direction] (8.41,11.93)--(12.02,11.93);
\draw[ef direction] (13.04,11.93)--(15.42,11.93);
\efText{6.50}{12.33}{$t\colon\pi/6\to0$}
\efText{10.21}{12.33}{Fixed path in $S^3$}
\efText{14.23}{12.33}{$t\colon 0\to-\pi/6$}
\else
\path[use as bounding box] (0,0) rectangle (17.6,11.15);

\efTitle{8.8}{10.79}{d}{Over each of the six spheres}
\ball{1.17}{9.01}{.92}{sea}
\fill[blue] (1.57,9.37) circle (2.2pt);
\node[text=blue] at (1.36,9.54) {$z$};
\node at (1.17,8.55) {$\Sigma_a$};
\arr{2.29}{9.01}{4.15}{9.01}
\efText{3.22}{9.60}{Remove\\$\Sigma_a$}
\ball{5.22}{9.01}{.83}{sea}
\node at (5.22,9.42) {$S^2$};
\arr{6.30}{9.01}{8.51}{9.01}
\efText{7.40}{9.60}{Twist with\\degree $+1$}
\revEnd{9.47}{9.01}{1.02}{sea}
\node at (9.47,9.00) {$S^3$};
\node at (10.74,9.01) {\large $+$};
\capTN{12.00}{8.61}{1.10}{blue}
\node at (12.00,9.87) {$\varepsilon\,\TN$};
\arr{13.03}{9.01}{15.48}{9.01}
\efText{14.25}{9.61}{Truncate and\\glue along $S^3$}
\revJoined{16.59}{8.77}{1.02}{sea}
\capTN{16.59}{9.331}{1.02}{blue}
\draw[fine,draw=blue] (16.65,10.07)--(16.94,10.24);
\node[anchor=west,text=blue] at (16.94,10.25) {nut};
\efText{1.17}{7.43}{A point $z$\\on $\Sigma_a$}
\efText{5.22}{7.43}{Normal sphere\\at $z$}
\efText{9.47}{7.43}{Hopf fibration\\$S^3\to S^2$}
\efText{12.00}{7.43}{One-centre\\Taub--NUT}
\efText{16.59}{7.43}{One nut\\over $z$}
\draw[ef rule] (.04,6.83)--(17.56,6.83);

\efTitle{8.8}{6.28}{e}{Over the fixed torus}
\toruspic{1.26}{4.41}{1.04}{ochre}
\fill[ochre] (1.83,4.04) circle (2.25pt);
\node[text=ochre] at (2.23,3.78) {$x$};
\node at (1.26,4.77) {$D$};
\arr{2.56}{4.41}{4.12}{4.41}
\efText{3.34}{5.00}{Remove\\$D$}
\revRP{5.22}{4.41}{1.30}{violet}
\node[text=violet] at (5.22,4.41) {$\mathbb{RP}^2$};
\arr{6.30}{4.41}{8.51}{4.41}
\efText{7.40}{5.18}{Twist with\\degree $-4$\\on $S^2$}
\revEnd{9.47}{4.41}{1.02}{violet}
\node at (9.47,4.41) {$S^3/Q_8$};
\node at (10.74,4.41) {\large $+$};
\efBolt{12.00}{3.77}{.99}
\node at (12.00,5.52) {$\varepsilon N_0$};
\arr{13.00}{4.41}{15.52}{4.41}
\efText{14.26}{5.16}{Truncate and\\glue along\\$S^3/Q_8$}
\revJoined{16.59}{4.02}{.99}{violet}
\efBolt{16.59}{4.5645}{.99}
\draw[fine,draw=rose] (16.94,5.48)--(17.13,5.96);
\node[text=rose] at (17.13,6.14) {bolt};
\efText{1.26}{2.72}{A point $x$\\on $D$}
\efText{5.22}{2.72}{Normal link at $x$\\$S^2/(y\sim-y)$}
\efText{9.47}{2.72}{Circle bundle\\$S^3/Q_8\to\mathbb{RP}^2$}
\efText{12.00}{2.72}{Atiyah--Hitchin\\quotient}
\efText{16.59}{2.72}{One $\mathbb{RP}^2$\\over $x$}
\draw[ef rule] (.04,2.00)--(17.56,2.00);

\foreach \x in {.55,1.51,2.47,3.43,4.39,5.35}{\ball{\x}{.94}{.37}{sea}}
\node[anchor=west] at (6.03,.94) {Six spheres of nuts};
\draw[ef rule] (9.70,.25)--(9.70,1.64);
\toruspic{11.23}{.94}{.94}{ochre}
\node at (12.75,.94) {$\times$};
\revRP{13.74}{.94}{.79}{rose}
\node[anchor=west] at (14.64,.94) {$D\times\mathbb{RP}^2$};
\fi
\end{tikzpicture}%
\unskip}\par
  \endgroup

\surgerycontinued{The square and the diameter. The degree in (d) is
measured on the lift to $\Sigma_{a,+}$. In (e) the
purple $\mathbb{RP}^2$ is the link at $x$ and the red one is the
central surface of $N_0$.}
\end{figure}

\medskip
\noindent\emph{E. Two polygons.}
The orthogonal maps commuting with $T$ form $\mathrm O(U)\times\mathrm O(V)$.
To leave only finitely many rotations, take a regular $m$-gon in
$S(U)$ and a regular $n'$-gon in $S(V)$, allowing diameters.
For vertices at angle $\theta$, $w_{rs}$ is $\cos\theta$ in $U$,
$-\cos\theta$ in $V$ and zero across the two planes.
Thus~\eqref{eq:more-incidence} and the parity of $p=m+n'$ give
\[
 m,n'\ge2,\qquad 6\nmid m,\qquad 3\nmid n',\qquad m\equiv n'\pmod2.
\]
The polygon symmetries lift to give all isometries of $Z_{m,n',k}$.
Rotations and simultaneous reflections lift to left translations on $H$.
The map $W_Q$ in~\eqref{eq:WH-WQ} sends $a$ to $\bar a$.
Quaternionic conjugation acts on $U$ by reflection across $\R\cdot1$
and on $V$ by $-\id$. The lift $W_H$ reverses $\omega_H$
by~\eqref{eq:WH-action}. After gluing, $(R,S)$ thus acts on $\omega$
by $(\det R)(\det S)$. Since $\rho=d\omega/3$ determines $\widehat\rho$, we obtain
\[
 \begin{aligned}
  \operatorname{Isom}(Z_{m,n',k},g)&=D_m\times D_{n'},\\
  \Aut(Z_{m,n',k},\tau)&=\{(R,S)\in D_m\times D_{n'}:\det R=\det S\}.
 \end{aligned}
\]

For $(m,n')=(4,2)$ the square $\{\pm1,\pm j\}$ and diameter $\{\pm i\}$
give the twelve sections of Figure~\ref{fig:more-D}, now paired by
$\iota$ into six spheres in $Q_\iota$.

\section{Circle surgery on nearly parallel \texorpdfstring{$\mathrm G_2$}{G2}-manifolds}
\label{sec:seven}

We apply the circle surgery of Section~\ref{sec:further}
to nearly parallel $\mathrm G_2$-manifolds. In F--H we start
with the squashed seven-sphere (defined in
Section~\ref{subsec:seven-squashed}). The group
$\mathrm{Sp}(2)\mathrm{Sp}(1)$ preserves the three-form and
acts transitively. The right circle $K\subset\mathrm{Sp}(1)$
acts freely with constant orbit length and quotient $\CP^3$.
We remove disjoint three-manifolds from $\CP^3$, twist the
circle bundle over their complement and glue in rescaled
Taub--NUT spaces. In H we also use an involution reversing
$K$ and glue in the Atiyah--Hitchin quotient $N_0$ over the
fixed locus in $\CP^3$, as in
Section~\ref{subsec:more-reversal}.

In I we adapt the surgery of Section~\ref{subsec:more-tori}
to a free circle in a four-torus. The circle length now varies
over the quotient.

\smallskip
\noindent\emph{Isometries and automorphisms.}
Let $(M,\varphi)$ be a proper nearly parallel
$\mathrm G_2$-manifold. We claim that the isometry
group coincides with the automorphism group,
\[
 \operatorname{Isom}(M,g_\varphi)=\Aut(M,\varphi).
\]
Since $\varphi$ determines $g_\varphi$, it suffices to
show that every isometry of $g_\varphi$ preserves $\varphi$.
The metric cone has holonomy $\mathrm{Spin}(7)$
and the irreducible summands of $\Lambda^4\R^8$ have dimensions
$1,7,27,35$. Thus
$\Phi=r^3\,dr\wedge\varphi+r^4 *_\varphi\varphi$ spans the space
of parallel four-forms on the cone. The radial extension of an
isometry $f$ of $g_\varphi$ pulls $\Phi$ back to $\pm\Phi$, so
$f^*\varphi=\pm\varphi$. In either case $f$ preserves
$\varphi\wedge d\varphi=28\,\dvol_{g_\varphi}$. Since $-\varphi$
induces the opposite orientation, $f^*\varphi=\varphi$.

\subsection{The choice of the surgery locus and the local model}
\label{subsec:seven-choice}
Let $(P,\varphi)$ be a compact nearly parallel $\mathrm G_2$-manifold
with $d\varphi=4*_\varphi\varphi$.
Suppose a circle $K$ acts
freely on $P$ and preserves $\varphi$. Let $Z$ generate $K$ with
period $2\pi$ and suppose for the moment that $|Z|=s$ is constant.
As in Section~\ref{subsec:more-local}, we first divide by the
subgroup of order $k$ in $K$. The circle bundle
\[
 P/\Z_k\longrightarrow B=P/K
\]
has fibres of length $2\pi\varepsilon$, where $\varepsilon=s/k$.
We want to make this fibre contractible.

\smallskip
\noindent\emph{Why do we remove three-manifolds?}
Suppose we remove a $d$-dimensional submanifold from $B$.
Since $\dim B=6$, the boundary of a normal ball is $S^{5-d}$.
The bundle is trivial on the ball. To change its restriction
to the boundary we need
\[
 H^2(S^{5-d};\Z)\ne0,\qquad\text{so}\qquad d=3 .
\]
A twist of degree $\pm1$ on a linking two-sphere gives the Hopf
fibration, so the fibre bounds a disk in the Hopf three-sphere.

\begin{figure}[!htbp]
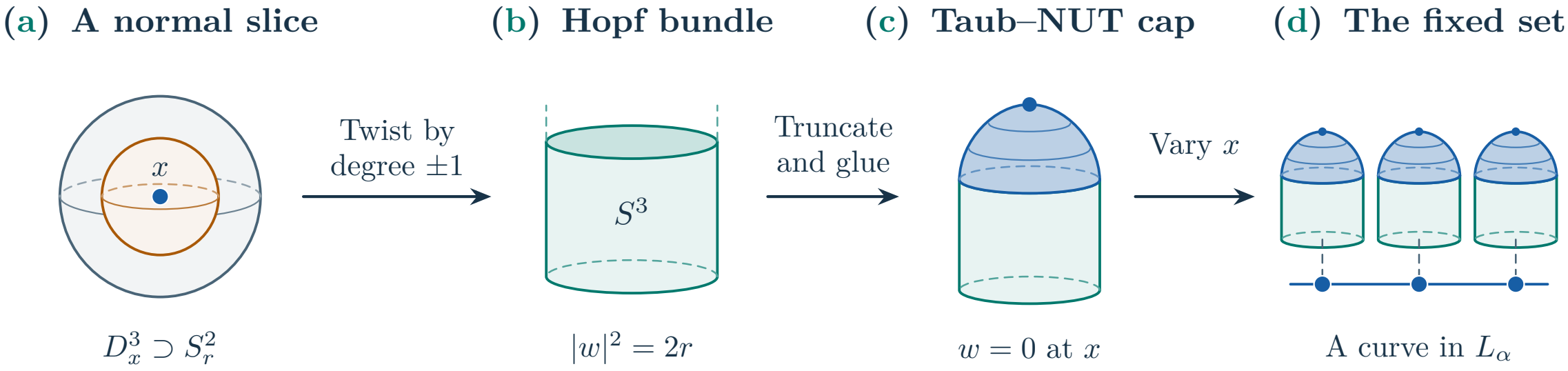

  \begingroup
  \centering
  \input{figures/selected/art}%
  \input{figures/selected/sphere-art}%
  \input{figures/selected/reverse-art}%
  \noindent\resizebox{\linewidth}{!}{\ignorespaces\input{figures/seven/art}\input{figures/seven/local}\unskip}\par
  \endgroup

\caption{Surgery at $x$ on a component $L_\alpha$ of the
surgery locus. In (a) $r$ is the radius of the linking sphere.
In (b) we use the Hopf map $w\mapsto\bar w i w/2$. As $x$ varies,
the origins of the four-balls in (c) trace out $L_\alpha$.}
\label{fig:seven-local}
\end{figure}

\smallskip
\noindent\emph{Why can we still use the Taub--NUT space?}
Set $g'=\varepsilon^{-2}g_\varphi$ and $\varphi'=\varepsilon^{-3}\varphi$.
On this scale the nearly parallel equation and the Einstein
equation~\cite{FKMSseven} become
\[
 d\varphi'=4\varepsilon\,{*}_{g'}\varphi',\qquad
 d{*}_{g'}\varphi'=0,\qquad
 \Ric(g')=6\varepsilon^2g'.
\]
A smooth blow-up limit therefore carries a torsion-free $\mathrm G_2$-structure.
The three directions tangent to the surgery locus give a factor
$\R^3$. For the normal factor we seek a Ricci-flat four-manifold
with a Hopf fibration at infinity and a single fixed point.

The one-centre Taub--NUT space has this circle action.
Let $e^1,e^2,e^3$ be
the standard coframe on $\R^3$ and let $\Theta_a$ be the parallel
two-forms in~\eqref{eq:TN-model}.
With the signs of Section~\ref{subsec:TN-geom},
\[
 \varphi_{\R^3\times\TN}=e^{123}-\sum_{a=1}^3 e^a\wedge\Theta_a
\]
is a torsion-free $\mathrm G_2$-structure for the product metric.
Here we take $v_0=1$ in~\eqref{eq:TN-V}, so the circle length at infinity
in $\varepsilon^2g_{\TN}$ is $2\pi\varepsilon$, as on $P/\Z_k$.

\smallskip
\noindent\emph{Which three-manifolds can we use?}
On restricting $\varphi_{\R^3\times\TN}$ to
$\R^3\times\{\mathrm{nut}\}$ we obtain $e^{123}$. An oriented
three-plane on which the three-form restricts to the volume
form is called \emph{associative}. To match the two structures
we therefore look for three-manifolds $L$ in $B$ for which the
horizontal lift of each $T_xL$ is associative.

More generally, every three-dimensional component of the
fixed point set of a group of automorphisms of $\varphi$
is associative for a suitable orientation.
Every automorphism of $\varphi$ preserves the cross product
defined by $g_\varphi(u\times v,w)=\varphi(u,v,w)$. If the
differential at a fixed point fixes two orthonormal vectors $u,v$,
it also fixes $u\times v$. Thus a three-dimensional fixed subspace
is associative for a suitable orientation.

We can test this condition on $B$. Put $\nu=Z/s$ and on $\nu^\perp$ set
\[
 \omega=\iota_\nu\varphi,\qquad
 \rho=\varphi|_{\nu^\perp},\qquad
 \widehat\rho=-\iota_\nu(*_\varphi\varphi).
\]
These forms descend to an $\SU(3)$-structure on $B$.
We claim that the horizontal lifts of $TL$ are associative up to
orientation precisely when $L$ is Lagrangian, i.e.
\begin{equation}\label{eq:seven-lagrangian}
                        \omega|_L=0 .
\end{equation}
Indeed, an associative plane contains the cross product
$u\times v$ of any two of its vectors.
Hence $\omega(u,v)=g_\varphi(u\times v,\nu)=0$ for horizontal
tangent vectors $u,v$. Conversely, since the circle preserves
$\varphi$ and $s$ is constant, Cartan's formula gives
\[
 d\omega=-\iota_\nu d\varphi=4\widehat\rho .
\]
If $\omega|_L=0$, pulling back this identity to $L$ gives
$\widehat\rho|_L=0$. On a Lagrangian three-plane the complex
volume form $\rho+i\widehat\rho$ has absolute value one on any
orthonormal basis by~\eqref{eq:standard-forms}. Thus $\rho$
restricts to the volume form for one of the two orientations.

As in Section~\ref{subsec:more-local}, we look for three-dimensional
orbits of groups preserving $\varphi$ and commuting with $K$.
By invariance it suffices to check~\eqref{eq:seven-lagrangian}
at one point on each orbit. This gives the examples in F and G.
In H we also use an involution preserving $\varphi$ and reversing $K$.
At a fixed point the differential of the involution sends
$Z$ to $-Z$, so its fixed subspace is horizontal. By the cross product argument above, a
three-dimensional fixed component projects locally to a Lagrangian
submanifold of $B$.

\smallskip
\noindent\emph{Can we twist along all the components?}
Let $L=L_1\sqcup\cdots\sqcup L_N$ be a disjoint union of closed
connected oriented three-manifolds embedded in $B$. Put $B'=B\setminus L$. Orient the normal bundles
using the orientations of $B$ and $L_\alpha$ and each linking
sphere as the boundary of the normal ball. As in~\eqref{eq:more-charge},
a twisting line bundle on $B'$ with linking degrees $q_\alpha$
exists precisely when
\begin{equation}\label{eq:seven-charge}
 \sum_{\alpha=1}^N q_\alpha[L_\alpha]=0
                     \qquad\text{in }H_3(B;\Z).
\end{equation}
The twist is then unique up to tensoring with a line bundle
restricted from $B$.

In F and G we take $|q_\alpha|=1$ on every component. In H
we take $|q_\alpha|=1$ on the components exchanged in pairs.
Over the fixed locus of the involution the normal link in the
quotient is $\mathbb{RP}^2$. As in Section~\ref{subsec:more-reversal},
the circle bundle for $N_0$ has degree of absolute value four
on the two-sphere covering this link.

\subsection{The squashed seven-sphere}\label{subsec:seven-squashed}
We apply the surgery to the squashed seven-sphere~\cite[\S5]{FKMSseven}.
Write $p=(p_1,p_2)\in S^7\subset\Hbb^2$ and
$(i_1,i_2,i_3)=(i,j,\ell)$. The fibre of the quaternionic Hopf
fibration $S^7\to S^4$ through $p$ is $p\,\mathrm{Sp}(1)$.
The vectors $pi_a=(p_1i_a,p_2i_a)$ form an orthonormal basis of
its tangent space for the round metric.

To obtain the squashed metric in our normalization, multiply round
lengths by $3/5$ along the Hopf fibres and by $3/\sqrt5$ on their
orthogonal complement. Keep the two subspaces orthogonal.
Let $\eta_a$ be the one-form dual to $pi_a$ for the round metric.
On the orthogonal complement of the Hopf fibres set
$\omega_a(U,V)=\langle Ui_a,V\rangle$, using the round inner product,
and extend $\omega_a$ by zero in the fibre directions. The nearly
parallel three-form is
\[
 \varphi_*=
 \frac{27}{125}\,\eta_1\wedge\eta_2\wedge\eta_3
 +\frac{27}{25}\sum_{a=1}^3\eta_a\wedge\omega_a,
 \qquad d\varphi_*=4*_{\varphi_*}\varphi_* .
\]

Left multiplication by $\mathrm{Sp}(2)$ preserves each $\eta_a,\omega_a$.
Right multiplication by $\mathrm{Sp}(1)$ acts on the two triples
by the same rotation, so it also preserves $\varphi_*$.
Take $K$ acting by $p\mapsto pe^{i\tau}$. Its generator $Z=pi$ has
length $3/5$. Thus
\[
 B=S^7/K=\CP^3,\qquad
 \varepsilon=\frac{|Z|}{k}=\frac{3}{5k}.
\]
The fibres of $S^7/\Z_k\to B$ have length $2\pi\varepsilon$.
Since $H_3(\CP^3;\Z)=0$, condition~\eqref{eq:seven-charge} holds
even for a single component.

\smallskip
\noindent\emph{The circle bundle and the filling.}
In F and G we remove $n$ copies of $S^2\times S^1$ and $m$ copies
of $S^3$ from $\CP^3$, with $m=0$ in F. Put $N=n+m$. To describe
the bundle on $B'$ and its filling we use the Hopf map in two
coordinate systems,
\[
 \mu(u,u')=\bigl((|u|^2-|u'|^2)/2,\bar u u'\bigr),\quad (u,u')\in\C^2,
 \qquad \mu_{\Hbb}(w)=\tfrac12\bar w i w,\quad w\in\Hbb .
\]
Indeed, for $w=u+u'j$ we have
$\mu_{\Hbb}(w)=\tfrac12(|u|^2-|u'|^2)i+i\bar u u'j$.
Both maps restrict to the Hopf fibration over each sphere
centred at the origin. In each case the fibre over the origin
is a single point.

We first construct a torus bundle over $B'$ by introducing
one auxiliary Hopf circle for each component of $L$.
We then take a quotient to obtain the twisted circle bundle.

Let $\pi\colon S^7\to\CP^3$ be the Hopf projection.
The inverse images of $n$ copies of $S^2\times S^1$ and $m$ copies
of $S^3$ are
given respectively by
\[
 \pi^{-1}(L_\alpha)
 =\{p:r_\alpha(p)=\Delta_\alpha(p)=0\},
 \qquad
 \pi^{-1}(L_{n+\beta})
 =\{p:S_\beta(p)=0\},
\]
where the defining functions are given
in~\eqref{eq:seven-product-functions}
and~\eqref{eq:seven-sphere-function}.
For each component we pull back the Hopf map by its
defining function. Combining these pullbacks gives
\begin{equation}\label{eq:seven-pullback}
\begin{aligned}
 \mathcal P_{n,m}=\{(p,(u_\alpha,u'_\alpha)_\alpha,
 (w_\beta)_\beta)
 &\in S^7\times(\C^2)^n\times\Hbb^m:\\
 \mu(u_\alpha,u'_\alpha)&=(r_\alpha(p),\Delta_\alpha(p)),
 \quad \mu_{\Hbb}(w_\beta)=S_\beta(p)\}.
\end{aligned}
\end{equation}

Over $[p]\in B'$ the representatives $p$ form one circle,
and each of the $N$ Hopf equations contributes another. Thus the fibre over $[p]$ is an
$(N+1)$-torus.

Under $p\mapsto pz$, $z\in S^1$, the functions
$r_\alpha$ and $S_\beta$ are unchanged, whereas
$\Delta_\alpha(pz)=z^2\Delta_\alpha(p)$.
To preserve the equation
$\bar u_\alpha u'_\alpha=\Delta_\alpha(p)$
we therefore multiply $u'_\alpha$ by $z^2$.
Together with the $N$ independent Hopf circle actions
this gives the action of $(S^1)^{N+1}$
\[
 p\mapsto pz,\qquad
 (u_\alpha,u'_\alpha)\mapsto
 z_\alpha(u_\alpha,z^2u'_\alpha),\qquad
 w_\beta\mapsto z_{n+\beta}w_\beta .
\]

The original circle bundle $S^7/\Z_k$ corresponds to
the $k$th tensor power of the Hopf line bundle on $\CP^3$.
To twist it we tensor with the dual of each of the
$N$ auxiliary Hopf line bundles.
Let $v_0$ be a unit vector in the original Hopf line
and $v_1,\ldots,v_N$ unit vectors in the auxiliary
Hopf lines over the same point of $B'$.
The corresponding unit vector in the twisted line is
\[
 v_0^{\otimes k}\otimes v_1^*\otimes\cdots\otimes v_N^*.
\]
Replacing $v_0$ by $zv_0$ multiplies its $k$th tensor
power by $z^k$, while replacing $v_j$ by $z_jv_j$
multiplies the dual vector $v_j^*$ by $z_j^{-1}$.
Thus the tensor is multiplied by
\[
 \chi(z,z_1,\ldots,z_N)=z^k(z_1\cdots z_N)^{-1}.
\]
To identify precisely those choices of unit vectors
which give the same tensor, we divide
$\mathcal P_{n,m}$ by
\begin{equation}\label{eq:seven-torus}
 T_k^N=\ker\chi
 =\{(z,z_1,\ldots,z_N):z^k=z_1\cdots z_N\}.
\end{equation}
Hence the quotient $\mathcal P_{n,m}/T_k^N$ over $B'$
is the required twisted circle bundle.

The same quotient gives the filling over $L$.
At most one Hopf variable can vanish at any point, since
the components are disjoint. Where a Hopf variable vanishes,
the corresponding
defining map has rank three and all the other Hopf maps
are submersions. Thus $\mathcal P_{n,m}$ is smooth.

$T_k^N$ acts freely. Indeed, if an element fixes a point,
then $z=1$ because $pz=p$. Each nonzero
Hopf variable then forces its own phase to be one.
At most one phase remains, and
\eqref{eq:seven-torus} forces it to be one as well.

The orbit map of the remaining circle is
$\mathcal P_{n,m}/T^N_k\to\CP^3$, $[p,(u_\alpha,u'_\alpha),(w_\beta)]
\mapsto[p]$. Over $B'$ it gives the twisted bundle. Over each
component the vanishing pair or quaternion gives four normal
coordinates, and the circle fixes their origin (Figure~\ref{fig:seven-local}).
For the configurations in F and G the quotient is simply connected with
\begin{equation}\label{eq:seven-count}
                        b_2=n+m,\qquad b_3=n-1 .
\end{equation}

\smallskip
\noindent\emph{Matching the three-forms.}
On the squashed seven-sphere the unit vector along the circle is
$\nu=\tfrac53\,pi$, with metric dual $\tfrac35\eta_1$. Thus
\[
 \varphi_*=\rho+\tfrac35\eta_1\wedge\omega,
 \qquad
 \omega=\iota_\nu\varphi_*=\tfrac9{25}(\eta_2\wedge\eta_3+5\omega_1).
\]
Both $\rho$ and $\omega$ descend to $\CP^3$. Let
$\pi_{\mathrm{ext}}$ denote the projection of the twisted circle
bundle onto $B'$. Choose a connection $\eta_{\mathrm{ext}}$ on
this bundle, normalized to take the value one on the generator
of period $2\pi$. The three-form on the exterior is
\[
 \varphi_{\mathrm{ext}}
 =\pi_{\mathrm{ext}}^*\rho
  +\varepsilon\,\eta_{\mathrm{ext}}\wedge\pi_{\mathrm{ext}}^*\omega,
 \qquad \varepsilon=\frac{3}{5k}.
\]

Fix $x$ on a component $L_\alpha$. Choose an orthonormal basis
of $T_xL_\alpha$ oriented by $\rho$, with dual basis $e^1,e^2,e^3$. Write $E_1,E_2,E_3$ for the
horizontal lifts of the tangent vectors to $S^7$. Since their
span is associative, the vectors $E_a\times\nu$ project to an
orthonormal basis of $N_xL_\alpha$. This basis identifies the three
normal directions at $x$ with the base $\R^3$ of the Taub--NUT
fibration.

Let $z_1,z_2,z_3$ be the normal coordinates in this
basis, so that
\[
 \omega_x=-\sum_{a=1}^3e^a\wedge dz_a.
\]
The defining maps in~\eqref{eq:seven-product-functions}
and~\eqref{eq:seven-sphere-function} have
orientation-preserving normal derivatives.
By polar decomposition we may deform them near the
zero section to fibrewise isometries.
We can thus choose the Taub--NUT frame so that
$Y=z/\varepsilon$.

By~\eqref{eq:TN-model}, the inner three-form satisfies
\[
 \begin{aligned}
 \varphi_{\mathrm{in}}
 &=e^{123}-\varepsilon^2\sum_{a=1}^3e^a\wedge\Theta_a\\
 &=\rho_x-\varepsilon\eta\wedge\omega_x
   +O(\varepsilon/|z|).
 \end{aligned}
\]
Since the dual Hopf bundle reverses the circle direction,
$-\eta$ and $\eta_{\mathrm{ext}}$ agree on the circle
generator. Thus the leading terms match those of
$\varphi_{\mathrm{ext}}$.
We use the normal connection to extend the fibrewise
forms along $L_\alpha$ and interpolate as in
Section~\ref{subsec:interpolation}.

\smallskip
\noindent\emph{The metric and its symmetries.}
Fix the configuration and take $k$ sufficiently large. As in
Theorem~\ref{thm:main}, we impose symmetries and vary the positions
of the components. In F--H we can prove that the linearized operator
has a uniformly bounded right inverse and that the equivariant
correction gives a proper nearly parallel structure.

To determine $\operatorname{Isom}_0=\Aut_0$ in G and H we also assume that,
after normalization and passage to a subsequence, independent Killing
fields on the glued manifolds converge to independent Killing fields
on the squashed sphere. We assume that the limiting flows preserve the
circle fibration and the configuration and, in H, commute with the involution.

\subsection{Surgery along copies of \texorpdfstring{$S^2\times S^1$}{S2 x S1}}
\label{subsec:seven-products}
\leavevmode\par\nopagebreak\smallskip
\noindent\emph{F. A regular polygon.}
We seek $n$ disjoint Lagrangian copies of $S^2\times S^1$
in $\CP^3$, giving $b_3=n-1$ by~\eqref{eq:seven-count}.
We first construct one such copy as an orbit of
$\SU(2)\times S^1$.

Identify $\SU(2)$ with the group $S^3$ of unit
quaternions. Let $\SU(2)\times S^1$ act on $S^7$ by
\[
 (q,e^{i\theta})\cdot p=q e^{\theta A}p,
 \qquad A(p_1,p_2)=(-p_2,p_1),
\]
where $q$ multiplies both entries on the left.
To diagonalize the circle action, set 
\[
 x=\frac{p_1+p_2i}{\sqrt2},\qquad
 y=\frac{p_1-p_2i}{\sqrt2}.
\]
Writing each quaternion as $z+jw$ with $z,w\in\C$,
we regard $x,y$ as columns in $\C^2$ and put
$\Delta=\det_{\C}(x,y)$.

The orbit through $p_t=(\cos t,i\sin t)$,
$0<t<\pi/4$, is given by
\[
 x=q\sqrt{c_t}\,e^{i\theta},\qquad
 y=q\sqrt{1-c_t}\,e^{-i\theta},\qquad
 c_t=\frac{1-\sin 2t}{2},\qquad q\in S^3.
\]
Its quotient by $K$ is
$\CP^1\times S^1\cong S^2\times S^1$,
parametrized by $([q],e^{2i\theta})$.

We determine when this orbit is Lagrangian. A basis of the tangent space
to the quotient orbit has horizontal lifts
\[
 U=jp_t,\qquad V=\ell p_t,\qquad
 W=Ap_t+(\sin 2t)p_ti.
\]
The circle $p\mapsto e^{i\theta}pe^{-i\theta}$ fixes $p_t$,
rotates the $U,V$-plane and fixes $W$. Thus
$\omega(U,W)=\omega(V,W)=0$. The formula for $\omega$ in
Section~\ref{subsec:seven-squashed} gives
\[
 \omega(U,V)=\tfrac9{25}(\cos^2 2t-5\sin^2 2t).
\]
The zero in $(0,\pi/4)$ is $t_0=\tfrac12\arctan(1/\sqrt5)$. Put
$b_0=\sin 2t_0=1/\sqrt6$.
The equations $|x|^2=c_{t_0}$ and $\Delta=0$ describe this orbit.
They combine into the quaternionic equation $p^*Ap=-b_0i$, since
\[
 p^*Ap+b_0i=2(|x|^2-c_{t_0})i-2j\Delta i .
\]
To see that these equations are transverse, varying $t$
gives $d|x|^2/dt=-\cos 2t\ne0$ while $\Delta$ remains
zero. Keeping $x$ fixed and varying $y$ in the complex
orthogonal complement of $x$ gives
 $\delta\Delta=\det_{\C}(x,\delta y),$
which takes every value in $\C$.
Thus the defining map has rank three along the orbit.

For unit imaginary quaternions $a,d$ choose $B_0\in\mathrm{Sp}(2)$
with $B_0^*AB_0=\operatorname{diag}(a,-d)$. Since $B_0$ commutes with $K$ and preserves $\varphi_*$, the
inverse image of the orbit under $[p]\mapsto[B_0p]$ is the Lagrangian
\begin{equation}\label{eq:seven-products}
 L(a,d)=\{[p]:\bar p_1 a p_1-\bar p_2 d p_2=-b_0 i\}.
\end{equation}
Fix $d$ and take $a_1,\ldots,a_n$ at the vertices of a regular
$n$-gon on a great circle, allowing a diameter for $n=2$.
For the surgery we need the three-manifolds $L(a_\alpha,d)$
to be pairwise disjoint. If $[p]$ belongs to two of them, subtracting
their equations gives
\[
 \bar p_1(a_\alpha-a_\beta)p_1=0.
\]
Since $a_\alpha\ne a_\beta$, we have $p_1=0$ and $|p_2|=1$.
Taking norms in~\eqref{eq:seven-products} then gives
$1=b_0=1/\sqrt6$, a contradiction.

In~\eqref{eq:seven-pullback} take $m=0$ and set
\begin{equation}\label{eq:seven-product-functions}
 \bar p_1a_\alpha p_1-\bar p_2 d p_2+b_0i
       =2r_\alpha(p)i-2j\Delta_\alpha(p)i .
\end{equation}

\begin{figure}[!htbp]
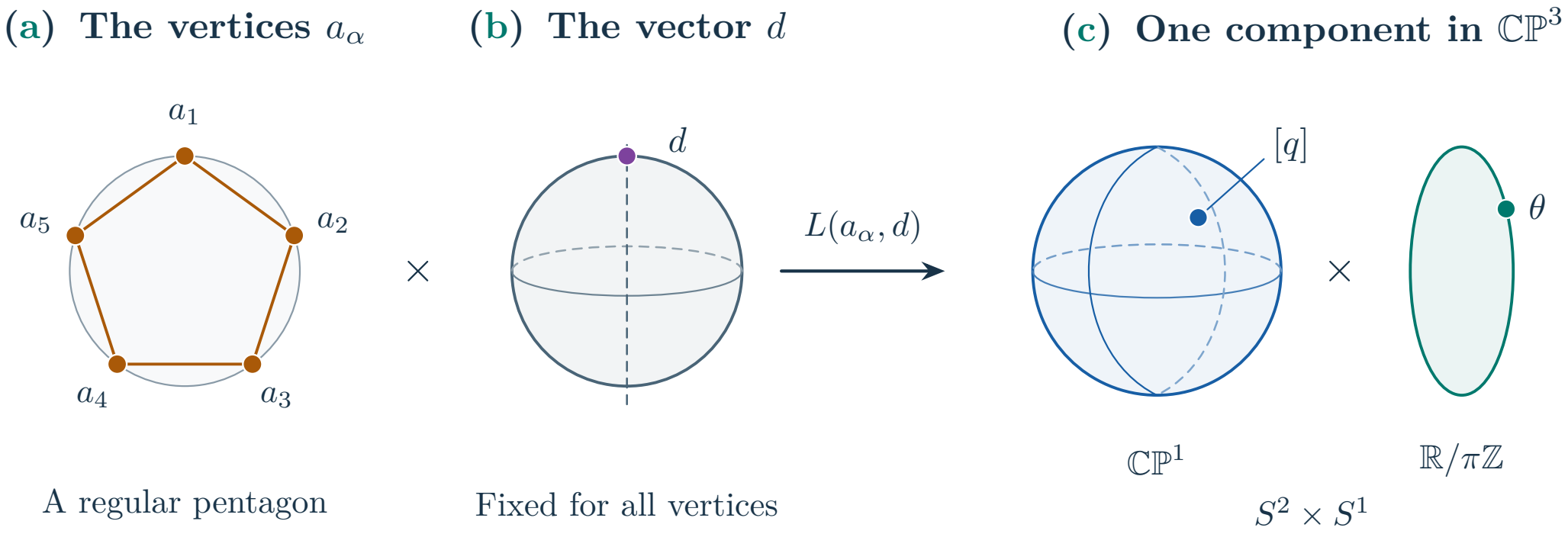

  \begingroup
  \centering
  \input{figures/selected/art}%
  \input{figures/selected/sphere-art}%
  \input{figures/selected/reverse-art}%
  \noindent\resizebox{\linewidth}{!}{\ignorespaces\input{figures/seven/art}\input{figures/seven/axes-F}\unskip}\par
  \endgroup

\caption{Each vertex $a_\alpha$ of the pentagon gives one
$L(a_\alpha,d)$. Panel (c) shows the coordinates $([q],\theta\bmod\pi)$.}\label{fig:axes-seven-F}
\end{figure}

\begin{figure}[!htbp]
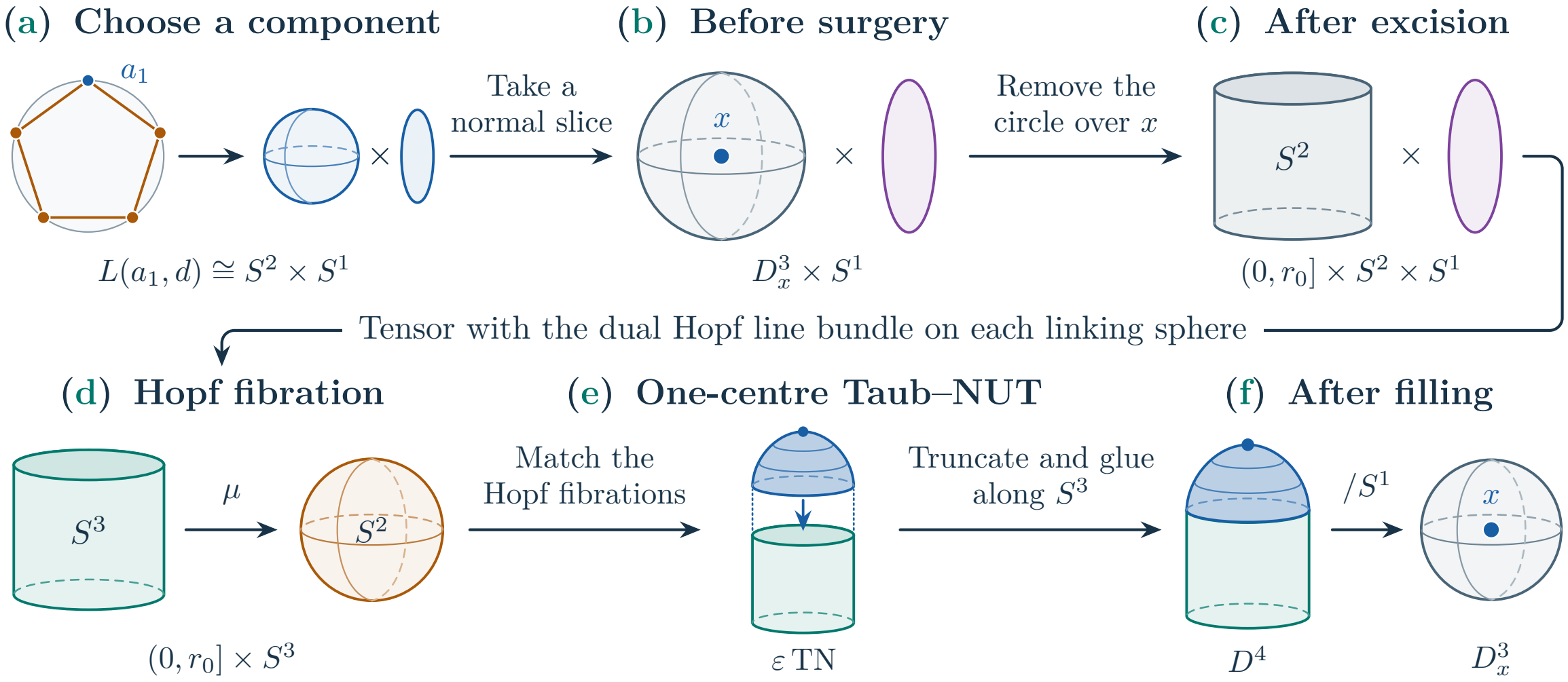

\phantomsection\label{flow:seven-F}%
  \begingroup
  \centering
  \input{figures/selected/art}%
  \input{figures/selected/sphere-art}%
  \input{figures/selected/reverse-art}%
  \noindent\resizebox{\linewidth}{!}{\ignorespaces\input{figures/seven/art}\input{figures/seven/slices}%
  \input{figures/seven/F}\unskip}\par
  \endgroup

\caption{Surgery along five copies of $S^2\times S^1$ in $\CP^3$.
In (b)--(f) we fix $x\in L(a_1,d)$ and use a normal ball
of radius $r_0$. As $x$ runs through $L(a_1,d)$ the nuts form a
fixed copy of $S^2\times S^1$. Repeat at the other four vertices.}\label{fig:seven-F}
\end{figure}

The rotations $p_2\mapsto e^{d\theta}p_2$ preserve the equations and
lift to the filling (\hyperref[flow:seven-F]{Figure~\ref*{fig:seven-F}}).
Together with the fibre circle they give
$T^2\subseteq\operatorname{Isom}_0=\Aut_0$ after the equivariant correction
of Section~\ref{subsec:seven-squashed}. Thus $c\le5$.
Here $b_2=n$ and $b_3=n-1$.

\subsection{Adding three-spheres}\label{subsec:seven-mixed}
\leavevmode\par\nopagebreak
\noindent\emph{G. The poles and the equator.}
Adding three-spheres raises $b_2$ while keeping $b_3=n-1$.
Let $\SU(2)$ act on $\CP^3$ by
$q\cdot[p_1,p_2]=[qp_1,p_2]$.
Its orbits are precisely the fibres of
\[
 f_2\colon\CP^3\longrightarrow\overline{\mathbb B}^3,
 \qquad [p_1,p_2]\longmapsto p_2i\bar p_2.
\]
For $0<x_2=|p_2|^2<1$, the value of $f_2([p])$ determines
$p_2$ up to the right circle action, while $p_1$ varies
freely on the three-sphere $|p_1|^2=1-x_2$.

We determine when this orbit is Lagrangian. At $p=(a,b)=(\sqrt{1-x_2},\sqrt{x_2})$ the horizontal lifts and
the restriction of $\omega$ are
\[
 \begin{aligned}
 U&=(aj,0),\qquad V=(a\ell,0),\qquad W=(ai,0)-a^2pi,\\
 \omega(U,W)&=\omega(V,W)=0,\qquad
 \omega(U,V)=\tfrac9{25}(1-x_2)(1-6x_2).
 \end{aligned}
\]
Thus~\eqref{eq:seven-lagrangian} gives $x_2=1/6$. Interchanging
the entries gives a second family. We write
\[
 F_\alpha(v)=\{[p]:p_\alpha i\bar p_\alpha=v/6\},\qquad \alpha=1,2,\quad
 v\in S^2\subset\Ima\Hbb .
\]
On $L(a,d)$ the reverse triangle inequality gives
$|1-2x_2|\le b_0$. Thus neither $F_2(v)$ nor $F_1(v)$ meets
any of the products.

For even $n\ge6$ take the vertices $a_1,\ldots,a_{n/2}$ of a regular
$(n/2)$-gon on a great circle. At each vertex use both signs of $d$
in~\eqref{eq:seven-product-functions}. For each sign the resulting
$n/2$ products are disjoint by F.
If $L(a,d)$ meets $L(a',-d)$, let $\theta$ be the angle
between $a$ and $a'$ and put $x_1=|p_1|^2$. Taking the difference
and then the sum of the two equations gives
\[
 x_1\sin(\theta/2)=1-x_1,\qquad x_1\cos(\theta/2)=b_0 .
\]
Thus $2\sin(\theta/2)=10/7$, which is impossible since $\theta/\pi$
is rational and $2\sin(\theta/2)$ is an algebraic integer.

\begin{figure}[p]
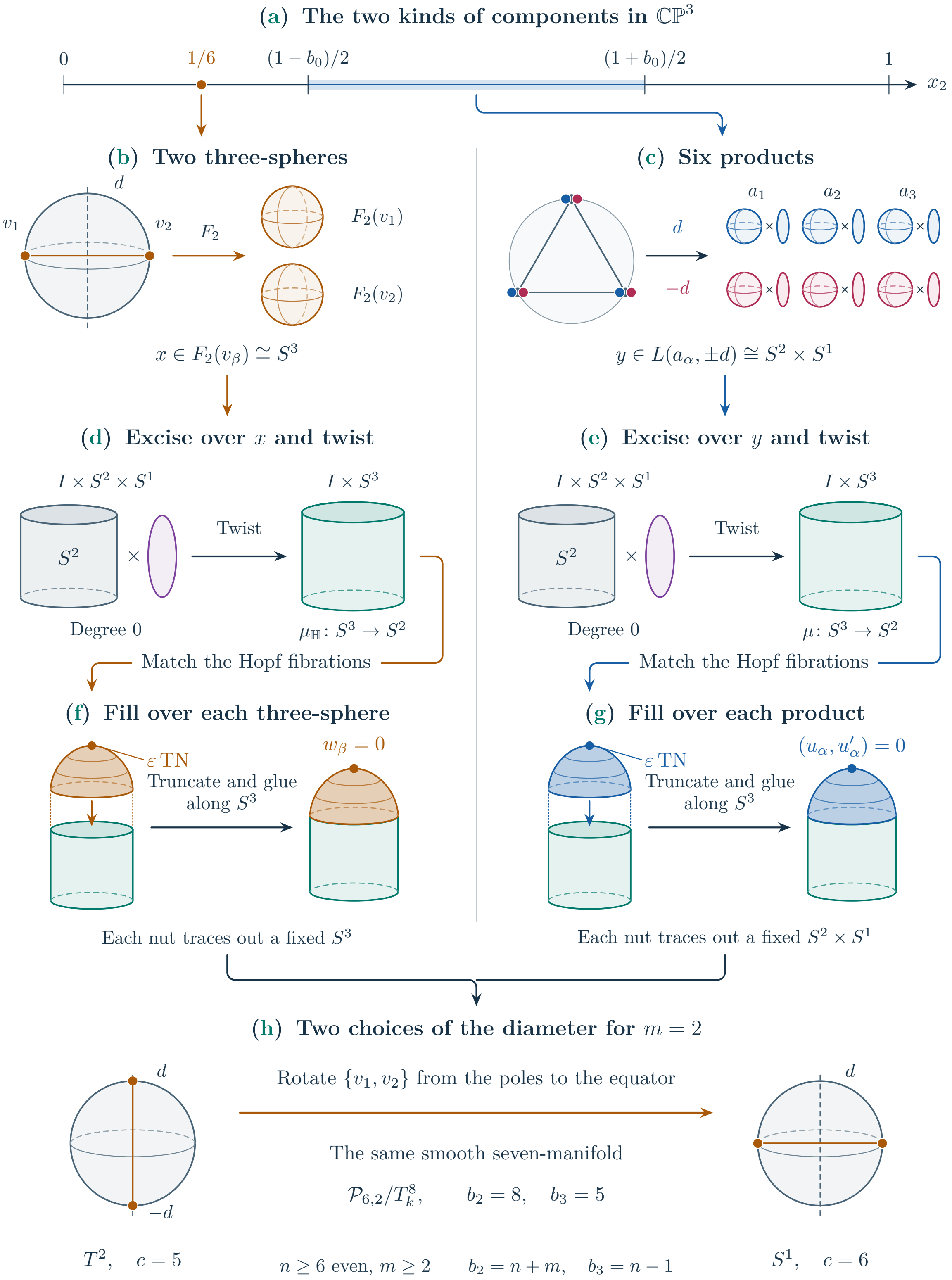

\phantomsection\label{flow:seven-G}%
  \begingroup
  \centering
  \input{figures/selected/art}%
  \input{figures/selected/sphere-art}%
  \input{figures/selected/reverse-art}%
  \noindent\resizebox{\linewidth}{!}{\ignorespaces\input{figures/seven/art}\input{figures/seven/slices}%
  \input{figures/seven/G}\unskip}\par
  \endgroup

\caption{Surgery along six copies of $S^2\times S^1$ and two
three-spheres. In (d) and (e) $I=(0,r_0]$ is the radial interval.
The blue and red products in (c) correspond to $d$ and $-d$,
respectively. The two choices in (h) give diffeomorphic manifolds.}\label{fig:seven-G}
\end{figure}

For $m\ge3$ take the vertices $v_\beta$ of a regular $m$-gon on
the equator perpendicular to $d$. For $m=2$ use the poles $\pm d$
or an equatorial diameter, in the order of Table~\ref{tab:seven}.
The inverse image of $F_2(v_\beta)$ in $S^7$ is the zero set of
\begin{equation}\label{eq:seven-sphere-function}
 S_\beta(p)=p_2i\bar p_2-\frac{v_\beta}{6}.
\end{equation}
The map $S_\beta$ has rank three along its zero set,
so its three components give local normal coordinates
along $F_2(v_\beta)$. \hyperref[flow:seven-G]{Figure~\ref*{fig:seven-G}} shows the filling.

\begin{figure}[!htbp]
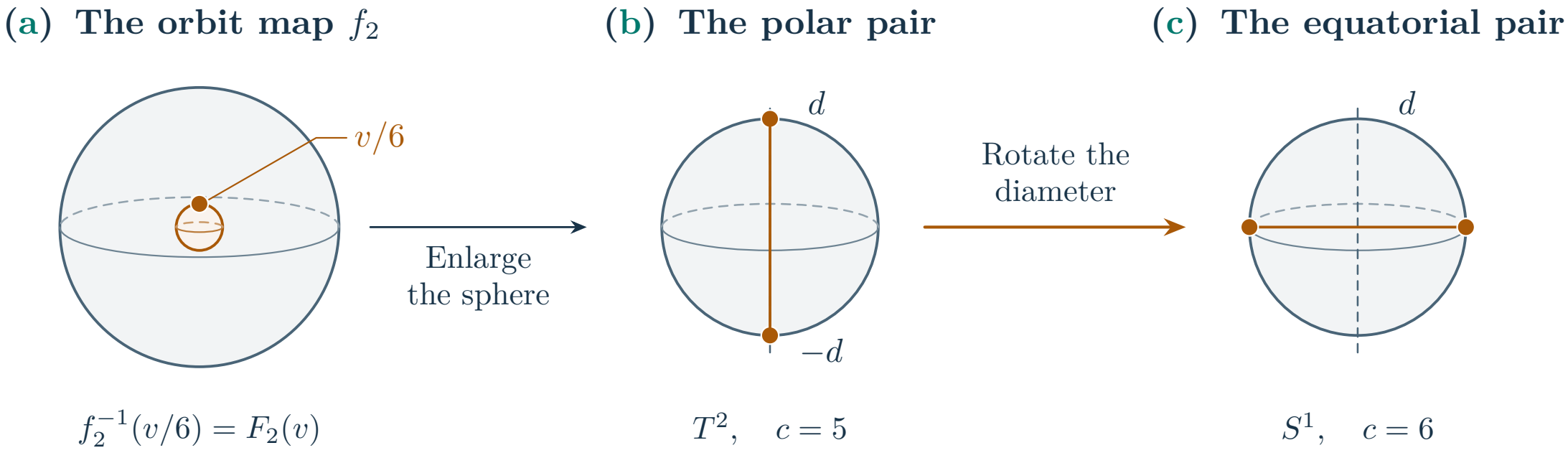

  \begingroup
  \centering
  \input{figures/selected/art}%
  \input{figures/selected/sphere-art}%
  \input{figures/selected/reverse-art}%
  \noindent\resizebox{\linewidth}{!}{\ignorespaces\input{figures/seven/art}\input{figures/seven/axes-G}\unskip}\par
  \endgroup

\caption{Each endpoint of a diameter on the sphere of radius $1/6$
has a three-sphere as its inverse image under $f_2$.}\label{fig:axes-seven-G}
\end{figure}

For $m=2$, the manifolds obtained by surgery along
$F_2(\pm d)$ and along $F_2(\pm v)$, with $v\perp d$,
are diffeomorphic. See \hyperref[flow:seven-G]{Figure~\ref*{fig:seven-G}}.

Under the Killing field hypothesis of
Section~\ref{subsec:seven-squashed}, consider the connected
group preserving the fibration and the surgery components.
The lifts of two distinct $F_2(v_\beta)$ span complex
subspaces whose intersection is $\Hbb\oplus0$, so the group
preserves both quaternionic factors.

Since all the vertices $a_\alpha$ must be fixed, the only
rotations apart from the fibre circle are
$p_2\mapsto e^{d\theta}p_2$. These act by
\[
 F_2(v)\longmapsto F_2(e^{d\theta}ve^{-d\theta}),
\]
fixing the poles $\pm d$ but moving the equatorial vertices.
They lift to the filling in the polar case.
Hence $\operatorname{Isom}_0=\Aut_0$ is $T^2$ at the poles
and $S^1$ on the equator, giving $c=5,6$, respectively.
In both cases $b_2=n+m$ and $b_3=n-1$.

\subsection{Reversing the circle}\label{subsec:seven-reverse}
\leavevmode\par\nopagebreak\smallskip
\noindent\emph{H. Two polygons.}
With $A(p_1,p_2)=(-p_2,p_1)$ as in F, put
\[
 \sigma p=(Ap)j,\qquad T_u=(u,uj)/\sqrt2,\qquad
 p=T_u+T_v i,\quad u,v\in\Hbb .
\]
The involution $\sigma$ preserves $\varphi_*$, reverses $K$ and
sends $(u,v)$ to $(u,-v)$. Its fixed sphere $v=0$ is horizontal
and associative. A point $[p]\in\CP^3$ is fixed if and only if
$\sigma p=pe^{i\tau}$ for some $\tau$.
Since $\sigma$ reverses the circle action,
$\sigma(pe^{i\theta})=pe^{i(\tau-\theta)}.$
Thus each fixed point in $\CP^3$ has exactly two
fixed lifts in $S^7$, namely $\pm pe^{i\tau/2}$.
The fixed set in $\CP^3$ is therefore
\[
 D=\{[T_u]:|u|=1\}\cong S^3/\{\pm1\}
 =\mathbb{RP}^3.
\]

Take a regular $m$-gon on a great circle with vertices $v_\beta$,
$m\ge3$. Since $(\sigma p)_1i\overline{(\sigma p)_1}=-p_2i\bar p_2$,
$\sigma$ exchanges $F_2(v_\beta)$ and $F_1(-v_\beta)$. These
three-spheres lie at
$x_2=1/6,5/6$, respectively, whereas $D$ lies at $x_2=1/2$.

\smallskip
\noindent\emph{Step 1. Twist along the $m$ pairs.}
Remove only the $2m$ spheres from $\CP^3$, leaving
$D$ in place. As in G, for each pair we take the
two Hopf bundles
\[
 \mu_{\Hbb}(w_{\beta,+})=p_2i\bar p_2-v_\beta/6,
 \qquad
 \mu_{\Hbb}(w_{\beta,-})=p_1i\bar p_1+v_\beta/6.
\]
Let $L_\ast$ be the $k$th tensor power of the original
Hopf line bundle tensored with the duals of these
$2m$ Hopf line bundles, as in Section~\ref{subsec:more-reversal}.

\smallskip
\noindent\emph{Step 2. The filling at a point of $D$.}
Fix $x\in D$ and let $S_x^2$ be a small normal sphere
in $\CP^3$. Since $\sigma$ acts antipodally on $S_x^2$,
the normal link of $D$ in the quotient is $\mathbb{RP}^2$.
As in Section~\ref{subsec:more-reversal}, we use $N_0$
for the filling. Its circle fibration at infinity pulls
back to
\[
 \Z_4\backslash S^3\longrightarrow S_x^2
\]
on the double cover. We therefore need a twist of
absolute degree four on each normal sphere.

We now remove $D$. Since $\Ima(v\bar u)$ is $K$-invariant and vanishes
precisely over $D$, it defines a map
\[
 f_D\colon\CP^3\setminus D\longrightarrow S^2,
 \qquad
 [p]\longmapsto\frac{\Ima(v\bar u)}{|\Ima(v\bar u)|}.
\]
Let $L_D$ be the pullback by $f_D$ of the Hopf line
bundle over $S^2$. Its unit circle bundle is given by
\[
 \bar z i z=f_D([p]),\qquad z\in S^3.
\]
Since $L_D$ has absolute degree one on each normal
sphere of $D$, we twist $L_\ast$ by tensoring it with $(L_D^*)^{\otimes4}$.

Take $4\mid k$. As in G, we obtain the circle bundle
by dividing by the kernel of the character
\[
 \chi=\exp i\bigl(k\tau-\textstyle\sum_{\beta,\pm}
 \gamma_{\beta,\pm}-4\gamma_D\bigr),
\]
where $\tau$ is the angle in $K$ and
$\gamma_{\beta,\pm},\gamma_D$ are the left circle
angles on $w_{\beta,\pm},z$.

Lift $\sigma$ by
\[
 (w_{\beta,+},w_{\beta,-},z)
 \longmapsto(jw_{\beta,-},jw_{\beta,+},jz),
\]
followed by the fibre rotation $(-1)^m$.
The lift inverts $\chi$ and its square belongs to
$\ker\chi$, so it induces an involution on the
twisted circle bundle.

 In the quotient by this involution each pair of
spheres gives a single end. We fill these $m$ ends
with Taub--NUT four-balls. We leave the end over
$D$ unfilled and truncate it to obtain a compact
manifold $U_{m,k}$ with boundary. We describe
the filling of this boundary in Step~3.

\medskip
\noindent\emph{Step 3. Gluing over the whole of $D$.}
Fix $x\in D$ and let $S_x^2$ be a small normal sphere.
Recall that the line bundle $L_\ast$ constructed in
Step~1 is still defined over $D$. Put
\[
 B_D=(L_D^*)^{\otimes4}.
\]
As in Section~\ref{subsec:more-reversal}, radial parallel
transport for an invariant unitary connection identifies
the fibres of $L_\ast$ over $S_x^2$ with $(L_\ast)_x$.
Thus a unit vector $e_x\in(L_\ast)_x$ gives the gluing map
over $S_x^2$
\[
 \Phi_{e_x}\colon
 \underbrace{S(B_D)}_{\text{model}}
 \longrightarrow
 \underbrace{S((L_\ast)_x\otimes B_D)}_{\text{exterior}},
 \qquad b\longmapsto e_x\otimes b.
\]
To glue in a family of copies of $N_0$ over $D$,
we must choose $e_x$ continuously in $x$ and fixed
by the lift of $\sigma$.

We make this choice explicitly.
Write $x=[T_g]$. Since $k$ is even, the two fixed
lifts $\pm T_g$ give the same unit vector
$T_g^{\otimes k}$.

For each pair of three-spheres, recall the two Hopf
equations in Step~1. At $p=T_g=(g,gj)/\sqrt2$ we have
\[
 p_2i\bar p_2
 =\tfrac12 gji\bar j\bar g
 =-p_1i\bar p_1.
\]
Hence
\[
 \begin{aligned}
 \mu_{\Hbb}(w_{\beta,-})
 =p_1i\bar p_1+v_\beta/6=-\mu_{\Hbb}(w_{\beta,+})=\mu_{\Hbb}(jw_{\beta,+}).
 \end{aligned}
\]
We may therefore take $w_{\beta,-}=jw_{\beta,+}$.
Since $je^{it}=e^{-it}j$, the tensor
\[
 t_\beta=w_{\beta,+}\otimes jw_{\beta,+}
\]
is independent of the phase of $w_{\beta,+}$.
Writing $\widehat t_\beta=t_\beta/|t_\beta|$, put
\[
 e_x=T_g^{\otimes k}\otimes
 \widehat t_1^*\otimes\cdots\otimes\widehat t_m^*.
\]

Recall that the lift of $\sigma$ in Step~2 acts
on each pair of Hopf variables by
\[
 (w_{\beta,+},w_{\beta,-})
 \longmapsto(jw_{\beta,-},jw_{\beta,+}).
\]
Since $w_{\beta,-}=jw_{\beta,+}$ over $D$, we have
\[
 (w_{\beta,+},jw_{\beta,+})
 \longmapsto(-w_{\beta,+},jw_{\beta,+}).
\]
Thus each $t_\beta$ changes sign, but the additional
fibre rotation $(-1)^m$ cancels the product of these signs.
Hence $e_x$ is fixed by the lift of $\sigma$.

\begin{figure}[p]
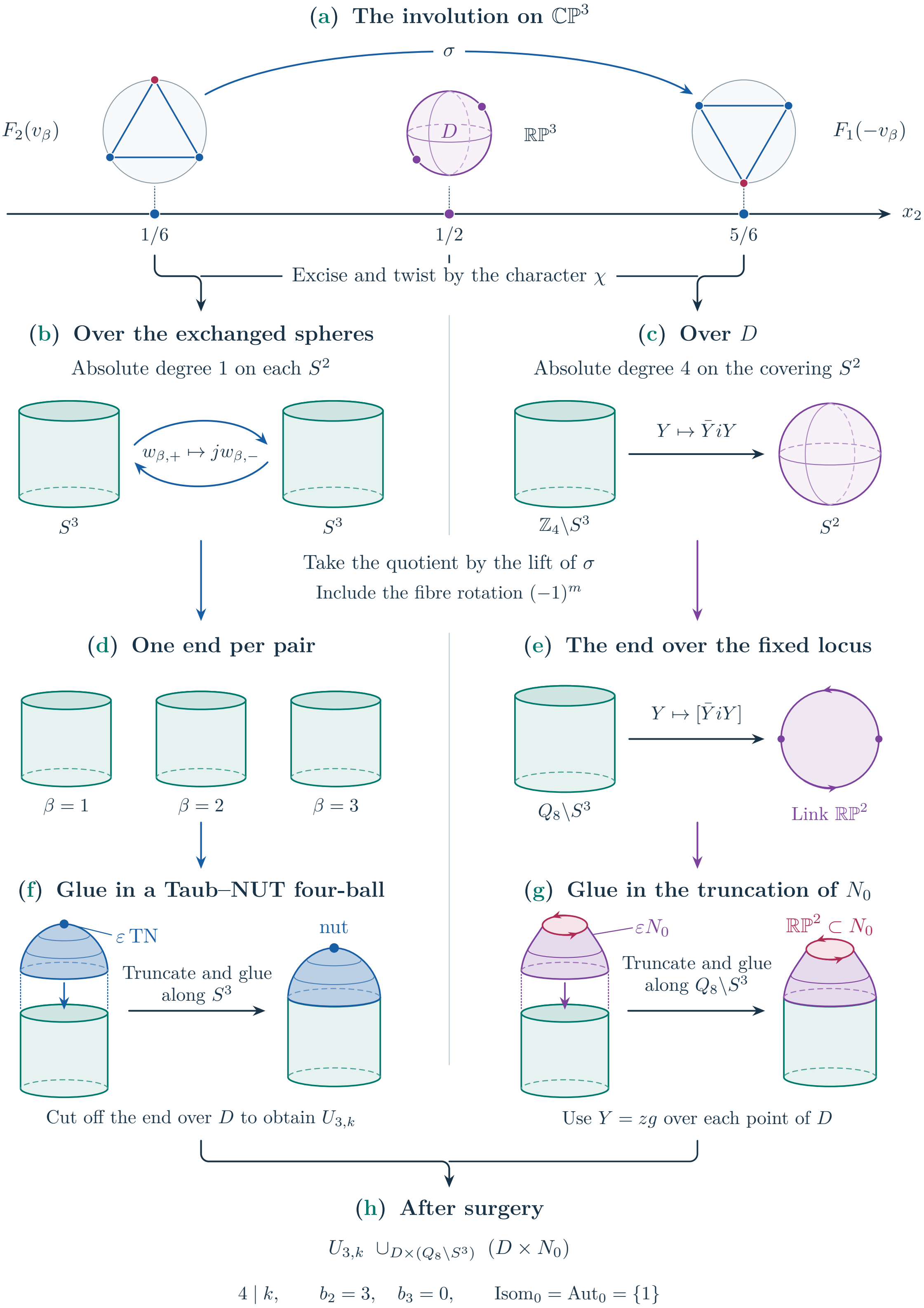

\phantomsection\label{flow:seven-H}%
  \begingroup
  \centering
  \input{figures/selected/art}%
  \input{figures/selected/sphere-art}%
  \input{figures/selected/reverse-art}%
  \noindent\resizebox{\linewidth}{!}{\ignorespaces\input{figures/seven/art}\input{figures/seven/slices}%
  \input{figures/seven/H}\unskip}\par
  \endgroup

\caption{Surgery for $m=3$ and $4\mid k$. The involution exchanges
the two ends in each pair on the left. On the right the degree
is measured on the double cover of the link $\mathbb{RP}^2$
in (e). The red $\mathbb{RP}^2$ in (g) is the central surface
of $N_0$.}\label{fig:seven-H}
\end{figure}

\smallskip
\noindent\emph{The boundary identification.}
It remains to identify the model circle bundles
$S(B_D)$ over the normal spheres with the boundary
of the truncated $N_0$ after taking the quotient.

At $x=[T_g]$ write the normal sphere of small radius
$r$ as
\[
 u=\sqrt{1-r^2}\,g,\qquad v=rg\xi,\qquad
 \xi\in S^2\subset\Ima\Hbb.
\]
Here $\xi$ parametrizes the normal directions at $x$.
The Hopf equation in Step~2 becomes
\[
 \bar z i z=g\xi\bar g.
\]
Putting $Y=zg$ gives the standard Hopf projection
\[
 \bar Y iY=\xi.
\]
Taking the fourth tensor power identifies $Y$ with
$iY$, while the lifted involution sends $Y$ to $jY$. Since
$\overline{iY}\,i(iY)=\bar Y iY$ and
$\overline{jY}\,i(jY)=-\bar Y iY$,
the quotient by $Q_8=\langle i,j\rangle$ gives
\[
 Q_8\backslash S^3\longrightarrow\mathbb{RP}^2,
 \qquad Q_8Y\longmapsto[\bar Y iY].
\]
This is the circle fibration at infinity
of $N_0$ described in Section~\ref{subsec:more-reversal}.

The maps $\Phi_{e_x}$ thus identify
\[
 \partial U_{m,k}\cong D\times(Q_8\backslash S^3).
\]
We attach $D$ times the truncation of $N_0$
(\hyperref[flow:seven-H]{Figure~\ref*{fig:seven-H}}).
The resulting manifold is simply connected with
$b_2=m$ and $b_3=0$.

Under the hypothesis of Section~\ref{subsec:seven-squashed},
the argument in G applies to both factors. The connected group
fixes every vertex of both polygons, leaving only the fibre circle.
A fibre rotation $\zeta$ descends only if $\zeta=\zeta^{-1}$.
Thus $\operatorname{Isom}_0=\Aut_0=\{1\}$ and $c=7$.

\subsection{Surgery along three-tori}\label{subsec:seven-tori}
\leavevmode\par\nopagebreak\smallskip
\noindent\emph{I. Two $T^3$-orbits.}
In Example B (Section~\ref{subsec:more-tori}) we divided a regular
$T^3$-orbit by a free circle to obtain a two-torus. To construct a three-torus in the same way
we need a $T^4$-action preserving the three-form. The isometry
group of the squashed seven-sphere has rank three, so we first
construct a different family of nearly parallel $\mathrm G_2$-manifolds.

For each sufficiently large integer $p$ we obtain infinitely many
proper nearly parallel $\mathrm G_2$-structures $\varphi$ on
\[
 X_p=\bigl(\#^{\,p}(S^2\times S^5)\bigr)
     \mathbin{\#}\bigl(\#^{\,3p+5}(S^3\times S^4)\bigr).
\]
Their metrics are pairwise non-isometric and satisfy
\begin{equation}\label{eq:seven-group}
 \operatorname{Isom}(X_p,g_\varphi)=\Aut(X_p,\varphi)=T^4 .
\end{equation}
This gives compact examples with the symmetry studied by
Russo and Swann~\cite[Corollary~4.7]{RSseven}.

We first construct these structures on $X_p$ directly. We then
fix one such structure and a free circle $K\subset T^4$.
Surgery along two three-tori in $X_p/K$ gives a second family
of proper nearly parallel structures on $X_{p+2}$.

\subsubsection{Direct construction on \texorpdfstring{$X_p$}{Xp}}
\label{subsubsec:seven-direct}
We prescribe all the collapsing circles at once and construct
the four-torus bundle over a punctured three-sphere.

\smallskip
\noindent\emph{The torus bundle.}
Write $T_\Lambda=\R^4/(2\pi\Lambda)$, where initially
$\Lambda=\Z^4$. We keep the Euclidean coordinates on $\R^4$
fixed when we change the lattice in the surgery. Choose a set
$\mathcal V$ of $N$ distinct primitive vectors in $\Lambda$
which generate $\Lambda$ and sum to zero. Each $v\in\mathcal V$
determines a point $n_v=v/|v|$ of $S^3$ and the circle $S^1_v$
generated by $v$ in $T_\Lambda$.

Put $U=S^3\setminus\{n_v:v\in\mathcal V\}$. Let $S^2_v$ be a small
sphere oriented outwards from $n_v$. We take the principal
$T_\Lambda$-bundle over $U$ whose $\R^4$-valued curvature $F$
has periods
\begin{equation}\label{eq:seven-periods}
             \frac1{2\pi}\int_{S^2_v}F=v .
\end{equation}
 
On $S^3$ with the small balls removed, Stokes' theorem
gives $\sum_v v=0$.

Since $v$ is primitive, we can take it as the first
vector of a lattice basis. In this basis~\eqref{eq:seven-periods} reads
$(1,0,0,0)$. Thus over $S^2_v$ the circle $S^1_v$ gives the
Hopf fibration and the other three circles give a product $T^3$.
Cut out the small balls about the $n_v$ and fill each boundary
$T^3\times S^3$ by $T^3\times\TN_R$,
where $\TN_R$ is the one-centre Taub--NUT space truncated at
radius $R$. The circle $S^1_v$ collapses at the nut, leaving
the singular orbit $T^3\times\{\mathrm{nut}\}$.  The
glued manifold $M$ has orbit space $S^3$. Write $\calO_n$ for
the orbit over $n$.

\smallskip
\noindent\emph{Why $p+5$ singular orbits?}
Removing $N$ points from $S^3$ gives $\pi_1(U)=0$ and
$\pi_2(U)\cong\Z^{N-1}$. By~\eqref{eq:seven-periods} the
connecting map $\pi_2(U)\to\Lambda$ sends the linking spheres
to the generators $v$ up to a common sign. The singular orbits
have codimension four, so adding them leaves $\pi_1$ and
$\pi_2$ unchanged.
Thus $M$ is simply connected and
\[
 b_2(M)=\operatorname{rank}\ker
 \bigl(\Z^{N-1}\longrightarrow\Z^4\bigr)=N-5.
\]
Since $b_2(X_p)=p$, we take $N=p+5$.

To identify $M$ up to diffeomorphism, suppose that a surjection
$\Lambda\to\Z^2$ sends each $v$ to a primitive vector.
Let $K_0$ be the kernel of the induced map
$T_\Lambda\to T^2$. This map is injective on each stabilizer
circle, so $K_0$ acts freely on $M$. Put
\[
 Y=M/K_0,\qquad \pi\colon Y\to S^3.
\]
Over $U$ the map $\pi$ is a principal $T^2$-bundle, so
\[
 TY|_{\pi^{-1}(U)}\cong\pi^*TU\oplus\underline{\R}^2
\]
is trivial. Since the omitted circles have
codimension four, $Y$ is spin. Thus Barden's
classification~\cite{BardenSeven} gives
$Y\cong\#^{\,N-3}(S^2\times S^3)$.

Factor $M\to Y$ into circle bundles $M\to W\to Y$.
Both $W$ and $M$ are simply connected and spin, and both
Euler classes are primitive. Applying~\cite[Theorem~C]{GRseven}
twice gives $M$ as a connected sum of products of spheres.
All degree-two classes on $W$ are pullbacks from $Y$,
so their pairwise cup products on $W$ vanish. The Gysin sequences give
\[
 b_3(M)=b_3(W)+b_2(W)=2(N-3)+(N-4)=3N-10.
\]
Since $b_2(M)=N-5$, we obtain $M\cong X_p$.

\smallskip
\noindent\emph{The equation on $S^3$.}
We seek a $T_\Lambda$-invariant metric $g$ and three-form
$\varphi$ on $M$ with $d\varphi=4*_\varphi\varphi$ and $g=g_\varphi$.
Equivalently, on the metric cone
$((0,\infty)\times M,dr^2+r^2g)$ we seek a parallel
$\mathrm{Spin}(7)$-form
\[
 \Phi=r^3\,dr\wedge\varphi+r^4*_\varphi\varphi .
\]
The torus fixes $r$, so the regular part of the cone quotient is
$(0,\infty)\times U$. We use the equations of Madsen and
Swann~\cite[Proposition~3.2 and Theorem~3.3]{MSseven} for
$d\Phi=0$. For the torus generators $U_i$ put $G_{ij}=g(U_i,U_j)$.
Contracting $\Phi$ with triples of generators gives $d\nu_i$.
In the coordinates $\nu_i$ the columns of $(r^2G)^{-1}$ must be
divergence free and their Lie brackets determine the curvature
of the torus connection.

We express $G$ in terms of a single unknown function $h$ on $S^3$.
 Write $n\colon S^3\hookrightarrow\R^4$
for the inclusion and $\sigma$ for the unit round metric.
For any function $f$ let $A_f=\nabla^2 f+fI$. Put
\[
 A=A_h,\qquad \tau=\left(\frac{16}{\det A}\right)^{1/5},
 \qquad w=\frac25\operatorname{tr}(A^{-1}A_\tau).
\]
We require $A>0$ and $w>0$ on $U$. With $E=dn$ the inclusion of
$T_nS^3$ in $\R^4$, set
\begin{equation}\label{eq:seven-metric}
 \begin{gathered}
 b=\tau n+\nabla\tau,\qquad G=\frac{bb^T}{w}+\tau EAE^T,\\
 g=\theta^T G\theta+\gamma,\qquad \gamma=\frac{w}{16\tau}A .
 \end{gathered}
\end{equation}
Here $\theta$ is a connection one-form on the principal
$T_\Lambda$-bundle over $U$, and $\gamma$ is the metric
on $U$, pulled back to the total space.
We take the multi-moment map on the cone to be
\[
 \nu=\frac{r^4}{\tau}n.
\]

For this choice the divergence equations hold identically.
The curvature $F$ is determined by $h$ and satisfies
\[
 16\,dF_h=-nP(h)\,\dvol_\sigma,\qquad
 P(h)=\operatorname{tr}(C A_t-C'A_\tau),
\]
where $t=\tau w$, $C=\operatorname{cof}A$ and
$C'=\left.\frac{d}{du}\right|_{u=0}\operatorname{cof}(A+uA_\tau)$.
Thus $F_h$ is closed on $U$ precisely when $P(h)=0$ there.
On the whole sphere the flux $2\pi v$ in~\eqref{eq:seven-periods}
gives a point source $2\pi v\,\delta_{n_v}$ for $dF_h$. Since
$v=|v|n_v$, we solve the scalar equation
\begin{equation}\label{eq:seven-scalar}
 P(h)=-32\pi\sum_{v\in\mathcal V}|v|\delta_{n_v}.
\end{equation}
Here $\delta_{n_v}$ is the unit point mass at $n_v$ and we
identify functions with densities using $\dvol_\sigma$.

\smallskip
\noindent\emph{Solving the equation.}
Separate the total weight $S$ from the distribution of the points
by putting
\[
 S=\sum_v|v|,\qquad \mu=\frac1S\sum_v |v|\delta_{n_v},
 \qquad \int_{S^3}n\,d\mu(n)=\frac1S\sum_v v=0 .
\]
We can solve~\eqref{eq:seven-scalar} whenever $\mu$ is sufficiently
close to the round probability measure $\mu_{\rm rd}$ in
$W^{-2,8/3}(S^3)$. The neighbourhood is independent of $S$ and
of the lattice. Given such a solution $h$, choose a connection $\theta$
on the principal $T_\Lambda$-bundle over $U$ with curvature
$F_h$. Equation~\eqref{eq:seven-metric} then gives the
metric $g$. Substituting $(r^2G)^{-1}$, $\theta$ and $\nu$
into the formula of Madsen and Swann~\cite[Proposition~3.2]{MSseven}
gives a parallel $\mathrm{Spin}(7)$-form $\Phi$ on the cone.
The nearly parallel three-form is
\[
 \varphi=\left.\iota_{\partial_r}\Phi\right|_{r=1}.
\]
Both $g$ and $\varphi$ extend smoothly across the $N$
singular orbits.

\smallskip
\noindent\emph{Infinitely many metrics on $X_p$.}
Fix a sufficiently large $p$ and take $\Lambda=\Z^4$
with standard basis $\bfe_1,\ldots,\bfe_4$.
We can choose $N=p+5$ period vectors with arbitrarily
large total weight $S$ while keeping $\mu$ sufficiently
close to $\mu_{\rm rd}$.
For the surgery below we also require each
$v=(a,b,c,d)$ to satisfy
\begin{equation}\label{eq:seven-primitive}
 \gcd(a,b+qd)=1\qquad(q\in\Z).
\end{equation}

To do so, fix a set $\mathcal V_0$ of generators of $\Z^4$
with sum zero and no opposite pair, and take
\[
 \mathcal V_\lambda=\mathcal V_0\cup
 \{\pm v_j(\lambda):1\le j\le m\},
 \qquad v_j(\lambda)=\lambda u_j+O(\sqrt\lambda),
\]
where $2m=N-|\mathcal V_0|$ and the directions
$u_j\in S^3$ are sufficiently uniformly distributed.

For all sufficiently large $\lambda$,
equation~\eqref{eq:seven-scalar} has a solution,
giving a nearly parallel $\mathrm G_2$-structure on $X_p$
with metric $g_\lambda$.
Since
\[
 \operatorname{Vol}(X_p,g_\lambda)\sim C\lambda^{-4}
\]
for some $C>0$, infinitely many of these metrics are
pairwise non-isometric.
Their Gromov--Hausdorff limit is $S^3$ with conical
singularities at $\pm u_1,\ldots,\pm u_m$.

\smallskip
\noindent\emph{Properness and the full symmetry group.}
A complete simply connected nearly parallel $\mathrm G_2$-manifold
which is not proper has automorphism group of rank at most
three~\cite[\S1]{RSseven}. Since $T_\Lambda$ preserves $\varphi$,
our structures are proper both before and after surgery.
Thus every isometry preserves $\varphi$ by
Section~\ref{sec:seven}.

We may choose the directions $u_j$ so that no nonidentity
linear map permutes the period vectors, even after adding
the pair $\pm\bfe_4/k$ in the surgery below.
Indeed, any such map must permute the unpaired vectors
$\mathcal V_0$. Since these vectors span $\R^4$, only finitely
many such maps are possible. We can exclude them all
by a small perturbation of the $u_j$.

We show that $T_\Lambda$ is its own normalizer in the
isometry group. Identifying each regular orbit's tangent
space with $\R^4$, we deduce from $\nu=r^4n/\tau$ that
\begin{equation}\label{eq:seven-restriction}
 \varphi|_{\calO_n}
 =-\frac4{\tau(n)}\iota_n\mathrm{vol}_{\R^4},
 \qquad \ker(\varphi|_{\calO_n})=\R n.
\end{equation}
An isometry normalizing $T_\Lambda$ induces a lattice
automorphism $D$ and, by~\eqref{eq:seven-restriction},
acts on the orbit space by
\[
 n\longmapsto (\det D)\frac{Dn}{|Dn|}.
\]
Since the isometry permutes the singular orbits and their
stabilizer circles, $(\det D)D$ permutes the period vectors.
Our choice of directions therefore gives $D=I$.

The isometry acts by translation on each regular fibre.
Since it preserves the horizontal distribution, the translation
is constant. Thus $T_\Lambda$ is its own
normalizer and hence equals the isometry group,
proving~\eqref{eq:seven-group}.

\subsubsection{Circle surgery from \texorpdfstring{$X_p$ to $X_{p+2}$}{Xp to Xp+2}}
\label{subsubsec:seven-surgery}
Fix one of the structures $\varphi$ just constructed on $X_p$.
In particular $\lambda$, the vectors $\mathcal V=\mathcal V_\lambda$ and
the metric $g_\varphi$ are now fixed. The circle $K$ generated
by $\bfe_4$ lies in the free two-torus given by projection onto
the first two coordinates. Consider the quotients
\[
 X_p\xrightarrow{\ \pi_K\ }B=X_p/K
       \xrightarrow{\ \pi\ }X_p/T^4=S^3 .
\]
Over a regular value $n$ the four-torus $\calO_n$ in $X_p$
projects to the three-torus $L_n=\calO_n/K=\pi^{-1}(n)$ in $B$.

\smallskip
\noindent\emph{Which two three-tori?}
By Section~\ref{subsec:seven-choice} we seek the orbits $L_n$
which are Lagrangian for the two-form $\omega$ on $B$.
Let $Z$ generate $K$ with period $2\pi$, put $s=|Z|$ and let
$\widehat\rho$ be the imaginary part of the complex volume form
on $B$. The definition of $\omega$ and Cartan's formula give
\[
 \pi_K^*(s\omega)=\iota_Z\varphi,\qquad d(s\omega)=4s\widehat\rho .
\]
Thus $\omega|_{L_n}=0$ still implies $\widehat\rho|_{L_n}=0$
as in the proof of~\eqref{eq:seven-lagrangian}.

The pullback of $s\omega|_{L_n}$ to $\calO_n$ is the contraction
of $\varphi|_{\calO_n}$ with $\bfe_4$. By~\eqref{eq:seven-restriction},
\[
 \omega|_{L_n}=0
 \quad\Longleftrightarrow\quad
 \bfe_4\in\ker(\varphi|_{\calO_n})=\R n
 \quad\Longleftrightarrow\quad n=\pm\bfe_4 .
\]
Both points are regular since $K$ acts freely, so the two
surgery tori are $L_\pm=\pi^{-1}(\pm\bfe_4)$. The inverse image
under $\pi$ of an arc joining the points and avoiding the singular
values is a cylinder with ends $L_+$ and $L_-$. With the same
torus orientation the two ends are homologous, so opposite linking
degrees satisfy~\eqref{eq:seven-charge}.

\smallskip
\noindent\emph{The twist and the two fillings.}
For a large positive integer $k$ divide $X_p$ by $\Z_k\subset K$. The
period of $Z$ drops from $2\pi$ to $2\pi/k$. Thus $\bfe_4/k$
generates the short circle $K/\Z_k$ with period $2\pi$ and
the new torus is $T_{\Lambda_k}$, where
\[
 \Lambda_k=\Z\bfe_1+\Z\bfe_2+\Z\bfe_3+\Z\,\frac{\bfe_4}{k}.
\]
The original vectors remain primitive in $\Lambda_k$ since their
first two coordinates are coprime.

\begin{figure}[!htbp]
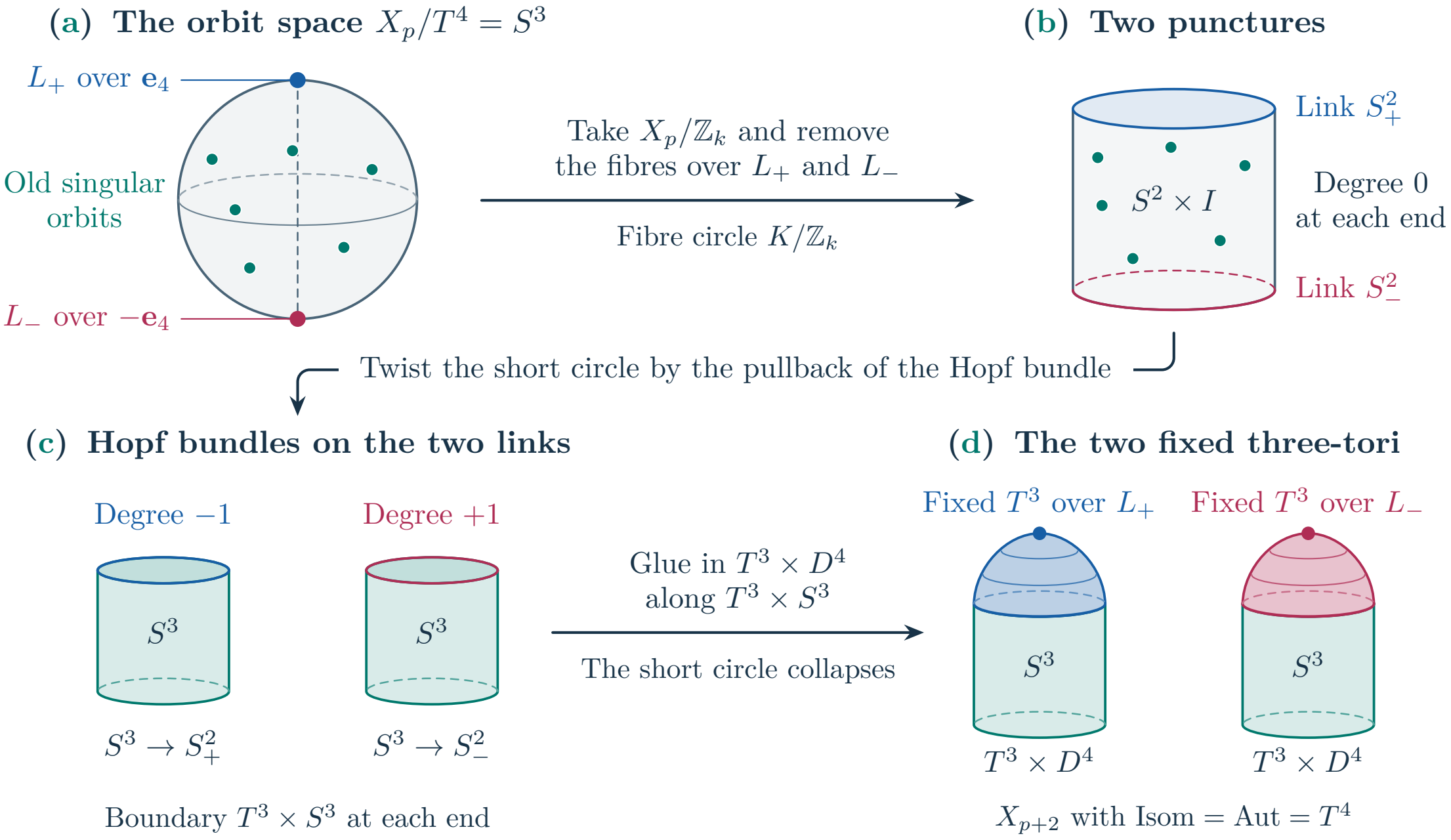

\phantomsection\label{flow:seven-I}%
  \begingroup
  \centering
  \input{figures/selected/art}%
  \input{figures/selected/sphere-art}%
  \input{figures/selected/reverse-art}%
  \noindent\resizebox{\linewidth}{!}{\ignorespaces\input{figures/seven/art}\input{figures/seven/I}\unskip}\par
  \endgroup

\caption{Surgery over the two points of $S^3$. The green points
represent old singular orbits. In (b) $I$ is the interval between
the cuts. Panels (c) and (d) show one normal slice at each end.
Each normal Hopf three-sphere bounds a four-ball whose centre
is fixed by the short circle.}\label{fig:seven-I}
\end{figure}

Near either point $\pi$ is the projection $T^3\times D^3\to D^3$.
Removing the preimages of $L_\pm$ under
$X_p/\Z_k\to B$ amounts to removing the two regular
$T^4$-orbits over $n=\pm\bfe_4$. The short circle bundle extends over each normal
ball and hence has degree zero on its boundary two-sphere. Twist the bundle by the pullback of the Hopf line
bundle under
\[
 B\setminus(L_+\sqcup L_-)\xrightarrow{\ \pi\ }
 S^3\setminus\{\pm\bfe_4\}\cong S^2\times(-1,1)
 \xrightarrow{\ \mathrm{pr}_1\ } S^2 .
\]
The outward linking spheres represent opposite classes in the
cylinder. Choose the orientation of $S^2$ so that the degrees
at the two points are $-1$ and $+1$, respectively.
The short circle now gives the Hopf fibration on each normal
sphere. We fill both ends as in Figure~\ref{fig:seven-I}.

Since the twist is trivial near the original singular orbits,
the period vectors after surgery are
\[
 \mathcal V_k'=\mathcal V\cup\{\pm\bfe_4/k\}.
\]
These period vectors generate $\Lambda_k$ and sum to zero.
To obtain a free two-torus action, use the projection
\[
 \Lambda_k\longrightarrow\Z^2,\qquad
 (a,b,c,d)\longmapsto(a,b+kd).
\]
The projection sends the new vectors to $(0,\pm1)$ and the
original ones to primitive vectors by~\eqref{eq:seven-primitive}.
Since there are now $p+7$ singular orbits, the topological
calculation in Section~\ref{subsubsec:seven-direct} gives
$X_{p+2}$ with $(b_2,b_3)=(p+2,3p+11)$.

\smallskip
\noindent\emph{The metric after surgery.}
The two new period vectors have length $1/k$, so the
normalized measure becomes
\[
 \mu_k'=\frac{S\mu+k^{-1}(\delta_{\bfe_4}+\delta_{-\bfe_4})}
 {S+2/k}
 \longrightarrow\mu\qquad\text{in }W^{-2,8/3}(S^3).
\]
Thus for all sufficiently large $k$ we can again
solve~\eqref{eq:seven-scalar}.
By the same symmetry argument, we obtain proper
nearly parallel $\mathrm G_2$-structures $\varphi_k$
on $X_{p+2}$ with
\[
 \operatorname{Isom}(X_{p+2},g_{\varphi_k})
 =\Aut(X_{p+2},\varphi_k)=T_{\Lambda_k}\cong T^4.
\]

As $k\to\infty$, the metrics collapse in the Gromov--Hausdorff
topology to $X_p/K$ with its quotient metric, and
\[
 \operatorname{Vol}(X_{p+2},g_{\varphi_k})
 \sim\frac1k\operatorname{Vol}(X_p,g_\varphi).
\]
Hence infinitely many of these metrics are pairwise non-isometric.

\end{document}